\documentclass[11pt,letterpaper]{article}
\usepackage{amsmath,mathtools,amsthm,amssymb}
\usepackage{txfonts}
\usepackage[authoryear,round]{natbib}
\usepackage[margin=1in]{geometry}
\usepackage{multirow,tabularx}
\usepackage{graphicx,booktabs,array,enumitem}
\usepackage{microtype}
\usepackage{needspace}
\usepackage{xcolor}
\usepackage[colorlinks=true,linkcolor=blue!45!black,citecolor=blue!45!black,urlcolor=blue!45!black]{hyperref}
\newcommand{\B}{\mathcal B}
\newcommand{\Rcal}{\mathcal R}
\newcommand{\Pz}{\mathbf P_0}

\newcommand{\norm}[1]{\lVert #1\rVert}
\newcommand{\toP}{\xrightarrow{\mathbf P_0}}
\DeclareMathOperator{\Var}{Var}
\DeclareMathOperator{\Cov}{Cov}
\DeclareMathOperator*{\argmax}{arg\,max}
\DeclareMathOperator{\dist}{dist}
\newcommand{\X}{\mathcal X}
\newcommand{\cT}{\overline\Theta}
\newcommand{\ms}{\mathsf M}
\newcommand{\lz}{\ell_0}
\providecommand{\T}{\mathsf T}
\providecommand{\paragraph}[1]{\par\Needspace{3\baselineskip}\addvspace{6pt}\noindent\textit{#1}\enspace}
\setlist[enumerate]{itemsep=2pt,topsep=4pt,leftmargin=*}
\setlist[itemize]{itemsep=2pt,topsep=4pt,leftmargin=*}
\allowdisplaybreaks[2]
\graphicspath{{figures/}}

\theoremstyle{plain}
\newtheorem{theorem}{Theorem}
\newtheorem{lemma}{Lemma}
\newtheorem{corollary}{Corollary}
\newtheorem{proposition}{Proposition}

\theoremstyle{definition}
\newtheorem{assumption}{Assumption}
\newtheorem{remark}{Remark}

\hypersetup{pdftitle={Uniform inference for Bayesian prediction and model comparison},
pdfauthor={David Kepplinger, Anand N. Vidyashankar and Dipak K. Dey}}
\title{Uniform inference for Bayesian prediction and model comparison}
\author{David Kepplinger\thanks{Department of Statistics, George Mason University, Fairfax, Virginia, U.S.A. \texttt{dkepplin@gmu.edu}}
\qquad Anand N. Vidyashankar\thanks{Department of Statistics, George Mason University, Fairfax, Virginia, U.S.A. \texttt{avidyash@gmu.edu}}
\qquad Dipak K. Dey\thanks{Department of Statistics, University of Connecticut, Storrs, Connecticut, U.S.A. \texttt{dipak.dey@uconn.edu}}}
\date{}
\begin{document}
\maketitle
\begin{abstract}
Generalized Bayesian prediction depends on the scoring rules used for
posterior updating and predictive evaluation. We develop uniform
inference for posterior means and modes, predictive densities and
leave-one-out predictive utilities along compact score paths.
Under misspecification, posterior concentration is established through
separation and prior-averaged empirical control on potentially
noncompact parameter spaces. Local curvature is derived from the
Bregman score, yielding uniform posterior Gaussian approximations and
joint sampling limits for the expected and maximum generalized
a posteriori estimators. Predictive densities admit limits in
model-specific Banach spaces, and actual posterior-predictive
leave-one-out utilities have a uniform influence representation.
The fitting contribution vanishes under matched updating and
evaluation and is retained under mismatch. A common multiplier
process preserves dependence across models and score indices,
providing paired simultaneous bands, confidence sets for
population-optimal models and inference for transverse ranking
switches. A noncompact normal example verifies the conditions
through the logarithmic endpoint.
\end{abstract}
\section{Introduction}\label{m:sec:introduction}

When candidate statistical models are misspecified, standard Bayesian updating based on the logarithmic score can be highly sensitive to tail discrepancies or outlying observations.
Generalized Bayesian inference can mitigate this sensitivity by replacing the log-likelihood with a suitable scoring rule, such as a beta score that downweights poorly fitted observations \citep{bissiri16,ghoshbasu16,choi}.
Predictive model comparison then involves two distinct scoring choices.
An updating score governs how each model's posterior is formed, whereas a possibly different evaluation score measures the quality of its posterior predictive density.
For instance, an analyst may update models robustly so extreme observations do not distort parameter estimates, yet evaluate forecasts under the logarithmic score or compare rankings across a spectrum of tail sensitivities.

\citet*{choi} establish consistency of such Bregman-score comparisons for fixed updating and evaluation rules.
In practice, however, a single score pair is rarely fixed in advance.
Investigators typically inspect posterior estimates, predictive densities and leave-one-out (LOO) rankings across a range of scoring indices before choosing which model and score pair to retain.
Pointwise asymptotics at a fixed index do not in general justify inference after exploring a tuning region; the inferential object is the entire indexed family of posteriors, predictions and predictive utilities.

Valid inference across this family confronts three interconnected phenomena.
First, under misspecification, each model's population target can vary continuously with the updating score.
Second, the conditional spread of a generalized posterior need not match the repeated-sampling uncertainty of its center, and under mismatched updating and evaluation scores, parameter-estimation error does not cancel from the predictive utility.
Third, because all summaries and comparisons use the same sample, they are strongly dependent across models and score indices.
Ignoring simultaneous exploration can lead to undercoverage, whereas ignoring positive cross-model covariance can produce unnecessarily wide intervals.

Our objective is to develop a uniform asymptotic theory linking posterior concentration, within-model estimation, prediction and predictive model comparison, thereby facilitating inference over a compact region of Bregman updating and evaluation scores.
The models may all be misspecified and the parameter spaces can be noncompact.
Only the score-index region must be compact.
Within each model, we study the expected generalized a posteriori estimator (EGAP), the maximum generalized a posteriori estimator (MGAP) and the posterior predictive density.
Across models, we study the actual LOO predictive utility, evaluating each model's deleted posterior predictive mixture rather than a plug-in density.

A classical measure of concentration on the real line is the L\'evy concentration function $Q_P(h)=\sup_x P([x,x+h])$, $h>0$ \citep{levy1937}.
Our concentration problem specifies the center of the neighborhood, namely the population target determined by the updating score. For model $k$ at index $b$, denote this target by $\theta_{k,b}^\star$ and its posterior by $\Pi_{n,k,b}$. Posterior concentration along the tuning path means that, for every $\delta>0$,
\[
 \max_k\sup_{b\in\B}\Pi_{n,k,b}
 \{\theta:\|\theta-\theta_{k,b}^\star\|>\delta\}
 \longrightarrow_{\mathbf P_0}0 .
\]
In one dimension this in particular forces the L\'evy concentration function of each posterior to tend to one at every fixed positive interval length, uniformly over the path. Our concentration argument uses ideas from consistency analysis on noncompact parameter spaces: separation of population score optima, control of empirical score contrasts, and prior mass near the targets. The resulting exponential exterior bounds provide the global control needed for local posterior approximations and predictive asymptotics.

Our first theoretical contribution establishes uniform within-model posterior and predictive asymptotics on potentially noncompact parameter spaces.
Under global separation and local Bregman curvature conditions, we prove uniform posterior concentration and a uniform total-variation Gaussian approximation across the updating path.
The EGAP, MGAP and empirical score maximizer then share a first-order Gaussian process limit under their respective tail conditions, and predictive densities have limits in model-specific Banach spaces.
A common empirical process preserves cross-model and cross-index covariance.

Our second contribution passes from actual LOO posterior predictive mixtures to a tractable joint comparison process valid through the logarithmic endpoint.
We prove that posterior averaging and LOO deletion are jointly negligible at the root-$n$ scale under relative-density conditions tailored to the unbounded logarithmic score.
The resulting uniform influence representation splits utility fluctuations into a direct evaluation-score term and a fitting term from parameter estimation.
Population stationarity eliminates the fitting term at first order when scores match, whereas under mismatch it persists in the joint covariance and must be retained.

This process representation supports a common-multiplier bootstrap using the same weights across all models and indices.
Preserving this dependence yields studentized simultaneous confidence bands for paired utility differences and simultaneous model confidence sets that retain coverage at data-selected score pairs within the fixed region.
Along smooth one-dimensional score paths, we also derive inference for transverse ranking switches.
We allow population utilities to cross along regular within-model target paths.
An analysis of 2024 National Center for Health Statistics singleton birthweights across four location--scale families and $225$ beta-score pairs illustrates how model separation and finite-sample tail behavior vary across the tuning grid.

Posterior concentration under misspecification dates to \cite{berk66,bunke98}; fixed generalized and quasi-posterior asymptotics are developed by \cite{chernohong03,kleijn12,muller13,miller}. Proper scoring rules and their estimating equations are discussed by \cite{gneiting07,dawid}, and robustness tuning by \cite{warwick05,yonekura23,jewson22}. Our noncompact concentration argument builds on \cite{kv}, while our joint and multiplier limits use empirical-process theory \citep{vw,diao14}.
Scoring-rule Bayesian model comparison is studied by \cite{dawidmusio15,shao19}; Bayesian LOO computation and uncertainty by \cite{vehtari17,sivula25}. Related cross-validation inference and confidence sets include \cite{bayle20,austernzhou25,lei20,kissel22,zhang24}; see also \cite{west96,giacomini06,white00,hansen05,hansen11,mogstad24} for predictive ability and model comparison.
\citet{choimiller26} quantify uncertainty in KL-based model comparison by treating likelihood values as data.
Here we analyze the full updating--evaluation family together with its dependence on the estimator and predictive processes. Our target is the best population predictive utility within the specified model collection at each pair of scores, without assuming any model is correctly specified.

\section{Predictive comparison across scoring rules}\label{m:sec:setup}
\subsection{Models and the score path}
Let $X_1,\ldots,X_n$ be independent with common distribution $P_0$, and put $P_n=n^{-1}\sum_{i=1}^n\delta_{X_i}$ and $\mathbb G_n=\sqrt n(P_n-P_0)$.
For integrable $h$, write $P_0h=\int h\,dP_0$, and let $\mathbf P_0$ denote probability under the joint law of the observations.
For $k=1,\ldots,K$, $K<\infty$, let $\{f_{k,\theta}:\theta\in\Theta_k\subseteq\mathbb R^{d_k}\}$ be densities relative to a common $\sigma$-finite measure $\mu$, with proper prior $\Pi_k$.
These postulated models may be nested, nonnested or all misspecified.

Let $\{\phi_b:b\in\B\}$ be differentiable convex divergence generators, where $\B=[b_-,b_+]$ is compact.
Put $m_b(v)=v\phi_b'(v)-\phi_b(v)$ and define
\begin{equation}\label{m:eq:score}
 S_b(f,x)=\phi_b'(f(x))-\int m_b(f(y))\,d\mu(y),
 \qquad s_{k,b}(\theta,x)=S_b(f_{k,\theta},x),
\end{equation}
whenever the expressions are defined.
Larger scores are preferred.
If $P_0$ has true density $g$ and the terms are finite,
\begin{equation}\label{m:eq:regret}
 P_0\{S_b(g)-S_b(f)\}
 =\int\{\phi_b(g)-\phi_b(f)-\phi_b'(f)(g-f)\}\,d\mu
 =D_{\phi_b}(g,f)\ge0.
\end{equation}
Importantly, the score is computed without knowing $g$.
We refer to the map $b\mapsto(S_b,D_{\phi_b})$ as the tuning path.
Changing $b$ can change the best-fitting parameter under misspecification.
Compactness of $\B$ does not impose compactness on $\Theta_k$.

For the beta family of \cite{choi}, with $\B\subset(0,\infty)$, the Bregman regret for $b>1$ equals $1/b$ times the density power divergence of \citet{basu98} at exponent $b-1$. We retain the score scaling of \cite{choi}, since scaling affects posterior spread. The generators are
\[
 \phi_b(v)=
 \begin{cases}v^b/\{b(b-1)\},&b\ne1,\\
 v\log v,&b=1,\end{cases}
 \qquad \phi_b''(v)=v^{b-2},\qquad m_b(v)=v^b/b .
\]
Here $\phi_b(0)=0$ by continuity.
At $b=1$ the score is $\log f(x)$ and the regret is Kullback--Leibler divergence.
For $b>1$, $S_b(f,x)=f(x)^{b-1}/(b-1)-b^{-1}\int f^b\,d\mu$.
Thus $b=1$ places full weight on low-density tail observations, whereas $b>1$ downweights poorly fitted observations and limits their influence on posterior updating and predictive evaluation.
In calculations involving $b=1$ we use its centered version
\begin{equation}\label{m:eq:centered-beta}
 S_b^c(f,x)=
 \frac{f(x)^{b-1}-1}{b-1}
 -\frac1b\left\{\int f^b\,d\mu-1\right\},\quad b>1;
 \qquad S_1^c(f,x)=\log f(x).
\end{equation}
For $b>1$ this subtracts the forecast-independent constant $1/\{b(b-1)\}$ and changes neither posterior weights nor comparisons at a fixed index.
Its limit is the logarithmic score whenever $f(x)>0$ and $\int f^b\,d\mu\to1$.
At $b=2$ the uncentered score is $f(x)-\tfrac12\int f^2\,d\mu$, with regret $\tfrac12\|g-f\|_{L_2(\mu)}^2$.
We suppress the superscript $c$ when using the centered convention.

\subsection{Generalized posterior, EGAP and MGAP}
For model $k$ and updating index $b$, the cumulative score is
\[
 nP_ns_{k,b}(\theta)
 =\sum_{i=1}^n s_{k,b}(\theta,X_i)
 =\sum_{i=1}^n\phi_b'(f_{k,\theta}(X_i))
       -n\int m_b(f_{k,\theta})\,d\mu .
\]
The last equality uses the uncentered score.
Centering only adds a term independent of $\theta$.
Define
\begin{equation}\label{m:eq:posterior}
 \Pi_{n,k,b}(d\theta)=
 \frac{\exp\{nP_ns_{k,b}(\theta)\}\Pi_k(d\theta)}
 {\int_{\Theta_k}\exp\{nP_ns_{k,b}(v)\}\Pi_k(dv)} .
\end{equation}
The normalizers of all full and deleted posteriors considered below are assumed finite and strictly positive.
Thus $\Pi_{n,k,b}\ll\Pi_k$.
An observation-dependent reference independent of $\theta$ can be subtracted before exponentiation, permitting integrable contrasts even when individual population scores have infinite means.

The expected generalized a posteriori estimator and maximum generalized a posteriori estimator are, respectively,
\begin{equation}\label{m:eq:egap-mgap}
 \theta^E_{n,k,b}=\int_{\Theta_k}\theta\,\Pi_{n,k,b}(d\theta),
 \qquad
 \theta^M_{n,k,b}\in\argmax_{\theta\in\Theta_k}\pi_{n,k,b}(\theta),
\end{equation}
whenever the mean and an attained measurable mode exist.
Here $\pi_{n,k,b}$ is a posterior density relative to the Lebesgue measure in the stated parameter coordinates.
The MGAP therefore maximizes $nP_ns_{k,b}+\log\pi_k$ when the prior has density $\pi_k$.
We also use an empirical score fit $\widehat\theta_{n,k,b}\in\argmax_\theta P_ns_{k,b}(\theta)$.
The local results specify the required stationarity.
For the beta family at $b=1$, \eqref{m:eq:posterior} is ordinary Bayes, and the EGAP and MGAP are the posterior mean and mode.

Prediction averages the model densities, giving
\begin{equation}\label{m:eq:predictive}
 p_{n,k,b}(y)=\int_{\Theta_k}f_{k,\theta}(y)\,
                          \Pi_{n,k,b}(d\theta).
\end{equation}
This mixture generally differs from the density evaluated at the EGAP or MGAP.
Varying $b$ produces posterior, estimator and predictive-density paths.

\subsection{Population targets and predictive utilities}
For each $k,b$, assume a unique population optimum $\theta^\star_{k,b}$ with finite contrast
\[
 C_{k,b,\theta}(x)=s_{k,b}(\theta^\star_{k,b},x)-s_{k,b}(\theta,x),
 \qquad d_{k,b}(\theta)=P_0C_{k,b,\theta}>0
 \quad(\theta\ne\theta^\star_{k,b}).
\]
Put $R_{n,k,b}(\theta)=P_nC_{k,b,\theta}$ and $q_{k,b}=f_{k,\theta^\star_{k,b}}$.
When absolute expected scores exist, $\theta^\star_{k,b}$ maximizes $P_0s_{k,b}$.
If the regret identity applies, $d_{k,b}(\theta)$ is $D_{\phi_b}(g,f_{k,\theta})-D_{\phi_b}(g,q_{k,b})$.
The model optimum need not equal the true density.

Let $u=(a,b)\in\Rcal\subseteq\B^2$, where $\Rcal$ is compact.
Update with $b$ and evaluate with $a$.
With $p^{(-i)}_{n-1,k,b}$ computed after deleting $X_i$, define
\begin{equation}\label{m:eq:utilities}
 \widehat U_{n,k}(u)
 =\frac1n\sum_{i=1}^n S_a(p^{(-i)}_{n-1,k,b},X_i),
 \qquad U_k(u)=P_0S_a(q_{k,b},\cdot).
\end{equation}
Utilities are finite, or defined after subtracting a common reference so that the resulting scores are integrable.
At each evaluation index $a$, this reference is the same across models and updating indices $b$, in both empirical and population comparisons.
The empirical winner and the population-optimal set are
\[
 \widehat k_n(u)\in\argmax_k\widehat U_{n,k}(u),
 \qquad \mathcal K_\star(u)=\argmax_k U_k(u).
\]
A fixed measurable rule selects $k_\star(u)\in\mathcal K_\star(u)$ and resolves empirical ties.
Under matching, both indices are identical, i.e., $a=b$, whereas under mismatch, $a$ evaluates the density learned with $b$.
At fixed $(a,b)$, maximizing $U_k$ minimizes $D_{\phi_a}(g,q_{k,b})$ whenever these divergences are finite.

The process results concern continuous, separated within-model target paths with positive local curvature, and crossings between different models' utilities are explicitly permitted.
However, a discontinuous change of the global population optimizer within a model is outside these regular-path results.
All processes are taken to be measurable, or are interpreted in outer probability with tight separable limits \cite{vw}.

We treat the normalization of the score as fixed.
Multiplication of an updating score by $w_b>0$ preserves its population and empirical optima but scales the asymptotic posterior precision in Section~\ref{m:sec:posterior-approx} by $w_b$.
The sampling sandwich covariance is unchanged and related learning-rate calibration is studied by \cite{lyddon19,syringmartin19}.
Numerical utilities under different evaluation scores are not presumed comparable across $a$.
\section{Uniform posterior and estimator limits}\label{m:sec-posterior}

Predictive comparison requires control of what each posterior learns as the updating score varies.
We first establish concentration without a compact parameter space, and then determine the local posterior law and the sampling laws of the EGAP and MGAP.

In the following we fix a model and suppress $k$ for notational simplicity.
Write $C_{b,\theta}=s_b(\theta_b^\star)-s_b(\theta)$, $d_b(\theta)=P_0C_{b,\theta}$ and $R_{n,b}(\theta)=n^{-1}\sum_{i=1}^n C_{b,\theta}(X_i)$.
For $\delta>0$, let $A_{b,\delta}=\{\theta:\|\theta-\theta_b^\star\|\ge\delta\}$ and $A_\delta=\{(b,\theta):b\in\B,\theta\in A_{b,\delta}\}$.
Centering the cumulative score at its population target gives
\begin{equation}\label{m:eq-centered-posterior}
 \frac{d\Pi_{n,b}}{d\Pi}(\theta)
 =\frac{e^{-nR_{n,b}(\theta)}}{Z_{n,b}},
 \qquad Z_{n,b}=\int e^{-nR_{n,b}(v)}\,\Pi(dv).
\end{equation}
The density ratio below refers to this version.
All posteriors under consideration have finite, strictly positive normalizers.

\subsection{Concentration without compactness}

The following conditions separate control of the exterior from control of the posterior normalizer.
The exterior argument uses classical separation ideas \citep{wald49,huber67,perlman72} and the noncompact consistency approach of \citet[Theorem~3.6 and Remark~3.7]{kv}.
Specifically, part \textup{(i)} bounds score contrasts from below over the entire noncompact exterior using finitely many positive-mean functions, while part \textup{(ii)} uses local prior averages near the target path to lower-bound the posterior normalizer uniformly in $b$.

\begin{assumption}[Global concentration]\label{m:ass-global}
\textup{(i)} For each nonempty $A_\delta$, use either the contrast $C_{b,\theta}$ or the normalized contrast $C_{b,\theta}/\{1+d_b(\theta)\}$ (the choice is fixed for that exterior), denoted $C^*_{b,\theta}$. Then there are finitely many $\ell_{\delta,j}\in L^1(P_0)$ such that $c_\delta:=\min_j P_0\ell_{\delta,j}>0$ and, for every $(b,\theta)\in A_\delta$, some $j$ satisfies $C^*_{b,\theta}\ge\ell_{\delta,j}$ on a common $P_0$-full set.

\textup{(ii)} For every sufficiently small $\eta>0$, finitely many compact intervals $I_{\eta,j}$ cover $\B$, and there are parameter balls $B_{\eta,j}$ with positive prior mass such that
\[
 \sup_{b\in I_{\eta,j}}\sup_{\theta\in B_{\eta,j}}d_b(\theta)
 \le\eta.
\]
Put $\nu_{\eta,j}=\Pi(\,\cdot\mid B_{\eta,j})$ and $h_{\eta,j,b}=\int C_{b,\theta}\,\nu_{\eta,j}(d\theta)$.
For every $j$ and $b\in I_{\eta,j}$, assume $P_0\int |C_{b,\theta}|\,\nu_{\eta,j}(d\theta)<\infty$, so that the local prior and $P_0$ averages can be interchanged.
On a common $P_0$-full set, $b\mapsto h_{\eta,j,b}(x)$ is continuous on $I_{\eta,j}$ and its supremum in absolute value has an $L^1(P_0)$ envelope.
Write $m_\eta=\min_j\Pi(B_{\eta,j})>0$.
\end{assumption}

Part (i) covers the entire exterior, including sequences escaping all bounded parameter regions.
Both choices imply population separation and, eventually almost surely, $\inf_{A_\delta}R_{n,b}\ge\min_j P_n\ell_{\delta,j}\to c_\delta$: in the normalized case multiply by $1+d_b(\theta)\ge1$ once the lower averages are positive.
In part (ii), continuity of the target path and of the regret near its graph, together with local prior support, supplies the fixed balls and intervals.
The continuity and envelope conditions on their prior averages yield the required uniform law.
A local integrable contrast envelope also supplies the stated Fubini condition.

\begin{theorem}[Uniform consistency]\label{m:thm-consistency}
Under Assumption~\ref{m:ass-global}\textup{(i)}, any measurable fit satisfying
\[
 \sup_b\{R_{n,b}(\widehat\theta_{n,b})
                  -\inf_\theta R_{n,b}(\theta)\}\longrightarrow0
 \quad\hbox{almost surely}
\]
is uniformly consistent for $\theta_b^\star$, defined in Section~\ref{m:sec:setup}.
Convergence in probability of this deficit gives consistency in probability.
If part \textup{(ii)} also holds, then for every nonempty $A_\delta$, sufficiently small $\eta<c_\delta$, and $0<\kappa_\delta<c_\delta-\eta$, eventually almost surely,
\begin{equation}\label{m:eq-posterior-exterior}
 \sup_{(b,\theta)\in A_\delta}
 \frac{d\Pi_{n,b}}{d\Pi}(\theta)
 \le m_\eta^{-1}e^{-n\kappa_\delta}.
\end{equation}
Consequently $\sup_b\Pi_{n,b}(A_{b,\delta})\to0$ almost surely.
\end{theorem}

\begin{proof}
An exterior fit has criterion deficit at least $\inf_{A_\delta}R_{n,b}$ because $R_{n,b}(\theta_b^\star)=0$.
Part (i) therefore proves the fit assertion.
For each fixed $j$, a finite $t$-net of $I_{\eta,j}$ gives
\[
 \sup_{b\in I_{\eta,j}}|(P_n-P_0)h_{\eta,j,b}|
 \le\max_l|(P_n-P_0)h_{\eta,j,b_l}|+(P_n+P_0)\omega_{j,t},
\]
where $\omega_{j,t}(x)=\sup_{|b-c|\le t}|h_{\eta,j,b}(x)-h_{\eta,j,c}(x)|$, with both indices in $I_{\eta,j}$.
The strong law and dominated convergence imply that the left side tends to zero almost surely, first letting $n\to\infty$ and then $t\downarrow0$.
There are finitely many $j$, and $P_0h_{\eta,j,b}\le\eta$.
For $b\in I_{\eta,j}$, Jensen's inequality now gives
\[
 Z_{n,b}\ge\Pi(B_{\eta,j})
       \int e^{-nR_{n,b}}\,d\nu_{\eta,j}
 \ge m_\eta e^{-nP_nh_{\eta,j,b}}.
\]
Combining this bound with the exterior lower bound proves \eqref{m:eq-posterior-exterior}.
Integration with respect to $\Pi$ proves concentration.
\end{proof}

\begin{corollary}[EGAP and MGAP consistency]\label{m:cor-center-consistency}
Under Theorem~\ref{m:thm-consistency}, the EGAP is uniformly consistent if $\int\|\theta\|\,\Pi(d\theta)<\infty$ and $\sup_b\|\theta_b^\star\|<\infty$.
Separately, if the prior has a specified bounded Lebesgue density $\pi$ with $\inf_b\pi(\theta_b^\star)>0$, any attained measurable global MGAP is uniformly consistent.
These conclusions hold almost surely, or in probability when the input bounds hold in probability.
\end{corollary}

For the mean, split the posterior integral at $A_{b,\delta}$ and use \eqref{m:eq-posterior-exterior}.
For the mode, compare $\pi(\theta)e^{-nR_{n,b}(\theta)}$ on the exterior with $\pi(\theta_b^\star)$.
These separate tail arguments are given in Corollary~\ref{cor:summcons}.
Direct uniform control of the weighted posterior tail or of the exterior posterior-density heights can replace the respective prior restrictions.

For illustration, consider a $N(\theta, 1)$ distribution with density $f_\theta$, using the logarithmic score. Finite expected score contrasts are equivalent to $P_0|X|<\infty$.
Writing $m=P_0X$, direct calculation gives
\[
 d(\theta)=\tfrac12(\theta-m)^2,\qquad
 \sup_{\theta\in\mathbb R}
 \frac{|R_n(\theta)-d(\theta)|}{1+d(\theta)}
 =\frac{|\bar X_n-m|}{\sqrt2}\longrightarrow0
 \quad\hbox{almost surely}.
\]
Together with local prior support, these bounds give the same numerator--denominator argument, although the unnormalized discrepancy has infinite supremum whenever $\bar X_n\ne m$.
Section~\ref{ex:normal-path} verifies the full noncompact beta-score path, including logarithmic updating and evaluation, for the normal location working family under finite centered Gaussian scale mixtures.

\subsection{Local curvature and posterior approximation}\label{m:sec:posterior-approx}
Throughout, $\nabla_\theta$ denotes the gradient of a scalar function, $D_\theta$ denotes the Jacobian of a vector-valued function and $D_\theta^2$ denotes the Hessian matrix with respect to $\theta$.
Put $\psi_b(\theta,x)=\nabla_\theta s_b(\theta,x)$ and $\psi_b^\star=\psi_b(\theta_b^\star,\cdot)$.
The following primitive local conditions concern a neighborhood of the target path.
Part (i) justifies differentiating the Bregman score under the integral, part (ii) supplies the $L^2$ regularity needed for uniform empirical-process equicontinuity of the score gradient and part (iii) ensures positive local curvature along the target path.

\begin{assumption}[Local family regularity]\label{m:ass-local}
The parameter space is open, $b\mapsto\theta_b^\star$ is continuous, and its image $\Theta_\star$ has a closed $\rho$-neighborhood $\Theta_\star^\rho\subset\Theta$.
The following three conditions hold on $\mathcal T=\B\times\Theta_\star^\rho$.
\begin{enumerate}
\item[(i)] The density versions used in the score are twice continuously differentiable in $\theta$ on a common $(\mu+P_0)$-full set.
The derivatives $\phi_b''$ and $\phi_b'''$ exist at the attained density values and have jointly continuous representatives.
Write
\[
 u_{b,\theta}=\phi_b''(f_\theta)\nabla_\theta f_\theta,
 \qquad m_{b,\theta}=\int f_\theta u_{b,\theta}\,d\mu.
\]
The functions $u,D_\theta u$ have $P_0$-almost-everywhere continuous versions on $\mathcal T$ and $L^1(P_0)$ envelopes.
The integrands $f_\theta u,D_\theta(f_\theta u)$ have $\mu$-almost-everywhere continuous versions and $L^1(\mu)$ envelopes, justifying differentiation of $\Psi_b(\theta):=P_0u_{b,\theta}-m_{b,\theta}$.
\item[(ii)] At one anchor, $u_{b_0,\theta_0}\in L^2(P_0)$, for some $\kappa\in(0,1]$, $L_b,L_\theta\in L^2(P_0)$ and $C_b,C_\theta<\infty$, uniformly on $\mathcal T$,
\begin{align*}
 \|u_{b,\theta}(x)-u_{c,\vartheta}(x)\|
 &\le L_b(x)|b-c|^\kappa+L_\theta(x)\|\theta-\vartheta\|,\\
 \|m_{b,\theta}-m_{c,\vartheta}\|
 &\le C_b|b-c|^\kappa+C_\theta\|\theta-\vartheta\|.
\end{align*}
The bounds hold on a common $P_0$-full set.
\item[(iii)] The matrices $J_b=-D_\theta \Psi_b(\theta_b^\star)$ are symmetric and positive definite.
\end{enumerate}
\end{assumption}

Since $m_b'(v)=v\phi_b''(v)$, the score gradient is
\begin{equation}\label{m:eq-score-gradient}
 \psi_b(\theta,x)=u_{b,\theta}(x)-m_{b,\theta},
 \qquad P_0\psi_b^\star=0.
\end{equation}
When $P_0$ has true density $g$, population differentiation gives, with $f=f_{\theta_b^\star}$ and all derivatives evaluated at the target,
\begin{align}\label{m:eq-curvature}
 J_b&=\int\phi_b''(f)\nabla_\theta f (\nabla_\theta f)^{\mathsf T}\,d\mu\notag\\
 &\quad+\int(f-g)
 \{\phi_b'''(f)\nabla_\theta f (\nabla_\theta f)^{\mathsf T}
                     +\phi_b''(f)D_\theta^2 f\}\,d\mu.
\end{align}
The second integral records misspecification.
Strict convexity of $\phi_b$ alone does not imply positive curvature in the parameter.
If $P_0$ has atoms, the definition $J_b=-D_\theta \Psi_b(\theta_b^\star)$ continues to apply without a density representation.

Continuity and compactness give $0<j_-I\le J_b\le j_+I$ and a H\"older target path.
The bounds in Assumption~\ref{m:ass-local}(ii) give finite bracketing entropy integrals for the gradient classes.
Hence $\{\mathbb G_n\psi_{k,b}^\star\}_{k,b}$ converges jointly to a centered Gaussian field $\{Z_k(b)\}_{k,b}$, and the gradient process is locally stochastically equicontinuous.
The derivations are in Lemmas~\ref{lem:target-curvature}--\ref{lem:score-process}.

For the local results, take measurable exact empirical score maximizers $\widehat\theta_{n,b}$. On the common exterior-separation event, continuity on each closed target ball yields an attained maximum there; the exterior bound excludes all competing points outside that ball. This gives existence and interiority simultaneously over $b$, and we use measurable versions.
Uniform consistency puts them in the interior simultaneously, so $P_n\psi_b(\widehat\theta_{n,b})=0$ there.
An approximately maximizing fit is sufficient for consistency.
An approximate fit used as a local center must additionally satisfy $\sup_b\sqrt n\|P_n\psi_b(\widehat\theta_{n,b})\|=o_{P_0}(1)$.
Integrating the population and centered empirical gradients along segments then gives, for every $M<\infty$,
\begin{equation}\label{m:eq-local-quadratic}
 \sup_{b,\,\|t\|\le M}
 \left|nP_n\{s_b(\widehat\theta_{n,b}+t/\sqrt n)
                    -s_b(\widehat\theta_{n,b})\}
             +\tfrac12t^{\mathsf T}J_bt\right|\toP0.
\end{equation}
The same argument supplies a uniform Gaussian bound on a fixed local tube.
This step uses gradient equicontinuity and population curvature.
The full empirical-centered bound is Lemma~\ref{lem:quadratic}.

\begin{theorem}[Uniform posterior Gaussian approximation]
\label{m:thm-posterior}
Suppose Assumptions~\ref{m:ass-global} and \ref{m:ass-local} hold and the exact empirical fits above exist.
Assume that the prior is locally absolutely continuous with a continuous, strictly positive density near $\Theta_\star$.
If $K_{n,b}$ denotes the conditional posterior law of $\sqrt n(\theta-\widehat\theta_{n,b})$, then
\[
 \sup_{b\in\B}d_{\mathrm{TV}}
 \{K_{n,b},N_d(0,J_b^{-1})\}\toP0.
\]
If the prior is globally absolutely continuous and $\varrho_{n,b}$ is the scaled posterior density, this is equivalently
\[
 \sup_b\int_{\mathbb R^d}
 |\varrho_{n,b}(t)-\gamma_b(t)|\,dt\toP0,
 \qquad
 \gamma_b(t)=(2\pi)^{-d/2}|J_b|^{1/2}e^{-t^{\mathsf T}J_bt/2}.
\]
No prior moment condition is required for these assertions.
\end{theorem}

The proof combines concentration, the local quadratic expansion, and truncation under the local Gaussian bound.
The full argument is given in Theorem~\ref{thm:posterior-TV}.
The same conclusions follow if the empirical separation and exponential exterior density-ratio bounds used in the proof are verified directly.

\subsection{Sampling laws of the EGAP and MGAP}

\begin{theorem}[Estimator processes]\label{m:thm-centers}
Under Assumptions~\ref{m:ass-global}\textup{(i)} and \ref{m:ass-local}, with measurable exact empirical maximizers,
\begin{equation}\label{m:eq-fit-linearization}
 \sup_b\left\|\sqrt n(\widehat\theta_{n,b}-\theta_b^\star)
                   -J_b^{-1}\mathbb G_n\psi_b^\star\right\|\toP0.
\end{equation}
Consequently, jointly over the finite model collection,
\[
 \{\sqrt n(\widehat\theta_{n,k,b}-\theta_{k,b}^\star)\}_{k,b}
 \rightsquigarrow\{H_k(b)\}_{k,b},\qquad
 H_k(b)=J_{k,b}^{-1}Z_k(b),
\]
in $\prod_k\ell^\infty(\B;\mathbb R^{d_k})$.
Under the conditions of Theorem~\ref{m:thm-posterior}, the following additional conclusions hold separately.
\begin{enumerate}
\item[(i)] If $\int\|\theta\|\,\Pi(d\theta)<\infty$, then $\sup_b\sqrt n\|\theta^E_{n,b}-\widehat\theta_{n,b}\|\toP0$.
\item[(ii)] If the prior is globally absolutely continuous with a continuous bounded density, then any measurable global posterior mode satisfies $\sup_b\sqrt n\|\theta^M_{n,b}-\widehat\theta_{n,b}\|\toP0$.
\end{enumerate}
Thus the EGAP and MGAP have the same joint process limit $H$ under their respective conditions.
\end{theorem}

The score equation and local linearization give \eqref{m:eq-fit-linearization}.
For the EGAP, the local Gaussian bound controls first moments and \eqref{m:eq-posterior-exterior} controls the weighted exterior.
For the MGAP, exterior density-height comparison localizes every mode, after which the quadratic drop in \eqref{m:eq-local-quadratic} gives the result.
Full proofs are given in Theorems~\ref{thm:fit-process}, \ref{thm:EGAP} and \ref{thm:MGAP}.
Direct weighted-tail and mode-localization conditions can replace the respective global prior restrictions.

At a fixed $(k,b)$, put $K_{k,b}=P_0[\psi_{k,b}^\star\psi_{k,b}^{\star\mathsf T}]$.
The posterior Gaussian covariance is $J_{k,b}^{-1}$, whereas the sampling covariance of the empirical fit, EGAP and MGAP is $J_{k,b}^{-1}K_{k,b}J_{k,b}^{-1}$.
Across models and updating indices,
\[
 \operatorname{Cov}\{H_k(b),H_\ell(c)\}
 =J_{k,b}^{-1}P_0[\psi_{k,b}^\star
                   \psi_{\ell,c}^{\star\mathsf T}]J_{\ell,c}^{-1}.
\]
This common-observation covariance is retained when we pass to predictive densities and model comparisons.
\section{Joint fluctuations of predictive densities and utilities}
\label{m:sec-utility}

The leave-one-out utility evaluates a density averaged under a deleted posterior.
We first obtain the predictive-density process and then show that posterior averaging and deletion have negligible effects at the $n^{-1/2}$ scale.
This connects the posterior results to the actual predictive comparison.

\subsection{Predictive-density process}

Let $\mathcal B_{\mathcal R}$ and $\mathcal A$ be the updating and evaluation projections of $\mathcal R$.
For model $k$, regard $F_k(\theta)=f_{k,\theta}$ as an element of a separable Banach space $E_k$.
The Bochner integral of $F_k$ is understood to represent the density mixture $p_{n,k,b}$.
A continuous inclusion into $L^1(\mu)$ is sufficient for this interpretation.

\begin{assumption}[Prediction map]\label{m:ass-prediction}
The map $F_k:\Theta_k\to E_k$ is strongly measurable and $\int\|F_k(\theta)\|_{E_k}\,\Pi_k(d\theta)<\infty$.
There are linear maps $\mathsf L_{k,b}:\mathbb R^{d_k}\to E_k$, continuous in $b$ in operator norm, for which
\begin{equation}\label{m:eq-prediction-derivative}
 \sup_{\substack{b\in\mathcal B_{\mathcal R}\\0<\|v\|\le\delta}}
 \frac{\|F_k(\theta^\star_{k,b}+v)-q_{k,b}
                   -\mathsf L_{k,b}v\|_{E_k}}{\|v\|}
 \longrightarrow0\qquad(\delta\downarrow0).
\end{equation}
\end{assumption}

The prior moment is automatic in $L^1(\mu)$, where every density has norm one.
Stronger predictive norms can require additional prior-tail control.
For example, $E=L^1(\mathbb R)\cap C_0(\mathbb R)$ with the sum norm requires an integrable inverse scale for a normal scale family.

\begin{theorem}[Predictive-density process]\label{m:thm-predict}
Suppose the global and local conditions of Section~\ref{m:sec-posterior}, including the local prior condition for the posterior approximation, hold, and Assumption~\ref{m:ass-prediction} is satisfied.
Then
\begin{align}
 &\max_k\sup_b\sqrt n\,
       \|p_{n,k,b}-F_k(\widehat\theta_{n,k,b})\|_{E_k}\toP0,
       \label{m:eq-prediction-fit}\\
 &\max_k\sup_b
 \left\|\sqrt n(p_{n,k,b}-q_{k,b})
       -\mathsf L_{k,b}J_{k,b}^{-1}\mathbb G_n\psi^\star_{k,b}
 \right\|_{E_k}\toP0. \label{m:eq-prediction-linear}
\end{align}
Consequently, $\{\sqrt n(p_{n,k,b}-q_{k,b})\}_{k,b}\rightsquigarrow\{\mathsf L_{k,b}H_k(b)\}_{k,b}$ in $\prod_k\ell^\infty(\mathcal B_{\mathcal R};E_k)$, where $H_k(b)=\mathbb G_0(J_{k,b}^{-1}\psi^\star_{k,b})$.
The additional tail conditions specific to the EGAP and MGAP are not needed for this theorem.
\end{theorem}

The proof integrates the local expansion \eqref{m:eq-prediction-derivative} against the posterior Gaussian approximation and controls the exterior by the prior norm moment.
Local first-moment control is needed in addition to total-variation convergence.
The full argument is given in Supplementary Theorem~\ref{thm:predict}.
Convergence in $L^1$ also implies convergence of predictive observation laws in total variation, but does not by itself control evaluation of a score at the observed points.

\subsection{From deleted predictive densities to fitted scores}

For a fixed model, suppress $k$ and let $D\Subset\Theta$ be a compact neighborhood of the target path, containing the local segments below.
Write $m_\Pi(x)=\int f_\theta(x)\,\Pi(d\theta)$ and $N_a(p)=\int m_a(p)\,d\mu$.
The following conditions give the pointwise and integrated controls needed for predictive evaluation.
Formulating the pointwise bounds in terms of relative densities allows the unbounded logarithmic score at $a=1$, which is not globally Lipschitz in the density, to be handled alongside $a>1$ in a single argument.

\begin{assumption}[Relative-density evaluation]\label{m:ass-relative}
The fitted densities have jointly measurable, strictly positive versions on a common $P_0$-full set.
On that set, the log density is twice differentiable in $\theta\in D$, and there are nonnegative $L,V,G$ with $P_0(L^2+V+G)<\infty$ such that
\begin{align}
 \sup_{\theta\in D}\|\nabla_\theta\log f_\theta(x)\|&\le L(x),&
 \sup_{\theta\in D}\|D_\theta^2\log f_\theta(x)\|&\le V(x),\notag\\[-2pt]
 \log^+\left\{\sup_{z\in D}\frac{m_\Pi(x)}{f_z(x)}\right\}
 &\le G(x). \label{m:eq-relative-envelope}
\end{align}
There are nonnegative $W$ and $w\ge1$ satisfying
\begin{gather}
 W(x)\ge
 \sup_{\substack{a\in\mathcal A,z\in D\\|t|\le1}}
 |f_z(x)e^t\phi_a''\{f_z(x)e^t\}|,\notag\\
 P_0W+P_0(WL)+P_0[\{W(L^2+V)\}^{2/3}]<\infty.
 \label{m:eq-relative-moments}
\end{gather}
For probability mixtures $p=\int f_\theta\,dQ$ used in the construction, the normalizer $N_a$ is differentiable along $q_t=f_z+t(p-f_z)$ and
\begin{equation}\label{m:eq-weighted-normalizer}
 \sup_{a\in\mathcal A,\,0\le t\le1}
       |q_t(y)\phi_a''\{q_t(y)\}|\le w(y).
\end{equation}
Assumption~\ref{m:ass-prediction} holds in a space $E$ continuously embedded in $L^1(w\,d\mu)$ for these density differences, and the predictive mixtures belong to $E$.
Finally, for model $k$ let $G_k\in L^2(P_0)$ be an envelope of $\|\psi_{k,b}(\theta,x)\|$ on the local tube of Assumption~\ref{m:ass-local}.
\end{assumption}

The updating-gradient requirement follows from the primitive local conditions.
The last moment in \eqref{m:eq-relative-moments} is adapted to the LOO remainder.
Specifically, with $Z=W(L^2+V)$, the condition $P_0Z^{2/3}<\infty$ implies that $n^{-3/2}\sum_iZ(X_i)\to0$ almost surely.
Moreover, \eqref{m:eq-weighted-normalizer} gives $|N_a(p)-N_a(f_z)|\le\|p-f_z\|_{L^1(w\,d\mu)}$.
For logarithmic evaluation, $W=1$ is admissible and $N_1(p)-N_1(f_z)=0$.
Thus the logarithmic endpoint is treated through relative densities, without a global density-to-score Lipschitz condition.

\begin{theorem}[Reduction of the actual LOO utility]\label{m:thm-loo}
For each model, suppose the conditions of Theorem~\ref{m:thm-posterior} and Assumptions~\ref{m:ass-prediction} and \ref{m:ass-relative} hold. The empirical separation and exponential exterior density-ratio bounds must hold uniformly for the full sample and all deletions when verified directly in place of Assumption~\ref{m:ass-global}. All posterior normalizers are finite and positive.
Then
\begin{equation}\label{m:eq-loo-reduction}
 \sqrt n\max_k\sup_{(a,b)\in\mathcal R}
 \left|\widehat U_{n,k}(a,b)
             -P_ns_{k,a}(\widehat\theta_{n,k,b})\right|\toP0.
\end{equation}
\end{theorem}

The finite lower-cover and prior-average arguments are uniform over deletions, since $\max_i H(X_i)/n\toP0$ for each integrable envelope $H$.
The deleted log kernel, centered at the full-sample fit, differs from the full kernel by the negative of one score increment.
On the local tube its magnitude is bounded by $\|t\|\max_i G_k(X_i)/\sqrt n=o_{P_0}(1)\|t\|$ on the $t=\sqrt n(\theta-\widehat\theta_{n,k,b})$ scale.
Thus the full-sample quadratic expansion and Gaussian envelope yield uniform local weighted $L^1$ convergence (weight $1+\|t\|^2$), while the exterior density-ratio bound controls the predictive tails.
Relative-density expansion controls evaluation at $X_i$ and the weighted predictive norm controls $N_a$.
Supplementary Lemma~\ref{loo:deleted} and Theorem~\ref{loo:theorem} give the details.
The folds share data throughout this argument.
Equation~\eqref{m:eq-loo-reduction} is a first-order statement.
It does not remove finite-sample differences at the $n^{-1}$ scale.

\subsection{Joint fluctuations and score matching}

For $u=(a,b)$, define
\[
 g_{k,u}=s_{k,a}(\theta^\star_{k,b},\cdot),\qquad
 r_{k,u}=P_0\nabla_\theta s_{k,a}(\theta^\star_{k,b},\cdot),\qquad
 \xi_{k,b}=J_{k,b}^{-1}\psi^\star_{k,b}.
\]
The following primitive conditions establish the empirical-process limits and the uniform Taylor expansion of the fitted criterion.

\begin{assumption}[Evaluation process]\label{m:ass-evaluation}
For each $k$, there are $\beta,\gamma>0$, $A_{k,0},A_{k,1}\in L^2(P_0)$ and $A_{k,2},W_k\in L^1(P_0)$ such that
\[
 |g_{k,u}|\le A_{k,0},\qquad
 |g_{k,u}-g_{k,v}|\le A_{k,1}\|u-v\|^\beta.
\]
The evaluation score is differentiable on the common target tube, its gradients are bounded by $W_k$, and
\[
 P_0\sup_{\substack{(a,b)\in\mathcal R\\\|v\|\le\delta}}
 \|\nabla_\theta s_{k,a}(\theta^\star_{k,b}+v,\cdot)
       -\nabla_\theta s_{k,a}(\theta^\star_{k,b},\cdot)\|
 \longrightarrow0.
\]
For $u=(a,b)$ and $v=(c,d)$, on a common $P_0$-full set,
\[
 \|\nabla_\theta s_{k,a}(\theta^\star_{k,b},x)
       -\nabla_\theta s_{k,c}(\theta^\star_{k,d},x)\|
 \le A_{k,2}(x)\|u-v\|^\gamma.
\]
\end{assumption}

\begin{theorem}[Joint utility and estimator process]\label{m:thm-joint}
Under the conditions of Theorem~\ref{m:thm-loo} and Assumption~\ref{m:ass-evaluation}, put $h_{k,u}=g_{k,u}+r_{k,u}^{\mathsf T}\xi_{k,b}$.
Then
\begin{equation}\label{m:eq-utility-influence}
 \max_k\sup_{u\in\mathcal R}
 \left|\sqrt n\{\widehat U_{n,k}(u)-U_k(u)\}
                          -\mathbb G_nh_{k,u}\right|\toP0.
\end{equation}
Jointly over $k$ and $u=(a,b)$,
\begin{equation}\label{m:eq-joint-limit}
 \left(
 \sqrt n\{\widehat U_{n,k}(u)-U_k(u)\},
 \sqrt n\{\widehat\theta_{n,k,b}-\theta^\star_{k,b}\}
 \right)
 \rightsquigarrow
 \left(\mathbb G_0h_{k,u},\,\mathbb G_0\xi_{k,b}\right).
\end{equation}
The convergence is in the product of the corresponding bounded-function spaces.
The empirical fit may be replaced by the EGAP or MGAP under its respective conditions in Theorem~\ref{m:thm-centers}.
\end{theorem}

The limits in \eqref{m:eq-joint-limit} use the same centered $P_0$-Gaussian process.
For any two indexing functions $v,w$, $\operatorname{Cov}(\mathbb G_0v,\mathbb G_0w)=P_0\{(v-P_0v)(w-P_0w)\}$.
Thus the representation retains covariance across models, tuning indices, utilities and fitted parameters.
Its proof combines the uniform evaluation-gradient law, the empirical-fit expansion and \eqref{m:eq-loo-reduction}.
The complete derivation is given in Supplementary Corollary~\ref{loo:joint}.

On the matched path, interior population stationarity gives $r_{k,(b,b)}=0$, so the first-order utility influence is simply $g_{k,(b,b)}$.
Under mismatch, the additional term $r_{k,(a,b)}^{\mathsf T}\xi_{k,b}$ records the effect of fitting under $b$ and evaluating under $a$.
Its covariance with the direct score term means that omitting it need not change the variance in a fixed direction.
Matching does not make the utility and estimator limits independent.
This cancellation is related to predictive-ability calculations that account for estimation \cite{west96}.
The significance of the joint limit is illustrated in Supplementary Section~\ref{sub:gauss-joint} with a misspecified normal location model. Even under matched updating and evaluation, the limiting covariance between the utility and fitted location can be nonzero. Under mismatch the fitting contribution can substantially modify this covariance while having little effect on the marginal utility variance. Calibrating posterior spread to the sampling variance of its center does not account for this dependence.

Population score matching also gives $U_k(a,b)\le U_k(a,a)$.
If $v=\theta^\star_{k,b}-\theta^\star_{k,a}\to0$, population Taylor expansion at the interior optimum yields
\[
 U_k(a,a)-U_k(a,b)
   =\tfrac12v^{\mathsf T}J_{k,a}v+o(\|v\|^2).
\]
This population utility loss is distinct from the variance effect of the mismatch term.

\section{Simultaneous inference for model comparison}
\label{m:sec-inference}

The joint process limit in Theorem~\ref{m:thm-joint} provides a basis for assessing uncertainty in predictive model comparisons over the tuning region. A model achieving the largest empirical predictive utility at a given score pair need not maximize the corresponding population utility. Further, the score pair at which the comparison is made may itself be selected after examining the data.
We therefore study simultaneous inference for differences between population predictive utilities. Since competing models are evaluated using the same observations, the limiting variance of a paired difference depends on the covariance of their influences. The joint process facilitates inference on model rankings by retaining this dependence throughout the tuning region.
Let $\mathcal I=\{1,\ldots,K\}\times\mathcal R$.

\subsection{A common-multiplier process}

Let $e_1,\ldots,e_n$ be independent and identically distributed, independent of the data, with mean zero, variance one, and $E|e_1|^{2+\nu}<\infty$ for some $\nu>0$.
Estimate the influence by
\begin{align}
 \widehat h_{k,u}(x)
 &=s_{k,a}(\widehat\theta_{n,k,b},x)
   +\widehat r_{k,u}^{\mathsf T}\widehat J_{k,b}^{-1}
      \psi_{k,b}(\widehat\theta_{n,k,b},x),\notag\\
 \widehat r_{k,u}
 &=P_n\nabla_\theta s_{k,a}(\widehat\theta_{n,k,b},\cdot),
 \qquad
 \widehat J_{k,b}
 =-P_nD_\theta\psi_{k,b}(\widehat\theta_{n,k,b},\cdot).
 \label{m:eq-estimated-influence}
\end{align}
Using the same multipliers for every $(k,u)$, form
\begin{equation}\label{m:eq-multiplier}
 \mathcal Z^*_{n,k}(u)
 =n^{-1/2}\sum_{i=1}^n e_i
       \{\widehat h_{k,u}(X_i)-P_n\widehat h_{k,u}\}.
\end{equation}
The following primitive square-integrability and smoothness conditions ensure uniform consistency of the estimated influences and their variances over the tuning region.

\begin{assumption}[Primitive conditions for multiplier inference]
\label{m:ass-bootstrap}
In addition to the conditions of Theorem~\ref{m:thm-joint}, the evaluation-gradient envelope $W_k$ in Assumption~\ref{m:ass-evaluation} belongs to $L^2(P_0)$.
On a fixed compact parameter neighborhood $D_k$ of the target path, one anchored evaluation score is square integrable and, for some $\zeta>0$ and $A_k\in L^2(P_0)$,
\[
 \sup_{\theta\in D_k}|s_{k,a}(\theta,x)-s_{k,c}(\theta,x)|
       \le A_k(x)|a-c|^\zeta,\qquad a,c\in\mathcal A.
\]
The primitive differentiation and envelope conditions of Assumption~\ref{m:ass-local} hold on this neighborhood.
\end{assumption}

These conditions imply uniform consistency of $\widehat r$, $\widehat J$ and the estimated influence functions in $L^2(P_0)$.
They also place the true and estimated influences in a fixed Donsker class with a square-integrable envelope, whose squared class satisfies a uniform law.
In particular, consistency of the curvature estimate in \eqref{m:eq-estimated-influence} is derived from the local primitives.
It is not imposed as a sample-Hessian assumption in the posterior approximation.
The verification is in Supplementary Lemma~\ref{lem:bootstrap-primitives}.

\begin{theorem}[Conditional multiplier validity]\label{m:thm-multiplier}
Under Assumption~\ref{m:ass-bootstrap}, conditionally on the data,
\[
 \{\mathcal Z^*_{n,k}(u)\}_{k,u}
       \rightsquigarrow_{P_0}
 \{\mathbb G_0h_{k,u}\}_{k,u}
       \quad\text{in }\ell^\infty(\mathcal I).
\]
All paired differences converge jointly to $\{\mathbb G_0(h_{k,u}-h_{\ell,u})\}_{k<\ell,u}$.
The sample variances of individual and paired influences are uniformly consistent.
\end{theorem}

The common-multiplier construction uses standard empirical-process methods \cite{vw}.
Related simultaneous score-based inference is developed in \cite{diao14}.
The proof, including the estimated influence replacement, is given in Supplementary Theorem~\ref{thm:multiplier}.

\subsection{Paired bands and confidence sets for optimal models}

For $k<\ell$ put $\sigma_{k\ell}(u)^2=\operatorname{Var}_0(h_{k,u}-h_{\ell,u})$, and let $\widehat\sigma_{k\ell}(u)$ be its sample analogue.
Assume $K\ge2$, write $\mathcal B_a=\{b:(a,b)\in\mathcal R\}$, and define
\begin{equation}\label{m:eq-paired-benchmark}
 B_\Delta(a)=\max_{k<\ell}\sup_{b\in\mathcal B_a}\sigma_{k\ell}(a,b),
 \qquad \inf_{a\in\mathcal A}B_\Delta(a)>0.
\end{equation}
Fix $\varpi\in(0,1)$ in advance.
Define $\widehat B_\Delta$ by replacing $\sigma$ with $\widehat\sigma$, and set
\[
 \widehat\tau_{k\ell}(u)=
 \max\{\widehat\sigma_{k\ell}(u),\,\varpi\widehat B_\Delta(a)\},
 \qquad \widehat\tau_{\ell k}=\widehat\tau_{k\ell}.
\]
The floor is scaled separately at each evaluation index and is unchanged by adding a common forecast-independent score reference.
It permits zero variances at particular pairs and indices without asserting a higher-order approximation there; ties in population utility need not imply degeneracy of the influence contrast (cf. \cite{vuong89,shi15,schennach17}). In the numerical study we fix $\varpi=0.05$. It is a stabilization choice relative to the benchmark standard deviation; we report its effect on local standard errors, but do not investigate sensitivity to other choices of $\varpi$.

Let $\widehat d_{1-\eta}$ be the conditional $(1-\eta)$ quantile of
\begin{equation}\label{m:eq-paired-supremum}
 T_n^{\Delta,*}
 =\max_{k<\ell}\sup_{u\in\mathcal R}
 \frac{|\mathcal Z^*_{n,k}(u)-\mathcal Z^*_{n,\ell}(u)|}
      {\widehat\tau_{k\ell}(u)}.
\end{equation}
The studentized construction is related to simultaneous band methods \cite{montiel19}.

\begin{theorem}[Simultaneous paired inference]\label{m:thm-paired}
Under Theorem~\ref{m:thm-multiplier} and \eqref{m:eq-paired-benchmark}, the bands
\begin{equation}\label{m:eq-paired-bands}
 \left[
 \widehat U_{n,k}(u)-\widehat U_{n,\ell}(u)
 \ \pm\ \frac{\widehat d_{1-\eta}\widehat\tau_{k\ell}(u)}{\sqrt n}
 \right],\qquad k<\ell,\ u\in\mathcal R,
\end{equation}
have asymptotic simultaneous coverage $1-\eta$.
\end{theorem}

Uniform variance consistency and conditional multiplier convergence give the studentized supremum limit.
The positive benchmark makes this Gaussian supremum nonzero.
Continuity of its distribution gives quantile consistency \cite{tsirelson76}.
Supplementary Theorem~\ref{thm:studentized-bands} gives the proof and individual utility bands under the separate individual-variance benchmark.

Write $\mathcal K_\star(u)=\arg\max_k U_k(u)$ and define
\begin{equation}\label{m:eq-model-set}
 \widehat{\mathcal K}_n(u)
 =\left\{k:
 \widehat U_{n,\ell}(u)-\widehat U_{n,k}(u)
 \le\frac{\widehat d_{1-\eta}\widehat\tau_{k\ell}(u)}{\sqrt n}
 \text{ for all }\ell\ne k\right\}.
\end{equation}
This is a model confidence set in the sense of \cite{hansen11}, formed simultaneously over the score region.
Related ranking uncertainty is studied in \cite{mogstad24}.

\begin{corollary}[Simultaneous model confidence sets]
\label{m:cor-model-set}
Under Theorem~\ref{m:thm-paired},
\[
 \liminf_{n\to\infty}P_0\left\{
 \mathcal K_\star(u)\subseteq\widehat{\mathcal K}_n(u)
                  \text{ for every }u\in\mathcal R\right\}\ge1-\eta.
\]
The inclusion therefore also holds at every measurable data-selected index $\widehat u_n\in\mathcal R$ on the same event.
\end{corollary}

\begin{proof}
On the event of simultaneous paired coverage, for $k\in\mathcal K_\star(u)$ and every $\ell\ne k$,
\[
 \widehat U_{n,\ell}(u)-\widehat U_{n,k}(u)
 \le U_\ell(u)-U_k(u)
       +\widehat d_{1-\eta}\widehat\tau_{k\ell}(u)/\sqrt n
 \le\widehat d_{1-\eta}\widehat\tau_{k\ell}(u)/\sqrt n.
\]
The event holds for all $u$, proving the assertion.
\end{proof}

The confidence-set coverage can be conservative near ties.
Its validity at a data-selected index is an unconditional consequence of simultaneous coverage, not conditional coverage given the selection.
The same multipliers also yield fitted-parameter and predictive-path inference.
These extensions are given in Supplementary Corollary~\ref{cor:fit-pred-bands}.

\subsection{Separated winners and ranking switches}

On a compact $\mathcal R_0\subseteq\mathcal R$ with continuous utilities and a unique winner at each index, the utility gap
\[
 \Gamma_{\mathcal R_0}
 =\inf_{u\in\mathcal R_0}
 \{U_{k_\star(u)}(u)-\max_{\ell\ne k_\star(u)}U_\ell(u)\}
\]
is positive.
Uniform utility consistency then gives $P_0\{\widehat k_n(u)=k_\star(u)\text{ for all }u\in\mathcal R_0\}\to1$.
On that event the selected-estimator process is the corresponding coordinate of the joint estimator process.
The full tagged formulation for model-specific parameter dimensions, and the Gaussian-argmax law near $n^{-1/2}$ local ties, are in Supplementary Propositions~\ref{prop:switch-regular} and~\ref{prop:switch}.

For inference at a crossing, let $u(t)$ be a continuous one-dimensional subpath, $t\in I$, and put $\Delta(t)=U_k\{u(t)\}-U_\ell\{u(t)\}$ and $\widehat\Delta_n(t)=\widehat U_{n,k}\{u(t)\}-\widehat U_{n,\ell}\{u(t)\}$.

\begin{proposition}[A regular ranking switch]\label{m:prop-switch}
Suppose $\Delta$ has a unique interior root $t_0$, is continuously differentiable near $t_0$, and satisfies $\Delta'(t_0)\ne0$.
Suppose $\widehat\Delta_n$ is continuous and the joint utility-process limit holds on $I$.
Then, with probability tending to one, there is a root $\widehat t_n$ near $t_0$.
Every such root is consistent and
\[
 \sqrt n(\widehat t_n-t_0)\rightsquigarrow
 -\frac{\mathbb G_0(h_{k,u(t_0)}-h_{\ell,u(t_0)})}
        {\Delta'(t_0)}.
\]
If $\sigma_{k\ell}\{u(t_0)\}>0$ and the variance is consistently estimated, the set
\begin{equation}\label{m:eq-switch-set}
 \mathcal C^{\mathrm{pt}}_{n,1-\eta}
 =\{t\in I:\sqrt n|\widehat\Delta_n(t)|
       \le z_{1-\eta/2}\widehat\sigma_{k\ell}\{u(t)\}\}
\end{equation}
satisfies $P_0(t_0\in\mathcal C^{\mathrm{pt}}_{n,1-\eta})\to1-\eta$.
\end{proposition}

The proof is a local root expansion using stochastic equicontinuity.
The complete argument is given in Supplementary Proposition~\ref{prop:ranking-switch}.
Inversion in \eqref{m:eq-switch-set} avoids estimating the slope.
Alternatively, inverting \eqref{m:eq-paired-bands} gives simultaneous coverage of all zero locations on the region, with coverage at least $1-\eta$ and generally conservative coverage for one crossing.
The two critical values answer different coverage questions.
An exactly degenerate paired influence may require higher-order analysis to distinguish labels.
A crossing between model utilities can occur while every within-model population target remains regular.
It is distinct from a change between within-model population-optimal branches.
\section{Numerical illustration and study design}\label{m:sec:numerical}
\subsection{Natality birthweight analysis with location--scale models}
\label{m:sec:natality}
We use birthweight from the 2024 National Center for Health Statistics natality public-use file \cite{cdc2024}, in a simple random sample of $n=1500$ singleton births described in Supplementary Section~\ref{n:sec:data}.
Birthweight is measured in kilograms and we compare four working families: normal, logistic, Student-$t$ with five degrees of freedom, and minimum Gumbel, each with one location and one scale parameter.
This is an illustrative marginal birthweight analysis on the screened singleton cohort; the screening variables are not regression predictors. A sample of $1500$ permits actual posterior-predictive LOO calculations and the repeated-sampling comparison below. These are models for the birthweight distribution, and our comparisons concern predictive utility rather than a claim that any family is the true density.

The centered beta score is used for updating and evaluation on
\[
 \mathcal R_{\mathrm{grid}}=\{1,1.01,1.025,1.05,1.075,1.1,1.2,\ldots,2\}^2.
\]
The additional indices near 1 capture the rapid change of several utilities in that region, giving $225$ index pairs.
The prior is uniform on the rectangle $[2,4.5]\times[0.15,1.2]$ for location and scale, fixed before any score-path fit.
For every family and updating index, the grid search with local refinement identifies a single interior maximizer with positive empirical curvature.
A sensitivity analysis with wider and narrower rectangles gives the same fits and utilities.
The posteriors and their deleted versions are computed by numerical quadrature.
Refining the quadrature and refitting changes the utilities by less than $10^{-7}$ in every configuration we checked, which suggests numerical stability but does not guarantee a uniform error bound for every posterior and deletion.
Supplementary Section~\ref{n:sec:computation} details the computations and checks.
Supplementary Section~\ref{sec:family-verification} further verifies the analytic conditions for these families under its stated support and population hypotheses.

\begin{table}[t]
\caption{Comparison of predictive utility of the four model families for the birthweight data.
$D_{n,k}=\max_{(a,b)}|\widehat U_{n,k}(a,b)-P_ns_{k,a}(\widehat\theta_{n,k,b})|$ is the largest gap between the LOO utility and the fitted criterion.
The last column counts the index pairs at which each family has the largest LOO utility.}
\label{m:tab:diagnostics}
\centering
\begin{tabular}{lrr}
\toprule
Family & $\sqrt n\,D_{n,k}$ & Largest utility\\
\midrule
Normal          & $0.171$ & $0$  \\
Logistic        & $0.053$ & $25$ \\
Student-$t_5$   & $0.056$ & $200$\\
Minimum Gumbel  & $1.106$ & $0$  \\
\bottomrule
\end{tabular}
\end{table}

Table~\ref{m:tab:diagnostics} compares the actual LOO utility $\widehat U_{n,k}(a,b)$ with the fitted criterion.
For the normal, logistic and Student-$t_5$ families, $\sqrt n D_{n,k}\le0.171$ in the reported table.
For the minimum Gumbel family, $\sqrt nD_{n,k}=1.11$, attained at $(a,b)=(1,2)$.
The gap arises from evaluating the posterior predictive mixture rather than the plug-in density, and is concentrated in the few heaviest births, where the doubly exponential right tail of the plug-in density is much lighter than that of the mixture.
Theorem~\ref{m:thm-loo} gives $\sqrt n\,D_n=o_{\mathbf P_0}(1)$ when $D_n$ denotes the unscaled maximal LOO--fitted gap under its assumptions.
The observed $\sqrt n D_{n,k}=1.106$ for minimum Gumbel shows that this first-order approximation is not yet accurate on that part of the observed grid at $n=1500$, but it does not by itself contradict the asymptotic result.
We therefore center all bands at the actual LOO utilities.
Student-$t_5$ achieves the largest LOO utility at $200$ out of $225$ index pairs and the logistic family at the remaining $25$, all with $a\ge1.7$ and $b\ge1.3$.
The fitted criterion selects the same family at $215$ index pairs.

The empirical ranking does not resolve uncertainty about the preferred model. Our primary inference procedure uses the fitted influence. The birthweight bands and confidence sets in Supplementary Section~\ref{n:sec:data-bands} illustrate the alternative posterior-predictive influence of Proposition~\ref{v:prop:pp-equivalence}, centered at the actual LOO utilities. Student-$t_5$ and logistic are both retained at all $225$ grid points by this alternative procedure. Although the two estimated influences are highly correlated in this sample, their standard deviations differ by up to $18\%$. These displays should not be read as finite-sample results for the fitted influence. The bands involving minimum Gumbel near $a=1$ also warrant caution because of the large untrimmed population variance discussed below.
 
\subsection{Simulation study}\label{m:sec:coverage}
\begin{figure}[t]
\centering
\includegraphics[width=\linewidth]{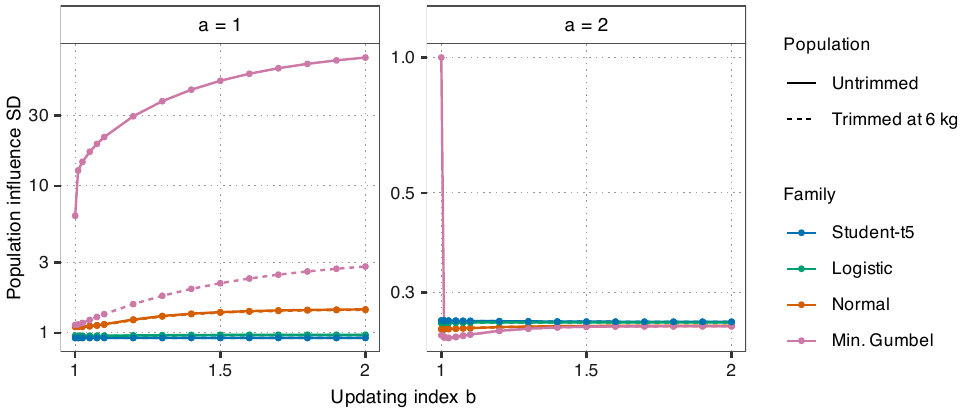}
\caption{Population influence standard deviations $\sigma_k(a,b)$ at $a=1$ (left) and $a=2$ (right) as functions of the updating index $b$, in the untrimmed population and the population trimmed at $6$ kg. The vertical axes are logarithmic.}
\label{m:fig:population-sd}
\end{figure}

The simulation assesses the accuracy of the proposed inference procedures using the same four working families and birthweight dataset as above.
However, instead of a single random sample, we validate the inference based on $1,\!000$ random samples drawn without replacement from the $3,\!412,\!526$ screened singleton births of $6\,\text{kg}$ and under.
We consider nested samples of sizes $n=500$, $1500$ and $3000$ and the same updating and evaluation grids above.
For the Monte Carlo study, we use a different target population, excluding the $139$ births above $6\,\text{kg}$ because their contribution dominates the minimum-Gumbel logarithmic-score variance. The reported coverage thus concerns the trimmed population, not the untrimmed cohort used in the illustration.
At $(a,b)=(1,2)$ the untrimmed minimum-Gumbel direct log-score standard deviation is $74.4$ versus $2.79$ in the trimmed population; the chance of including a birth above $6$ kg at $n=1500$ is only $0.059$ (Fig.~\ref{m:fig:population-sd} and Supplementary Table~\ref{n:tab:population-tail}).

The population targets $U_k(a,b)=P_0s_{k,a}(\theta^\star_{k,b},\cdot)$ are computed on this trimmed, finite population, and the numerical population search identifies a single interior maximizer for every family and updating index on the grid.
The Student-$t_5$ and logistic population utilities nearly tie, with Student-$t_5$ best at $162$ index pairs and the logistic family at the other $63$.
Their ranking switches once along the matched path, at $b^\star=1.494$, but the switch is only weakly identified even at $n=3000$.
The other pairs have a constant ranking over the grid, and their population differences exceed the population band half-widths at about half or more of the index pairs for $n\ge1500$, but at none for $n=500$ (Supplementary Table~\ref{n:tab:population-separation}).
Even after trimming, the minimum Gumbel family has much larger influence variance at $a=1$ than the other families, mostly due to the few births above $5$ kg.
The sharp decrease in the minimum-Gumbel influence standard deviation for the untrimmed population at $a=2$ as $b$ increases from $1$ to $1.01$ is consistent with the fitting contribution to the influence function, since for $b>1$ the factor $f_{k,\theta}(x)^{b-1}$ in the updating gradient attenuates the contribution of extreme right-tail observations.

We use the fitted influence \eqref{m:eq-estimated-influence}, actual posterior-predictive LOO centers, and common Rademacher multipliers. Table~\ref{m:tab:mc} reports simultaneous coverage over $1000$ replications. For the reduced collection without minimum Gumbel, the variance floor and multiplier critical value are recomputed using only the remaining three families.

\begin{table}[t]
\caption{Simultaneous coverage (\%) of the paired $95\%$ bands using the fitted influence and actual LOO centers. The reduced natality collection excludes minimum Gumbel and is calibrated separately. Each entry is based on $1000$ replications, with Monte Carlo standard error at most $1.6$ percentage points.}
\label{m:tab:mc}
\centering
\begin{tabular}{lrrr}
\toprule
Generating law and collection & $n=500$ & $1500$ & $3000$\\
\midrule
Natality, all pairs & $74.7$ & $84.8$ & $85.4$\\
Natality, reduced collection & $84.6$ & $91.6$ & $92.2$\\
Normal mixture, all pairs & $80.6$ & $86.2$ & $88.5$\\
Skew-normal, all pairs & $89.0$ & $92.1$ & $93.1$\\
\bottomrule
\end{tabular}
\end{table}

For the trimmed natality population, coverage improves with $n$ but remains below $95\%$: at $n=3000$ it is $85.4\%$ for all pairs and $92.2\%$ for the reduced collection. Its logarithmic score is particularly sensitive to rare heavy births; typical samples contain few of the observations responsible for much of the variance. In the fitted-influence procedure the model confidence sets contain the population-best family at every grid point in $97.3$, $98.7$ and $98.6\%$ of replications, and their average sizes decrease from $3.66$ to $2.16$.

The two controlled designs in Supplementary Section~\ref{n:sec:mc-controlled} distinguish the effects of tail behavior from the finite-population sampling scheme. The normal mixture has a Gaussian right tail; the skew-normal law has a lighter right tail and a well-separated best family. The fitted-influence coverage improves in both designs. The bounded-support verification is not invoked for these unbounded generating laws. These results illustrate the slow finite-sample convergence that can arise near the logarithmic endpoint when the score variance is concentrated in rare observations.

Supplementary Section~\ref{n:sec:mc-results} compares the fitted influence with the alternative posterior-predictive influence, and examines separate multipliers, pointwise quantiles, omission of the fitting contribution and fitted-criterion centers using the latter as the baseline. In these comparisons ignoring cross-model covariance increases median widths by more than fourfold, while pointwise quantiles lose simultaneous coverage. In the posterior-predictive ablations, omission of the fitting term is particularly consequential under mismatch. The scaled LOO--fitted difference decreases for the normal, logistic and Student-$t_5$ families, but stays near $1.3$--$1.4$ for minimum Gumbel at the sample sizes studied, so the first-order LOO approximation has not reached its asymptotic regime for this family. The first-order result does not specify a second-order complexity correction. The supplementary pointwise inversion sets contain the actual natality population crossing in $94$--$96\%$ of replications, but are generally wide.

The numerical definitions and computational protocol are in Supplementary Section~\ref{n:sec:protocol}.

\section{Discussion}\label{m:sec:discussion}

Our uniform theory links posterior concentration, within-model estimation, prediction and leave-one-out model comparison. The concentration bounds supply the global control, and a common empirical process describes the subsequent joint sampling fluctuations over the score region.
Treating updating and evaluation indices jointly separates the role of the updating score, which governs the misspecified population target, from that of the evaluation score, which ranks competing predictive densities.
When the two scores match, first-order stationarity removes the fitting term from the utility influence without rendering utilities and parameter estimates independent.
Under mismatch, the fitting term remains in the joint covariance and can increase or decrease comparison variances depending on its correlation with the direct score.
Throughout, posterior spread and repeated-sampling covariance remain distinct, and the common-multiplier procedure targets the latter while preserving cross-model dependence.

Simultaneous coverage over the fixed tuning region extends automatically to any data-selected score pair within that region, although this unconditional guarantee does not imply conditional validity given a selected model or an unchanged fixed-index limit under arbitrary tuning rules.
Supplementary Section~\ref{app:finite-selection} gives conditional finite-sample bounds on separated regions, while Section~\ref{v:sec:halfline} illustrates verification with a moment condition rather than bounded data. Different regimes along the score path also behave differently, with separated winners yielding uniform selection consistency, transverse crossings admitting asymptotically normal switch-point estimation and local ties producing non-standard argmax limits.
The variance floor stabilizes studentization near zero-variance comparisons without resolving exact first-order degeneracies, which require higher-order analysis.

Our numerical study highlights a finite-sample limitation near the logarithmic endpoint.
When a working family has much lighter tails than the data-generating law, as the minimum Gumbel family does for the heaviest birthweights, a few rare observations can dominate both the influence variance and the gap between leave-one-out posterior predictive utilities and fitted criteria.
Even when all asymptotic conditions hold, the Gaussian approximation and first-order leave-one-out reduction can converge slowly in such regimes.
Higher-order expansions for deleted predictive mixtures and tail-robust studentization methods would strengthen finite-sample reliability under severe tail misspecification.

Several theoretical extensions remain open.
Our Gaussian process limits assume regular within-model target paths with a unique population optimum and positive local curvature across the updating interval.
Under severe misspecification or multimodality, varying the updating score can trigger a discontinuous jump between competing local optima within a model, where tight Gaussian process limits break down and new theory is needed.
Beyond the Bregman curvature identity, our proof structure extends to other regular observation-wise proper scoring rules satisfying analogous gradient, prediction and relative-density conditions.
Incorporating data-driven learning-rate calibration, which rescales posterior precision without changing the first-order sampling sandwich, as well as extending the uniform theory to dependent observations and growing parameter dimensions are natural further directions.
\clearpage
\section*{Acknowledgment}
This project was supported by resources provided by the Office of Research Computing at George Mason University (URL: \url{https://orc.gmu.edu}), with computing resources funded in part by grants from the National Science Foundation (Award Number 2018631).

\section*{Supplementary material (appendices)}
\addcontentsline{toc}{section}{Supplementary material (appendices)}
The following appendices give the detailed assumptions and proofs, family verifications, and additional numerical results. The supplementary numbering is retained to facilitate comparison with the journal version.
\makeatletter
\@for\cnt:=section,subsection,equation,table,figure,theorem,lemma,corollary,proposition,definition,assumption,remark,step,condition,property,restrictions,example,algo\do{%
 \setcounter{\cnt}{0}%
 \expandafter\edef\csname the\cnt\endcsname{S\noexpand\arabic{\cnt}}%
 \expandafter\edef\csname theH\cnt\endcsname{supp.\noexpand\arabic{\cnt}}%
}
\makeatother

\makeatletter
\@for\cnt:=lemma,corollary,proposition,definition,assumption,remark,step,condition,property,restrictions,example,algo\do{%
  \expandafter\let\csname c@\cnt\endcsname\c@theorem
}
\makeatother
\renewcommand{\thesubsection}{\thesection.\arabic{subsection}}
\renewcommand{\theHsubsection}{\theHsection.\arabic{subsection}}
\section{Notation and scoring conventions}\label{sec:setup}

The main paper studies a finite collection of predictive models jointly over
updating and evaluation indices. This supplement gives the detailed
assumptions, proofs, and additional results. All probabilities and empirical
processes are taken under the true law $P_0$.

Let $X_1,\ldots,X_n$ be independent with common law $P_0$ and write
$P_n=n^{-1}\sum_{i=1}^n\delta_{X_i}$,
$\mathbb G_n=\sqrt n(P_n-P_0)$ and $\Pz$ for their joint probability.
For $k=1,\ldots,K$, $K<\infty$, the model
$\{f_{k,\theta}:\theta\in\Theta_k\subseteq\mathbb R^{d_k}\}$ consists of
densities relative to a common $\sigma$-finite measure $\mu$, and $\Pi_k$
is a proper prior. The models may be nested, nonnested, or all
misspecified, and the parameter spaces need not be compact.

For a differentiable convex generator $\phi_b$, $b\in\B$, put
$m_b(v)=v\phi_b'(v)-\phi_b(v)$ and
\[
 S_b(f,x)=\phi_b'(f(x))-\int m_b(f(y))\,d\mu(y),\qquad
 s_{k,b}(\theta,x)=S_b(f_{k,\theta},x).
\]
Larger scores are preferred. The updating interval $\B$ is compact,
and the comparison region is a compact set $\Rcal\subseteq\B^2$.
For the beta family, $\phi_b(v)=v^b/\{b(b-1)\}$ for $b\ne1$ and
$\phi_1(v)=v\log v$. Thus $\phi_b''(v)=v^{b-2}$ and
$m_b(v)=v^b/b$. On a path containing $b=1$, the score for $b>1$ is
centered by subtracting $\{b(b-1)\}^{-1}$:
\[
 s_{k,b}^{\rm c}(\theta,x)
 =\frac{f_{k,\theta}(x)^{b-1}-1}{b-1}
 -\frac1b\left\{\int f_{k,\theta}^b\,d\mu-1\right\},\qquad
 s_{k,1}^{\rm c}(\theta,x)=\log f_{k,\theta}(x).
\]
We suppress the superscript when this convention is understood. This
centering does not change posterior weights, score gradients, or comparisons
between models at the same evaluation index. The scale of the score is held
fixed: multiplication by a positive factor changes posterior spread even
though it preserves the population optimum and its sampling sandwich covariance.

For every $k,b$, assume there is a unique population score optimum
$\theta^\star_{k,b}$, characterized by the finite contrasts
\[
 d_{k,b}(\theta)
 =P_0\{s_{k,b}(\theta^\star_{k,b},\cdot)-s_{k,b}(\theta,\cdot)\},
 \qquad d_{k,b}(\theta)>0\quad(\theta\ne\theta^\star_{k,b}),
\]
and put $q_{k,b}=f_{k,\theta^\star_{k,b}}$. Individual expected scores
need not be finite when their contrasts are integrable. The generalized
posterior, when its normalizer is finite and strictly positive, is
\[
 \Pi_{n,k,b}(d\theta)
 =\frac{e^{nP_ns_{k,b}(\theta)}\Pi_k(d\theta)}
 {\int e^{nP_ns_{k,b}(v)}\Pi_k(dv)}.
\]
Its expected generalized a posteriori estimator (EGAP) and maximum
generalized a posteriori estimator (MGAP) are
\[
 \theta^E_{n,k,b}=\int\theta\,\Pi_{n,k,b}(d\theta),\qquad
 \theta^M_{n,k,b}\in\argmax_\theta\pi_{n,k,b}(\theta),
\]
when the mean and an attained measurable mode exist. The density
$\pi_{n,k,b}$ is relative to Lebesgue measure in the stated parameter
coordinates. The empirical score fit is denoted by
$\widehat\theta_{n,k,b}$; exact or approximate maximization requirements
are specified in the relevant results.

The posterior predictive density is
$p_{n,k,b}=\int f_{k,\theta}\,\Pi_{n,k,b}(d\theta)$.
Let $p^{(-i)}_{n-1,k,b}$ denote the predictive density after deleting
$X_i$. For $u=(a,b)\in\Rcal$, define
\[
 \widehat U_{n,k}(u)=\frac1n\sum_{i=1}^n
 S_a(p^{(-i)}_{n-1,k,b},X_i),\qquad
 U_k(u)=P_0S_a(q_{k,b},\cdot).
\]
If a reference function is needed for integrability, then at each
evaluation index $a$ the same reference is subtracted across all models
and updating indices $b$, in the empirical and population comparisons.
The maximizing labels are $\widehat k_n(u)$ and $k_\star(u)$, with a
fixed measurable tie rule; $\mathcal K_\star(u)=\argmax_k U_k(u)$ denotes
the complete set of maximizers. Matching means $a=b$.

The process results concern regular within-model target paths. A crossing
between two models' utilities is compatible with this regularity; a change
between distinct within-model population optima is a separate issue.
All processes and selections use measurable versions, or the usual
outer-probability formulation with tight separable limits \cite{vw}.

\section{Posterior concentration and consistency of predictive comparison}
\label{sec:cons}

Section~\ref{sec:setup} compares models through their leave-one-out
predictive utilities. We now give conditions under which these
utilities estimate their population counterparts uniformly over the
updating and evaluation indices:
\[
 \max_{1\le k\le K}\sup_{(a,b)\in\Rcal}
 \bigl|\widehat U_{n,k}(a,b)-U_k(a,b)\bigr|
 \longrightarrow 0.
\]
On a region where the population winner is uniformly separated from
its competitors, this convergence implies that the empirical and
population selections agree throughout the region.

The first question is what the posterior learns within each model.
We therefore begin with the updating index $b$ and show that the
posterior concentrates around $\theta^\star_{k,b}$ uniformly in $b$.
The model may be misspecified, and $\Theta_k$ need not be compact.
We then use the same argument for the deleted samples and introduce
the evaluation index $a$ when comparing their predictive densities.

\paragraph{Population and empirical regrets.}
Fix a model $k$ and suppress its label. Thus $\Theta=\Theta_k$,
$\Pi=\Pi_k$ is the proper prior on $\Theta$, and
$\theta_b^\star=\theta^\star_{k,b}$ is the population score optimum
under the true law $P_0$. Write
\[
 C_{b,\theta}(x)
 :=s_b(\theta_b^\star,x)-s_b(\theta,x).
\]
The population and empirical regrets are, respectively,
\[
 \begin{aligned}
 d_b(\theta)
   &=P_0C_{b,\theta},\\
 R_{n,b}(\theta)
   &=P_nC_{b,\theta}
     =\frac1n\sum_{i=1}^n
       \{s_b(\theta_b^\star,X_i)-s_b(\theta,X_i)\}.
 \end{aligned}
\]
In particular, $d_b(\theta_b^\star)=R_{n,b}(\theta_b^\star)=0$.
As in Section~\ref{sec:setup}, only the expected score contrasts
need to be finite.

Subtracting the empirical score at $\theta_b^\star$ from the
criterion does not change the posterior. Consequently,
$\Pi_{n,b}\ll\Pi$, with
\begin{equation}\label{eq:cons-centered-posterior}
 \frac{d\Pi_{n,b}}{d\Pi}(\theta)
 =\frac{\exp\{-nR_{n,b}(\theta)\}}{Z_{n,b}},
 \qquad
 Z_{n,b}=\int_\Theta\exp\{-nR_{n,b}(v)\}\,\Pi(dv).
\end{equation}
We assume that the posteriors under consideration, including those
based on deleted samples, have finite, strictly positive normalizers.
Suprema of the density ratio refer to the version in
\eqref{eq:cons-centered-posterior}.

\paragraph{Excluding parameters away from the target.}
For $\delta>0$, put
\[
 A_{b,\delta}=\{\theta\in\Theta:
                    \|\theta-\theta_b^\star\|\ge\delta\},
 \qquad
 A_\delta=\{(b,\theta):b\in\B,\ \theta\in A_{b,\delta}\}.
\]
Kepplinger and Vidyashankar
\cite[Theorem~3.6 and Remark~3.7]{kv} use population separation
and empirical criterion control to locate approximate maximizers
without compactness of the parameter space, in the tradition of \cite{wald49,huber67,perlman72}. Here it suffices to
bound the empirical regret from below on $A_\delta$. The following
condition uses only finitely many ordinary laws of large numbers.

\begin{assumption}[Finite lower cover]\label{ass:cons-lower-cover}
For each $\delta>0$ for which $A_\delta$ is nonempty, choose either $C_{b,\theta}$ or $C_{b,\theta}/\{1+d_b(\theta)\}$ as the contrast $C^*_{b,\theta}$ on $A_\delta$. There exist
$\ell_{\delta,1},\ldots,\ell_{\delta,J_\delta}\in L^1(P_0)$ with
\[
 c_\delta:=\min_{1\le j\le J_\delta}P_0\ell_{\delta,j}>0
\]
such that, for every $(b,\theta)\in A_\delta$, there is an index
$j=j(b,\theta)$ for which
\[
 C^*_{b,\theta}(x)\ge\ell_{\delta,j}(x)
\]
on a common $P_0$-full set.
\end{assumption}

The cover includes the entire exterior, even when $\Theta$ is
unbounded. It already implies population separation:
$\inf_{(b,\theta)\in A_\delta}d_b(\theta)\ge c_\delta$.
Moreover, eventually almost surely (once the finitely many lower averages are positive),
\begin{equation}\label{eq:cons-exterior}
 \inf_{(b,\theta)\in A_\delta}R_{n,b}(\theta)
 \ge \min_{1\le j\le J_\delta}P_n\ell_{\delta,j},
 \qquad
 \min_{1\le j\le J_\delta}P_n\ell_{\delta,j}
 \xrightarrow{\mathrm{a.s.}}c_\delta .
\end{equation}
The normalized alternative in Assumption~\ref{ass:cons-lower-cover} uses the classical idea of rescaling the contrast before establishing uniform control.
Indeed, once the empirical averages of the lower functions are
positive, multiplication by $1+d_b(\theta)\ge1$ preserves the
lower bound in \eqref{eq:cons-exterior}.

\paragraph{Fixed prior neighborhoods of the target path.}
We use fixed parameter balls rather than conditioning the prior on
moving regret sublevel sets. This avoids regularity assumptions on
the boundaries of such sets.

\begin{assumption}[Finite fixed-ball prior cover]\label{ass:cons-prior}
For every sufficiently small $\eta>0$, there are finitely many
compact intervals $I_{\eta,j}$ covering $\B$ and parameter balls
$B_{\eta,j}\subset\Theta$, $j=1,\ldots,J_\eta$, such that
\[
 \Pi(B_{\eta,j})>0,\qquad
 \sup_{b\in I_{\eta,j}}\sup_{\theta\in B_{\eta,j}}
 d_b(\theta)\le\eta.
\]
For each $j$, define the fixed conditional prior
$\nu_{\eta,j}=\Pi(\,\cdot\mid B_{\eta,j})$ and
\[
 h_{\eta,j,b}(x)=\int_{B_{\eta,j}}C_{b,\theta}(x)
                              \,\nu_{\eta,j}(d\theta).
\]
For every fixed $j$ and $b\in I_{\eta,j}$, assume
\[
 P_0\int_{B_{\eta,j}}|C_{b,\theta}|\,\nu_{\eta,j}(d\theta)<\infty.
\]
For $b\in I_{\eta,j}$, $h_{\eta,j,b}$ is defined on a common
$P_0$-full set, $b\mapsto h_{\eta,j,b}(x)$ is continuous, and
$\sup_{b\in I_{\eta,j}}|h_{\eta,j,b}(x)|$ has an $L^1(P_0)$
envelope. Put $m_\eta=\min_j\Pi(B_{\eta,j})>0$.
\end{assumption}

The absolute-integrability condition is automatic under a local
integrable envelope for the contrasts. It is imposed separately for
each fixed $j,b$; no uniform absolute-contrast envelope is required.

The fixed-ball geometric condition follows, for example, from a
continuous population target path, joint continuity of
$(b,\theta)\mapsto d_b(\theta)$ along its graph, and positive prior
mass in every target neighborhood. Compactness of $\B$ yields a
finite subcover. The absolute-integrability condition and the envelope
and pointwise continuity of the \emph{fixed-ball} averages need
separate checking.
No continuity of $\Pi(\,\cdot\mid N_{b,\eta})$ is assumed.

\begin{lemma}[Uniform law for fixed prior averages]
\label{lem:cons-prior-ulln}
Under Assumption~\ref{ass:cons-prior}, for each such $\eta$,
\[
 \max_{j\le J_\eta}\sup_{b\in I_{\eta,j}}
 |(P_n-P_0)h_{\eta,j,b}|\xrightarrow{\mathrm{a.s.}}0.
\]
Furthermore,
\[
 \limsup_n\max_{j\le J_\eta}\sup_{b\in I_{\eta,j}}
 \int R_{n,b}(\theta)\,\nu_{\eta,j}(d\theta)\le\eta
 \qquad\mathrm{a.s.}
\]
\end{lemma}

\begin{proof}
Fix $j$. For $t>0$ choose a finite $t$-net of the compact
interval $I_{\eta,j}$. Let
\[
 \omega_{j,t}(x)=\sup_{\substack{b,c\in I_{\eta,j}\\|b-c|\le t}}
 |h_{\eta,j,b}(x)-h_{\eta,j,c}(x)|.
\]
The finite-net inequality is
\[
 \sup_{b\in I_{\eta,j}}|(P_n-P_0)h_{\eta,j,b}|
 \le\max_\ell|(P_n-P_0)h_{\eta,j,b_\ell}|
 +(P_n+P_0)\omega_{j,t}.
\]
For fixed $t$, the first term tends to zero almost surely. By
continuity on the compact index interval and dominated convergence,
$P_0\omega_{j,t}\to0$ as $t\downarrow0$. The strong law then proves
the uniform assertion. There are finitely many $j$. The fixed-$j,b$
absolute-integrability condition justifies Fubini's theorem, so
\[
 P_0h_{\eta,j,b}
 =\int_{B_{\eta,j}}d_b(\theta)\,\nu_{\eta,j}(d\theta)
 \le\eta,
\]
which proves the second assertion.
\end{proof}

\begin{theorem}[Uniform consistency under misspecification]
\label{thm:con}
Under Assumption~\ref{ass:cons-lower-cover}, every measurable
empirical fit $\widehat\theta_{n,b}$ satisfying
\[
 \sup_{b\in\B}
 \left\{R_{n,b}(\widehat\theta_{n,b})
          -\inf_{\theta\in\Theta}R_{n,b}(\theta)\right\}
 \xrightarrow{\mathrm{a.s.}}0
\]
is uniformly consistent:
\[
 \sup_{b\in\B}\|\widehat\theta_{n,b}-\theta_b^\star\|
 \xrightarrow{\mathrm{a.s.}}0.
\]
If the optimization deficit tends to zero in probability, the
consistency conclusion holds in probability.

For the posterior, suppose in addition that
Assumption~\ref{ass:cons-prior} holds. Fix $\delta>0$ with
$A_\delta$ nonempty, choose $\eta<c_\delta$ sufficiently small,
and let $0<\kappa_\delta<c_\delta-\eta$. Then, eventually almost
surely,
\begin{equation}\label{eq:cons-posterior-bound}
 \sup_{(b,\theta)\in A_\delta}
 \frac{d\Pi_{n,b}}{d\Pi}(\theta)
 \le m_\eta^{-1}e^{-n\kappa_\delta}.
\end{equation}
In particular, for every $\delta>0$,
\[
 \sup_{b\in\B}\Pi_{n,b}(A_{b,\delta})
 \xrightarrow{\mathrm{a.s.}}0.
\]
\end{theorem}

\begin{proof}
Since $R_{n,b}(\theta_b^\star)=0$, an exterior empirical fit has
optimization deficit at least
\[
\inf_{(b,\theta)\in A_\delta}R_{n,b}(\theta).
\]
By \eqref{eq:cons-exterior}, the latter is eventually at least
$c_\delta/2$ almost surely. This proves the assertion for the
empirical fit without a prior condition.

For $b\in I_{\eta,j}$, Jensen's inequality on the fixed ball
$B_{\eta,j}$ gives
\[
 \begin{aligned}
 Z_{n,b}
 &\ge\Pi(B_{\eta,j})
       \int e^{-nR_{n,b}(\theta)}\,\nu_{\eta,j}(d\theta)\\
 &\ge m_\eta\exp\{-nP_nh_{\eta,j,b}\}.
 \end{aligned}
\]
Taking the worst case over the finitely many intervals gives
\[
 \sup_{(b,\theta)\in A_\delta}\frac{d\Pi_{n,b}}{d\Pi}(\theta)
 \le m_\eta^{-1}
 \exp\!\left[-n\left\{
       \inf_{(b,\theta)\in A_\delta}R_{n,b}(\theta)
       -\max_j\sup_{b\in I_{\eta,j}}P_nh_{\eta,j,b}
       \right\}\right].
\]
By \eqref{eq:cons-exterior} and Lemma~\ref{lem:cons-prior-ulln},
the limit inferior of the quantity in braces is at least
$c_\delta-\eta$ almost surely. This proves
\eqref{eq:cons-posterior-bound}. Integration with respect to $\Pi$
gives the posterior mass conclusion.
\end{proof}

\begin{remark}[An alternative through normalized score contrasts]
\label{rem:cons-relative}
In some models both parts of the proof follow from a direct
calculation without the finite lower cover. For this remark write
$N_{b,\eta}=\{\theta:d_b(\theta)\le\eta\}$ and
$m_\eta^{\rm rel}=\inf_b\Pi(N_{b,\eta})$. Suppose
\[
 \Delta_\delta:=\inf_{(b,\theta)\in A_\delta}d_b(\theta)>0,
 \qquad m_\eta^{\rm rel}>0,
\]
for each nonempty exterior and each sufficiently small $\eta>0$.
Define
\[
 r_n=\sup_{b\in\B,\,\theta\in\Theta}
       \frac{|R_{n,b}(\theta)-d_b(\theta)|}{1+d_b(\theta)} .
\]
On $\{r_n<1\}$,
\[
 \inf_{(b,\theta)\in A_\delta}R_{n,b}(\theta)
 \ge (1-r_n)\Delta_\delta-r_n,\qquad
 \sup_{b,\,\theta\in N_{b,\eta}}R_{n,b}(\theta)
 \le (1+r_n)\eta+r_n.
\]
Thus, whenever one can prove $r_n\to0$, the same numerator and
denominator comparison gives uniform consistency in the corresponding
mode of convergence. The finite lower cover and the prior-averaged
ULLN above establish the two required bounds separately.
\end{remark}

\paragraph{Example: Gaussian location with the logarithmic score.}
Take $f_\theta$ to be the $N(\theta,1)$ density,
$\Theta=\mathbb R$, and $s(\theta,x)=\log f_\theta(x)$. Since
\[
 s(\theta,x)-s(0,x)=\theta x-\frac{\theta^2}{2},
\]
the finite-contrast assumption of Section~\ref{sec:setup} is
equivalent here to $P_0|X|<\infty$: take $\theta=1$ for necessity.
Let $m=P_0X$. Maximizing $\theta m-\theta^2/2$ gives
$\theta^\star=m$, whether or not the true law is Gaussian. Writing
$t=\theta-m$, we obtain
\[
 C_\theta(x)=\tfrac12t^2-t(x-m),\qquad
 d(\theta)=\tfrac12t^2,\qquad
 R_n(\theta)-d(\theta)=-t(\bar X_n-m).
\]
Consequently,
\[
 r_n=|\bar X_n-m|
       \sup_{t\in\mathbb R}\frac{|t|}{1+t^2/2}
     =\frac{|\bar X_n-m|}{\sqrt2}
     \xrightarrow{\mathrm{a.s.}}0 .
\]
The exterior gap is $\Delta_\delta=\delta^2/2$. On the exterior, the normalized contrast has positive mean bounded below by $\Delta_\delta/(1+\Delta_\delta)$ and is affine in $x-m$ with bounded coefficients. Finite coefficient nets with the envelope $1+|x-m|$ give arbitrarily small $L^1(P_0)$ brackets, hence positive-mean lower endpoints as in Assumption~\ref{ass:cons-lower-cover}. Any proper
prior charging every neighborhood of $m$ satisfies the required
prior mass condition. The local prior averages have an integrable affine envelope, so Theorem~\ref{thm:con} applies. By contrast,
$\sup_{\theta\in\mathbb R}|R_n(\theta)-d(\theta)|=\infty$ whenever
$\bar X_n\ne m$. No second moment of the true law is needed for
these conclusions.

\begin{corollary}[Consistency of the EGAP and MGAP]
\label{cor:summcons}
Under the exterior and posterior bounds established above, consider
the following two summaries separately.
\begin{enumerate}
\item If $\int\|\theta\|\,\Pi(d\theta)<\infty$ and
$\sup_b\|\theta_b^\star\|<\infty$, the posterior mean
$\theta^E_{n,b}=\int\theta\,\Pi_{n,b}(d\theta)$ exists eventually
almost surely for all $b$, and
\[
 \sup_b\|\theta^E_{n,b}-\theta_b^\star\|
 \xrightarrow{\mathrm{a.s.}}0.
\]
\item Suppose $\Pi$ has a specified Lebesgue density $\pi$ in the
chosen parameter coordinates, with
$\sup_{\theta\in\Theta}\pi(\theta)<\infty$ and
$\inf_b\pi(\theta_b^\star)>0$. Then any attained measurable global
posterior density mode $\theta^M_{n,b}$ satisfies
\[
 \sup_b\|\theta^M_{n,b}-\theta_b^\star\|
 \xrightarrow{\mathrm{a.s.}}0 .
\]
\end{enumerate}
If the input bounds hold in probability, the corresponding
conclusions hold in probability, with the summaries defined on
events of probability tending to one.
\end{corollary}

\begin{proof}
For the mean, let $L_{n,\delta}$ denote the left side of
\eqref{eq:cons-posterior-bound}. Splitting the posterior integral
at $A_{b,\delta}$ gives
\[
 \sup_b\|\theta^E_{n,b}-\theta_b^\star\|
 \le \delta+
 L_{n,\delta}
 \left\{\int\|\theta\|\,\Pi(d\theta)+\sup_b\|\theta_b^\star\|\right\}.
\]
The same split gives integrability. Let $n\to\infty$ and then
$\delta\downarrow0$. More generally, it suffices that the exterior
posterior integral of $\|\theta-\theta_b^\star\|$ vanish uniformly.

For the mode, compare the unnormalized posterior density at
$\theta$ with its height at $\theta_b^\star$. Since
$R_{n,b}(\theta_b^\star)=0$,
\[
 \sup_{(b,\theta)\in A_\delta}
 \frac{\pi(\theta)e^{-nR_{n,b}(\theta)}}{\pi(\theta_b^\star)}
 \le
 \frac{\sup_\Theta\pi}{\inf_b\pi(\theta_b^\star)}
 \exp\!\left\{-n\inf_{(b,\theta)\in A_\delta}R_{n,b}(\theta)\right\}
 \longrightarrow0
 \quad\mathrm{a.s.}
\]
Thus no global mode lies on the exterior eventually. The prior
density bounds may be replaced by this direct comparison of
exterior and interior heights.
\end{proof}

\paragraph{Deleted predictive densities and model comparison.}
We now restore the model index $k$. For $n\ge2$ let
\[
 P_{n-1}^{(-i)}h=\frac1{n-1}\sum_{j\ne i}h(X_j).
\]
Let $F_k(\theta)=f_{k,\theta}$ take values in a separable Banach
space $E_k$, with $q_{k,b}=F_k(\theta^\star_{k,b})$. We use
strongly measurable density maps and identify their Bochner
integrals with the corresponding predictive density mixtures.
When scores are evaluated at observations, common measurable
representatives are understood.

\begin{corollary}[Consistency of the predictive comparison]
\label{cor:consloo}
Suppose Assumptions~\ref{ass:cons-lower-cover}
and~\ref{ass:cons-prior} hold for each of the finitely many models.
Assume
\[
 \lim_{\delta\downarrow0}
 \sup_{\substack{b\in\B,\ \theta\in\Theta_k\\
                  \|\theta-\theta^\star_{k,b}\|<\delta}}
 \|F_k(\theta)-q_{k,b}\|_{E_k}=0,\qquad
 \int\|F_k(\theta)\|_{E_k}\,\Pi_k(d\theta)<\infty,\qquad
 \sup_b\|q_{k,b}\|_{E_k}<\infty .
\]
Then
\[
 \max_{1\le k\le K}\max_{1\le i\le n}\sup_{b\in\B}
 \|p^{(-i)}_{n-1,k,b}-q_{k,b}\|_{E_k}
 \xrightarrow{\mathrm{a.s.}}0 .
\]

For the utility conclusion, write
$v_{k,u}(x)=S_a(q_{k,b},x)$, $u=(a,b)$, using the common reference
of Section~\ref{sec:setup} if necessary. Suppose that, on a common
$P_0$-full set, $u\mapsto v_{k,u}(x)$ is continuous on $\Rcal$ and
that $\max_k\sup_{u\in\Rcal}|v_{k,u}|$ has an integrable envelope.
Suppose that for the predictive densities under consideration and
all $k,u$, whenever $\|p-q_{k,b}\|_{E_k}$ is sufficiently small,
\[
 |S_a(p,x)-S_a(q_{k,b},x)|
 \le V(x)\,\omega(\|p-q_{k,b}\|_{E_k})
\]
on a common $P_0$-full set, where $P_0V<\infty$ and $\omega$ is
nondecreasing with $\omega(t)\to0$ as $t\downarrow0$.
Then
\[
 e_n:=\max_{1\le k\le K}\sup_{u\in\Rcal}
       |\widehat U_{n,k}(u)-U_k(u)|
 \xrightarrow{\mathrm{a.s.}}0.
\]

\end{corollary}

\begin{proof}
First consider the effect of deletion. For any class $\mathcal H$
with integrable envelope $H$,
\[
 \max_{1\le i\le n}\sup_{h\in\mathcal H}
 |P_{n-1}^{(-i)}h-P_nh|
 \le
 \frac{P_nH+\max_{1\le i\le n}H(X_i)}{n-1}
 \xrightarrow{\mathrm{a.s.}}0 .
\]
Indeed, $P_nH\to P_0H$ almost surely, and integrability gives
$\sum_{n\ge1}\Pz\{H(X_n)>n\epsilon\}<\infty$ for every
$\epsilon>0$. Hence $\max_{i\le n}H(X_i)/n\to0$ almost surely.

For each fixed $\delta,\eta$, apply this bound to the finite lower
cover and to the finitely many classes $\{h_{\eta,j,b}:b\in I_{\eta,j}\}$. Thus
\eqref{eq:cons-exterior} and Lemma~\ref{lem:cons-prior-ulln} hold
simultaneously for all deleted empirical measures. Repeating the
posterior comparison with $n-1$ retained observations gives, for
each model and $0<\kappa_\delta<c_\delta-\eta$,
\[
 \max_{1\le i\le n}\sup_{(b,\theta)\in A_\delta}
 \frac{d\Pi^{(-i)}_{n-1,b}}{d\Pi}(\theta)
 \le m_\eta^{-1}e^{-(n-1)\kappa_\delta}
 \qquad\text{eventually almost surely}.
\]
No independence among the deleted fits is used.

Let $\omega_{F,k}(\delta)$ denote the local density-map supremum in
the statement and let $L^{(-)}_{n,k,\delta}$ denote the last
exterior density-ratio supremum for model $k$. Splitting each
predictive integral at its target ball gives
\[
 \max_i\sup_b\|p^{(-i)}_{n-1,k,b}-q_{k,b}\|_{E_k}
 \le \omega_{F,k}(\delta)
 +L^{(-)}_{n,k,\delta}
  \left\{\int\|F_k(\theta)\|_{E_k}\,\Pi_k(d\theta)
                +\sup_b\|q_{k,b}\|_{E_k}\right\}.
\]
Let $n\to\infty$, then $\delta\downarrow0$, and take the maximum
over the finitely many models. For $E_k=L^1(\mu)$, the two
density-norm bounds are automatic since every density has norm one.

For the utilities, the finite-net argument in
Lemma~\ref{lem:cons-prior-ulln}, applied to the compact set $\Rcal$
and the functions $v_{k,u}$, gives
\[
  \max_k\sup_{u\in\Rcal}|(P_n-P_0)v_{k,u}|
  \xrightarrow{\mathrm{a.s.}}0.
\]
Let $z_n$ denote the maximal predictive-density error.
Adding and subtracting $P_nv_{k,u}$ gives
\[
 e_n\le (P_nV)\omega(z_n)
       +\max_k\sup_{u\in\Rcal}|(P_n-P_0)v_{k,u}|,
\]
so $e_n\to0$ almost surely.
\end{proof}

To return to model selection, suppose the population winner is
unique on $\Rcal$ and
\[
 \Gamma_{\Rcal}:=
 \inf_{u\in\Rcal}\min_{\ell\ne k_\star(u)}
 \{U_{k_\star(u)}(u)-U_\ell(u)\}>0 .
\]
Then
\[
 \{\exists\,u\in\Rcal:\widehat k_n(u)\ne k_\star(u)\}
 \subseteq \{2e_n\ge\Gamma_{\Rcal}\}.
\]
Consequently the empirical selector agrees with the population
selector throughout $\Rcal$ eventually almost surely. If utility
consistency holds in probability, the probability of an error
anywhere on $\Rcal$ tends to zero.

\paragraph{A fixed comparison pair.}
For a fixed model $k$ and pair $u=(a,b)$, control of the largest
error over all deletions is not necessary. Put
\[
 \Delta_{n,i}(x)
 =S_a(p^{(-i)}_{n-1,k,b},x)-S_a(q_{k,b},x).
\]
By exchangeability and independence of the held-out observation
from its training sample,
\[
 \mathbf E_0\bigl|\widehat U_{n,k}(u)-P_nv_{k,u}\bigr|
 \le\frac1n\sum_{i=1}^n
          \mathbf E_0|\Delta_{n,i}(X_i)|
 =\mathbf E_0 P_0|\Delta_{n,1}|.
\]
Thus $\mathbf E_0P_0|\Delta_{n,1}|\to0$, together with the ordinary
law of large numbers for $v_{k,u}$, gives utility consistency in
probability at that pair.

\section{Curvature, posterior spread, and sampling uncertainty}
\label{sec:post}

Section~\ref{sec:cons} establishes uniform consistency of the
empirical score maximizer and posterior concentration around the
population score-optimal path. We now determine the local posterior
shape and the sampling distribution of its center. Under
misspecification these are different objects: the population
curvature determines the local posterior spread, whereas the sampling
law also depends on the variance of the score gradient.

Fix one model and suppress its index. Write
\[
 \mathbb G_n=\sqrt n(P_n-P_0),\qquad
 \psi_b(\theta,x)=\nabla_\theta s_b(\theta,x),\qquad
 \psi_b^\star(x)=\psi_b(\theta_b^\star,x).
\]
Only the updating index $b$ is needed in this section.

\subsection{Primitive local regularity}

We use the notation $\dot f := \nabla_\theta f$ and $\ddot f := D_\theta^2 f$, adopted from \citet{vw}.
Assume that $b\mapsto\theta_b^\star$ is continuous on the compact
interval $\B$. Its image is therefore compact. We impose the following
conditions only in a neighborhood of its graph.

\begin{assumption}[Local family regularity]
\label{ass:primitive-local}
The parameter space $\Theta$ is open and the continuous target path
consists of interior points. Choose $\rho_\Theta>0$ so that the closed
$\rho_\Theta$-neighborhood $\Theta_\star^{\rho_\Theta}$ of the compact path image
$\Theta_\star=\{\theta_b^\star:b\in\B\}$ is contained in
$\Theta$. The following conditions hold on the fixed product
$\mathcal T_{\rho_\Theta}=\B\times\Theta_\star^{\rho_\Theta}$.
\begin{enumerate}
\item[(i)] For the density versions used in the score, the map
$\theta\mapsto f_\theta(x)$ is twice continuously differentiable on
a common $(\mu+P_0)$-full set. The functions $\phi_b''$ and
$\phi_b^{\prime\prime\prime}$ exist at all density values attained on the product,
with jointly continuous representatives in $(b,\theta)$.
\item[(ii)] Put
\[
 u_{b,\theta}(x)=\phi_b^{\prime\prime}(f_\theta(x))\dot f_\theta(x),
 \qquad
 m_{b,\theta}=\int f_\theta u_{b,\theta}\,d\mu.
\]
The functions $u_{b,\theta}$ and $D_\theta u_{b,\theta}$ have
continuous versions on $\mathcal T_{\rho_\Theta}$ on a common
$P_0$-full set and admit $L^1(P_0)$ envelopes. The integrands
$f_\theta u_{b,\theta}$ and $D_\theta(f_\theta u_{b,\theta})$ have
continuous versions on a common $\mu$-full set and admit
$L^1(\mu)$ envelopes. Thus both $P_0u$ and
$m_{b,\theta}$ may be differentiated in $\theta$, and
$(b,\theta)\mapsto D_\theta \Psi_b(\theta)$ is continuous, where
$\Psi_b(\theta)=P_0u_{b,\theta}-m_{b,\theta}$.
\item[(iii)] For an anchor $(b_0,\theta_0)\in\mathcal T_{\rho_\Theta}$,
$u_{b_0,\theta_0}\in L^2(P_0)$. There are
$\kappa_H\in(0,1]$, $L_b,L_\theta\in L^2(P_0)$ and
$C_b,C_\theta<\infty$ such that for all $b,c\in\B$ and all
$\theta,\vartheta\in\Theta_\star^{\rho_\Theta}$,
\begin{align}
 \|u_{b,\theta}(x)-u_{c,\theta}(x)\|
 &\le L_b(x)|b-c|^{\kappa_H},
 \label{eq:primitive-holder-b}\\
 \|u_{b,\theta}(x)-u_{b,\vartheta}(x)\|
 &\le L_\theta(x)\|\theta-\vartheta\|,
 \label{eq:primitive-lipschitz-theta}\\
 \|m_{b,\theta}-m_{c,\theta}\|
 &\le C_b|b-c|^{\kappa_H},
 \label{eq:primitive-normalization-b}\\
 \|m_{b,\theta}-m_{b,\vartheta}\|
 &\le C_\theta\|\theta-\vartheta\|.
 \label{eq:primitive-normalization-theta}
\end{align}
The bounds hold on a common $P_0$-full set.
\item[(iv)] At every target,
\[
 J_b=-D_\theta \Psi_b(\theta_b^\star)
\]
is symmetric and strictly positive definite.
\end{enumerate}
\end{assumption}

For the beta family the random part of the score gradient is
$u_{b,\theta}=f_\theta^{b-2}\dot f_\theta$, with
\[
 D_\theta u_{b,\theta}
 =(b-2)f_\theta^{b-3}\dot f_\theta\dot f_\theta^{\mathsf T}
 +f_\theta^{b-2}\ddot f_\theta.
\]
These expressions and $m_{b,\theta}$ give direct ways to verify
Assumption~\ref{ass:primitive-local}; at $b=1$ the verification
must also control the low-density logarithmic derivatives.

\subsection{Population score, target path, and curvature}

For the Bregman score,
\[
 s_b(\theta,x)
 =
 \phi_b'(f_\theta(x))
 -
 \int m_b(f_\theta(y))\,d\mu(y),
 \qquad
 m_b(v)=v\phi_b'(v)-\phi_b(v).
\]
Since
\[
 m_b'(v)=v\phi_b''(v),
\]
Assumption~\ref{ass:primitive-local} gives
\begin{equation}\label{eq:psi-form}
 \psi_b(\theta,x)
 =
 \phi_b''(f_\theta(x))\dot f_\theta(x)
 -
 \int
 f_\theta\phi_b''(f_\theta)\dot f_\theta\,d\mu .
\end{equation}
If
\[
 u_{b,\theta}(x)
 =
 \phi_b''(f_\theta(x))\dot f_\theta(x),
\]
then
\begin{equation}\label{eq:Gpsi-reduction}
 \mathbb G_n\{\psi_b(\theta)-\psi_c(\vartheta)\}
 =
 \mathbb G_n\{u_{b,\theta}-u_{c,\vartheta}\}.
\end{equation}

Suppose $P_0$ has true density $g$ with respect to $\mu$. Then
\begin{equation}\label{eq:Hb}
 \Psi_b(\theta)
 :=
 P_0\psi_b(\theta)
 =
 \int
 (g-f_\theta)
 \phi_b''(f_\theta)\dot f_\theta\,d\mu .
\end{equation}
Since $\theta_b^\star$ is an interior population optimum,
\begin{equation}\label{eq:H-target}
 \Psi_b(\theta_b^\star)=0.
\end{equation}

Differentiating \eqref{eq:Hb} in $\theta$ and writing
$f=f_{\theta_b^\star}$,
\begin{align}
 J_b
 &=
 \int
 \phi_b''(f)\dot f\dot f^{\mathsf T}\,d\mu
 \notag\\
 &\quad+
 \int
 (f-g)
 \left\{
 \phi_b'''(f)\dot f\dot f^{\mathsf T}
 +
 \phi_b''(f)\ddot f
 \right\}\,d\mu .
 \label{eq:J-structural}
\end{align}
Under correct specification the second integral is zero. Under
misspecification it must be retained.

\begin{lemma}[Uniform curvature and H\"older target path]
\label{lem:target-curvature}
Under Assumption~\ref{ass:primitive-local}, there are
$0<j_-\le j_+<\infty$ such that
\begin{equation}\label{eq:J-bounds}
 j_-I\le J_b\le j_+I,
 \qquad b\in\B.
\end{equation}
Moreover, after decreasing $\rho_\Theta$ if necessary, there is
$C_\star<\infty$ such that
\begin{equation}\label{eq:target-holder}
 \|\theta_b^\star-\theta_c^\star\|
 \le C_\star|b-c|^{\kappa_H},
 \qquad b,c\in\B.
\end{equation}
\end{lemma}

\begin{proof}
Continuity of $J_b$ follows from the differentiated integral
representation and Assumption~\ref{ass:primitive-local}.
Compactness of $\B$ and positive definiteness give
\eqref{eq:J-bounds}.

By continuity of $(b,\theta)\mapsto D_\theta \Psi_b(\theta)$ and
\eqref{eq:J-bounds}, choose $\delta>0$ such that
\[
\sup_{\substack{b\in\B\\
\|\theta-\theta_b^\star\|\le\delta}}
\|D_\theta \Psi_b(\theta)+J_b\|
\le \frac{j_-}{2}.
\]
If $|b-c|$ is sufficiently small, continuity of the target path gives
$\|\theta_b^\star-\theta_c^\star\|\le\delta$. Put
\[
A_{b,c}
=
\int_0^1
D_\theta \Psi_b\{\theta_b^\star+t(\theta_c^\star-\theta_b^\star)\}\,dt.
\]
Then
\[
\|A_{b,c}+J_b\|\le \frac{j_-}{2},
\]
and therefore
\[
\sigma_{\min}(A_{b,c})\ge \frac{j_-}{2}.
\]
Since
\[
\Psi_b(\theta_b^\star)=\Psi_c(\theta_c^\star)=0,
\]
\begin{align*}
\frac{j_-}{2}\|\theta_c^\star-\theta_b^\star\|
&\le
\|A_{b,c}(\theta_c^\star-\theta_b^\star)\|\\
&=
\|\Psi_b(\theta_c^\star)-\Psi_b(\theta_b^\star)\|\\
&=
\|\Psi_b(\theta_c^\star)-\Psi_c(\theta_c^\star)\|.
\end{align*}
From \eqref{eq:psi-form},
\eqref{eq:primitive-holder-b}, and
\eqref{eq:primitive-normalization-b},
\[
\sup_{\theta\in\Theta_\star^{\rho_\Theta}}
\|\Psi_b(\theta)-\Psi_c(\theta)\|
\le (P_0L_b+C_b)|b-c|^{\kappa_H}.
\]
Hence
\[
\|\theta_c^\star-\theta_b^\star\|
\le
\frac{2(P_0L_b+C_b)}{j_-}|b-c|^{\kappa_H}
\]
locally in $b$. Compactness of $\B$ extends the bound to all
$b,c\in\B$, after increasing the constant.
\end{proof}

Define
\[
 \alpha_0(\delta)
 =
 \sup_{\substack{b\in\B\\
 z,w\in B(\theta_b^\star,\delta),\ z\ne w}}
 \frac{
 \|\Psi_b(w)-\Psi_b(z)+J_b(w-z)\|
 }{\|w-z\|}.
\]

\begin{lemma}[Uniform population linearization]
\label{lem:population-linearization}
Under Assumption~\ref{ass:primitive-local},
\[
 \alpha_0(\delta)\longrightarrow0
 \qquad(\delta\downarrow0).
\]
\end{lemma}

\begin{proof}
For $z,w\in B(\theta_b^\star,\delta)$,
\[
 \Psi_b(w)-\Psi_b(z)
 =
 \int_0^1
 D_\theta \Psi_b\{z+t(w-z)\}(w-z)\,dt.
\]
Therefore
\[
 \alpha_0(\delta)
 \le
 \sup_{\substack{b\in\B\\
 \|\theta-\theta_b^\star\|\le\delta}}
 \|D_\theta \Psi_b(\theta)+J_b\|.
\]
The right-hand side converges to zero by uniform continuity on the
compact target graph.
\end{proof}

\subsection{Empirical equicontinuity and the score-process limit}

\begin{lemma}[Local empirical equicontinuity]
\label{lem:empirical-equicontinuity}
Under Assumption~\ref{ass:primitive-local}, for every $\epsilon>0$,
\[
 \lim_{\delta\downarrow0}
 \limsup_{n\to\infty}
 \Pz\left\{
 \sup_{\substack{b\in\B\\
 \|\theta-\theta_b^\star\|\le\delta}}
 \left\|
 \mathbb G_n
 \{\psi_b(\theta)-\psi_b^\star\}
 \right\|>\epsilon
 \right\}
 =0.
\]
\end{lemma}

\begin{proof}
Let $\zeta=(b,\theta)$ and define
\[
 d_{\mathcal T}(\zeta,\zeta')
 =
 |b-c|^{\kappa_H}+\|\theta-\vartheta\|,
 \qquad
 \zeta'=(c,\vartheta).
\]
By
\eqref{eq:primitive-holder-b}--\eqref{eq:primitive-lipschitz-theta},
\[
 \|u_{b,\theta}(x)-u_{c,\vartheta}(x)\|
 \le
 L_b(x)|b-c|^{\kappa_H}
 +
 L_\theta(x)\|\theta-\vartheta\|.
\]
Put
\[
 L=L_b+L_\theta\in L^2(P_0).
\]
For each coordinate $r$,
\[
 |u_{\zeta,r}(x)-u_{\zeta',r}(x)|
 \le L(x)d_{\mathcal T}(\zeta,\zeta').
\]

As in Theorem~2.7.11 of \citet{vw}, we use brackets from a parameter net. The H\"older coordinate requires an anisotropic mesh, so we give the construction. An $\eta$-net in the $d_{\mathcal T}$-metric requires at most
\[
 C\eta^{-d-1/\kappa_H}
\]
points. Writing
\[
\mathcal U_r
=
\{u_{\zeta,r}:\zeta\in\mathcal T_{\rho_\Theta}\},
\]
the brackets
\[
 [u_{\zeta_j,r}-\eta L,\,
   u_{\zeta_j,r}+\eta L]
\]
therefore give
\[
 N_{[]}
 \left(
 2\eta\|L\|_{P_0,2},
 \{u_{\zeta,r}:\zeta\in\mathcal T_{\rho_\Theta}\},
 L^2(P_0)
 \right)
 \le
 C\eta^{-d-1/\kappa_H}.
\]
Consequently,
\[
 \int_0^1
 \sqrt{
 \log
 N_{[]}(\epsilon,\mathcal U_r,L^2(P_0))
 }\,d\epsilon<\infty.
\]
Each coordinate class is $P_0$-Donsker, and the vector process is
asymptotically uniformly equicontinuous in its $L^2(P_0)$ metric.

Finally,
\[
 \sup_{\substack{b\in\B\\
 \|\theta-\theta_b^\star\|\le\delta}}
 \|u_{b,\theta}-u_{b,\theta_b^\star}\|_{P_0,2}
 \le
 \|L_\theta\|_{P_0,2}\delta.
\]
The assertion follows from \eqref{eq:Gpsi-reduction}.
\end{proof}

The same primitive bounds yield the process central limit theorem
along the target path.

\begin{lemma}[Score-process central limit theorem]
\label{lem:score-process}
Under Assumption~\ref{ass:primitive-local}, for one model,
\[
 \{\mathbb G_n\psi_b^\star:b\in\B\}
 \Rightarrow
 \{Z(b):b\in\B\}
\]
in $\ell^\infty(\B;\mathbb R^d)$, where $Z$ is centered Gaussian and
\[
 \operatorname{Cov}\{Z(b),Z(c)\}
 =
 P_0[
 \psi_b^\star\psi_c^{\star\mathsf T}
 ].
\]
For finitely many models the corresponding vector processes converge
jointly.
\end{lemma}

\begin{proof}
For each coordinate, the target class is a subclass of the tube class in Lemma~\ref{lem:empirical-equicontinuity}. By \eqref{eq:Gpsi-reduction} the centered empirical processes of the two gradients agree. Since $P_0\psi_b^\star=0$, the displayed covariance follows. A finite union over models preserves the Donsker property.
\end{proof}

\subsection{Quadratic expansion around the empirical fit}

Let
\[
 M_{n,b}(\theta)=P_ns_b(\theta).
\]
By Section~\ref{sec:cons}, every measurable exact empirical maximizer
$\widehat\theta_{n,b}$ satisfies
\begin{equation}\label{eq:emp-consistency}
 \sup_{b\in\B}
 \|\widehat\theta_{n,b}-\theta_b^\star\|
 \toP0.
\end{equation}
Since the compact target path has positive distance from
$\Theta^c$,
\[
 \Pz\left\{
 \widehat\theta_{n,b}\in\operatorname{int}\Theta
 \text{ for every }b\in\B
 \right\}\to1.
\]
On this event,
\begin{equation}\label{eq:emp-score}
 P_n\psi_b(\widehat\theta_{n,b})=0,
 \qquad b\in\B.
\end{equation}

For a center $z$, define
\[
 \Lambda_{n,b}^{z}(t)
 =
 n\left[
 M_{n,b}\left(z+\frac{t}{\sqrt n}\right)-M_{n,b}(z)
 \right].
\]

\begin{lemma}[Empirical-centered quadratic expansion]
\label{lem:quadratic}
Under Assumption~\ref{ass:primitive-local} and uniform consistency
of the centers, let $z_{n,b}$ satisfy
\[
 \sup_b\|z_{n,b}-\theta_b^\star\|\toP0.
\]
If the segment joining $z_{n,b}$ and
$z_{n,b}+t/\sqrt n$ lies in
$B(\theta_b^\star,\delta)$, then
\begin{align}
&
\left|
 \Lambda_{n,b}^{z_{n,b}}(t)
 -
 t^{\mathsf T}\sqrt nP_n\psi_b(z_{n,b})
 +
 \frac12t^{\mathsf T}J_bt
\right|
\notag\\
&\qquad\le
 \frac12\alpha_0(\delta)\|t\|^2
 +
 2\omega_n(\delta)\|t\|,
 \label{eq:quad-bound}
\end{align}
where
\[
 \omega_n(\delta)
 =
 \sup_{\substack{b\in\B\\
 \|\theta-\theta_b^\star\|\le\delta}}
 \left\|
 \mathbb G_n
 \{\psi_b(\theta)-\psi_b^\star\}
 \right\|.
\]
Consequently, for every $M<\infty$,
\begin{equation}\label{eq:LAN-center}
 \sup_{b\in\B}\sup_{\|t\|\le M}
 \left|
 \Lambda_{n,b}^{\widehat\theta_{n,b}}(t)
 +
 \frac12t^{\mathsf T}J_bt
 \right|
 \toP0.
\end{equation}
\end{lemma}

\begin{proof}
Put $v=t/\sqrt n$. Then
\begin{align*}
 \Lambda_{n,b}^{z}(t)
 &=
 \sqrt n
 \int_0^1
 t^{\mathsf T}P_n\psi_b(z+uv)\,du
\\
 &=
 t^{\mathsf T}\sqrt nP_n\psi_b(z)
\\
 &\quad+
 \sqrt n
 \int_0^1
 t^{\mathsf T}
 \{\Psi_b(z+uv)-\Psi_b(z)\}\,du
\\
 &\quad+
 \int_0^1
 t^{\mathsf T}
 \mathbb G_n
 \{\psi_b(z+uv)-\psi_b(z)\}\,du .
\end{align*}
By Lemma~\ref{lem:population-linearization},
\[
 \|\Psi_b(z+uv)-\Psi_b(z)+uJ_bv\|
 \le
 u\alpha_0(\delta)\|v\|,
\]
and therefore
\[
 \left|
 \sqrt n
 \int_0^1
 t^{\mathsf T}
 \{\Psi_b(z+uv)-\Psi_b(z)\}\,du
 +
 \frac12t^{\mathsf T}J_bt
 \right|
 \le
 \frac12\alpha_0(\delta)\|t\|^2.
\]
Also,
\begin{align*}
&
\left\|
 \mathbb G_n
 \{\psi_b(z+uv)-\psi_b(z)\}
\right\|
\\
&\qquad\le
\left\|
 \mathbb G_n
 \{\psi_b(z+uv)-\psi_b^\star\}
\right\|
+
\left\|
 \mathbb G_n
 \{\psi_b(z)-\psi_b^\star\}
\right\|
\\
&\qquad\le2\omega_n(\delta).
\end{align*}
This proves \eqref{eq:quad-bound}.

For fixed $M$, put
\[
 \delta_{n,M}
 =
 \sup_b\|z_{n,b}-\theta_b^\star\|
 +
 \frac{M}{\sqrt n}.
\]
Then $\delta_{n,M}\toP0$. Lemmas
\ref{lem:population-linearization} and
\ref{lem:empirical-equicontinuity} imply
\[
 \alpha_0(\delta_{n,M})\toP0,\qquad
 \omega_n(\delta_{n,M})\toP0.
\]
Taking $z_{n,b}=\widehat\theta_{n,b}$ and using
\eqref{eq:emp-score} proves \eqref{eq:LAN-center}.
\end{proof}

Choose a fixed $\delta>0$ small enough that
$\alpha_0(\delta)\le j_-/2$. For each $C_0<\infty$, on the event
\[
E_{n,\delta,C_0}=\{\omega_n(\delta)\le C_0\},
\]
\begin{equation}\label{eq:Gaussian-envelope}
 \Lambda_{n,b}^{\widehat\theta_{n,b}}(t)
 \le -\frac{j_-}{4}\|t\|^2+2C_0\|t\|
\end{equation}
for every $b$ and every $t$ whose associated segment lies in the
$\delta$-tube. The full local gradient class is Donsker, so
$\omega_n(\delta)=O_{\Pz}(1)$ for fixed $\delta$; consequently,
for every $\varepsilon>0$ one can choose $C_0<\infty$ such that
\[
\limsup_n\Pz(E_{n,\delta,C_0}^c)<\varepsilon.
\]
No assertion that $\Pz(E_{n,\delta,C_0})\to1$ for a fixed
$C_0$ is made. All local Gaussian tail arguments below use this
tightness statement, with $\varepsilon$ arbitrary.

\begin{remark}[Approximate maximizers]
Let $\widetilde\theta_{n,b}$ be uniformly consistent and define
\[
 \Delta_n
 =
 \sup_b
 \left[
 \sup_{\theta\in\Theta}M_{n,b}(\theta)
 -
 M_{n,b}(\widetilde\theta_{n,b})
 \right].
\]
If
\[
 n\Delta_n\toP0,
\]
then
\[
 \sup_b
 \sqrt n\,
 \|P_n\psi_b(\widetilde\theta_{n,b})\|
 \toP0.
\]
Indeed, put
\[
 g_{n,b}=\sqrt nP_n\psi_b(\widetilde\theta_{n,b}),
\qquad
 t_{n,b}
 =
 \tau g_{n,b}/\|g_{n,b}\|
\]
when $g_{n,b}\ne0$. Uniform consistency and the positive distance
of the target path from $\Theta^c$ make these perturbations feasible
with probability tending to one. Approximate maximality and
Lemma~\ref{lem:quadratic} give
\[
 \tau\sup_b\|g_{n,b}\|
 \le
 n\Delta_n
 +
 \frac12j_+\tau^2
 +
 o_{\Pz}(1).
\]
First let $n\to\infty$ and then $\tau\downarrow0$.
\end{remark}

\subsection{Uniform Gaussian posterior limit}

Assume that the prior is locally absolutely continuous with density
$\pi$ on a neighborhood of the target path, where $\pi$ is continuous
and strictly positive. No prior moment is needed in this subsection.

Let $K_{n,b}$ denote the posterior law of
\[
 T=\sqrt n(\theta-\widehat\theta_{n,b}).
\]

\begin{theorem}[Uniform posterior Gaussian approximation]
\label{thm:posterior-TV}
Assume Assumptions~\ref{ass:cons-lower-cover}, \ref{ass:cons-prior} and \ref{ass:primitive-local}, a proper prior with continuous strictly positive local density, and measurable exact full-sample maximizers. Alternatively, for the global inputs, one may verify directly uniform empirical separation and the exponential exterior bound \eqref{eq:cons-posterior-bound} (with probability tending to one). Then
\[
 \sup_{b\in\B}
 d_{\mathrm{TV}}
 \left\{
 K_{n,b},
 N_d(0,J_b^{-1})
 \right\}
 \toP0.
\]
If $\Pi$ is globally absolutely continuous and
$\varrho_{n,b}$ is the density of $K_{n,b}$, then
\[
 \sup_{b\in\B}
 \int_{\mathbb R^d}
 |\varrho_{n,b}(t)-\gamma_b(t)|\,dt
 \toP0,
\]
where
\[
 \gamma_b(t)
 =
 \frac{|J_b|^{1/2}}{(2\pi)^{d/2}}
 e^{-t^{\mathsf T}J_bt/2}.
\]
\end{theorem}

\begin{proof}
Fix sufficiently small $\delta>0$ and set
\[
 B_{b,\delta}=B(\theta_b^\star,\delta).
\]
Section~\ref{sec:cons} gives
\begin{equation}\label{eq:post-localization}
 \sup_b\Pi_{n,b}(B_{b,\delta}^c)\toP0.
\end{equation}
Thus conditioning the posterior on $B_{b,\delta}$ changes its law
by at most the quantity in \eqref{eq:post-localization} in total
variation.

On the transformed local set define
\[
 v_{n,b}(t)
 =
 \pi\left(
 \widehat\theta_{n,b}+\frac{t}{\sqrt n}
 \right)
 \exp\left\{
 \Lambda_{n,b}^{\widehat\theta_{n,b}}(t)
 \right\},
\]
and
\[
 v_b(t)
 =
 \pi(\theta_b^\star)
 e^{-t^{\mathsf T}J_bt/2}.
\]
For every $M<\infty$, \eqref{eq:LAN-center}, consistency, and
uniform continuity of $\pi$ give
\[
 \sup_b\sup_{\|t\|\le M}
 |v_{n,b}(t)-v_b(t)|
 \toP0.
\]
Fix $\varepsilon>0$ and choose $C_0$ so that the complement of
$E_{n,\delta,C_0}$ has asymptotic probability below $\varepsilon$.
By \eqref{eq:Gaussian-envelope}, on this event,
\[
 v_{n,b}(t)
 \le C\exp\left\{-\frac{j_-}{4}\|t\|^2
                       +2C_0\|t\|\right\}
\]
throughout the transformed local tube. For each fixed $C_0$ the
right-hand side has Gaussian-integrable tails. Hence
\[
 \lim_{M\to\infty}\limsup_n
 \Pz\left\{
 \sup_b
 \int_{\substack{\|t\|>M\\
 \widehat\theta_{n,b}+t/\sqrt n\in B_{b,\delta}}}
 v_{n,b}(t)\,dt>\epsilon
 \right\}=0.
\]
The same tail bound holds for $v_b$. First choose $C_0$ for an
arbitrary $\varepsilon$, then remove the tail cutoff, and finally
let $\varepsilon\downarrow0$. Therefore
\begin{equation}\label{eq:unnormalized-L1}
 \sup_b\int|v_{n,b}-v_b|\,dt\toP0.
\end{equation}

Put
\[
 A_{n,b}=\int v_{n,b}(t)\,dt,\qquad
 A_b=\int v_b(t)\,dt.
\]
Then
\[
 \sup_b|A_{n,b}-A_b|\toP0,
\]
and
\[
 A_b
 =
 \pi(\theta_b^\star)
 (2\pi)^{d/2}|J_b|^{-1/2}.
\]
Thus
\[
 0<\inf_bA_b\le\sup_bA_b<\infty,
\]
and consequently, with probability tending to one,
\[
 \inf_bA_{n,b}>c>0.
\]
On this event,
\begin{align*}
 \int
 \left|
 \frac{v_{n,b}}{A_{n,b}}
 -
 \frac{v_b}{A_b}
 \right|dt
 &\le
 \frac{1}{A_{n,b}}
 \int|v_{n,b}-v_b|\,dt
\\
 &\quad+
 \left|
 \frac1{A_{n,b}}-\frac1{A_b}
 \right|A_b
\\
 &\le
 C\int|v_{n,b}-v_b|\,dt.
\end{align*}
Equation \eqref{eq:unnormalized-L1} proves the localized result, and
\eqref{eq:post-localization} removes the localization.
\end{proof}

The same calculation gives the local first-moment control needed for
the EGAP.

\begin{lemma}[Local moment control]
\label{lem:local-first-moment}
Under the assumptions of Theorem~\ref{thm:posterior-TV}, for $r=1,2$, every sufficiently small fixed $\delta>0$ and every $\epsilon>0$,
\[
 \lim_{M\to\infty}\limsup_n
 \Pz\left\{
 \sup_b
 \int_{\substack{\|t\|>M\\
 \widehat\theta_{n,b}+t/\sqrt n\in B_{b,\delta}}}
 \|t\|^rK_{n,b}(dt)
 >\epsilon
 \right\}=0.
\]
\end{lemma}

\begin{proof}
For any $\varepsilon>0$, choose $C_0$ as in
\eqref{eq:Gaussian-envelope}. On an event with asymptotic
probability at least $1-\varepsilon$, the local normalizers
satisfy $\inf_bA_{n,b}\ge c>0$ and
\[
 v_{n,b}(t)
 \le C e^{-j_-\|t\|^2/4+2C_0\|t\|}.
\]
Hence
\[
 \sup_b
 \int_{\substack{\|t\|>M\\\mathrm{local}}}
 \|t\|^rK_{n,b}(dt)
 \le
 C'
 \int_{\|t\|>M}
 \|t\|^r
 e^{-j_-\|t\|^2/4+2C_0\|t\|}\,dt.
\]
For fixed $C_0$ the right side tends to zero as $M\to\infty$.
Now let $\varepsilon\downarrow0$.
\end{proof}

\subsection{Sampling distribution of the empirical fit}

\begin{theorem}[Empirical-fit process under misspecification]
\label{thm:fit-process}
Suppose Assumption~\ref{ass:primitive-local}, Assumption~\ref{ass:cons-lower-cover} (or the uniform empirical exterior gap \eqref{eq:cons-exterior} with probability tending to one), and measurable exact empirical maximizers hold. Then
\[
 \sup_{b\in\B}
 \left\|
 \sqrt n(\widehat\theta_{n,b}-\theta_b^\star)
 -
 J_b^{-1}\mathbb G_n\psi_b^\star
 \right\|
 \toP0.
\]
Consequently, jointly over the finitely many models,
\[
 \{\sqrt n(\widehat\theta_{n,k,b}
                -\theta_{k,b}^\star)\}_{k,b}
 \Rightarrow
 \{H_k(b)\}_{k,b},
 \qquad
 H_k(b)=J_{k,b}^{-1}Z_k(b).
\]
\end{theorem}

\begin{proof}
Set
\[
 a_{n,b}
 =
 \sqrt n(\widehat\theta_{n,b}-\theta_b^\star).
\]
By \eqref{eq:emp-score},
\begin{align}
 0
 &=
 \sqrt nP_n\psi_b(\widehat\theta_{n,b})
 \notag\\
 &=
 \mathbb G_n\psi_b^\star
 +
 \sqrt n\Psi_b(\widehat\theta_{n,b})
 +
 \mathbb G_n
 \{\psi_b(\widehat\theta_{n,b})-\psi_b^\star\}.
 \label{eq:fit-score-expansion}
\end{align}
By Lemma~\ref{lem:population-linearization},
\[
 \Psi_b(\widehat\theta_{n,b})
 =
 -J_b(\widehat\theta_{n,b}-\theta_b^\star)
 +
 r_{n,b},
\]
with
\[
 \sup_b\sqrt n\|r_{n,b}\|
 \le
 \alpha_0(\delta_n)\sup_b\|a_{n,b}\|,
 \qquad
 \delta_n
 =
 \sup_b\|\widehat\theta_{n,b}-\theta_b^\star\|
 \toP0.
\]
Lemma~\ref{lem:empirical-equicontinuity} gives
\[
 \sup_b
 \left\|
 \mathbb G_n
 \{\psi_b(\widehat\theta_{n,b})-\psi_b^\star\}
 \right\|
 \toP0.
\]
Lemma~\ref{lem:score-process} gives
\[
 \sup_b\|\mathbb G_n\psi_b^\star\|=O_{\Pz}(1).
\]
Therefore,
\[
 j_-\sup_b\|a_{n,b}\|
 \le
 \sup_b\|\mathbb G_n\psi_b^\star\|
 +
 \alpha_0(\delta_n)\sup_b\|a_{n,b}\|
 +
 o_{\Pz}(1).
\]
Since $\alpha_0(\delta_n)\toP0$,
\[
 \sup_b\|a_{n,b}\|=O_{\Pz}(1).
\]
Returning to \eqref{eq:fit-score-expansion},
\[
 \sup_b
 \left\|
 J_ba_{n,b}
 -
 \mathbb G_n\psi_b^\star
 \right\|
 \toP0.
\]
Uniform boundedness of $J_b^{-1}$ proves the expansion. The process
limit follows from Lemma~\ref{lem:score-process}.
\end{proof}

At one index define
\[
 K_b
 =
 P_0[
 \psi_b^\star\psi_b^{\star\mathsf T}
 ].
\]
Then
\[
 \operatorname{Cov}\{H(b)\}
 =
 J_b^{-1}K_bJ_b^{-1}.
\]
For two model-index pairs,
\[
 \operatorname{Cov}\{H_k(b),H_\ell(c)\}
 =
 J_{k,b}^{-1}
 P_0[
 \psi_{k,b}^\star
 \psi_{\ell,c}^{\star\mathsf T}
 ]
 J_{\ell,c}^{-1}.
\]

\subsection{EGAP}

For the EGAP result assume additionally that
\begin{equation}\label{eq:first-prior-moment}
 \int_\Theta\|\theta\|\,\Pi(d\theta)<\infty.
\end{equation}
No prior moment is used in Theorem~\ref{thm:posterior-TV}.

Section~\ref{sec:cons} gives, for every sufficiently small fixed
$\delta>0$, constants $C_\delta,c_\delta>0$ such that, with
probability tending to one,
\begin{equation}\label{eq:exterior-RN}
 \sup_b
 \sup_{\|\theta-\theta_b^\star\|\ge\delta}
 \frac{d\Pi_{n,b}}{d\Pi}(\theta)
 \le
 C_\delta e^{-nc_\delta}.
\end{equation}
Since the target path is bounded and
$\widehat\theta_{n,b}$ is uniformly consistent,
\[
 \sup_b\|\widehat\theta_{n,b}\|=O_{\Pz}(1).
\]
Therefore
\begin{align}
&
\sup_b
\sqrt n
\int_{\|\theta-\theta_b^\star\|\ge\delta}
\|\theta-\widehat\theta_{n,b}\|
\,\Pi_{n,b}(d\theta)
\notag\\
&\qquad\le
\sqrt nC_\delta e^{-nc_\delta}
\left\{
\int_\Theta\|\theta\|\,\Pi(d\theta)
+
\sup_b\|\widehat\theta_{n,b}\|
\right\}
\toP0.
\label{eq:EGAP-exterior}
\end{align}

\begin{theorem}[EGAP equivalence and sampling limit]
\label{thm:EGAP}
Assume the conditions of Theorem~\ref{thm:posterior-TV} and the
empirical-fit limit of Theorem~\ref{thm:fit-process}. Let
\[
 \theta^E_{n,b}
 =
 \int_\Theta\theta\,\Pi_{n,b}(d\theta).
\]
Under \eqref{eq:first-prior-moment},
\[
 \sup_{b\in\B}
 \sqrt n
 \|\theta^E_{n,b}-\widehat\theta_{n,b}\|
 \toP0.
\]
Consequently,
\[
 \{\sqrt n(\theta^E_{n,k,b}
                -\theta_{k,b}^\star)\}_{k,b}
 \Rightarrow
 \{H_k(b)\}_{k,b}.
\]
\end{theorem}

\begin{proof}
The posterior first moment is finite on events whose probabilities
tend to one: it is finite on the local tube because the tube is
bounded, and the exterior contribution is finite by
\eqref{eq:first-prior-moment} and \eqref{eq:exterior-RN}.

Put
\[
 T=\sqrt n(\theta-\widehat\theta_{n,b}).
\]
Then
\[
 \sqrt n
 (\theta^E_{n,b}-\widehat\theta_{n,b})
 =
 \int T\,K_{n,b}(dT).
\]
Fix $\delta>0$ and $M<\infty$. Decompose this integral as
\[
 I_{1,n,b}+I_{2,n,b}+I_{3,n,b}
\]
over
\[
 \{\|T\|\le M\},
\]
\[
 \{\|T\|>M,\
   \theta\in B(\theta_b^\star,\delta)\},
\]
and
\[
 B(\theta_b^\star,\delta)^c,
\]
respectively.

For the bounded part, total-variation convergence gives
\[
 \sup_b
 \left\|
 I_{1,n,b}
 -
 \int_{\|t\|\le M}t\,\gamma_b(t)\,dt
 \right\|
 \toP0.
\]
Since $\gamma_b$ is centered and
\eqref{eq:J-bounds} holds,
\[
 \lim_{M\to\infty}
 \sup_b
 \left\|
 \int_{\|t\|\le M}t\,\gamma_b(t)\,dt
 \right\|=0.
\]
Lemma~\ref{lem:local-first-moment} gives
\[
 \lim_{M\to\infty}
 \limsup_n
 \Pz\left\{
 \sup_b\|I_{2,n,b}\|>\epsilon
 \right\}=0.
\]
Equation \eqref{eq:EGAP-exterior} gives
\[
 \sup_b\|I_{3,n,b}\|\toP0.
\]
Letting first $n\to\infty$ and then $M\to\infty$ proves
\[
 \sup_b
 \sqrt n
 \|\theta^E_{n,b}-\widehat\theta_{n,b}\|
 \toP0.
\]
The process limit follows from
Theorem~\ref{thm:fit-process}.
\end{proof}

\subsection{MGAP}

For the MGAP result assume additionally that the prior is globally
absolutely continuous with continuous density $\pi$ and
\begin{equation}\label{eq:bounded-prior}
 \sup_{\theta\in\Theta}\pi(\theta)<\infty.
\end{equation}
Local positivity and compactness of the target path give
\[
 \inf_{b\in\B}\pi(\theta_b^\star)>0.
\]

\begin{lemma}[Posterior-density no escape]
\label{lem:MGAP-noescape}
For every sufficiently small fixed $\delta>0$, with probability
tending to one, every global posterior density maximizer lies in
$B(\theta_b^\star,\delta)$, simultaneously for all $b\in\B$.
\end{lemma}

\begin{proof}
Section~\ref{sec:cons} gives, for some $c_\delta>0$,
\[
 \inf_{\substack{b\in\B\\
 \|\theta-\theta_b^\star\|\ge\delta}}
 R_{n,b}(\theta)
 \ge c_\delta
\]
with probability tending to one. Therefore
\begin{align*}
&
\sup_{\substack{b\in\B\\
\|\theta-\theta_b^\star\|\ge\delta}}
\frac{
\pi(\theta)e^{-nR_{n,b}(\theta)}
}{
\pi(\theta_b^\star)
}
\\
&\qquad\le
\frac{\sup_\Theta\pi}
     {\inf_b\pi(\theta_b^\star)}
e^{-nc_\delta}
\longrightarrow0.
\end{align*}
Thus every exterior posterior density value is eventually smaller
than its value at $\theta_b^\star$. On the closed local tube the
posterior density is continuous and the tube is compact, so a
maximum is attained there and is global.
\end{proof}

Let $\theta^M_{n,b}$ be a measurable global posterior-density mode.

\begin{theorem}[MGAP equivalence and sampling limit]
\label{thm:MGAP}
Under the conditions of Theorem~\ref{thm:posterior-TV},
Theorem~\ref{thm:fit-process}, and \eqref{eq:bounded-prior},
\[
 \sup_{b\in\B}
 \sqrt n
 \|\theta^M_{n,b}-\widehat\theta_{n,b}\|
 \toP0.
\]
Consequently,
\[
 \{\sqrt n(\theta^M_{n,k,b}
                -\theta_{k,b}^\star)\}_{k,b}
 \Rightarrow
 \{H_k(b)\}_{k,b}.
\]
\end{theorem}

\begin{proof}
Put
\[
 t^M_{n,b}
 =
 \sqrt n
 (\theta^M_{n,b}-\widehat\theta_{n,b}).
\]
By Lemma~\ref{lem:MGAP-noescape}, all modes lie in a fixed local tube
with probability tending to one. Maximality gives
\begin{equation}\label{eq:MGAP-max}
 0
 \le
 \Lambda_{n,b}^{\widehat\theta_{n,b}}(t^M_{n,b})
 +
 \log
 \frac{
 \pi(\widehat\theta_{n,b}+t^M_{n,b}/\sqrt n)
 }{
 \pi(\widehat\theta_{n,b})
 }.
\end{equation}
On that tube,
\[
 0<\pi_-\le\pi(\theta)\le\pi_+<\infty.
\]
Fix $\varepsilon>0$ and choose $C_0$ by the tightness statement
following \eqref{eq:Gaussian-envelope}. On
$E_{n,\delta,C_0}$, \eqref{eq:MGAP-max} gives
\[
 -\frac{j_-}{4}\|t^M_{n,b}\|^2
 +2C_0\|t^M_{n,b}\|+\log(\pi_+/\pi_-)\ge0.
\]
The resulting bound is uniform in $b$, and $\varepsilon$ is
arbitrary.
Hence
\[
 \sup_b\|t^M_{n,b}\|=O_{\Pz}(1).
\]

Fix $M<\infty$. On
$\{\sup_b\|t^M_{n,b}\|\le M\}$,
uniform continuity of $\log\pi$ on the compact local tube gives
\[
 \sup_b
 \left|
 \log
 \frac{
 \pi(\widehat\theta_{n,b}+t^M_{n,b}/\sqrt n)
 }{
 \pi(\widehat\theta_{n,b})
 }
 \right|
 \toP0.
\]
Equation \eqref{eq:LAN-center} gives
\[
 \sup_b
 \left|
 \Lambda_{n,b}^{\widehat\theta_{n,b}}(t^M_{n,b})
 +
 \frac12
 (t^M_{n,b})^{\mathsf T}J_bt^M_{n,b}
 \right|
 \toP0.
\]
Substitution in \eqref{eq:MGAP-max} yields
\[
 0
 \le
 -\frac12
 (t^M_{n,b})^{\mathsf T}J_bt^M_{n,b}
 +
 o_{\Pz}(1)
\]
uniformly in $b$. Hence
\[
 \frac{j_-}{2}
 \sup_b\|t^M_{n,b}\|^2
 \le o_{\Pz}(1),
\]
which proves the asserted equivalence. The process limit follows
from Theorem~\ref{thm:fit-process}.
\end{proof}

\subsection{Posterior spread and sampling uncertainty}

At a fixed $(k,b)$ define
\[
 K_{k,b}
 =
 P_0[
 \psi_{k,b}^\star
 \psi_{k,b}^{\star\mathsf T}
 ].
\]
The limiting conditional posterior law is
\[
 N_{d_k}(0,J_{k,b}^{-1}),
\]
whereas the empirical fit, EGAP, and MGAP have sampling covariance
\[
 J_{k,b}^{-1}K_{k,b}J_{k,b}^{-1}.
\]
Thus, under misspecification,
\[
 \boxed{
 \text{posterior spread}=J_{k,b}^{-1},
 \qquad
 \text{sampling uncertainty}
 =
 J_{k,b}^{-1}K_{k,b}J_{k,b}^{-1}.
 }
\]
For two model-index pairs,
\[
 \operatorname{Cov}\{H_k(b),H_\ell(c)\}
 =
 J_{k,b}^{-1}
 P_0[
 \psi_{k,b}^\star
 \psi_{\ell,c}^{\star\mathsf T}
 ]
 J_{\ell,c}^{-1}.
\]
The common observations therefore induce dependence across both
models and tuning indices. The next section transfers these
parameter limits to posterior predictive densities and predictive utilities.

\section{Predictive densities and first-order fluctuations of the actual leave-one-out utility}
\label{loo:section}

The predictive utility is evaluated at a density averaged under a
deleted posterior. Replacing this density by a fitted density, and
then replacing the deleted fit by the full-sample fit, are not
identities. We first derive the predictive-density limit and then
show that both replacements have vanishing effect at the
$n^{-1/2}$ sampling scale. Corrections at scale $n$ are not addressed in the present
first-order analysis.

For model $k$, let
\[
F_k(\theta)=f_{k,\theta},
\qquad
q_{k,b}=F_k(\theta_{k,b}^\star),
\]
viewed as elements of a separable Banach space $E_k$. Whenever
$F_k$ is averaged in $E_k$, its Bochner integral is understood to
represent the predictive density mixture; a continuous inclusion
into $L^1(\mu)$ is sufficient. Let
$\mathcal B_{\mathcal R}$ denote the projection of
$\mathcal R$ onto its updating coordinate. When no confusion can
arise, we suppress the model index.

\subsection{Predictive-density limits}

\begin{assumption}[Prediction map]
\label{ass:prediction-map}
For each model $k$ the following hold.

\begin{enumerate}
\item[(i)]
The map
\[
F_k:\Theta_k\longrightarrow E_k
\]
is Bochner measurable.

\item[(ii)]
There are bounded linear maps
\[
\mathsf L_{k,b}:\mathbb R^{d_k}\longrightarrow E_k,
\qquad
b\in\mathcal B_{\mathcal R},
\]
such that
\begin{equation}
\label{eq:F-differentiability}
\eta_k(\delta)
:=
\sup_{\substack{b\in\mathcal B_{\mathcal R}\\
0<\|h\|\le\delta}}
\frac{
\|F_k(\theta_{k,b}^\star+h)
-F_k(\theta_{k,b}^\star)
-\mathsf L_{k,b}h\|_{E_k}
}{
\|h\|
}
\longrightarrow0
\end{equation}
as $\delta\downarrow0$.

\item[(iii)]
The map $b\mapsto\mathsf L_{k,b}$ is continuous in operator norm.
Consequently,
\[
\sup_{b\in\mathcal B_{\mathcal R}}
\|\mathsf L_{k,b}\|_{\mathrm{op}}<\infty.
\]

\item[(iv)]
The prior satisfies
\begin{equation}
\label{eq:F-prior-moment}
\int_{\Theta_k}
\|F_k(\theta)\|_{E_k}\,\Pi_k(d\theta)<\infty.
\end{equation}
\end{enumerate}
\end{assumption}

Condition \eqref{eq:F-prior-moment} is automatic when
$E_k=L_1(\mu)$, since every model density has unit $L_1$ norm.
In stronger spaces it is a genuine prior restriction: for example,
in an unbounded normal scale family with $E=L^1\cap C_0$ it entails
$\int \sigma^{-1}\,\Pi(d\sigma)<\infty$. Working in $L^1$
alone does not justify pointwise predictive-score comparisons.

Let
\[
p_{n,k,b}
=
\int F_k(\theta)\,\Pi_{n,k,b}(d\theta)
\]
be the full-sample posterior predictive density.

\begin{theorem}[Predictive-density process]
\label{thm:predict}
Suppose Assumption~\ref{ass:prediction-map} and the conditions of Theorems~\ref{thm:posterior-TV} and \ref{thm:fit-process} hold. Then
\begin{equation}
\label{eq:predict-fit-equivalence}
\max_k\sup_{b\in\mathcal B_{\mathcal R}}
\sqrt n\,
\|p_{n,k,b}-F_k(\widehat\theta_{n,k,b})\|_{E_k}
\toP0.
\end{equation}
Consequently,
\begin{align}
&
\max_k\sup_{b\in\mathcal B_{\mathcal R}}
\left\|
\sqrt n(p_{n,k,b}-q_{k,b})
-
\mathsf L_{k,b}
J_{k,b}^{-1}
\mathbb G_n\psi_{k,b}^\star
\right\|_{E_k}
\toP0,
\label{eq:predict-linearization}
\end{align}
and therefore
\[
\{\sqrt n(p_{n,k,b}-q_{k,b})\}_{k,b}
\rightsquigarrow
\{\mathsf L_{k,b}H_k(b)\}_{k,b}
\]
in the product space
$\prod_{k=1}^K\ell^\infty(\mathcal B_{\mathcal R};E_k)$.
\end{theorem}

\begin{proof}
Fix a model and suppress $k$. Put
\[
\widehat h_{n,b}
=
\widehat\theta_{n,b}-\theta_b^\star
\]
and let $K_{n,b}$ be the posterior law of
\[
T=\sqrt n(\theta-\widehat\theta_{n,b}).
\]
Fix a sufficiently small $\delta>0$. On the local tube write
\[
r_b(h)
=
F(\theta_b^\star+h)-F(\theta_b^\star)-\mathsf L_bh.
\]
Then
\[
\|r_b(h)\|_E\le\eta(\delta)\|h\|,
\qquad
\|h\|\le\delta.
\]

For
\[
\theta
=
\widehat\theta_{n,b}+\frac{t}{\sqrt n},
\]
we have
\begin{align*}
\sqrt n
\{F(\theta)-F(\widehat\theta_{n,b})\}
&=
\mathsf L_bt
\\
&\quad+
\sqrt n
\left[
r_b\left(\widehat h_{n,b}+\frac{t}{\sqrt n}\right)
-r_b(\widehat h_{n,b})
\right].
\end{align*}
Hence
\begin{align}
&
\left\|
\sqrt n
\{F(\theta)-F(\widehat\theta_{n,b})\}
-\mathsf L_bt
\right\|_E
\notag\\
&\qquad\le
\eta(\delta)
\left\{
\|t\|+2\sqrt n\|\widehat h_{n,b}\|
\right\}.
\label{eq:F-local-rem}
\end{align}

Theorem~\ref{thm:fit-process} gives
\[
\sup_b\sqrt n\|\widehat h_{n,b}\|=O_{\Pz}(1).
\]
Theorem~\ref{thm:posterior-TV} and
Lemma~\ref{lem:local-first-moment} give
\[
\sup_b
\left\|
\int_{\mathrm{local}}t\,K_{n,b}(dt)
\right\|
\toP0
\]
and
\[
\sup_b
\int_{\mathrm{local}}\|t\|\,K_{n,b}(dt)
=
O_{\Pz}(1).
\]
Integrating \eqref{eq:F-local-rem}, first letting $n\to\infty$ and
then $\delta\downarrow0$, yields
\begin{equation}
\label{eq:predict-local}
\sup_b
\left\|
\sqrt n
\int_{\mathrm{local}}
\{F(\theta)-F(\widehat\theta_{n,b})\}
\,\Pi_{n,b}(d\theta)
\right\|_E
\toP0.
\end{equation}

For the exterior, Section~\ref{sec:cons} gives
\[
\sup_b
\sup_{\|\theta-\theta_b^\star\|\ge\delta}
\frac{d\Pi_{n,b}}{d\Pi}(\theta)
\le
C_\delta e^{-nc_\delta}
\]
with probability tending to one. Hence
\begin{align*}
&
\sup_b\sqrt n
\int_{\|\theta-\theta_b^\star\|\ge\delta}
\|F(\theta)-F(\widehat\theta_{n,b})\|_E
\,\Pi_{n,b}(d\theta)
\\
&\qquad\le
\sqrt n C_\delta e^{-nc_\delta}
\left\{
\int\|F(\theta)\|_E\,\Pi(d\theta)
+
\sup_b\|F(\widehat\theta_{n,b})\|_E
\right\}
\toP0.
\end{align*}
Together with \eqref{eq:predict-local}, this proves
\eqref{eq:predict-fit-equivalence}.

Uniform differentiability gives
\[
\sup_b
\left\|
\sqrt n
\{F(\widehat\theta_{n,b})-q_b\}
-
\mathsf L_b
\sqrt n(\widehat\theta_{n,b}-\theta_b^\star)
\right\|_E
\toP0.
\]
Theorem~\ref{thm:fit-process} proves
\eqref{eq:predict-linearization}.
\end{proof}

\subsection{Uniform stability under one deletion}

For $i=1,\ldots,n$, define
\[
P_{n-1}^{(-i)}
=
\frac1{n-1}
\sum_{j\ne i}\delta_{X_j}.
\]
Let
\[
\widehat\theta_{n-1,k,b}^{(-i)},
\qquad
\Pi_{n-1,k,b}^{(-i)},
\qquad
p_{n-1,k,b}^{(-i)}
\]
denote the corresponding empirical maximizer, generalized posterior,
and posterior predictive density.

The separation and denominator arguments of
Section~\ref{sec:cons} remain valid uniformly over one deletion. If
$H\in L^1(P_0)$ is any envelope used there, then
\[
\frac{\max_{1\le i\le n}H(X_i)}{n}\toP0.
\]
Thus each finite lower-cover average and each prior-averaged empirical
mean entering the consistency proof changes by $o_{\Pz}(1)$
uniformly over $i$.

\begin{assumption}[Local deletion envelope]
\label{ass:deletion}
For each model there is $G_k\in L^2(P_0)$ such that, on the target
tube,
\[
\sup_{b\in\mathcal B_{\mathcal R}}
\|\psi_{k,b}(\theta,x)\|
\le G_k(x).
\]
\end{assumption}

\begin{lemma}[All deletions have the same first-order center]
\label{loo:deleted}
Suppose Assumptions~\ref{ass:cons-lower-cover},
\ref{ass:cons-prior}, \ref{ass:primitive-local},
\ref{ass:prediction-map} and \ref{ass:deletion} hold, the prior has
a continuous strictly positive local density, and the exact full-sample
fits are taken measurably. For the global inputs it suffices alternatively
that the empirical exterior gap and exponential posterior density-ratio
bounds of Section~\ref{sec:cons} hold with probability tending to one,
uniformly for the full sample and all deletions. All normalizers are finite
and positive. Write $z_{n,b}=\widehat\theta_{n,b}$ and
$Q_{n,i,b}=\Pi_{n-1,b}^{(-i)}$. Let $K_{n,i,b}$ be the $Q_{n,i,b}$-law
of $T=\sqrt n(\theta-z_{n,b})$, with $K_{n,i,b}^{\mathrm{loc}}$ its
restriction to $\|\theta-\theta_b^\star\|<\delta$ for any sufficiently
small fixed $\delta>0$. Then for constants $c_\delta,C_\delta>0$,
with probability tending to one,
\begin{equation}\label{eq:loo-input-exterior}
 \max_i\sup_b\sup_{\|\theta-\theta_b^\star\|\ge\delta}
 \frac{dQ_{n,i,b}}{d\Pi}(\theta)\le C_\delta e^{-c_\delta n}.
\end{equation}
For every $\varepsilon>0$, on events of asymptotic probability at
least $1-\varepsilon$, for fixed $c>0,C_\varepsilon<\infty$,
\begin{equation}\label{eq:loo-input-gaussian}
 \frac{dK_{n,i,b}^{\mathrm{loc}}}{dt}(t)
 \le C_\varepsilon e^{-c\|t\|^2+C_\varepsilon\|t\|}
 \quad\text{uniformly in }i,b,t.
\end{equation}
Moreover,
\begin{equation}\label{eq:loo-weighted-convergence}
 \max_i\sup_b\int(1+\|t\|^2)
 \left|\frac{dK_{n,i,b}^{\mathrm{loc}}}{dt}(t)-\gamma_b(t)\right|dt
 \toP0 ,
\end{equation}
and, in the space of Assumption~\ref{ass:prediction-map},
\begin{equation}\label{loo:means}
 \max_i\max_k\sup_b\sqrt n
 \|p_{n-1,k,b}^{(-i)}-F_k(\widehat\theta_{n,k,b})\|_{E_k}
 \toP0 .
\end{equation}
If measurable exact deleted fits are also taken, then
\begin{align}
 \max_i\max_k\sup_b\sqrt n
 \|\widehat\theta_{n-1,k,b}^{(-i)}-\widehat\theta_{n,k,b}\|&\toP0,
 \label{loo:fits}\\
 \max_i\max_k\sup_b\sqrt n
 \|p_{n-1,k,b}^{(-i)}-F_k(\widehat\theta_{n-1,k,b}^{(-i)})\|_{E_k}
 &\toP0.\label{eq:deleted-predictive-fit}
\end{align}
\end{lemma}

\begin{proof}
Suppress $k$. For each of the finitely many lower-cover functions,
and each integrable envelope $H$ for the local prior averages,
\[
 \max_i |(P_{n-1}^{(-i)}-P_n)h|
 \le\frac{P_n H+\max_i H(X_i)}{n-1}=o_{P_0}(1),
 \qquad |h|\le H.
\]
The last equality follows from the law of large numbers and
$nP_0(H>n\epsilon)\le\epsilon^{-1}P_0[H\mathbf1_{\{H>n\epsilon\}}]\to0$.
In the normalized case apply this to the lower functions for the
normalized contrasts and multiply by $1+d_b(\theta)$ after the
lower averages are positive. Thus the empirical exterior and
Jensen denominator bounds in Theorem~\ref{thm:con} hold on one event
for all deletions; replacing $n$ by $n-1$ gives
\eqref{eq:loo-input-exterior}. The same events give uniform
consistency of any exact deleted maximizers. Existence on these events
follows by maximizing on closed local target balls, on which the
criterion is continuous, since the exterior is strictly inferior to
the feasible target.

By Assumption~\ref{ass:deletion},
\begin{equation}\label{eq:max-G}
 B_n:=\max_iG(X_i)/\sqrt n=o_{P_0}(1)
\end{equation}
by the preceding tail argument applied to $G^2$. The exact deletion
identity is
\[
 \frac{dQ_{n,i,b}}{d\Pi_{n,b}}(\theta)
 =\frac{\exp\{-s_b(\theta,X_i)\}}
 {\int \exp\{-s_b(v,X_i)\}\Pi_{n,b}(dv)}.
\]
Use it locally, with the full-sample center $z=z_{n,b}$.
The deleted log kernel relative to its value at $z$ is
\[
 \Lambda_{n,i,b}(t)
 =\Lambda_{n,b}^{z}(t)
   -\{s_b(z+t/\sqrt n,X_i)-s_b(z,X_i)\}.
\]
With probability tending to one, $z$ belongs to the $\delta/2$
target ball for every $b$. For $z+t/\sqrt n$ in the $\delta$ ball
the segment lies in the target tube, so the last difference in
absolute value is at most $B_n\|t\|$. Lemma~\ref{lem:quadratic}
therefore gives
\[
 \max_i\sup_{b,\|t\|\le M}
 |\Lambda_{n,i,b}(t)+t^{\mathsf T}J_bt/2|\toP0
 \quad(M<\infty),
\]
and, on events of asymptotic probability at least $1-\varepsilon$,
\[
 \Lambda_{n,i,b}(t)\le-j_-\|t\|^2/4+(2C_0+B_n)\|t\|
\]
throughout the transformed local ball, with deterministic $C_0$
chosen for $\varepsilon$ as in \eqref{eq:Gaussian-envelope}.
There is no need here to approximate a deleted maximizer.

Let $v_{n,i,b}(t)=\pi(z+t/\sqrt n)e^{\Lambda_{n,i,b}(t)}$
on the transformed local ball and zero elsewhere, and
$v_b(t)=\pi(\theta_b^\star)e^{-t^{\mathsf T}J_bt/2}$.
Uniform continuity of the prior density, consistency and the
last two bounds imply, by truncation at $\|t\|\le M$,
\[
 \max_i\sup_b\int(1+\|t\|^2)|v_{n,i,b}(t)-v_b(t)|dt\toP0 .
\]
Indeed the compact-ball integrand converges uniformly in probability,
and the tails are bounded by a constant times the integral of
$(1+\|t\|^2)e^{-j_-\|t\|^2/4+(2C_0+1)\|t\|}$ outside the ball,
on the stated events and $B_n\le1$. First let $M\to\infty$ and
then $\varepsilon\downarrow0$. Since
$\inf_b\int v_b(t)dt>0$, the local normalizers
$A_{n,i,b}=\int v_{n,i,b}(t)dt$ are bounded below uniformly with
probability tending to one. The restricted scaled posterior density
is $Q_{n,i,b}(B_{b,\delta})v_{n,i,b}/A_{n,i,b}$, and its mass
factor differs from one by at most $C_\delta e^{-c_\delta n}$.
This proves \eqref{eq:loo-input-gaussian} and
\eqref{eq:loo-weighted-convergence}. In particular,
\begin{equation}\label{eq:loo-input-moments}
 \max_i\sup_b\left\|\int t\,K_{n,i,b}^{\mathrm{loc}}(dt)\right\|
 =o_{P_0}(1),\qquad
 \max_i\sup_b\int\|t\|^2 K_{n,i,b}^{\mathrm{loc}}(dt)=O_{P_0}(1).
\end{equation}

For prediction, write $v=z-\theta_b^\star$ and use the uniform
Fr\'echet expansion in Assumption~\ref{ass:prediction-map} twice.
On the local ball,
\[
 \|\sqrt n\{F(z+t/\sqrt n)-F(z)\}-\mathsf L_bt\|_E
 \le\eta(\delta)(\|t\|+2\sqrt n\|v\|),
\]
where $\eta(\delta)\to0$. Theorem~\ref{thm:fit-process} gives
$\sup_b\sqrt n\|v\|=O_{P_0}(1)$. Integrate this inequality
using \eqref{eq:loo-input-moments}, first at fixed $\delta$ and
then let $\delta\downarrow0$. The exterior contribution is at most
\[
 \sqrt n C_\delta e^{-c_\delta n}
 \left(\int\|F(\theta)\|_E\Pi(d\theta)+\sup_b\|F(z_{n,b})\|_E\right)
 =o_{P_0}(1).
\]
This proves \eqref{loo:means}.

Finally, by uniform deleted-fit consistency, every deleted maximizer
is in the $\delta$ ball with probability tending to one. The
quadratic upper bound for $\Lambda_{n,i,b}$ and its value zero at
$t=0$ first localize all maximizing $t$ in a bounded ball with
arbitrarily high probability. The uniform quadratic approximation
on this ball and $J_b\ge j_- I$ imply
$\max_i\sup_b\sqrt n\|\widehat\theta_{n-1,b}^{(-i)}-z_{n,b}\|=o_{P_0}(1)$.
Applying the same differentiability bound to these two centers
gives \eqref{eq:deleted-predictive-fit} from \eqref{loo:means}.
\end{proof}

\subsection{Relative-density conditions for predictive evaluation}

The global inequality
$|S_a(p,x)-S_a(q,x)|\le V(x)\|p-q\|_E$ is unnecessarily
restrictive for logarithmic and near-logarithmic scoring. We instead
control the predictive density \emph{relative to the full-sample fit},
then exploit the derivative of the Bregman score on a logarithmic
density scale. This allows unbounded densities.

Fix a model and suppress $k$. Let $D\Subset\Theta$ be a compact
neighborhood of its population target path. Write
\[
 z_{n,b}=\widehat\theta_{n,b},\quad
 Q_{n,i,b}=\Pi_{n-1,b}^{(-i)},\quad
 p_{n,i,b}=\int f_\theta\,Q_{n,i,b}(d\theta),
\]
and let $m_\Pi(x)=\int f_\theta(x)\,\Pi(d\theta)$.
Throughout this subsection the fitted densities are strictly positive
$P_0$-almost everywhere, with jointly measurable versions.

\begin{assumption}[Local log-density derivatives and exterior ratios]
\label{ass:relative-density}
There are nonnegative measurable functions $L,V,G$ satisfying
\[
 P_0L^2<\infty,\qquad P_0V<\infty,\qquad P_0G<\infty
\]
and, on a common $P_0$-full set,
\begin{align}
 \sup_{\theta\in D}\|\nabla_\theta\log f_\theta(x)\|
 &\le L(x),\\
 \sup_{\theta\in D}\|D_\theta^2\log f_\theta(x)\|
 &\le V(x),\label{eq:relative-Hessian}\\
 \log^+\left\{\sup_{z\in D}
 \frac{m_\Pi(x)}{f_z(x)}\right\}&\le G(x).
 \label{eq:prior-predictive-ratio}
\end{align}
The log density is twice differentiable on $D$, and local segments
used in the proof stay in $D$. The prior-predictive ratio in
\eqref{eq:prior-predictive-ratio} may be infinite on a $P_0$-null set.
\end{assumption}

\begin{remark}[Compact and noncompact parameter regions]
\label{rem:split-ratio}
Condition \eqref{eq:prior-predictive-ratio} can be verified by choosing
any compact $K\subset\Theta$ and bounding
\begin{align*}
\sup_{z\in D}\frac{m_\Pi(x)}{f_z(x)}
&\le \Pi(K)\sup_{\theta\in K,z\in D}
  \frac{f_\theta(x)}{f_z(x)}\\
&\quad+\sup_{z\in D}\int_{K^c}
 \frac{f_\theta(x)}{f_z(x)}\,\Pi(d\theta).
\end{align*}
The first term uses a compact-parameter likelihood-ratio envelope;
the second averages the noncompact tails under the prior. Neither
$f_\theta$ nor its pointwise supremum must be bounded in $x$.
Since $P_0G<\infty$, the elementary maximal inequality gives
\[
 \max_{i\le n}G(X_i)/n\longrightarrow_{P_0}0.
\]
A $(1+\delta)$ moment of $G$ is not needed: indeed,
$nP_0\{G(X)>\varepsilon n\}\le\varepsilon^{-1}
P_0[G\mathbf1_{\{G>\varepsilon n\}}]\to0$.
The tail condition
$tP_0\{G(X)>t\}\to0$ would already suffice for convergence in
probability, but integrability is a convenient primitive condition.
\end{remark}

For the evaluation functional put
\[
 N_a(p)=\int m_a(p(y))\,d\mu(y),\qquad
 S_a(p,x)=\phi_a'(p(x))-N_a(p).
\]
Let $\mathcal A$ denote the compact evaluation-index projection of
$\mathcal R$.

\begin{assumption}[Bregman evaluation and weighted prediction]
\label{ass:relative-evaluation}
There are nonnegative measurable functions $W$ and $w$, $w\ge1$,
such that
\begin{equation}\label{eq:eval-W}
\begin{gathered}
 W(x)\ge\sup_{a\in\mathcal A,z\in D,|t|\le1}
 \left|f_z(x)e^t\phi_a''(f_z(x)e^t)\right|,\\
 P_0W<\infty,\qquad P_0(WL)<\infty,\qquad
 P_0\!\left[\{W(L^2+V)\}^{2/3}\right]<\infty.
\end{gathered}
\end{equation}
An admissible predictive density is a probability mixture
$\int f_\theta\,Q(d\theta)$, where $Q$ is a probability measure
on $\Theta$ for which the integral is defined; model densities
$f_z$ are included by taking $Q=\delta_z$. In particular, this
includes full and deleted posterior predictive mixtures and their
convex combinations with model densities. The normalizing functionals
are differentiable along the relevant segments of these densities,
and on all such segments
\begin{equation}\label{eq:eval-weight}
 \sup_{a\in\mathcal A,\,0\le t\le1}
 \left|q_t(y)\phi_a''(q_t(y))\right|\le w(y),
 \quad q_t=f_z+t(p-f_z).
\end{equation}
The prediction map and prior satisfy
Assumption~\ref{ass:prediction-map} in a Banach space $E$
continuously embedded in $L^1(w\,d\mu)$, i.e.,
$\|v\|_{L^1(w\,d\mu)}\le C_E\|v\|_E$, for the density
differences used here. The relevant posterior predictive mixtures
belong to $E$.
\end{assumption}

The last moment assumption reflects the exact $n^{-1/2}$ scale of
the LOO remainder: for $Z=W(L^2+V)\ge0$, the Marcinkiewicz--Zygmund
strong law gives $n^{-3/2}\sum_{i=1}^n Z(X_i)\to0$ almost
surely when $P_0Z^{2/3}<\infty$. In the common case
$V\le C(1+L^2)$, the convenient stronger conditions
$P_0W<\infty$ and $P_0(WL^2)<\infty$ imply all three
requirements in \eqref{eq:eval-W} by Cauchy--Schwarz.
The derivative bound \eqref{eq:eval-weight} is \emph{not} a stochastic
assumption: by the fundamental theorem of calculus it gives
\begin{equation}\label{eq:normalization-weight-bound}
\sup_{a\in\mathcal A}|N_a(p)-N_a(f_z)|
\le\int|p-f_z|w\,d\mu
\le C_E\|p-f_z\|_E.
\end{equation}
For beta scores on $1\le a\le a_+$, a sufficient primitive
verification is a measurable envelope
$M(y)\ge\sup_{\theta\in\Theta}f_\theta(y)$, finite $\mu$-almost
everywhere, with
\[
 w(y)=1+M(y)^{a_+-1},\qquad
 W(x)=C\{1+\sup_{z\in D}f_z(x)^{a_+-1}\},
\]
provided the corresponding weighted prediction-map conditions hold.
Such an envelope may be unbounded. At $a=1$,
$N_1(p)=\int p\,d\mu=1$ for densities, and the normalization
difference is identically zero.

\subsection{First-order reduction of the actual leave-one-out utility}

\begin{theorem}[Relative-density reduction of predictive LOO]
\label{loo:theorem}
For each model suppose the hypotheses of Lemma~\ref{loo:deleted}
hold in the predictive space of Assumption~\ref{ass:relative-evaluation},
together with Assumptions~\ref{ass:relative-density} and
\ref{ass:relative-evaluation}. The lemma supplies the exterior bound,
local Gaussian envelope and moment bounds
\eqref{eq:loo-input-exterior}--\eqref{eq:loo-input-moments},
and the predictive approximation \eqref{loo:means}, all centered
at the full-sample fit.
Then
\[
 \sqrt n\max_k\sup_{(a,b)\in\mathcal R}
 \left|\widehat U_{n,k}(a,b)
 -P_ns_{k,a}(\widehat\theta_{n,k,b})\right|
 \longrightarrow_{P_0}0.
\]
The same conclusion covers the logarithmic evaluation score when
its displayed assumptions are verified; it does not require a
global point-evaluation Lipschitz condition on the densities.
The corresponding uniform utility-consistency implication is given
in Remark~\ref{rem:loo-utility-consistency}.
\end{theorem}

\begin{proof}
Fix a model and suppress its label. Put $z=\widehat\theta_{n,b}$
and let $T=\sqrt n(\theta-z)$ under $Q_{n,i,b}$, writing $p_{n,i,b}=p_{n-1,b}^{(-i)}$.
Fix $\varepsilon>0$ and choose the constants in the local Gaussian
envelope \eqref{eq:loo-input-gaussian} of Lemma~\ref{loo:deleted}.
Let $E_{n,\varepsilon}$ be the intersection of the events on which
\eqref{eq:loo-input-gaussian} and \eqref{eq:loo-input-exterior} hold
and the events
\[
 \max_i L(X_i)/\sqrt n\le1,\qquad
 \max_i V(X_i)/n\le c,\qquad
 \max_i G(X_i)/n\le c_\delta/2,
\]
where $c$ and $c_\delta$ are the corresponding positive constants
in these two bounds. By integrability of $L^2,V,G$,
\[
 \liminf_n\mathbf P_0(E_{n,\varepsilon})\ge1-\varepsilon.
\]
The constants denoted by $C_\varepsilon$ below may change from line
to line.

Put $\ell_{n,i,b}=\nabla_\theta\log f_z(X_i)$. For
$\theta=z+t/\sqrt n$ in the local tube, Taylor's formula gives
\[
 \log\frac{f_\theta(X_i)}{f_z(X_i)}
 =\frac{\ell_{n,i,b}^{\mathsf T}t}{\sqrt n}+R_{n,i,b}(t),
 \quad |R_{n,i,b}(t)|\le\frac{V(X_i)\|t\|^2}{2n}.
\]
To control the remainder without introducing an unnecessary square
of $V(X_i)$, use
\[
 e^{x+y}-1-x=(e^x-1-x)+e^x(e^y-1),\qquad
 |e^{x+y}-1-x|\le(\tfrac12x^2+|y|)e^{|x|+|y|},
\]
with $x=\ell_{n,i,b}^{\mathsf T}t/\sqrt n$ and
$y=R_{n,i,b}(t)$. Consequently,
\begin{align*}
&\left|\frac{f_\theta(X_i)}{f_z(X_i)}-1
-\frac{\ell_{n,i,b}^{\mathsf T}t}{\sqrt n}\right|\\
&\quad\le\frac{C\{L(X_i)^2+V(X_i)\}\|t\|^2}{n}
 \exp\left\{\frac{L(X_i)\|t\|}{\sqrt n}
 +\frac{V(X_i)\|t\|^2}{2n}\right\}.
\end{align*}
Since $P_0L^2+P_0V<\infty$,
\[
 \max_{i\le n}L(X_i)/\sqrt n=o_{P_0}(1),\qquad
 \max_{i\le n}V(X_i)/n=o_{P_0}(1).
\]
On events of arbitrarily high asymptotic probability, the
exponential factor is integrable against the local Gaussian envelope
and its integral, multiplied by $\|t\|^2$, is bounded by a
deterministic $C_\varepsilon$. Hence the relative local predictive
remainder is bounded by
$C_\varepsilon\{L(X_i)^2+V(X_i)\}/n$ uniformly in $i,b$.

For the exterior, the posterior density-ratio bound and
\eqref{eq:prior-predictive-ratio} give
\begin{align*}
 \frac{\int_{\mathrm{exterior}}f_\theta(X_i)
 Q_{n,i,b}(d\theta)}{f_z(X_i)}
 &\le C_\varepsilon e^{-cn}
 \frac{m_\Pi(X_i)}{f_z(X_i)}\\
 &\le C_\varepsilon e^{-cn+G(X_i)}.
\end{align*}
Because $P_0G<\infty$,
$\max_iG(X_i)=o_{P_0}(n)$, so this contribution is
$o_{P_0}(n^{-r})$ for every fixed $r>0$, uniformly in $i,b$.
The exterior posterior mass is itself exponentially small. Therefore,
with $m_{n,i,b}=\int t\,K_{n,i,b}^{\mathrm{loc}}(dt)$,
\begin{equation}\label{eq:relative-predictive-expansion}
 \frac{p_{n,i,b}(X_i)}{f_z(X_i)}
 =1+\frac{\ell_{n,i,b}^{\mathsf T}m_{n,i,b}}{\sqrt n}
 +R_{n,i,b}^{\mathrm{pred}},
\end{equation}
where, on $E_{n,\varepsilon}$ and for all large $n$,
\begin{equation}\label{eq:relative-predictive-error}
 \max_{i,b}
 \frac{|R_{n,i,b}^{\mathrm{pred}}|}
 {1+L(X_i)^2+V(X_i)}
 \le C_\varepsilon/n+o_{P_0}(n^{-1}).
\end{equation}
Here the final remainder accounts for the exponentially small
exterior contributions and local-mass deficit. In particular,
$\max_{i,b}|p_{n,i,b}(X_i)/f_z(X_i)-1|=o_{P_0}(1)$.
The logarithm of this ratio is therefore bounded by twice its
absolute difference from one, with probability tending to one.

By the fundamental theorem of calculus and \eqref{eq:eval-W},
\begin{align*}
&|\phi_a'(p_{n,i,b}(X_i))-\phi_a'(f_z(X_i))|\\
&\qquad\le W(X_i)
 \left|\log\frac{p_{n,i,b}(X_i)}{f_z(X_i)}\right|.
\end{align*}
Combining \eqref{eq:relative-predictive-expansion}--
\eqref{eq:relative-predictive-error}, uniformly in $a,b$,
\begin{align*}
&\sqrt n P_n\left[W(X_i)
 \left|\log\frac{p_{n,i,b}(X_i)}{f_{z_{n,b}}(X_i)}\right|\right]\\
&\quad\le C_\varepsilon\left\{
 \max_{i,b}\|m_{n,i,b}\|\,P_n(WL)
 +\frac{P_n\{W(L^2+V)\}}{\sqrt n}\right\}
 +o_{P_0}(1)=o_{P_0}(1).
\end{align*}
By \eqref{eq:eval-W}, $P_n(WL)=O_{P_0}(1)$.
For $Z=W(L^2+V)$ the Marcinkiewicz--Zygmund law yields
\[
 \frac{P_nZ}{\sqrt n}
 =\frac1{n^{3/2}}\sum_{i=1}^n Z(X_i)
 \longrightarrow0\qquad\mathrm{a.s.},
\]
because $P_0Z^{2/3}<\infty$. These bounds imply the claimed
$o_{P_0}(1)$ remainder. The arbitrariness of $\varepsilon$
removes the restriction to these events.

For the score normalization, \eqref{eq:normalization-weight-bound}
and \eqref{loo:means}, in the weighted
prediction space give
\[
 \sqrt n\max_{i,b}\sup_{a\in\mathcal A}
 |N_a(p_{n,i,b})-N_a(f_{z_{n,b}})|=o_{P_0}(1).
\]
Consequently,
\[
 \sqrt n\sup_{a,b}\left|
 \widehat U_n(a,b)-P_ns_a(\widehat\theta_{n,b})\right|
 =o_{P_0}(1).
\]
A finite maximum over models preserves this conclusion.
\end{proof}

\begin{remark}[Utility consistency via relative densities]
\label{rem:loo-utility-consistency}
The conclusion of Theorem~\ref{loo:theorem} also provides an
alternative to the score-modulus condition in
Corollary~\ref{cor:consloo}. Suppose the population evaluation-score
class $v_{k,u}=s_{k,a}(\theta_{k,b}^\star,\cdot)$ satisfies
\[
 \max_k\sup_{u\in\Rcal}|(P_n-P_0)v_{k,u}|=o_{P_0}(1)
\]
and the evaluation-gradient envelope is integrable. Then
\begin{align*}
\max_k\sup_u|\widehat U_{n,k}(u)-U_k(u)|
&\le\max_k\sup_u|\widehat U_{n,k}(u)
          -P_ns_{k,a}(\widehat\theta_{n,k,b})|\\
&\quad+\max_k(P_nW_k)\max_{k,b}
          \|\widehat\theta_{n,k,b}-\theta_{k,b}^\star\|\\
&\quad+\max_k\sup_u|(P_n-P_0)v_{k,u}|
=o_{P_0}(1).
\end{align*}
This in-probability utility-consistency result applies at the
logarithmic evaluation endpoint whenever the relative-density
hypotheses are verified; the global norm-modulus of
Corollary~\ref{cor:consloo} need not hold.
\end{remark}

\subsection{Joint utility and estimator fluctuations}

For $u=(a,b)\in\mathcal R$, define
\[
g_{k,u}(x)
=
s_{k,a}(\theta_{k,b}^\star,x),
\]
\[
r_{k,u}
=
P_0\nabla_\theta
s_{k,a}(\theta_{k,b}^\star,\cdot),
\]
and
\[
\xi_{k,b}(x)
=
J_{k,b}^{-1}\psi_{k,b}^\star(x).
\]
If an observation-dependent reference is needed to make the score
values integrable, the same reference is used in the empirical and
population utilities.

\begin{assumption}[Primitive evaluation-process regularity]
\label{ass:evaluation-process}
For each model $k$ the following hold.

\begin{enumerate}
\item[(i)]
There exist $\beta>0$ and
$A_{k,0},A_{k,1}\in L^2(P_0)$ such that
\[
|g_{k,u}(x)|
\le A_{k,0}(x),
\qquad u\in\mathcal R,
\]
and
\[
|g_{k,u}(x)-g_{k,v}(x)|
\le
A_{k,1}(x)\|u-v\|^\beta,
\qquad u,v\in\mathcal R.
\]

\item[(ii)]
The map
$\theta\mapsto s_{k,a}(\theta,x)$ is differentiable on the common
target tube and there is $W_k\in L^1(P_0)$ such that
\[
\sup_{\substack{(a,b)\in\mathcal R\\
\|\theta-\theta_{k,b}^\star\|\le\rho_\Theta}}
\|\nabla_\theta s_{k,a}(\theta,x)\|
\le W_k(x).
\]

\item[(iii)]
With
\[
\omega_{k,\delta}(x)
=
\sup_{\substack{(a,b)\in\mathcal R\\
\|v\|\le\delta}}
\left\|
\nabla_\theta
s_{k,a}(\theta_{k,b}^\star+v,x)
-
\nabla_\theta
s_{k,a}(\theta_{k,b}^\star,x)
\right\|,
\]
we have
\[
P_0\omega_{k,\delta}\longrightarrow0
\qquad(\delta\downarrow0).
\]

\item[(iv)]
There exist $\gamma>0$ and
$A_{k,2}\in L^1(P_0)$ such that, on a common $P_0$-full set,
\begin{align}
&
\left\|
\nabla_\theta s_{k,a}(\theta_{k,b}^\star,x)
-
\nabla_\theta s_{k,c}(\theta_{k,d}^\star,x)
\right\|
\notag\\
&\qquad\le
A_{k,2}(x)
\|(a,b)-(c,d)\|^\gamma
\label{eq:gradient-holder}
\end{align}
for all $(a,b),(c,d)\in\mathcal R$.
\end{enumerate}
\end{assumption}

\begin{lemma}[Uniform law for target evaluation gradients]
\label{lem:gradient-ULLN}
Under Assumption~\ref{ass:evaluation-process},
\[
\sup_{u=(a,b)\in\mathcal R}
\left\|
(P_n-P_0)
\nabla_\theta
s_{k,a}(\theta_{k,b}^\star,\cdot)
\right\|
\toP0.
\]
Moreover,
\[
u\longmapsto r_{k,u}
\]
is Hölder continuous on $\mathcal R$.
\end{lemma}

\begin{proof}
Let
\[
h_u(x)
=
\nabla_\theta
s_{k,a}(\theta_{k,b}^\star,x).
\]
For an $\eta$-net
$u_1,\ldots,u_{N_\eta}$ of the compact finite-dimensional set
$\mathcal R$,
\[
N_\eta\le C\eta^{-q}
\]
for some finite $q$. For every $u$, choose $u_j$ with
$\|u-u_j\|\le\eta$. By \eqref{eq:gradient-holder},
\[
\|h_u-h_{u_j}\|
\le
A_{k,2}\eta^\gamma.
\]
Hence
\begin{align*}
\sup_{u\in\mathcal R}
\|(P_n-P_0)h_u\|
&\le
\max_{1\le j\le N_\eta}
\|(P_n-P_0)h_{u_j}\|
\\
&\quad+
\eta^\gamma(P_n+P_0)A_{k,2}.
\end{align*}
For fixed $\eta$, the first term converges to zero in probability by
the ordinary law of large numbers applied to the finite net. The
second converges to
\[
2\eta^\gamma P_0A_{k,2}.
\]
First let $n\to\infty$ and then $\eta\downarrow0$.

Also,
\[
\|r_{k,u}-r_{k,v}\|
\le
P_0A_{k,2}\|u-v\|^\gamma,
\]
which proves the second assertion.
\end{proof}

\begin{lemma}[Joint empirical-process limit]
\label{lem:joint-empirical}
Under Assumptions~\ref{ass:evaluation-process} and \ref{ass:primitive-local}, the joint class
\[
\left\{
g_{k,u}:k,\ u\in\mathcal R
\right\}
\cup
\left\{
\psi_{k,b}^\star:k,\ b\in\mathcal B_{\mathcal R}
\right\}
\]
is $P_0$-Donsker. Consequently its empirical process converges to a
joint tight centered Gaussian field $\mathbb G_0$ with covariance
\[
\operatorname{Cov}\{\mathbb G_0h,\mathbb G_0h'\}
=
P_0[
(h-P_0h)(h'-P_0h')
].
\]
\end{lemma}

\begin{proof}
Fix $k$. By Assumption~\ref{ass:evaluation-process}(i), an $\eta$-net
of the finite-dimensional compact set $\mathcal R$ gives brackets
\[
[g_{k,u_j}-A_{k,1}\eta^\beta,\,
 g_{k,u_j}+A_{k,1}\eta^\beta]
\]
of $L^2(P_0)$ width at most
\[
2\eta^\beta\|A_{k,1}\|_{P_0,2}.
\]
Since the net has polynomial cardinality,
\[
N_{[]}
\left(
2\eta^\beta\|A_{k,1}\|_{P_0,2},
\{g_{k,u}:u\in\mathcal R\},
L^2(P_0)
\right)
\le
C\eta^{-q}.
\]
Thus the bracketing entropy integral is finite.

Lemma~\ref{lem:score-process} gives the same conclusion for
\[
\{\psi_{k,b}^\star:b\in\mathcal B_{\mathcal R}\}.
\]
The number of models is finite, so the union of these classes is
$P_0$-Donsker. The covariance formula follows from the covariance
kernel of the empirical process.
\end{proof}

\begin{corollary}[Joint fluctuations of utilities and estimates]
\label{loo:joint}
Under the conditions of Theorem~\ref{loo:theorem}, Theorem~\ref{thm:fit-process} and Assumption~\ref{ass:evaluation-process}, jointly in $k$ and
$u=(a,b)\in\mathcal R$,
\begin{align}
&
\left(
\sqrt n[\widehat U_{n,k}(u)-U_k(u)],
\sqrt n[
\widehat\theta_{n,k,b}-\theta_{k,b}^\star]
\right)
\notag\\
&\qquad\rightsquigarrow
\left(
\mathbb G_0[
g_{k,u}
+
r_{k,u}^{\mathsf T}\xi_{k,b}],
\,
\mathbb G_0\xi_{k,b}
\right).
\label{eq:joint-utility-fit}
\end{align}
The empirical fit may be replaced by the EGAP or MGAP under the conditions of Theorems~\ref{thm:EGAP} and \ref{thm:MGAP}, respectively.
\end{corollary}

\begin{proof}
Put
\[
\Delta_{n,k,b}
=
\widehat\theta_{n,k,b}-\theta_{k,b}^\star.
\]
For
\[
\max_{k,b}\|\Delta_{n,k,b}\|\le\delta,
\]
the fundamental theorem of calculus gives
\begin{align}
&
\left|
P_n[
s_{k,a}(\widehat\theta_{n,k,b})-g_{k,u}]
-
r_{k,u}^{\mathsf T}\Delta_{n,k,b}
\right|
\notag\\
&\qquad\le
\|\Delta_{n,k,b}\|
\left[
P_n\omega_{k,\delta}
+
\left\|
(P_n-P_0)
\nabla_\theta
s_{k,a}(\theta_{k,b}^\star,\cdot)
\right\|
\right].
\label{eq:utility-Taylor}
\end{align}
Theorem~\ref{thm:fit-process} gives
\[
\max_k\sup_b
\sqrt n\|\Delta_{n,k,b}\|
=
O_{\Pz}(1).
\]
For every fixed $\delta$,
\[
P_n\omega_{k,\delta}
\toP
P_0\omega_{k,\delta},
\]
and Assumption~\ref{ass:evaluation-process}(iii) gives
\[
P_0\omega_{k,\delta}\to0.
\]
Lemma~\ref{lem:gradient-ULLN} gives
\[
\max_k\sup_{u\in\mathcal R}
\left\|
(P_n-P_0)
\nabla_\theta
s_{k,a}(\theta_{k,b}^\star,\cdot)
\right\|
\toP0.
\]
Therefore
\[
\sqrt n
\max_k\sup_u
\left|
P_n[
s_{k,a}(\widehat\theta_{n,k,b})-g_{k,u}]
-
r_{k,u}^{\mathsf T}\Delta_{n,k,b}
\right|
\toP0.
\]
Consequently,
\begin{align*}
\sqrt n
\{
P_ns_{k,a}(\widehat\theta_{n,k,b})-U_k(u)
\}
&=
\mathbb G_ng_{k,u}
+
r_{k,u}^{\mathsf T}
\sqrt n\Delta_{n,k,b}
+
o_{\Pz}(1)
\\
&=
\mathbb G_n
\left[
g_{k,u}
+
r_{k,u}^{\mathsf T}\xi_{k,b}
\right]
+
o_{\Pz}(1)
\end{align*}
uniformly in $k,u$, by
Theorem~\ref{thm:fit-process}. Theorem~\ref{loo:theorem} replaces
the plug-in utility by the actual LOO utility.
Lemma~\ref{lem:joint-empirical} and the continuous mapping theorem
give \eqref{eq:joint-utility-fit}. The EGAP and MGAP replacements
follow from their uniform first-order equivalence to the empirical
fit.
\end{proof}

\subsection{Matched and mismatched evaluation}

For matched updating and evaluation,
\[
u=(b,b),
\]
interior stationarity gives
\[
r_{k,(b,b)}
=
P_0\nabla_\theta
s_{k,b}(\theta_{k,b}^\star,\cdot)
=
0.
\]
Hence
\[
\sqrt n
\{\widehat U_{n,k}(b,b)-U_k(b,b)\}
\rightsquigarrow
\mathbb G_0g_{k,(b,b)}.
\]

For $a\ne b$, the term
\[
r_{k,(a,b)}^{\mathsf T}\xi_{k,b}
\]
retains the first-order effect of estimating the within-model target
under updating index $b$ and evaluating it under index $a$.

Even in the matched case,
\[
\operatorname{Cov}
\left\{
\mathbb G_0g_{k,(b,b)},
\mathbb G_0\xi_{\ell,c}
\right\}
\]
need not vanish, since the utility and estimator processes are driven
by the same observations.

The reduction in Theorem~\ref{loo:theorem} is a first-order,
$n^{-1/2}$ statement. It does not imply that deletion or posterior
averaging is negligible at scale $n$.
The first-order cancellation under matched evaluation is related to
classical predictive-ability calculations that account for parameter
estimation \cite{west96}, although our result is simultaneous along a
score path.

\begin{proposition}[Population score matching]\label{prop:matching}
For each model $k$ and $a,b\in\B$ for which the expectations are
finite,
\[
U_k(a,b)\le U_k(a,a).
\]
If $\theta_{k,b}^\star$ approaches $\theta_{k,a}^\star$ and the
population score is twice continuously differentiable at the latter,
then, with $h=\theta_{k,b}^\star-\theta_{k,a}^\star$,
\[
U_k(a,a)-U_k(a,b)
=\tfrac12h^{\mathsf T}J_{k,a}h+o(\|h\|^2).
\]
\end{proposition}
\begin{proof}
The first inequality is the definition of the population optimizer
at evaluation index $a$. For the second, Taylor-expand
$\theta\mapsto P_0s_{k,a}(\theta)$ at its interior maximizer;
the first derivative vanishes and the negative Hessian is $J_{k,a}$.
\end{proof}

\subsection{A normal location illustration}\label{sub:gauss-joint}

We make Corollary~\ref{loo:joint} (Theorem~\ref{m:thm-joint} of the main text) explicit for a single model with a scalar parameter, and contrast it with an approximation based on marginal variances and independence.
The working model $f_\theta$ is the density of a $N(\theta, 1)$, $\theta\in\mathbb R$, and we suppress the model index.
For beta scores, $\int f_\theta^b\,d\mu$ does not depend on $\theta$.
With $D_b(x)=x-\theta^\star_b$ and $f=f_{\theta^\star_b}$, therefore,
\[
 \psi^\star_b=f^{\,b-1}D_b,\qquad
 J_b=P_0[f^{\,b-1}\{1-(b-1)D_b^2\}],\qquad
 r_{(a,b)}=P_0\{f^{\,a-1}D_b\}.
\]
We update with $b\in\{1,1.5\}$ and evaluate with $a\in\{1,1.5,2\}$.
As the marginal independence approximation (labelled Standard in the figure) we take the Bernstein--von Mises variance $J_b^{-1}$ of the generalized posterior for the fitted location, the fixed-parameter variance $\Var_{P_0}(g_u)$ for the utility, and independence between the two.
We take the contaminated law
\[
 P_0=(1-\varepsilon)\,N(0,1)+\varepsilon\,N(3,1/4),\qquad
 \varepsilon\in\{0,0.05,0.2\}.
\]
At $\varepsilon=0$ the model is correct and $P_0$ is symmetric about $\theta^\star_b=0$.
Then $r_{(a,b)}=0$, and $g_u$ is even and $\xi_b$ odd about zero, so the utility and the fitted location are uncorrelated.
All $P_0$-expectations are computed by Gauss--Hermite quadrature on each mixture component.

For $\varepsilon>0$ this law is a location--scale mixture, discussed in Section~\ref{sub:normal-ls} under Assumption~\ref{ass:normal-ls} on the population target.
We use a proper prior with continuous positive density and finite first moment, so the EGAP conclusions apply. We verify Assumption~\ref{ass:normal-ls} analytically on the updating interval $[1,1.5]$; the evaluation interval is $[1,2]$.
Put $\alpha=b-1$. For $0<\alpha\le1/2$ and $0<\varepsilon<1$, the population derivative is
\[
 M_\alpha'(t)=-C_1t e^{-B_1t^2}+C_2(3-t)e^{-B_2(3-t)^2},
 \quad B_1=\frac{\alpha}{2(1+\alpha)},\quad
 B_2=\frac{\alpha}{2(1+\alpha/4)},
\]
where $C_j>0$ are the component coefficients in \eqref{eq:ls-criterion} after differentiation. All critical points lie in $(0,3)$. On this interval put
\[
 R_\alpha(t)=\frac{C_2(3-t)}{C_1t}
 e^{B_1t^2-B_2(3-t)^2}.
\]
Since $B_1<B_2\le2/9$,
\[
 (\log R_\alpha)'(t)=-\frac1t-\frac1{3-t}+2B_1t+2B_2(3-t)
 < -\frac43+6B_2\le0 .
\]
Also $R_\alpha(0+)=\infty$ and $R_\alpha(3-)=0$. Thus $R_\alpha(t)=1$ has a unique solution, at which
$M_\alpha''(t)=C_1t e^{-B_1t^2}R_\alpha'(t)<0$.
The case $\varepsilon=0$ and the endpoint $\alpha=0$ are immediate. Corollary~\ref{ex:ls-transfer} now applies on the continuous updating interval. The following grid calculation also examines updating indices beyond $1.5$.
By Remark~\ref{rem:normal-ls-check}, every critical point of $\theta\mapsto P_0s_b(\theta)$ in our example lies in $[0,3]$ for $b>1$, and at $b=1$ the criterion is concave with maximizer $3\varepsilon$.
We scan $[0,3]$ with Newton refinement on the grid $(b,\varepsilon)\in[1,2]\times[0,0.2]$ with spacings $0.01$ and $0.005$, respectively.
At every scanned grid point the search identifies a single local maximizer $\theta^\star_b\in[0,0.6]$, with $J_b\ge0.10$ and population regret $d_b \geq 0.011$ for $|\theta-\theta^\star_b|\ge0.5$.
Both minima occur at $(b,\varepsilon)=(2,0.2)$.
A numerical search identifies a second local maximum near the contaminating component at higher contamination rates, around $\varepsilon=0.35$ when $b=2$.

\begin{figure}[htbp]
\centering
\includegraphics[width=\textwidth]{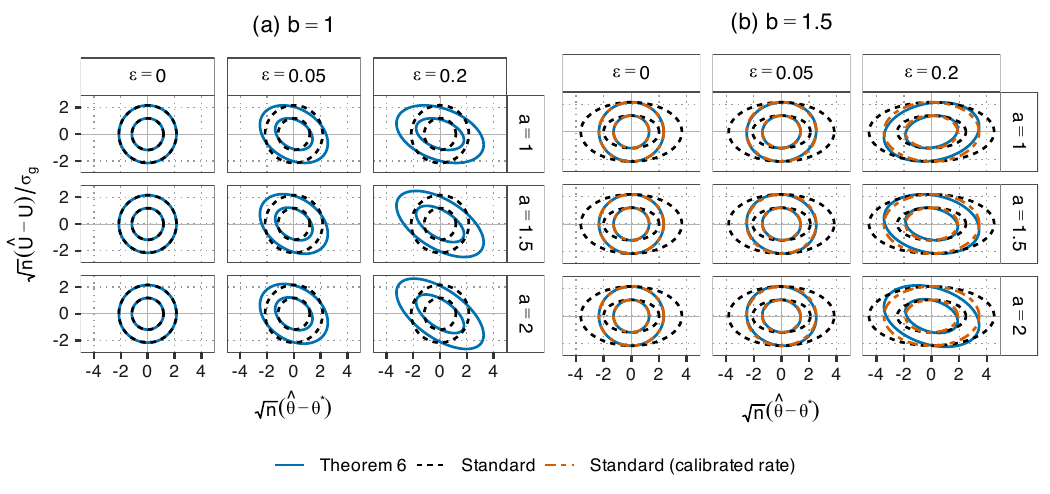}
\caption{Contours ($50\%$ and $90\%$) of the limit in Corollary~\ref{loo:joint} (solid blue) and of the marginal independence approximation (dashed black) of the scaled fitted location and the scaled LOO utility, by evaluation index $a$ (rows) and contamination level $\varepsilon$ (columns).
(a) Ordinary Bayes, $b=1$, with the posterior mean $\sqrt n(\widehat\theta_{n,1}-\theta^\star_1)$.
(b) $b=1.5$, with the EGAP $\sqrt n(\theta^E_{n,1.5}-\theta^\star_{1.5})$; the dash-dotted orange contours are the marginal independence approximation computed from the generalized posterior with calibrated learning rate $w_{1.5}=J_{1.5}/K_{1.5}$.
Utilities are divided by the standard deviation $\sigma_g$ of $g_u$, so that the marginal independence approximation of the utility has unit variance in every panel.}
\label{fig:gauss-joint}
\end{figure}

For ordinary Bayes, $b=1$, we have $\theta^\star_1=m=P_0X$, $J_1=1$ and $\xi_1=X-m$.
Under matching, $h_{(1,1)}=\log q_1=-\tfrac12\log(2\pi)-\tfrac12(X-m)^2$.
With the central moments $\mu_j$ of $P_0$, the joint limit of the utility and the posterior mean therefore has
\begin{equation}\label{eq:gauss-joint-matched}
\begin{gathered}
 \Var(\mathbb G_0h_{(1,1)})=\tfrac14(\mu_4-\mu_2^2),\qquad
 \Var(\mathbb G_0\xi_1)=\mu_2,\\
 \operatorname{Cor}(\mathbb G_0h_{(1,1)},\mathbb G_0\xi_1)
 =\frac{-\mu_3}{\{\mu_2(\mu_4-\mu_2^2)\}^{1/2}}.
\end{gathered}
\end{equation}
Under mismatch, $h_{(a,1)}=g_{(a,1)}+r_{(a,1)}(X-m)$.
At $\varepsilon=0$, $\mu_2=1$ and $\mu_3=0$, so the limit coincides with the marginal independence approximation (Fig.~\ref{fig:gauss-joint}(a)).
With contamination, the posterior mean has the sandwich variance $\mu_2$ instead of the model-based variance, which stretches the contours horizontally.
Matching removes the fitting term, so the marginal utility limit at $a=1$ coincides with the standard one.
However, by \eqref{eq:gauss-joint-matched} the skewness of $P_0$ makes the utility and the posterior mean negatively correlated, which tilts the contours.
Under mismatch, the term $r_{(a,1)}\xi_1$ also inflates the utility variance and strengthens the correlation.

For $b=1.5$, the update downweights the contaminating component, so $\theta^\star_{1.5}$ stays closer to the center of the core than the mean.
The comparison with the marginal independence approximation now changes even at $\varepsilon=0$ (Fig.~\ref{fig:gauss-joint}(b)).
With unit learning rate, the generalized posterior variance $J_{1.5}^{-1}$ exceeds the sandwich variance $J_{1.5}^{-1}K_{1.5}J_{1.5}^{-1}$, where $K_b=P_0(\psi^{\star2}_b)$, so the independence-based contours are too wide horizontally rather than too narrow.
This is the learning-rate calibration issue mentioned in Section~\ref{m:sec:setup} of the main text and studied by \cite{lyddon19,syringmartin19}.
The matched correlation at $a=b=1.5$ is weaker than at $a=b=1$, because the robust update reduces the leverage of the contaminating observations.
At $(a,b)=(1,1.5)$ the mismatch gradient $r_{(1,1.5)}$ is largest, yet the utility variance is almost unchanged.
Instead, adding $r_{(1,1.5)}\xi_{1.5}$ to the direct score term $g_{(1,1.5)}$ reverses the sign of its correlation with the EGAP.
Hence, as noted after Theorem~\ref{m:thm-joint}, omitting the mismatch term need not change a marginal variance but still affects the joint law.

Calibrating the learning rate removes only part of the discrepancy.
Multiplying the score by $w_b=J_b/K_b$ makes the posterior variance $(w_bJ_b)^{-1}$ equal to the sandwich variance, and leaves the fit and the limit in Corollary~\ref{loo:joint} unchanged.
Here $w_{1.5}$ decreases from $2.44$ at $\varepsilon=0$ to $1.73$ at $\varepsilon=0.2$, and we use its fixed population value for updating, leaving evaluation unchanged.
With this rate, the marginal independence approximation agrees with the limit at $\varepsilon=0$ and has the correct marginal variance of the EGAP under contamination (Fig.~\ref{fig:gauss-joint}(b), dash-dotted).
The remaining discrepancy is the joint law, because the calibration of the posterior spread cannot produce the correlation between the utility and the EGAP, which reaches $-0.30$ at $(a,b)=(2,1.5)$, nor the small change of the utility variance under mismatch.

\section{Simultaneous uncertainty assessment along the score path}
\label{sec:simultaneous}

For $u=(a,b)\in\mathcal R$ put
\[
 h_{k,u}(x)=g_{k,u}(x)+r_{k,u}^{\mathsf T}\xi_{k,b}(x),
 \qquad \mathcal I=\{1,\ldots,K\}\times\mathcal R.
\]
The joint process theorem gives the uniform asymptotic representation
\begin{equation}\label{eq:uniform-influence}
 \left\|\sqrt n(\widehat U_n-U)-\mathbb G_nh\right\|_{\mathcal I}
 \longrightarrow_{P_0}0.
\end{equation}
The procedures indexed by different models and scoring rules use the
same observations and exhibit dependence. Their joint asymptotic law
accounts for covariance across both models and score indices and
provides simultaneous uncertainty assessment, including at
sample-dependent indices in the fixed regular region. This does not
involve maximization of numerical utilities across distinct
evaluation scores, whose scales need not be comparable.

For a score or contrast function $h$, write
$\sigma(h)=\{P_0(h-P_0h)^2\}^{1/2}$. Recall that $\mathcal A$ is the evaluation-index projection of
$\Rcal$, and put $\mathcal B_a=\{b:(a,b)\in\Rcal\}$. Fix in advance a fraction
$\varpi\in(0,1)$ and define
\[
\begin{aligned}
 \sigma_k(u)&=\sigma(h_{k,u}),\qquad
 \sigma_{k\ell}(u)=\sigma(h_{k,u}-h_{\ell,u}),\\
 B_U(a)&=\max_k\sup_{b\in\mathcal B_a}\sigma_k(a,b),\\
 B_\Delta(a)&=\max_{k<\ell}\sup_{b\in\mathcal B_a}
                         \sigma_{k\ell}(a,b).
\end{aligned}
\]
When $K=1$, the paired quantities below are omitted.
For individual-utility inference we use the condition
\begin{equation}\label{eq:floor-utility}
\inf_{a\in\mathcal A}B_U(a)>0.
\end{equation}
For paired inference, assume $K\ge2$ and
\begin{equation}\label{eq:floor-regularity}
\inf_{a\in\mathcal A}B_\Delta(a)>0.
\end{equation}
The two conditions are logically distinct. When $K\ge2$, the paired
condition implies the individual one, since
$\sigma_{k\ell}(u)\le\sigma_k(u)+\sigma_\ell(u)$ and
hence $B_U(a)\ge B_\Delta(a)/2$. The individual condition
also applies when $K=1$.
Put $\lambda_U(a)=\varpi B_U(a)$ and
$\lambda_\Delta(a)=\varpi B_\Delta(a)$, and let
\[
 \tau_k(u)=\max\{\sigma_k(u),\lambda_U(a)\},\qquad
 \tau_{k\ell}(u)=\max\{\sigma_{k\ell}(u),\lambda_\Delta(a)\}.
\]
The floors vary with the evaluation score and are scale-equivariant
under positive rescaling of that score. Moreover, since paired
influence functions cancel a common model-independent additive
reference, the paired floor and its confidence sets share this
reference invariance. The floors protect standardization at small
or zero first-order variances; they do not provide higher-order
inference for an exactly degenerate pair. The fraction $\varpi$ is
fixed in advance.

\subsection{Multiplier process and primitive verification}

Let $e_1,\ldots,e_n$ be independent of the observations and of one
another, with $Ee_i=0$, $Ee_i^2=1$, and
$E|e_i|^{2+\nu}<\infty$ for some $\nu>0$. For each estimated
influence function
\begin{equation}\label{eq:plugin-influence}
 \widehat h_{k,(a,b)}(x)
 =s_{k,a}(\widehat\theta_{n,k,b},x)
 +\widehat r_{k,(a,b)}^{\mathsf T}
 \widehat J_{k,b}^{-1}
 \psi_{k,b}(\widehat\theta_{n,k,b},x),
\end{equation}
use the \emph{same} multipliers for every model and every index:
\begin{equation}\label{eq:bootstrap-process}
 \mathcal Z_{n,k}^*(u)
 =\frac1{\sqrt n}\sum_{i=1}^n e_i
 \{\widehat h_{k,u}(X_i)-P_n\widehat h_{k,u}\}.
\end{equation}
Here
\[
\widehat r_{k,u}=P_n\nabla_\theta s_{k,a}
 (\widehat\theta_{n,k,b},\cdot),\qquad
\widehat J_{k,b}=-P_nD_\theta\psi_{k,b}
 (\widehat\theta_{n,k,b},\cdot).
\]

\begin{assumption}[Primitive score conditions for multiplier inference]
\label{ass:bootstrap-primitives}
For every model, in addition to the preceding first-order
conditions, the following hold on a fixed compact parameter
neighborhood $D_k$ of the target path.
\begin{enumerate}
\item[(i)] The gradient envelope in
Assumption~\ref{ass:evaluation-process}(ii) belongs to $L^2(P_0)$.
\item[(ii)] For some $\zeta>0$ and $A_k\in L^2(P_0)$,
\[
\sup_{\theta\in D_k}
 |s_{k,a}(\theta,x)-s_{k,c}(\theta,x)|
 \le A_k(x)|a-c|^\zeta,
 \qquad a,c\in\mathcal A.
\]
One anchored score in this class belongs to $L^2(P_0)$.
\item[(iii)] The empirical fits are uniformly consistent,
Assumption~\ref{ass:primitive-local}(ii) holds on the local tube,
and the curvature matrices are uniformly nonsingular.
\end{enumerate}
\end{assumption}

\begin{lemma}[Bootstrap plug-in regularity from score primitives]
\label{lem:bootstrap-primitives}
Under Assumptions~\ref{ass:bootstrap-primitives}, \ref{ass:primitive-local}, \ref{ass:evaluation-process} and uniform consistency of the full fits,
\begin{equation}\label{eq:bootstrap-plugconsistency}
 \max_k\sup_{u\in\mathcal R}
 \|\widehat h_{k,u}-h_{k,u}\|_{P_0,2}
 \longrightarrow_{P_0}0.
\end{equation}
Moreover, the functions $h_{k,u}$ and $\widehat h_{k,u}$ belong,
with probability tending to one, to a fixed $P_0$-Donsker class
$\mathcal H^+$ with an $L^2(P_0)$ envelope; its squared-function
class is $P_0$-Glivenko--Cantelli. Consequently, the sample
variances of all individual influences and paired influences
converge uniformly to their population counterparts.
\end{lemma}
\begin{proof}
First, Assumption~\ref{ass:primitive-local}(ii) supplies jointly
continuous local Hessians dominated by an $L^1(P_0)$ envelope.
The finite-net uniform law on the compact tube therefore gives
\[
 \max_k\sup_b\|\widehat J_{k,b}-J_{k,b}\|
 \longrightarrow_{P_0}0.
\]
The proof of Lemma~\ref{lem:gradient-ULLN}, the local gradient
modulus of Assumption~\ref{ass:evaluation-process}(iii), and
uniform consistency similarly give
$\max_k\sup_u\|\widehat r_{k,u}-r_{k,u}\|\to_{P_0}0$.
Uniform nonsingularity implies uniform convergence and boundedness
of $\widehat J_{k,b}^{-1}$ on events of probability tending to one.

Let $\theta=\theta_{k,b}^\star$ and
$\widehat\theta=\widehat\theta_{n,k,b}$. By (i),
\[
\sup_{a,b}\|s_{k,a}(\widehat\theta)-s_{k,a}(\theta)\|_{P_0,2}
 \le\|W_k\|_{P_0,2}
 \sup_b\|\widehat\theta-\theta\|=o_{P_0}(1).
\]
The $L^2$ Lipschitz bounds of
Assumption~\ref{ass:primitive-local}(iii) give the analogous
statement for the updating gradients $\psi_{k,b}$. Together with
the coefficient convergence, this proves
\eqref{eq:bootstrap-plugconsistency}.

Choose a smaller compact target neighborhood $D_k$ inside the neighborhood of Assumption~\ref{ass:bootstrap-primitives}, so all sufficiently short segments between its points stay inside the larger neighborhood. For a fixed sufficiently large $C$, consider the class of functions
\[
 \mathcal H_k^+
 =\{s_{k,a}(\theta,\cdot)+c^{\mathsf T}
 \psi_{k,b}(\vartheta,\cdot):
 a\in\mathcal A,\ b\in\mathcal B,
 \theta,\vartheta\in D_k,\ \|c\|\le C\}.
\]
The score-index bound in (ii), the $L^2$ envelope for evaluation
gradients, and the $L^2$ Lipschitz/H\"older bounds for updating
gradients yield polynomial $L^2(P_0)$ bracketing numbers for this
compact finite-dimensional class, with a square-integrable envelope.
A finite union over models preserves the Donsker property. For pairs of parameters within mesh size $\eta$, the score and gradient increments have a common bound $\eta^{\kappa'}B(x)$ for some $\kappa'>0$ and $B\in L^2(P_0)$, by the bracket construction in Lemma~\ref{lem:empirical-equicontinuity}. For paired differences use $\mathcal H^+-\mathcal H^+$, with brackets obtained by subtracting opposite endpoints of the constituent brackets. For either class, with envelope $M\in L^2(P_0)$, the inequality $|f^2-g^2|\le 2M|f-g|$ gives $L^1(P_0)$ brackets for the squared functions centered at squared net functions, of radius $2MB\eta^{\kappa'}$ (with doubled increment constants for differences). Both squared classes are therefore Glivenko--Cantelli. On events where the estimated
coefficients and centers lie in the displayed compact sets,
$h_{k,u},\widehat h_{k,u}\in\mathcal H^+$.

Uniform consistency of $P_n f$ and $P_n f^2$ on this class,
combined with \eqref{eq:bootstrap-plugconsistency}, proves the
uniform consistency of the sample variances, for both individual
functions and their finite pairwise differences.
\end{proof}

\begin{theorem}[Conditional multiplier validity]
\label{thm:multiplier}
Under Lemma~\ref{lem:bootstrap-primitives} and the joint
utility-process conditions, conditionally on the data,
\[
 \{\mathcal Z_{n,k}^*(u):(k,u)\in\mathcal I\}
 \rightsquigarrow_{P_0}
 \{\mathbb G_0h_{k,u}:(k,u)\in\mathcal I\}
 \quad\text{in }\ell^\infty(\mathcal I).
\]
In addition, the conditional paired process
$\mathcal Z_{n,k}^*-\mathcal Z_{n,\ell}^*$ converges jointly to
$\mathbb G_0(h_{k,u}-h_{\ell,u})$ for all model pairs.
\end{theorem}
\begin{proof}
The $2+\nu$ moment implies the multiplier integrability condition
$\|e\|_{2,1}<\infty$. The conditional multiplier central limit
theorem for a fixed $P_0$-Donsker class
\cite[Theorem~2.9.6]{vw} gives tightness and stochastic
equicontinuity in the $L^2(P_0)$ semimetric. Replacing population
centering by empirical centering contributes
\[
 -\sqrt n\,\bar e\,(P_n-P_0)f,
\]
which is uniformly $o_{P_0}(1)$ on $\mathcal H^+$ because
$\sqrt n\,\bar e=O_{P_0}(1)$ conditionally and
$\sup_{f\in\mathcal H^+}|(P_n-P_0)f|=o_{P_0}(1)$.
By \eqref{eq:bootstrap-plugconsistency} and the conditional
stochastic equicontinuity,
\[
 \sup_{k,u}|\mathbb G_n^*(\widehat h_{k,u}-h_{k,u})|
 =o_{P_0}(1)
\]
in conditional probability. The deterministic-indexed subfamily
$\{h_{k,u}\}$ therefore has the claimed conditional Gaussian
limit. Forming the finite paired differences is continuous in the
supremum norm and preserves the joint law.
\end{proof}

\subsection{Studentized simultaneous utility and paired-comparison bands}

The studentized sup-$t$ construction is related to simultaneous
band methods \cite{montiel19}. Let $\widehat\sigma_k(u)$ and
$\widehat\sigma_{k\ell}(u)$ be the
sample standard deviations of $\widehat h_{k,u}$ and
$\widehat h_{k,u}-\widehat h_{\ell,u}$, respectively, and put
\[
\begin{aligned}
\widehat B_U(a)&=\max_k\sup_{b\in\mathcal B_a}
                           \widehat\sigma_k(a,b),\\
\widehat B_\Delta(a)&=\max_{k<\ell}\sup_{b\in\mathcal B_a}
                           \widehat\sigma_{k\ell}(a,b),\\
\widehat\lambda_{U,n}(a)&=\varpi\widehat B_U(a),\qquad
\widehat\lambda_{\Delta,n}(a)=\varpi\widehat B_\Delta(a).
\end{aligned}
\]
\[
\begin{aligned}
\widehat\tau_k(u)
 &=\max\{\widehat\sigma_k(u),\widehat\lambda_{U,n}(a)\},\\
\widehat\tau_{k\ell}(u)
 &=\max\{\widehat\sigma_{k\ell}(u),
                             \widehat\lambda_{\Delta,n}(a)\}.
\end{aligned}
\]
Define the conditional multiplier suprema
\begin{align*}
T_n^{U,*}
 &=\max_k\sup_{u\in\mathcal R}
 \frac{|\mathcal Z_{n,k}^*(u)|}{\widehat\tau_k(u)},\\
T_n^{\Delta,*}
 &=\max_{k<\ell}\sup_{u\in\mathcal R}
 \frac{|\mathcal Z_{n,k}^*(u)-\mathcal Z_{n,\ell}^*(u)|}
 {\widehat\tau_{k\ell}(u)}.
\end{align*}
Let $\widehat c_{1-\eta}$ and $\widehat d_{1-\eta}$ be their
conditional $(1-\eta)$ quantiles, respectively, for
$0<\eta<1$.

\begin{theorem}[Studentized simultaneous inference]
\label{thm:studentized-bands}
Suppose Theorem~\ref{thm:multiplier} holds. Under the individual
benchmark condition \eqref{eq:floor-utility}, the simultaneous bands
\begin{equation}\label{eq:studentized-utility-bands}
 \left[\widehat U_{n,k}(u)
 \pm\frac{\widehat c_{1-\eta}\widehat\tau_k(u)}{\sqrt n}\right],
 \quad (k,u)\in\mathcal I,
\end{equation}
have asymptotic simultaneous coverage $1-\eta$.
If $K\ge2$ and the paired benchmark condition
\eqref{eq:floor-regularity} holds, then the paired bands
\begin{equation}\label{eq:studentized-difference-bands}
 \left[(\widehat U_{n,k}-\widehat U_{n,\ell})(u)
 \pm\frac{\widehat d_{1-\eta}\widehat\tau_{k\ell}(u)}{\sqrt n}\right],
 \qquad k<\ell,\ u\in\mathcal R,
\end{equation}
have asymptotic simultaneous coverage $1-\eta$.
The conclusions hold without requiring the paired variances to be
positive at every index.
\end{theorem}
\begin{proof}
Lemma~\ref{lem:bootstrap-primitives} gives uniform consistency
of all individual and paired variance estimates. In particular,
\[
\begin{aligned}
 \sup_{a\in\mathcal A}|\widehat B_U(a)-B_U(a)|
 &\le\max_k\sup_{u\in\Rcal}
      |\widehat\sigma_k(u)-\sigma_k(u)|,\\
 \sup_{a\in\mathcal A}|\widehat B_\Delta(a)-B_\Delta(a)|
 &\le\max_{k<\ell}\sup_{u\in\Rcal}
      |\widehat\sigma_{k\ell}(u)-\sigma_{k\ell}(u)|.
\end{aligned}
\]
Both right-hand sides are $o_{P_0}(1)$. Under \eqref{eq:floor-utility}, the estimated individual-utility
floor is uniformly bounded away from zero with probability tending
to one. The maximum map is Lipschitz, so
$\widehat\tau_k\to\tau_k$ uniformly. Conditional multiplier
convergence and the continuous mapping theorem give the limits of
the studentized utility supremum. The positive benchmark implies
that its Gaussian limit is nonzero. The law of its absolute supremum
is continuous and strictly increasing at positive quantiles by the
Gaussian-supremum continuity theorem \cite{tsirelson76} and the
linear support of a centered Gaussian law. Conditional quantile
consistency gives the stated utility-band coverage.

Under \eqref{eq:floor-regularity} with $K\ge2$, the same argument
applies separately to the paired floor, paired multiplier process,
and paired Gaussian supremum. Individual or paired zero-variance
indices do not cause division by zero; the corresponding variance
floor does not assert a higher-order approximation.
\end{proof}

\subsection{Confidence sets for population-optimal models}

The term \emph{model confidence set} follows
\cite{hansen11}; related uncertainty assessments for rankings
are studied in \cite{mogstad24}. Our construction is simultaneous
along a fixed regular score path and retains cross-model covariance. Define
\[
 \mathcal K_*(u)=\arg\max_{1\le k\le K}U_k(u)
\]
and
\begin{equation}\label{eq:model-confidence-set}
 \widehat{\mathcal K}_n(u)
 =\left\{k:
 \widehat U_{n,\ell}(u)-\widehat U_{n,k}(u)
 \le\frac{\widehat d_{1-\eta}\widehat\tau_{k\ell}(u)}{\sqrt n}
 \ \text{for every }\ell\ne k\right\}.
\end{equation}

\begin{corollary}[Simultaneous model-confidence sets]
\label{cor:model-confidence}
Suppose $K\ge2$, Theorem~\ref{thm:multiplier} holds, and
\eqref{eq:floor-regularity} is satisfied.
\[
\liminf_{n\to\infty}P_0\left\{
 \mathcal K_*(u)\subseteq\widehat{\mathcal K}_n(u)
 \quad\text{for every }u\in\mathcal R\right\}\ge1-\eta.
\]
The same inclusion therefore holds at any measurable
sample-dependent index $\widehat u_n\in\mathcal R$.
\end{corollary}
\begin{proof}
On the event that all paired bands
\eqref{eq:studentized-difference-bands} cover their population
differences, for each $k\in\mathcal K_*(u)$ and all $\ell\ne k$,
\begin{align*}
 \widehat U_{n,\ell}(u)-\widehat U_{n,k}(u)
 &\le U_\ell(u)-U_k(u)
 +\frac{\widehat d_{1-\eta}\widehat\tau_{k\ell}(u)}{\sqrt n}\\
 &\le\frac{\widehat d_{1-\eta}\widehat\tau_{k\ell}(u)}{\sqrt n}.
\end{align*}
The same event covers every $u$, so it also covers random indices.
The inclusion need not have exact coverage $1-\eta$; it can be
conservative, particularly near ties.
\end{proof}

\begin{remark}[Unstudentized paired comparison]
Without studentization, for every realization of the common
multipliers,
\[
 \max_{k<\ell}\sup_u
 |\mathcal Z_{n,k}^*(u)-\mathcal Z_{n,\ell}^*(u)|
 \le2\max_k\sup_u|\mathcal Z_{n,k}^*(u)|.
\]
Thus the unstudentized paired-difference quantile is no larger than
twice the unstudentized utility quantile. There is no analogous
universal width ordering \emph{after} studentization.
\end{remark}

\subsection{Simultaneous inference for fitted and predictive paths}

Put
$\widehat\xi_{k,b}=\widehat J_{k,b}^{-1}
\psi_{k,b}(\widehat\theta_{n,k,b},\cdot)$ and define
\[
 \mathcal H_{n,k}^*(b)=\frac1{\sqrt n}\sum_i e_i
 \{\widehat\xi_{k,b}(X_i)-P_n\widehat\xi_{k,b}\}.
\]
For an estimator $\widehat{\mathsf L}_{k,b}$ of
$DF_k(\theta_{k,b}^\star)$, set
$\mathcal P_{n,k}^*(b)=\widehat{\mathsf L}_{k,b}
\mathcal H_{n,k}^*(b)$.

\begin{corollary}[Fit and predictive-path multiplier processes]
\label{cor:fit-pred-bands}
Under Lemma~\ref{lem:bootstrap-primitives}, suppose each prediction
map $F_k$ is continuously Fr\'echet differentiable on a fixed
neighborhood of its target path, with a uniformly continuous
derivative in operator norm. Set
$\widehat{\mathsf L}_{k,b}=DF_k(\widehat\theta_{n,k,b})$.
Then uniform fit consistency gives
\begin{equation}\label{eq:fit-predictive-operator-consistency}
 \max_k\sup_b\|\widehat{\mathsf L}_{k,b}
 -\mathsf L_{k,b}\|_{\mathrm{op}}\longrightarrow_{P_0}0.
\end{equation}
Consequently, jointly over the finitely many models and uniformly in $b$,
conditionally on the data,
\[
 (\mathcal H_{n,k}^*(b),\mathcal P_{n,k}^*(b))
 \rightsquigarrow_{P_0}
 (H_k(b),\mathsf L_{k,b}H_k(b)).
\]
Consequently, bootstrap quantiles of the corresponding supremum
norms give simultaneous confidence regions for the target parameter
path and predictive-density path, at their root-$n$ scales, under
the usual nondegeneracy of the limiting norm statistics. The
parameter conclusion extends to the EGAP and MGAP under their
first-order equivalence conditions.
\end{corollary}
\begin{proof}
The $L^2(P_0)$-consistent parameter influence functions lie in a
fixed finite-dimensional-index Donsker enlargement by
Lemma~\ref{lem:bootstrap-primitives}; hence the conditional
multiplier theorem gives the joint parameter process. Uniform
operator consistency from \eqref{eq:fit-predictive-operator-consistency}
and boundedness of the derivative maps permit
the conditional continuous mapping theorem in the product Banach
spaces. The preceding posterior-mean and posterior-mode equivalences
transfer the parameter limits to EGAP and MGAP.
\end{proof}

\subsection{Inference for transverse ranking switches}

\begin{proposition}[Location of a regular ranking switch]
\label{prop:ranking-switch}
Let $u(t)$ be a continuous one-dimensional subpath, $t$ in a compact
interval $I$, and write
\[
 \Delta(t)=U_k(u(t))-U_\ell(u(t)),\qquad
 \widehat\Delta_n(t)=\widehat U_{n,k}(u(t))
 -\widehat U_{n,\ell}(u(t)).
\]
Suppose $\Delta$ has a unique interior root $t_0$, is continuously
differentiable near $t_0$, and $\Delta'(t_0)\ne0$. Suppose
$\widehat\Delta_n$ is continuous and the uniform joint utility
process limit holds on $I$. Then with probability tending to one
there is a root $\widehat t_n$ near $t_0$, and every such root is
consistent. Moreover,
\begin{equation}\label{eq:ranking-switch-limit}
 \sqrt n(\widehat t_n-t_0)
 \rightsquigarrow -\frac{\mathbb G_0
 (h_{k,u(t_0)}-h_{\ell,u(t_0)})}{\Delta'(t_0)}.
\end{equation}
If $\sigma_{k\ell}(u(t_0))>0$ and
$\widehat\sigma_{k\ell}(u(t_0))\to_{P_0}
\sigma_{k\ell}(u(t_0))$ (as follows from
Lemma~\ref{lem:bootstrap-primitives} under its assumptions), define
the inversion set
\begin{equation}\label{eq:switch-inversion-set}
\mathcal C_{n,1-\eta}
=\left\{t\in I:
\sqrt n|\widehat\Delta_n(t)|
\le z_{1-\eta/2}\,\widehat\sigma_{k\ell}(u(t))
\right\},
\end{equation}
where $z_{1-\eta/2}$ is the standard normal quantile. Then
$P_0\{t_0\in\mathcal C_{n,1-\eta}\}\to1-\eta$;
no estimator of $\Delta'(t_0)$ is needed for this coverage
statement. The derivative assumption remains relevant for the root
limit \eqref{eq:ranking-switch-limit}. The inversion set may be
disconnected in finite samples. This is distinct from a
discontinuity of the within-model population target as the updating
score varies.
\end{proposition}
\begin{proof}
On a small fixed interval about $t_0$, the nonzero derivative
ensures opposite signs of $\Delta$ at its two endpoints. Uniform
consistency of $\widehat\Delta_n$ preserves the signs with
probability tending to one, so the intermediate-value theorem
gives a root. Uniqueness of the population zero and uniform
consistency show all such local roots converge to $t_0$.
Uniform asymptotic linearity also gives
$\sup_t|\widehat\Delta_n(t)-\Delta(t)|=O_{P_0}(n^{-1/2})$;
nonzero local slope then implies
$\widehat t_n-t_0=O_{P_0}(n^{-1/2})$.
Stochastic equicontinuity of the paired empirical process and
Taylor expansion of $\Delta$ at $t_0$ yield
\[
0=\Delta'(t_0)(\widehat t_n-t_0)
 +n^{-1/2}\mathbb G_n
 (h_{k,u(t_0)}-h_{\ell,u(t_0)})
 +o_{P_0}(n^{-1/2}).
\]
This proves \eqref{eq:ranking-switch-limit}. At the true crossing,
$\Delta(t_0)=0$ and the paired influence-process limit gives
\[
\frac{\sqrt n\,\widehat\Delta_n(t_0)}
 {\widehat\sigma_{k\ell}(u(t_0))}
 \rightsquigarrow N(0,1)
\]
when the paired first-order variance is positive and consistently
estimated. The definition \eqref{eq:switch-inversion-set} therefore
gives the stated pointwise coverage by normal quantile continuity.
For simultaneous coverage of multiple crossings a joint critical
value, rather than $z_{1-\eta/2}$, is needed.
\end{proof}

\section{A noncompact normal location family, including logarithmic updating}
\label{ex:normal-path}

The next verification includes the logarithmic score in \emph{both}
the updating and evaluation indices. The working location family is
\[
 f_\theta(x)=c_s\exp\left\{-\frac{(x-\theta)^2}{2s^2}\right\},
 \quad c_s=(\sqrt{2\pi}s)^{-1},\quad \theta\in\mathbb R,
\]
where $s>0$ is fixed. To encompass the motivating contaminated-normal
example, take
\begin{equation}\label{eq:scale-mixture}
 P_0=\sum_{j=1}^J w_jN(m,\tau_j^2),\qquad
 w_j>0,\quad \sum_{j=1}^Jw_j=1,\quad 0<\tau_j<\infty.
\end{equation}
The single Gaussian law corresponds to $J=1$. Every law in
\eqref{eq:scale-mixture} is sub-Gaussian, and the working variance
$s^2$ need not equal any of the $\tau_j^2$.
Section~\ref{sub:normal-ls} removes the centering of the components
under a separation assumption on the population target.

Write $\alpha=b-1\in[0,\alpha_+]$, with $\alpha_+<\infty$,
and let
\begin{equation}\label{ex:normal-Kernel}
 K_{\alpha,\theta}(x)
 =\exp\left\{-\frac{\alpha(x-\theta)^2}{2s^2}\right\}.
\end{equation}
The \emph{centered} beta score, continuous at $\alpha=0$, is
\begin{equation}\label{ex:normal-reward}
 s_\alpha(\theta,x)=
 \begin{cases}
 \displaystyle \frac{c_s^\alpha}{\alpha}K_{\alpha,\theta}(x)
 -\frac{c_s^\alpha}{(1+\alpha)^{3/2}}
 -\frac1{\alpha(1+\alpha)},&\alpha>0,\\[5pt]
 \log f_\theta(x),&\alpha=0.
 \end{cases}
\end{equation}
The subtracted constant for $\alpha>0$ does not affect the
updating posterior or model comparisons at a fixed evaluation index.
The gradient and population regret are likewise unchanged.

\subsection{Uniform population separation, including the endpoint}

Put $r_j=\tau_j^2/s^2$ and, for $\alpha\ge0$,
\[
 B_{j,\alpha}=\frac{\alpha}{2(s^2+\alpha\tau_j^2)}.
\]
For $\alpha>0$, set
\[
 A_{j,\alpha}=
 \frac{w_jc_s^\alpha}{\alpha\sqrt{1+\alpha r_j}}.
\]

\begin{proposition}[Population target and uniform separation]
\label{ex:normal-global}
For every $\alpha\in[0,\alpha_+]$, the unique population target is
$\theta_\alpha^\star=m$. Writing $h=\theta-m$, its regret satisfies
\begin{equation}\label{ex:normal-regret}
 d_\alpha(m+h)
 =\sum_{j=1}^J A_{j,\alpha}
   (1-e^{-B_{j,\alpha}h^2}),\quad\alpha>0,
 \qquad d_0(m+h)=\frac{h^2}{2s^2}.
\end{equation}
There exist $0<c<C<\infty$, depending only on the fixed model and
scale-mixture parameters, such that
\begin{equation}\label{eq:uniform-normal-regret}
 c\frac{h^2}{1+\alpha h^2}
 \le d_\alpha(m+h)\le
 C\frac{h^2}{1+\alpha h^2},
 \qquad \alpha\in[0,\alpha_+],\ h\in\mathbb R.
\end{equation}
Consequently, for every $\delta>0$,
\begin{equation}\label{ex:normal-gap}
 \inf_{\alpha\in[0,\alpha_+],\,|h|\ge\delta}
 d_\alpha(m+h)>0.
\end{equation}
\end{proposition}
\begin{proof}
For $X\sim N(m,\tau_j^2)$, Gaussian integration gives
\[
 E K_{\alpha,m+h}(X)
 =(1+\alpha r_j)^{-1/2}e^{-B_{j,\alpha}h^2}.
\]
Summing over $j$ and subtracting the values at $h=0$ yields
\eqref{ex:normal-regret}. At $\alpha=0$ the expected log score is
maximized uniquely at $P_0X=m$, with regret $h^2/(2s^2)$.
For $t\ge0$, $t/(1+t)\le1-e^{-t}\le\min(t,1)$, with a change
of universal constants in the lower inequality if desired.
The quantities $c_s^\alpha$ and $1+\alpha r_j$ are bounded above
and away from zero on $[0,\alpha_+]$. Substitution in
\eqref{ex:normal-regret} gives
\eqref{eq:uniform-normal-regret}, including its continuous
limit at $\alpha=0$. This also proves \eqref{ex:normal-gap}.
\end{proof}

\begin{lemma}[Uniform prior mass]
\label{ex:normal-prior-mass}
If $\Pi((m-\epsilon,m+\epsilon))>0$ for every $\epsilon>0$, then
for every $\eta>0$,
\[
\inf_{0\le\alpha\le\alpha_+}
\Pi\{\theta:d_\alpha(\theta)\le\eta\}>0.
\]
\end{lemma}
\begin{proof}
The upper bound in \eqref{eq:uniform-normal-regret} gives
$d_\alpha(m+h)\le Ch^2$. Choose $\epsilon>0$ with
$C\epsilon^2\le\eta$ and use the prior's positive mass on the
same fixed interval for every $\alpha$.
\end{proof}

\subsection{Normalized contrasts and the global empirical process}

\begin{proposition}[Uniform normalized-contrast bound]
\label{ex:normal-global-emp}
Under \eqref{eq:scale-mixture},
\begin{equation}\label{ex:normal-global-lln}
 r_n=\sup_{\substack{0\le\alpha\le\alpha_+\\h\in\mathbb R}}
 \frac{|(P_n-P_0)\{s_\alpha(m)-s_\alpha(m+h)\}|}
 {1+d_\alpha(m+h)}
 =O_{P_0}(n^{-1/2}).
\end{equation}
The same bound holds uniformly over all single deletions with
$P_n$ replaced by $P_{n-1}^{(-i)}$, and $r_n^{(-i)}$ maximized over
$i\le n$. The empirical-process argument extends to sub-Gaussian $P_0$
when $m$ remains the population optimizer and the uniform regret
comparison \eqref{eq:uniform-normal-regret} is separately verified.
For every fixed $\alpha_0>0$, the auxiliary DKW estimate
\begin{equation}\label{ex:normal-cdf}
 \sup_{\alpha\in[\alpha_0,\alpha_+],\,\theta\in\mathbb R}
 |(P_n-P_0)s_\alpha(\theta)|
 \le 2M_{\alpha_0}\|F_n-F_0\|_\infty,
 \quad M_{\alpha_0}=\max_{\alpha\in[\alpha_0,\alpha_+]}
 \frac{c_s^\alpha}{\alpha},
\end{equation}
continues to hold, but its constant diverges at $\alpha=0$;
it is not used to establish \eqref{ex:normal-global-lln}.
\end{proposition}
\begin{proof}
Write
$Q_{\alpha,h}=s_\alpha(m+h,\cdot)-s_\alpha(m,\cdot)$.
For $\alpha>0$,
\[
 Q_{\alpha,h}(x)=\frac{c_s^\alpha}{\alpha}
 \left\{e^{-\alpha(x-m-h)^2/(2s^2)}
          -e^{-\alpha(x-m)^2/(2s^2)}\right\},
\]
while
$Q_{0,h}(x)=h(x-m)/s^2-h^2/(2s^2)$.
For $v_\alpha(y)=ye^{-\alpha y^2/(2s^2)}$,
\[
 \partial_xQ_{\alpha,h}(x)
 =\frac{c_s^\alpha}{s^2}
 \{v_\alpha(x-m)-v_\alpha(x-m-h)\}.
\]
Since $\sup_{\alpha\ge0,y}|v_\alpha'(y)|<\infty$ and
$\sup_y|v_\alpha(y)|\le C\alpha^{-1/2}$ for $\alpha>0$,
\[
 |\partial_xQ_{\alpha,h}(x)|
 \le C\min\{|h|,\alpha^{-1/2}\},\qquad\alpha>0,
\]
with the bound $C|h|$ at $\alpha=0$. Combining this with
\eqref{eq:uniform-normal-regret}, splitting at $\alpha h^2=1$,
shows that
\[
 \sup_{\alpha,h,x}
 \frac{|\partial_xQ_{\alpha,h}(x)|}{1+d_\alpha(m+h)}<\infty.
\]
The same regret comparison shows
$\sup_{\alpha,h}|Q_{\alpha,h}(m)|/(1+d_\alpha(m+h))<\infty$.
Consequently the normalized contrasts have an envelope
$C(1+|x-m|)$, and, after subtracting their value at $x=m$,
they belong to a fixed class of uniformly Lipschitz functions
anchored at $m$.

For a sub-Gaussian $P_0$, this anchored Lipschitz class has finite
$L^2(P_0)$ bracketing entropy integral. To see this directly,
truncate to $|x-m|\le T_\epsilon$, where
$T_\epsilon=O(\sqrt{\log(1/\epsilon)})$ is chosen so that the
$L^2(P_0)$ norm of the linear tail envelope is at most $\epsilon$.
A mesh on the truncated interval, followed by quantization of the
function values, gives
\[
 \log N_{[]}(\epsilon,\mathcal F,L^2(P_0))
 \le C\epsilon^{-1}\sqrt{\log(1/\epsilon)}
      \log(1/\epsilon)
\]
for all sufficiently small $\epsilon$. Its square-root entropy
integral is finite. Thus the class is $P_0$-Donsker, proving
\eqref{ex:normal-global-lln}. The subtraction of a constant in
$x$ has no effect on the centered empirical process.
For the lower cover, retain the uniformly bounded anchor values and quantize them as well. On a bounded interval use the same Lipschitz brackets, and outside use the linear tail envelope. This gives finite $L^1(P_0)$ brackets of every positive width, requiring only $P_0|X|<\infty$ for the bracketing step. On $|\theta-m|\ge\delta$, the normalized mean is at least $c_\delta'=\Delta_\delta/(1+\Delta_\delta)>0$, with $\Delta_\delta$ the exterior regret gap. Take brackets of width less than $c_\delta'/2$, retaining only those meeting the exterior class. Each remaining lower endpoint has mean at least $c_\delta'/2$. This verifies the normalized alternative in Assumption~\ref{ass:cons-lower-cover}. On compact location neighborhoods the centered score has a polynomial envelope through $\alpha=0$, by $1-e^{-v}\le v$ for $v\ge0$. Local continuity, prior support and this envelope verify Assumption~\ref{ass:cons-prior}.

For deletions, write $\widetilde C_{\alpha,h}=
\{s_\alpha(m)-s_\alpha(m+h)\}/(1+d_\alpha(m+h))$.
The preceding envelope implies
$\sup_{\alpha,h}|\widetilde C_{\alpha,h}(x)|
\le C(1+|x-m|)=:E(x)$, where $P_0E^2<\infty$.
Therefore
\begin{align*}
 \max_{i\le n}\sup_{\alpha,h}
 |(P_{n-1}^{(-i)}-P_n)\widetilde C_{\alpha,h}|
 &\le\frac{P_nE+\max_{i\le n}E(X_i)}{n-1}
 =o_{P_0}(n^{-1/2}).
\end{align*}
This proves the deleted bound.

Finally, for $\alpha\ge\alpha_0>0$, the centered score differs from
$c_s^\alpha K_{\alpha,\theta}/\alpha$ by an $x$-independent
constant. The superlevel sets of $K_{\alpha,\theta}$ are intervals,
so layer-cake integration and the cdf inequality yield
\eqref{ex:normal-cdf}.
\end{proof}

\begin{corollary}[Uniform concentration including $b=1$]
\label{ex:normal-consistency}
Suppose the prior charges every neighborhood of $m$. For each
$\delta>0$, with probability tending to one, uniformly in
$\alpha\in[0,\alpha_+]$ and all $i\le n$, the full and deleted
posteriors satisfy exterior density-ratio bounds of the form
$Ce^{-cn}$ (relative to their respective prior measures). In
particular,
\[
 \sup_{0\le\alpha\le\alpha_+}
 \Pi_{n,\alpha}(|\theta-m|\ge\delta)\to_{P_0}0,
\]
with the analogous deleted-posterior conclusion, and all exact
empirical and deleted fits converge uniformly to $m$.
\end{corollary}
\begin{proof}
By \eqref{ex:normal-global-lln}, both the full and the deleted
empirical regrets satisfy, uniformly in $(\alpha,\theta)$,
\[
 |R_{n,\alpha}(\theta)-d_\alpha(\theta)|
 \le r_n\{1+d_\alpha(\theta)\},\qquad r_n=o_{P_0}(1),
\]
with the same assertion for all deletions. The lower bound in
\eqref{eq:uniform-normal-regret} gives a positive exterior gap
$c_\delta$. Thus the empirical exterior regret is eventually at
least $c_\delta/2$ with probability tending to one. On a fixed
small prior ball about $m$, the empirical regret is at most
$\eta+o_{P_0}(1)$, uniformly in $\alpha$, with
$\eta<c_\delta/4$. Jensen's inequality (or a direct infimum bound)
therefore lower-bounds the posterior normalizers by a fixed prior
mass times $e^{-n(\eta+o_{P_0}(1))}$, and likewise for deletions.
Comparing exterior numerators and denominators proves the uniform
exponential posterior density-ratio bound. The same exterior gap
proves uniform consistency of the empirical maximizers.
\end{proof}

\subsection{Local primitive regularity and process limits}

The score gradient is, for every $\alpha\in[0,\alpha_+]$,
\begin{equation}\label{ex:normal-gradient}
 \psi_\alpha(\theta,x)
 =\frac{c_s^\alpha}{s^2}(x-\theta)K_{\alpha,\theta}(x),
 \qquad \psi_0(\theta,x)=\frac{x-\theta}{s^2}.
\end{equation}
In particular,
\begin{equation}\label{ex:normal-J}
 J_\alpha
 =\sum_{j=1}^J
 \frac{w_jc_s^\alpha}{s^2(1+\alpha r_j)^{3/2}},
 \qquad J_0=s^{-2}.
\end{equation}

\begin{proposition}[Uniform local derivative envelopes]
\label{ex:normal-local}
Let $D\Subset\mathbb R$ contain $m$. There exists $C_D<\infty$
such that for every $x\in\mathbb R$,
\begin{equation}\label{ex:normal-envelope}
\sup_{\alpha\in[0,\alpha_+],\,\theta\in D}
 \left\{|\psi_\alpha(\theta,x)|
 +|\partial_\theta\psi_\alpha(\theta,x)|
 +|\partial_\alpha\psi_\alpha(\theta,x)|\right\}
 \le C_D(1+|x-m|^3).
\end{equation}
The population curvature \eqref{ex:normal-J} is bounded and bounded
away from zero on $[0,\alpha_+]$. Therefore all primitive local
conditions in Section~\ref{sec:post} hold on the full updating
interval, including its logarithmic endpoint.
\end{proposition}
\begin{proof}
Differentiate \eqref{ex:normal-gradient}. The terms in
$\partial_\theta\psi_\alpha$ and
$\partial_\alpha\psi_\alpha$ are bounded by polynomials in
$|x-\theta|$ of degrees two and three, respectively, times
$c_s^\alpha K_{\alpha,\theta}(x)$. Since
$0<K_{\alpha,\theta}(x)\le1$ for all $\alpha\ge0$ and
$\theta\in D$, the displayed polynomial envelope follows.
Every Gaussian scale mixture in \eqref{eq:scale-mixture} has finite
moments of every order. Joint $L^1$ and $L^2$ local derivative
conditions follow by dominated differentiation; the deterministic
normalization component of the score gradient is zero in this
location family. Formula \eqref{ex:normal-J} and compactness imply
uniform positive curvature.
\end{proof}

The population linearization remainder is $O(|h|^3)$ uniformly over
$\alpha\in[0,\alpha_+]$, since
$P_0\psi_\alpha(m+h)=-h\sum_jJ_{j,\alpha}e^{-B_{j,\alpha}h^2}$,
where $J_{j,\alpha}=w_jc_s^\alpha/
\{s^2(1+\alpha r_j)^{3/2}\}$. Thus the uniform posterior Gaussian
approximation, estimator process, and all deletion conclusions of
Sections~\ref{sec:post}--\ref{loo:section} apply by
Corollary~\ref{ex:normal-consistency} and
Proposition~\ref{ex:normal-local}.

\begin{corollary}[Estimator and posterior limits]
\label{ex:normal-limits}
In $\ell^\infty([0,\alpha_+])$,
\[
\{\sqrt n(\widehat\theta_{n,\alpha}-m)\}_{\alpha}
\rightsquigarrow \{H_\alpha=J_\alpha^{-1}Z_\alpha\}_{\alpha},
\]
where the centered Gaussian process has covariance
\begin{equation}\label{ex:normal-K}
\operatorname{Cov}(Z_\alpha,Z_\delta)
=\frac{c_s^{\alpha+\delta}}{s^4}
 \sum_{j=1}^J\frac{w_j\tau_j^2}
 {(1+(\alpha+\delta)r_j)^{3/2}}.
\end{equation}
Thus
$\operatorname{Cov}(H_\alpha,H_\delta)
=J_\alpha^{-1}\operatorname{Cov}(Z_\alpha,Z_\delta)J_\delta^{-1}$.
For the single-Gaussian case $J=1$, this simplifies to
\begin{equation}\label{ex:normal-sandwich}
 \operatorname{Cov}(H_\alpha,H_\delta)
 =\tau^2\left\{
 \frac{(1+\alpha r)(1+\delta r)}
 {1+(\alpha+\delta)r}\right\}^{3/2},\quad r=\tau^2/s^2.
\end{equation}
If the prior density is continuous and strictly positive near $m$,
the uniform posterior Gaussian approximation with covariance
$J_\alpha^{-1}$ holds. With a finite prior first moment, the EGAP
has the estimator limit; with a globally bounded continuous prior
density, the MGAP has the same limit.
\end{corollary}
\begin{proof}
The score class has a polynomial $L^2(P_0)$ envelope and a compact
finite-dimensional index, with the local Hölder bounds in
Proposition~\ref{ex:normal-local}. The process and posterior
results follow from the corresponding theorems of
Section~\ref{sec:post}, using the established exterior bounds.
Equation \eqref{ex:normal-K} follows from Gaussian integration:
$E_{N(m,\tau_j^2)}[(X-m)^2e^{-t(X-m)^2/(2s^2)}]
=\tau_j^2(1+t\tau_j^2/s^2)^{-3/2}$.
The special-case simplification is algebraic.
\end{proof}

Let
$E=L^1(\mathbb R)\cap C_0(\mathbb R)$,
$\|f\|_E=\|f\|_1+\|f\|_\infty$.
\begin{corollary}[Predictive-density process]
\label{ex:normal-predictive-cor}
For $p_{n,\alpha}=\int f_\theta\,\Pi_{n,\alpha}(d\theta)$,
\begin{equation}\label{ex:normal-predictive}
 \{\sqrt n(p_{n,\alpha}-f_m)\}_{0\le\alpha\le\alpha_+}
 \rightsquigarrow
 \{\dot f_mH_\alpha\}_{0\le\alpha\le\alpha_+}
 \quad\text{in }\ell^\infty([0,\alpha_+];E),
 \qquad \dot f_m(x)=\frac{x-m}{s^2}f_m(x).
\end{equation}
\end{corollary}
\begin{proof}
$F(\theta)=f_\theta$ satisfies
$DF(\theta)h=h\dot f_\theta$ and
\[
D^2F(\theta)(x)
=\left\{\frac{(x-\theta)^2}{s^4}-\frac1{s^2}\right\}
 f_\theta(x),\quad
\sup_\theta\|D^2F(\theta)\|_E<\infty.
\]
Also $\sup_\theta\|f_\theta\|_E=1+c_s$; thus the prediction-map
conditions hold and Theorem~\ref{thm:predict} applies. In addition,
\[
\|DF(\widehat\theta_{n,\alpha})-DF(m)\|_{\mathrm{op}}
\le\left(\sup_\theta\|D^2F(\theta)\|_E\right)
   |\widehat\theta_{n,\alpha}-m|,
\]
so \eqref{eq:fit-predictive-operator-consistency} holds uniformly
through the logarithmic updating endpoint.
\end{proof}

\begin{remark}[Prior moments and the logarithmic endpoint]
For any \emph{fixed positive} $\alpha$, the beta score is bounded
in $(x,\theta)$ and the posterior's Radon--Nikodym derivative with
respect to the prior is bounded above and below by positive constants
for each fixed sample size. A Cauchy prior therefore yields no EGAP
at such an index, although the posterior Gaussian approximation
and predictive limit remain valid. At $\alpha=0$, the update is an
ordinary Gaussian likelihood; its quadratic tails can make the
posterior mean finite even under a Cauchy prior. Thus the preceding
no-EGAP observation must not be extended to the log endpoint.
\end{remark}

\subsection{An asymmetric law separates updating and evaluation}

For this subsection use a single normal baseline $N(0,\tau^2)$ and
write $B_\alpha=\alpha/\{2(s^2+\alpha\tau^2)\}$; the updating
and evaluation exponents here remain bounded away from zero.

\label{sec:tilt-example}

Let
\[
P_\epsilon
=
(1-\epsilon)N(0,\tau^2)
+
\epsilon N(d,\tau^2),
\qquad
d\ne0.
\]
Write
\[
\alpha=b-1,
\qquad
\gamma=a-1.
\]
Both indices range over fixed compact subsets of $(0,\infty)$.

Define
\[
G_\alpha(\epsilon,t)
=
P_\epsilon\psi_\alpha(t).
\]

\begin{lemma}[Uniform perturbation of the population criterion]
\label{ex:perturbation-bound}
There exists $C<\infty$ such that
\begin{equation}
\sup_{\alpha,\theta}
|
P_\epsilon s_\alpha(\theta)
-
P_0s_\alpha(\theta)
|
\le
C\epsilon.
\label{ex:population-perturbation}
\end{equation}
\end{lemma}

\begin{proof}
Since
\[
P_\epsilon-P_0
=
\epsilon
\{N(d,\tau^2)-N(0,\tau^2)\},
\]
\[
|
(P_\epsilon-P_0)s_\alpha(\theta)
|
\le
2\epsilon
\sup_{\alpha,\theta,x}
|s_\alpha(\theta,x)|.
\]
The final supremum is finite by
\eqref{ex:normal-reward}.
\end{proof}

\begin{proposition}[Motion of the target]
\label{ex:asym-target}
For all sufficiently small $\epsilon\ge0$, there exists a unique
globally separated maximizer $t_{\epsilon,\alpha}$, uniformly in
$\alpha$, satisfying
\[
G_\alpha(\epsilon,t_{\epsilon,\alpha})=0.
\]
Moreover,
\begin{equation}
t_{\epsilon,\alpha}
=
\epsilon d e^{-B_\alpha d^2}
+
R_{\epsilon,\alpha},
\qquad
\sup_\alpha|R_{\epsilon,\alpha}|
\le C\epsilon^2.
\label{ex:asym-target-expansion}
\end{equation}
The population curvature along the branch is uniformly positive.
\end{proposition}

\begin{proof}
At $(\epsilon,t)=(0,0)$,
\[
G_\alpha(0,0)=0,
\]
\[
\partial_tG_\alpha(0,0)=-J_\alpha,
\]
and
\[
\partial_\epsilon G_\alpha(0,0)
=
J_\alpha d e^{-B_\alpha d^2}.
\]
Since
\[
\inf_{\alpha\in A}J_\alpha>0,
\]
there exist $\epsilon_0,\delta,c>0$ such that
\begin{equation}
-\partial_tG_\alpha(\epsilon,t)
\ge c
\label{ex:uniform-invertibility}
\end{equation}
for
\[
0\le\epsilon\le\epsilon_0,
\qquad
|t|\le\delta,
\qquad
\alpha\in A.
\]
At $\epsilon=0$,
\[
G_\alpha(0,-\delta)>0,
\qquad
G_\alpha(0,\delta)<0
\]
uniformly in $\alpha$. Since the gradient score is uniformly bounded,
these inequalities persist for sufficiently small $\epsilon$.
Continuity and \eqref{ex:uniform-invertibility} therefore give a unique
solution $t_{\epsilon,\alpha}\in(-\delta,\delta)$.

Differentiating,
\[
\partial_\epsilon G_\alpha
+
\partial_tG_\alpha\,
t'_{\epsilon,\alpha}
=
0,
\]
so
\[
t'_{0,\alpha}
=
d e^{-B_\alpha d^2}.
\]
Differentiating again,
\[
\partial_{\epsilon\epsilon}G_\alpha
+
2\partial_{\epsilon t}G_\alpha
t'_{\epsilon,\alpha}
+
\partial_{tt}G_\alpha
(t'_{\epsilon,\alpha})^2
+
\partial_tG_\alpha
t''_{\epsilon,\alpha}
=
0.
\]
Hence
\begin{equation}
t''_{\epsilon,\alpha}
=
-
\frac{
\partial_{\epsilon\epsilon}G_\alpha
+
2\partial_{\epsilon t}G_\alpha t'_{\epsilon,\alpha}
+
\partial_{tt}G_\alpha(t'_{\epsilon,\alpha})^2
}{
\partial_tG_\alpha
}.
\label{ex:second-target-derivative}
\end{equation}
The numerator is uniformly bounded on the compact rectangle and the
denominator is bounded away from zero by
\eqref{ex:uniform-invertibility}. Thus
\[
\sup_{\epsilon\le\epsilon_0,\alpha\in A}
|t''_{\epsilon,\alpha}|<\infty.
\]
Taylor's theorem gives
\eqref{ex:asym-target-expansion}.

At $\epsilon=0$ the criterion has the uniform exterior gap
\eqref{ex:normal-gap}. By
\eqref{ex:population-perturbation}, that gap persists for sufficiently
small $\epsilon$. Thus every global maximizer belongs to the local
branch. Uniform positivity of the curvature follows by continuity.
\end{proof}

For evaluation index $\gamma$, define
\[
M_{\gamma,\alpha}(\epsilon)
=
P_\epsilon
\psi_\gamma(t_{\epsilon,\alpha}).
\]

\begin{proposition}[Mismatch derivative]
\label{ex:asym}
Uniformly in $(\gamma,\alpha)$,
\begin{equation}
P_\epsilon
\psi_\gamma(t_{\epsilon,\alpha})
=
\epsilon dJ_\gamma
\left(
e^{-B_\gamma d^2}
-
e^{-B_\alpha d^2}
\right)
+
R'_{\epsilon,\gamma,\alpha},
\label{ex:mismatch-expansion}
\end{equation}
where
\[
\sup_{\gamma,\alpha}
|R'_{\epsilon,\gamma,\alpha}|
\le C'\epsilon^2.
\]
For $\gamma=\alpha$,
\[
P_\epsilon
\psi_\alpha(t_{\epsilon,\alpha})
=0.
\]
For every fixed $\gamma\ne\alpha$,
\[
P_\epsilon
\psi_\gamma(t_{\epsilon,\alpha})
\ne0
\]
for all sufficiently small $\epsilon>0$.
\end{proposition}

\begin{proof}
Since
\[
M_{\gamma,\alpha}(0)=0,
\]
\begin{align*}
M'_{\gamma,\alpha}(0)
&=
\left.
\partial_\epsilon
P_\epsilon\psi_\gamma(t)
\right|_{(0,0)}
+
\partial_tP_0\psi_\gamma(0)
t'_{0,\alpha}
\\
&=
J_\gamma d e^{-B_\gamma d^2}
-
J_\gamma d e^{-B_\alpha d^2}.
\end{align*}
Uniform boundedness of the second derivative of
$M_{\gamma,\alpha}(\epsilon)$ gives the stated
$O(\epsilon^2)$ remainder.

Finally,
\[
B_\alpha
=
\frac{\alpha}
{2(s^2+\alpha\tau^2)}
\]
is strictly increasing in $\alpha$. The mismatched coefficient is
therefore nonzero when $\gamma\ne\alpha$. The matched identity is
the defining score equation.
\end{proof}

\begin{corollary}[Predictive LOO including matched logarithmic scoring]
\label{ex:allloo}
Consider finitely many normal location families $N(\theta,s_k^2)$
with fixed working scales $s_k>0$ and proper priors charging the
regular population target neighborhoods, with continuous strictly
positive local densities. Suppose $P_0$ is a centered finite Gaussian
scale mixture \eqref{eq:scale-mixture}. Let both updating and
evaluation exponents vary on compact sets containing zero:
\[
 b-1\in[0,\alpha_+],\qquad a-1\in[0,\gamma_+].
\]
Then, uniformly on any compact subregion of this rectangle,
\[
\sqrt n\max_k\sup_{a,b}\left|
 \widehat U_{n,k}(a,b)-P_ns_{k,a}(\widehat\theta_{n,k,b})
 \right|\longrightarrow_{P_0}0.
\]
The joint utility/estimator process of
Corollary~\ref{loo:joint}, and the associated multiplier inference,
therefore apply at the fully matched logarithmic corner $(a,b)=(1,1)$.
For the small asymmetric contamination of
Proposition~\ref{ex:asym-target}, the LOO reduction also holds
on a regular path with updating exponents bounded away from zero;
the evaluation exponent may still attain zero, so $a=1$ is included.
\end{corollary}
\begin{proof}
We verify the primitives of Theorem~\ref{loo:theorem}. For any
compact neighborhood $D$ of the population target path, normal
location densities satisfy
\[
 \sup_{\theta\in D}|\partial_\theta\log f_\theta(x)|
 \le L(x):=\frac{|x|+C_D}{s^2},\qquad
 \sup_{\theta\in D}|\partial_\theta^2\log f_\theta(x)|
 \le V(x):=s^{-2}.
\]
Every location density and its predictive mixture is bounded by
$c_s=(\sqrt{2\pi}s)^{-1}$. Thus, for the prior predictive
$m_\Pi(x)$,
\[
 \sup_{z\in D}\frac{m_\Pi(x)}{f_z(x)}
 \le \exp\left\{\frac{(|x|+C_D)^2}{2s^2}\right\}.
\]
This verifies Assumption~\ref{ass:relative-density} with a
quadratic $G$. For beta scores $1\le a\le1+\gamma_+$,
$\,v\phi_a''(v)=v^{a-1}$ (with value one at $a=1$), so the
observation derivative weight $W$ can be chosen constant on the
relevant log-density segments. Likewise the normalization weight
$w$ can be chosen constant, because all predictive densities are
bounded by $c_s$. The prediction map is differentiable in
$E=L^1\cap C_0$, which embeds continuously into the required
weighted $L^1$ space. All the moments in
Assumption~\ref{ass:relative-evaluation} are finite under the
Gaussian scale mixture.

Proposition~\ref{ex:normal-global-emp} and
Corollary~\ref{ex:normal-consistency} give the uniform exterior
bounds, including every deletion and $b=1$.
Proposition~\ref{ex:normal-local} supplies the joint $L^2$
score-gradient and local-Hessian envelopes through the endpoint;
the proofs in Section~\ref{sec:post} consequently give the
uniform Gaussian local posterior envelope and local scaled-moment
limits for the full and deleted samples. The normal predictive-map
calculation in Corollary~\ref{ex:normal-predictive-cor} verifies the
corresponding uniform first-order predictive equivalence. Finally,
the centered beta evaluation scores and their location derivatives
have polynomial $L^1(P_0)$ and $L^2(P_0)$ envelopes on the compact
index rectangle, including the $a=1$ limit. Thus all assumptions
of Theorem~\ref{loo:theorem} and
Corollary~\ref{loo:joint} hold.

Under the small asymmetric mixture, the same normal density
bounds and moment conditions apply. The global separation and
local positive-curvature conditions on the strictly positive
updating-index interval follow from
Proposition~\ref{ex:asym-target}; the identical argument then
proves the stated restricted extension.
\end{proof}

\begin{corollary}[Multiplier verification for the normal-score path]
\label{ex:normal-bootstrap}
Under Corollary~\ref{ex:allloo}, construct
\[
\widehat J_{k,b}=-P_n\partial_\theta
 \psi_{k,b}(\widehat\theta_{n,k,b}),\qquad
\widehat r_{k,(a,b)}=P_n\nabla_\theta
 s_{k,a}(\widehat\theta_{n,k,b},\cdot).
\]
Then the primitive bootstrap conditions of
Lemma~\ref{lem:bootstrap-primitives} hold for the beta-score paths,
including both logarithmic endpoints. The covariance-aware multiplier
procedures of Section~\ref{sec:simultaneous} are therefore valid
under their stated nondegeneracy requirements.
\end{corollary}
\begin{proof}
For location parameters in a compact neighborhood, the centered
beta score is differentiable jointly in its location and positive
exponent, with a continuous extension at exponent zero. For example,
$\{e^{-\alpha t^2/(2s^2)}-1\}/\alpha$ and its derivatives in
$\alpha$ have polynomial envelopes in $|t|$ for
$0\le\alpha\le\alpha_+$, and the scale-independent centering terms
are smooth. The same is true for the location gradients and Hessians.
Finite Gaussian scale mixtures have all polynomial moments, so the
required $L^2(P_0)$ Lipschitz/H\"older envelopes and
$L^1(P_0)$ Hessian envelopes are available uniformly. The uniform
consistency of fitted locations and the finite-dimensional
bracketing arguments of Lemma~\ref{lem:bootstrap-primitives} now
verify the plug-in multiplier conditions.
\end{proof}

\subsection{Location--scale mixtures}
\label{sub:normal-ls}

The centering of the components in \eqref{eq:scale-mixture} is used to identify the target as $m$ and to obtain the explicit regret \eqref{ex:normal-regret}.
We now allow for unequal locations, i.e.,
\begin{equation}\label{eq:ls-mixture}
 P_0=\sum_{j=1}^J w_jN(m_j,\tau_j^2),\qquad
 w_j>0,\quad \sum_{j=1}^Jw_j=1,\quad m_j\in\mathbb R,\quad 0<\tau_j<\infty,
\end{equation}
and keep the working family, the score \eqref{ex:normal-reward} and the updating range $\alpha\in[0,\alpha_+]$.
Put $\bar m=\sum_jw_jm_j$, $m_-=\min_jm_j$, $m_+=\max_jm_j$, $I=[m_-,m_+]$ and $M_\alpha(\theta)=P_0s_\alpha(\theta)$.
With $A_{j,\alpha}$ and $B_{j,\alpha}$ as in Section~\ref{ex:normal-path}, Gaussian integration as in the proof of Proposition~\ref{ex:normal-global} gives
\begin{equation}\label{eq:ls-criterion}
 M_\alpha(\theta)=M_\alpha^\infty+\sum_{j=1}^JA_{j,\alpha}e^{-B_{j,\alpha}(\theta-m_j)^2},\quad\alpha>0,
 \qquad
 M_0(\theta)=M_0^\circ-\frac{(\theta-\bar m)^2}{2s^2},
\end{equation}
where $M_\alpha^\infty=\lim_{|\theta|\to\infty}M_\alpha(\theta)$ and $M_0^\circ$ do not depend on $\theta$.
At $\alpha=0$ the target is $\bar m$ with curvature $s^{-2}$.
For $\alpha>0$ the criterion can be multimodal when the components are well separated. We assume a unique global optimum with positive curvature on the updating range.

\begin{assumption}[Separated mixture target]
\label{ass:normal-ls}
For every $\alpha\in(0,\alpha_+]$, $M_\alpha$ has a unique maximizer $\theta^\star_\alpha$ on $\mathbb R$, and $J_\alpha=-M_\alpha''(\theta^\star_\alpha)>0$.
\end{assumption}

Differentiating \eqref{eq:ls-criterion}, with $u_j=\theta^\star_\alpha-m_j$ and $J_{j,\alpha}$ as in Section~\ref{ex:normal-path},
\begin{equation}\label{eq:ls-J}
 J_\alpha=\sum_{j=1}^JJ_{j,\alpha}\,e^{-B_{j,\alpha}u_j^2}\left(1-2B_{j,\alpha}u_j^2\right),
\end{equation}
which reduces to \eqref{ex:normal-J} when all $m_j$ are equal.
Individual terms are negative when $|u_j|$ is large, so positivity is not automatic.

\begin{remark}[Checking Assumption~\ref{ass:normal-ls}]
\label{rem:normal-ls-check}
For $\alpha>0$, each term in \eqref{eq:ls-criterion} increases on $(-\infty,m_j]$ and decreases on $[m_j,\infty)$.
Hence $M_\alpha'>0$ on $(-\infty,m_-)$ and $M_\alpha'<0$ on $(m_+,\infty)$, and every critical point of $M_\alpha$ lies in $I$.
Since $M_\alpha>M_\alpha^\infty$ everywhere, a maximizer exists, and it lies in $I$.
Moreover, with $y=x-\theta$,
\[
 M_\alpha''(\theta)=-\frac{c_s^\alpha}{s^2}P_0\left[K_{\alpha,\theta}\left(1-\frac{\alpha y^2}{s^2}\right)\right],
 \qquad
 \left|c_s^\alpha K_{\alpha,\theta}(x)\left(1-\frac{\alpha y^2}{s^2}\right)-1\right|\le C\alpha(1+y^2),
\]
so $\sup_{\theta\in I}|M_\alpha''(\theta)+s^{-2}|\le C'\alpha$.
Thus there is $\alpha_1>0$ such that $M_\alpha$ is strictly concave on $I$ for $\alpha\le\alpha_1$, and Assumption~\ref{ass:normal-ls} holds automatically on $(0,\alpha_1]$.
On $[\alpha_1,\alpha_+]$ it is a condition on a one-dimensional criterion over the compact interval $I$, which can be checked numerically, as in Section~\ref{sub:gauss-joint}.
\end{remark}

\begin{proposition}[Uniform separation for location--scale mixtures]
\label{ex:ls-global}
Under \eqref{eq:ls-mixture} and Assumption~\ref{ass:normal-ls}, put $\theta^\star_0=\bar m$ and $d_\alpha(\theta)=M_\alpha(\theta^\star_\alpha)-M_\alpha(\theta)$.
The path $\alpha\mapsto\theta^\star_\alpha$ is continuous on $[0,\alpha_+]$ with values in $I$, and $\inf_{\alpha\in[0,\alpha_+]}J_\alpha>0$.
There exist $0<c<C<\infty$ such that
\begin{equation}\label{eq:ls-regret}
 c\frac{h^2}{1+\alpha h^2}
 \le d_\alpha(\theta^\star_\alpha+h)\le
 C\frac{h^2}{1+\alpha h^2},
 \qquad \alpha\in[0,\alpha_+],\ h\in\mathbb R.
\end{equation}
Consequently, for every $\delta>0$,
\[
 \inf_{\alpha\in[0,\alpha_+],\,|\theta-\theta^\star_\alpha|\ge\delta}d_\alpha(\theta)>0.
\]
\end{proposition}
\begin{proof}
\emph{Continuity.}
For $\alpha>0$, $s_\alpha(\theta,x)=c_s^\alpha\{K_{\alpha,\theta}(x)-1\}/\alpha+\kappa(\alpha)$, where $\kappa$ is continuous on $(0,\alpha_+]$ with a finite limit at zero by the continuity of \eqref{ex:normal-reward}.
Since $|K_{\alpha,\theta}(x)-1|\le\alpha(x-\theta)^2/(2s^2)$, the score has the envelope $C(1+(x-\theta)^2)$ uniformly in $\alpha\in[0,\alpha_+]$.
Its first two derivatives w.r.t.\ $\theta$ have polynomial envelopes in $|x-\theta|$, uniformly in $\alpha$, as in the proof of Proposition~\ref{ex:normal-local}.
Since \eqref{eq:ls-mixture} has moments of all orders, dominated convergence shows that $(\alpha,\theta)\mapsto M_\alpha^{(k)}(\theta)$, $k=0,1,2$, is continuous on $[0,\alpha_+]\times\mathbb R$.
By Remark~\ref{rem:normal-ls-check} and $\bar m\in I$, each $\theta^\star_\alpha$ is the unique maximizer of $M_\alpha$ over the compact set $I$.
Berge's maximum theorem therefore gives continuity of the path.
Then $\alpha\mapsto J_\alpha$ is continuous and positive on $[0,\alpha_+]$, with $J_0=s^{-2}$, so $j_-=\inf_\alpha J_\alpha>0$.

\emph{Upper bound.}
Since $|K_{\alpha,\theta}(x)\{1-\alpha(x-\theta)^2/s^2\}|\le1+2/e$, the display in Remark~\ref{rem:normal-ls-check} gives $\sup_{\alpha,\theta}|M_\alpha''(\theta)|<\infty$.
As $M_\alpha'(\theta^\star_\alpha)=0$, Taylor's theorem gives $d_\alpha(\theta^\star_\alpha+h)\le Ch^2$.
For $\alpha>0$ also $d_\alpha\le M_\alpha(\theta^\star_\alpha)-M_\alpha^\infty\le\sum_jA_{j,\alpha}\le C/\alpha$.
Since $\min(p,q)\le2pq/(p+q)$ for $p,q>0$, the upper bound in \eqref{eq:ls-regret} follows; at $\alpha=0$, $d_0(\bar m+h)=h^2/(2s^2)$.

\emph{Lower bound.}
By uniform continuity of $M''$ on $[0,\alpha_+]\times\{\theta:\operatorname{dist}(\theta,I)\le1\}$, there is $\delta_0\in(0,1]$ such that $-M_\alpha''(\theta)\ge j_-/2$ whenever $|\theta-\theta^\star_\alpha|\le\delta_0$.
Taylor's theorem gives $d_\alpha(\theta^\star_\alpha+h)\ge j_-h^2/4$ for $|h|\le\delta_0$.

Put $H=2(m_+-m_-)+1$ and let $h\ge H$; the case $h\le-H$ is symmetric, and $\alpha=0$ is explicit.
With $\theta=\theta^\star_\alpha+h$ and $v=\theta-m_+$, we have $v\ge h-(m_+-m_-)\ge h/2$.
Because $\theta^\star_\alpha$ maximizes $M_\alpha$ and $m_+\in I$,
\[
 d_\alpha(\theta)\ge M_\alpha(m_+)-M_\alpha(\theta)
 =\sum_{j=1}^JA_{j,\alpha}\Bigl\{e^{-B_{j,\alpha}(m_+-m_j)^2}-e^{-B_{j,\alpha}(\theta-m_j)^2}\Bigr\}.
\]
Every summand is nonnegative, since $\theta-m_j\ge m_+-m_j\ge0$.
Retaining a component with $m_j=m_+$ and using $1-e^{-t}\ge t/(1+t)$,
\[
 d_\alpha(\theta)\ge\frac{A_{j,\alpha}B_{j,\alpha}v^2}{1+B_{j,\alpha}v^2}.
\]
Here $A_{j,\alpha}B_{j,\alpha}=J_{j,\alpha}/2$ is bounded away from zero on $(0,\alpha_+]$ and $B_{j,\alpha}\le\alpha/(2s^2)$.
Since $v\mapsto v^2/(1+\alpha v^2)$ is increasing and $v\ge h/2$, this gives $d_\alpha(\theta^\star_\alpha+h)\ge c\,h^2/(1+\alpha h^2)$.

On the compact set $\{(\alpha,h):\alpha\in[0,\alpha_+],\ \delta_0\le|h|\le H\}$, the map $(\alpha,h)\mapsto d_\alpha(\theta^\star_\alpha+h)$ is continuous, and it is positive by uniqueness of the maximizer.
Its minimum $\eta>0$ satisfies $\eta\ge(\eta/H^2)h^2\ge(\eta/H^2)h^2/(1+\alpha h^2)$ there.
Combining the three ranges proves the lower bound, and the gap follows.
\end{proof}

\begin{corollary}[Transfer to location--scale mixtures]
\label{ex:ls-transfer}
Assume \eqref{eq:ls-mixture}, that Assumption~\ref{ass:normal-ls} holds for every working scale $s_k$, and that each prior has a Lebesgue density that is continuous and strictly positive on a neighborhood of $I$.
Then Lemma~\ref{ex:normal-prior-mass}, Propositions~\ref{ex:normal-global-emp} and~\ref{ex:normal-local}, and Corollaries~\ref{ex:normal-consistency}, \ref{ex:normal-limits} and~\ref{ex:normal-predictive-cor} hold with $m$ replaced by $\theta^\star_\alpha$ and $f_m$ by $f_{\theta^\star_\alpha}$, under the same additional prior conditions for the EGAP and MGAP.
In Proposition~\ref{ex:normal-local}, $D$ is a compact neighborhood of $I$ and the envelope \eqref{ex:normal-envelope} is $C_D(1+|x-\bar m|^3)$.
The curvature is \eqref{eq:ls-J}, and \eqref{ex:normal-K} is replaced by
\[
 \operatorname{Cov}(Z_\alpha,Z_\gamma)=P_0\{\psi_\alpha(\theta^\star_\alpha)\psi_\gamma(\theta^\star_\gamma)\}.
\]
The first conclusion of Corollary~\ref{ex:allloo} and Corollary~\ref{ex:normal-bootstrap} hold under \eqref{eq:ls-mixture}.
In particular, the joint utility/estimator process of Corollary~\ref{loo:joint} and, under their respective nondegeneracy conditions, the multiplier procedures of Section~\ref{sec:simultaneous} apply on the full rectangle $b-1\in[0,\alpha_+]$, $a-1\in[0,\gamma_+]$, including $(a,b)=(1,1)$.
\end{corollary}
\begin{proof}
We indicate the changes to the earlier proofs.

\emph{Prior mass.}
By \eqref{eq:ls-regret}, $d_\alpha(\theta)\le C(\theta-\theta^\star_\alpha)^2$.
If the prior density is at least $\pi_->0$ on $\{\theta:\operatorname{dist}(\theta,I)\le\epsilon_0\}$, then $\Pi(|\theta-\theta^\star_\alpha|<\epsilon)\ge2\epsilon\pi_-$ for $\epsilon\le\epsilon_0$ and every $\alpha$, because $\theta^\star_\alpha\in I$.

\emph{Normalized contrasts.}
Put $Q_{\alpha,h}=s_\alpha(\theta^\star_\alpha+h,\cdot)-s_\alpha(\theta^\star_\alpha,\cdot)$.
The identity for $\partial_xQ_{\alpha,h}$ in the proof of Proposition~\ref{ex:normal-global-emp} holds with $m$ replaced by $\theta^\star_\alpha$, so $|\partial_xQ_{\alpha,h}|\le C\min\{|h|,\alpha^{-1/2}\}$.
The lower bound in \eqref{eq:ls-regret}, split at $\alpha h^2=1$, gives $\sup_{\alpha,h,x}|\partial_xQ_{\alpha,h}(x)|/\{1+d_\alpha(\theta^\star_\alpha+h)\}<\infty$, exactly as before.
Anchor the class at the fixed point $\bar m$.
Since $|\partial_\theta s_\alpha(\theta,\bar m)|\le C|\bar m-\theta|$ and $\theta^\star_\alpha\in I$, $|Q_{\alpha,h}(\bar m)|\le C|h|(1+|h|)$, and for $\alpha>0$ also $|Q_{\alpha,h}(\bar m)|\le 2c_s^\alpha/\alpha$.
If $\alpha h^2\le1$, the lower bound in \eqref{eq:ls-regret} gives $d_\alpha\ge ch^2/2$; if $\alpha h^2>1$, it gives $d_\alpha\ge c/(2\alpha)$.
In both cases $|Q_{\alpha,h}(\bar m)|\le C\{1+d_\alpha(\theta^\star_\alpha+h)\}$.
The normalized contrasts therefore again form an anchored, uniformly Lipschitz class with envelope $C(1+|x-\bar m|)$.
The bracketing and deletion arguments use only this property and sub-Gaussianity of $P_0$, which holds under \eqref{eq:ls-mixture}.
The estimate \eqref{ex:normal-cdf} does not depend on $P_0$ and is unchanged.

\emph{Consistency.}
The same lower-bracket construction verifies Assumption~\ref{ass:cons-lower-cover} using the gap from Proposition~\ref{ex:ls-global}. Local continuity with a polynomial envelope and the finite fixed-ball prior cover verify Assumption~\ref{ass:cons-prior}. The proof of Corollary~\ref{ex:normal-consistency} then applies with $\theta^\star_\alpha$ in place of $m$.

\emph{Local regularity and limits.}
Take $D$ to be a compact neighborhood of $I$.
The proof of \eqref{ex:normal-envelope} bounds the derivatives by polynomials in $|x-\theta|$ with $\theta\in D$ and does not use the location of the target, so the envelope holds in the form $C_D(1+|x-\bar m|^3)$.
The normalization integrands and their parameter derivatives also admit integrable envelopes, obtained by multiplying the polynomial factors by a Gaussian tail envelope over $D$. Continuity of the path and $\inf_\alpha J_\alpha>0$ come from Proposition~\ref{ex:ls-global}, so Assumption~\ref{ass:primitive-local} holds on $[0,\alpha_+]$ with $\kappa_H=1$.
The proof of Corollary~\ref{ex:normal-limits} then applies verbatim, except for the closed-form covariance, which is replaced by its definition.
Since $P_0\psi_\alpha(\theta^\star_\alpha)=0$, $Z_\alpha$ is centered with the stated covariance.
The Gaussian integrals can still be evaluated in closed form by completing the square, but we do not need this.

In the proof of Corollary~\ref{ex:normal-predictive-cor}, the derivative $\mathsf L_\alpha h=h\dot f_{\theta^\star_\alpha}$ now depends on $\alpha$.
Since $\|\dot f_\theta-\dot f_\vartheta\|_E\le\sup_t\|D^2F(t)\|_E\,|\theta-\vartheta|$ and the path is continuous, $\alpha\mapsto\mathsf L_\alpha$ is continuous in operator norm, as Assumption~\ref{ass:prediction-map}(iii) requires.
The rest of that proof is unchanged.

\emph{Leave-one-out and multiplier conditions.}
The proofs of Corollaries~\ref{ex:allloo} and~\ref{ex:normal-bootstrap} use the density bounds of the normal location family on a compact neighborhood $D$ of the target path, polynomial moments of $P_0$, and the exterior, local and predictive conclusions above.
All of these hold under \eqref{eq:ls-mixture}.
The one new point is that $s_{k,a}(\theta^\star_{k,b},\cdot)$ and $\nabla_\theta s_{k,a}(\theta^\star_{k,b},\cdot)$ now depend on $b$ through the target.
By Lemma~\ref{lem:target-curvature}, \eqref{eq:target-holder} holds with $\kappa_H=1$, so $b\mapsto\theta^\star_{k,b}$ is Lipschitz.
Combined with the polynomial envelopes of $\psi_{k,a}$ and $\partial_\theta\psi_{k,a}$ on $D$, uniform in $a-1\in[0,\gamma_+]$, this gives the H\"older conditions of Assumption~\ref{ass:evaluation-process}(i) and (iv) in $u=(a,b)$.
\end{proof}

The small asymmetric contamination of Section~\ref{sec:tilt-example} is a special case of \eqref{eq:ls-mixture}.
Propositions~\ref{ex:asym-target} and~\ref{ex:asym} remain useful because they give explicit first-order expansions of the target and of the mismatch gradient.
Corollary~\ref{ex:ls-transfer} instead covers fixed contamination levels and the logarithmic updating endpoint, at the cost of checking Assumption~\ref{ass:normal-ls}.

\section{Selected fits and local model ties}
\label{sec:selection}

Let
\[
k_\star(u)
=
\argmax_{1\le k\le K}U_k(u),
\qquad
\widehat k_n(u)
=
\argmax_{1\le k\le K}\widehat U_{n,k}(u),
\]
under the fixed measurable tie rule.
For $u=(a,b)$, write
\[
A_k(u)
:=
\mathbb G_0
\left[
g_{k,u}+r_{k,u}^{\mathsf T}\xi_{k,b}
\right],
\qquad
H_k(b):=\mathbb G_0\xi_{k,b}.
\]

\subsection{Regular regions}

Let $\mathcal R_0\subseteq\mathcal R$ be compact and suppose the
winner is unique at every $u\in\mathcal R_0$. Define
\begin{equation}
\Gamma_{\mathcal R_0}
=
\inf_{u\in\mathcal R_0}
\left[
U_{k_\star(u)}(u)
-
\max_{\ell\ne k_\star(u)}U_\ell(u)
\right].
\label{eq:regular-gap}
\end{equation}

\begin{proposition}[Uniform selection on a regular region]
\label{prop:switch-regular}
If the $U_k$ are continuous on $\mathcal R_0$, then
\[
\Gamma_{\mathcal R_0}>0
\]
and
\[
\Pz\{
\widehat k_n(u)=k_\star(u)
\text{ for every }u\in\mathcal R_0
\}
\longrightarrow1.
\]
Moreover, the tagged centered selected-estimator process converges to
\[
\{
(k_\star(u),H_{k_\star(u)}(b)):
u=(a,b)\in\mathcal R_0
\}.
\]
\end{proposition}

\begin{proof}
Continuity and compactness imply
\[
\Gamma_{\mathcal R_0}>0.
\]
Furthermore,
\begin{align*}
&
\{\exists u\in\mathcal R_0:
\widehat k_n(u)\ne k_\star(u)\}
\\
&\qquad\subseteq
\left\{
\max_k\sup_{u\in\mathcal R_0}
|\widehat U_{n,k}(u)-U_k(u)|
\ge
\frac{\Gamma_{\mathcal R_0}}2
\right\}.
\end{align*}
Corollary~\ref{loo:joint} gives
\[
\max_k\sup_{u\in\mathcal R_0}
|\widehat U_{n,k}(u)-U_k(u)|
=
O_{\Pz}(n^{-1/2}),
\]
which proves the first assertion. On the event of correct labels,
selection is the deterministic coordinate map applied to the joint
estimator process, proving the second assertion.
\end{proof}

\subsection{Local ties}

Fix
\[
u_0=(a_0,b_0)
\]
and let
\[
T
=
\{k:U_k(u_0)=\max_\ell U_\ell(u_0)\}.
\]
Assume that the minimum below is positive if $T$ is a proper
subset of $\{1,\ldots,K\}$; when $T$ is the full model set take
$\Delta_0=+\infty$:
\[
\Delta_0
=
\min_{\ell\notin T}
\left[
\max_kU_k(u_0)-U_\ell(u_0)
\right]
>0.
\]
For fixed $v=(v_a,v_b)$, put
\[
u_{n,v}
=
(a_{n,v},b_{n,v})
:=
u_0+\frac{v}{\sqrt n}\in\mathcal R
\]
for every sufficiently large $n$ and each direction under consideration.

\begin{proposition}[Local switching at an $n^{-1/2}$ tie]
\label{prop:switch}
Suppose every $U_k$ is differentiable at $u_0$ and the limiting
utility paths are continuous at $u_0$. Then, jointly over $k\in T$ and every fixed finite collection
of directions $v$,
\begin{equation}\label{eq:local-tie-expansion}
\left\{\sqrt n\,[\widehat U_{n,k}(u_{n,v})-U_\star(u_0)]\right\}_{k,v}
\rightsquigarrow
\left\{\nabla U_k(u_0)^{\mathsf T}v+A_k(u_0)\right\}_{k,v},
\end{equation}
where
\[
U_\star(u_0)=\max_kU_k(u_0).
\]
With the joint Gaussian field $A_k$ defined at the start of this
section, put
\begin{equation}
J(v)
=
\argmax_{k\in T}
\left\{
\nabla U_k(u_0)^{\mathsf T}v+A_k(u_0)
\right\}.
\label{eq:local-tie-argmax}
\end{equation}
If the maximizer in \eqref{eq:local-tie-argmax} is almost surely
unique, then
\[
\left(
\widehat k_n(u_{n,v}),
\sqrt n
[
\widehat\theta_{n,\widehat k_n(u_{n,v}),b_{n,v}}
-
\theta^\star_{\widehat k_n(u_{n,v}),b_{n,v}}
]
\right)
\rightsquigarrow
\left(
J(v),
H_{J(v)}(b_0)
\right)
\]
jointly over the selected finite set of directions.
\end{proposition}

\begin{proof}
For $k\in T$,
\[
U_k(u_{n,v})
=
U_\star(u_0)
+
\frac1{\sqrt n}
\nabla U_k(u_0)^{\mathsf T}v
+
o(n^{-1/2}).
\]
By the joint asymptotic linear representation in
Corollary~\ref{loo:joint} and stochastic equicontinuity,
\[
\sqrt n\{\widehat U_{n,k}(u_{n,v})-U_k(u_{n,v})\}
-\mathbb G_nh_{k,u_0}\toP0,
\quad
h_{k,u}=g_{k,u}+r_{k,u}^{\mathsf T}\xi_{k,b}.
\]
The finite vector of empirical-process terms converges jointly to
$\{A_k(u_0)\}_{k\in T}$. Slutsky's theorem proves
\eqref{eq:local-tie-expansion}.

If $\ell\notin T$, then
\[
U_\star(u_0)-U_\ell(u_0)\ge\Delta_0,
\]
so labels outside $T$ are excluded with probability tending to one.
The finite-dimensional argmax map is continuous whenever its
maximizer is unique. The selected-estimator conclusion follows from
the joint estimator process.

The centering is at the moving model-specific target
\[
\theta^\star_{k,b_{n,v}},
\]
so no target-path drift appears.
The a.s.-unique-argmax hypothesis is substantive. For example,
if two models have the same population predictive density at a
matched tuning index, then their leading utility influence functions
coincide, and this Gaussian argmax does not resolve their tie.
Such degenerate comparisons require higher-order analysis;
related non-Gaussian behavior of LOO model-comparison differences is
discussed by Sivula et al. \cite{sivula25}.
\end{proof}

\begin{remark}
If the estimator were instead centered at
$\theta^\star_{k,b_0}$ and the target path were differentiable at
$b_0$, then
\[
\sqrt n
\{
\theta^\star_{k,b_{n,v}}
-
\theta^\star_{k,b_0}
\}
\longrightarrow
\dot\theta^\star_{k,b_0}v_b.
\]
\end{remark}

\section{Supplementary finite-sample selection bounds}
\label{app:finite-selection}
These conditional concentration and exponential-selection results are
provide a complementary view of separated model comparisons. They are separate from the simultaneous
Gaussian inference developed in Section~\ref{sec:simultaneous}.

\subsection{Finite-sample ranking bounds}

Assume all suprema below are measurable; otherwise interpret the
corresponding statements in outer probability.

For $u=(a,b)$ write
\[
w=k_\star(u),
\]
and, for $\ell\ne w$,
\[
Y_{\ell,u}
=
S_a(q_{w,b},\cdot)
-
S_a(q_{\ell,b},\cdot),
\qquad
\gamma_{\ell,u}
=
P_0Y_{\ell,u}>0.
\]

\begin{proposition}[Paired and simultaneous concentration bounds]
\label{prop:conc}
Suppose an event $\mathcal E_n$ satisfies
\[
\Pz(\mathcal E_n)\ge1-q_n
\]
and, on $\mathcal E_n$,
\begin{equation}
|\widehat U_{n,k}(u)
-
P_nS_a(q_{k,b},\cdot)|
\le
e_{n,k}(u)
\label{eq:utility-budget}
\end{equation}
simultaneously in $k,u$, with deterministic budgets.

For $\ell\ne w$, define
\[
D_{\ell,u}
=
\gamma_{\ell,u}
-
e_{n,w}(u)
-
e_{n,\ell}(u).
\]
If
\[
D_{\ell,u}>0,
\]
then
\begin{equation}
\Pz\{\widehat k_n(u)\ne w\}
\le
q_n
+
\sum_{\ell\ne w}
\exp\left\{
-\frac{
nD_{\ell,u}^2
}{
2(v_{\ell,u}+L_{\ell,u}D_{\ell,u}/3)
}
\right\},
\label{eq:paired-Bernstein}
\end{equation}
where
\[
v_{\ell,u}
=
\operatorname{Var}_0(Y_{\ell,u}),
\qquad
L_{\ell,u}
=
\operatorname{osc}_xY_{\ell,u}.
\]

The paired Bernstein inequality assumes finite variance and finite
oscillation for every competitor appearing in the bound.

For a simultaneous bound define
\[
\mathcal H
=
\left\{
1-\frac{Y_{\ell,u}}{\gamma_{\ell,u}}
:
u\in\mathcal R_0,\
\ell\ne k_\star(u)
\right\},
\]
\[
B
=
\sup_{h\in\mathcal H}\operatorname{osc}_xh,
\]
\[
A_n
=
E_0
\sup_{h\in\mathcal H}(P_n-P_0)h,
\]
and
\[
\rho_n
=
\sup_{\substack{u\in\mathcal R_0\\
\ell\ne k_\star(u)}}
\frac{
e_{n,k_\star(u)}(u)
+
e_{n,\ell}(u)
}{
\gamma_{\ell,u}
}.
\]
If
\[
0<B<\infty,
\qquad
1-\rho_n>A_n,
\]
then
\begin{equation}
\Pz\{
\exists u\in\mathcal R_0:
\widehat k_n(u)\ne k_\star(u)
\}
\le
q_n
+
\exp\left\{
-\frac{
2n(1-\rho_n-A_n)^2
}{B^2}
\right\}.
\label{eq:simultaneous-McDiarmid}
\end{equation}
\end{proposition}

\begin{proof}
On $\mathcal E_n$, if $\ell$ defeats $w$ at $u$, then
\[
P_nY_{\ell,u}
\le
e_{n,w}(u)+e_{n,\ell}(u),
\]
and hence
\[
(P_0-P_n)Y_{\ell,u}
\ge
D_{\ell,u}.
\]
Bernstein's inequality and the union bound over $\ell\ne w$ give
\eqref{eq:paired-Bernstein}.

For the simultaneous assertion, a ranking error implies
\[
\sup_{h\in\mathcal H}
(P_n-P_0)h
\ge
1-\rho_n.
\]
Replacing one observation changes the displayed supremum by at most
$B/n$. McDiarmid's inequality \cite{mcdiarmid} gives
\[
\Pz\left\{
\sup_{h\in\mathcal H}(P_n-P_0)h
\ge1-\rho_n
\right\}
\le
\exp\left\{
-\frac{
2n(1-\rho_n-A_n)^2
}{B^2}
\right\}.
\]
Add
\[
\Pz(\mathcal E_n^c)\le q_n.
\]
\end{proof}

The deterministic-budget hypothesis in
Proposition~\ref{prop:conc} is stronger than the first-order
$o_{\Pz}(n^{-1/2})$ reduction in Section~\ref{loo:section}; the
latter alone does not imply an exponentially small $q_n$.

\subsection{An exponential bound for the normal-score region}

\begin{corollary}[Uniform exponential selection bound]
\label{ex:dkw}
Consider finitely many normal location models from
Section~\ref{ex:normal-path}, including the small asymmetric
contamination of Proposition~\ref{ex:asym}. Let updating and
evaluation exponents range over compact sets bounded away from zero.
On every compact region $\mathcal R_0$ with a unique population
winner there exist $t>0$ and $n_0<\infty$ such that
\begin{equation}
\Pz\{
\exists u\in\mathcal R_0:
\widehat k_n(u)\ne k_\star(u)
\}
\le
2e^{-2nt^2},
\qquad
n\ge n_0.
\label{eq:normal-DKW-selection}
\end{equation}
\end{corollary}

\begin{proof}
Let
\[
\mathcal D_n(t)
=
\{\|F_n-F\|_\infty\le t\}.
\]
Then every leave-one-out empirical cdf satisfies
\[
\max_i
\|F_n^{(-i)}-F\|_\infty
\le
t+\frac1{n-1}.
\]
Therefore \eqref{ex:normal-cdf} gives
\begin{equation}
\max_{i,k,\alpha,\theta}
|
(P_{n-1}^{(-i)}-P_0)
\{s_{k,\alpha}(\theta)
-s_{k,\alpha}(\theta^\star_{k,\alpha})\}
|
\le
4M_{\rm upd}
\left(
t+\frac1{n-1}
\right),
\label{eq:dkw-deleted-score}
\end{equation}
where, with the maxima over the respective compact updating and
evaluation exponent sets,
\[
M_{\rm upd}=\max_{k,\alpha}\frac{c_{s_k}^\alpha}{\alpha},
\qquad
M_{\rm eval}=\max_{k,\gamma}\frac{c_{s_k}^\gamma}{\gamma}.
\]

Fix $\delta>0$ and let
\[
\Delta_\delta
=
\min_{k,\alpha}
\inf_{
|\theta-\theta^\star_{k,\alpha}|
\ge\delta
}
d_{k,\alpha}(\theta)>0.
\]
For sufficiently small $t$ and sufficiently large $n$,
the Section~\ref{sec:cons} posterior comparison gives
\begin{equation}
\max_{i,k,\alpha}
\Pi_{n-1,k,\alpha}^{(-i)}
\{
|\theta-\theta^\star_{k,\alpha}|
\ge\delta
\}
\le
C_\delta e^{-c_\delta n}.
\label{eq:dkw-posterior-tail}
\end{equation}

Let
\[
L_F
=
\sup_k
\sup_{\theta,\vartheta}
\frac{
\|f_{k,\theta}-f_{k,\vartheta}\|_E
}{
|\theta-\vartheta|
}
<\infty
\]
on the relevant target tubes, and
\[
M_F
=
\sup_{k,\theta}\|f_{k,\theta}\|_E<\infty.
\]
Then
\begin{align*}
&
\|p_{n-1,k,\alpha}^{(-i)}
-
q_{k,\alpha}\|_E
\\
&\le
\int_{
|\theta-\theta^\star_{k,\alpha}|
\le\delta
}
\|f_{k,\theta}
-f_{k,\theta^\star_{k,\alpha}}\|_E
\,\Pi_{n-1,k,\alpha}^{(-i)}(d\theta)
\\
&\quad+
\int_{
|\theta-\theta^\star_{k,\alpha}|
>\delta
}
\|f_{k,\theta}
-f_{k,\theta^\star_{k,\alpha}}\|_E
\,\Pi_{n-1,k,\alpha}^{(-i)}(d\theta)
\\
&\le
L_F\delta
+
2M_FC_\delta e^{-c_\delta n}.
\end{align*}
Hence
\begin{equation}
\max_{i,k,\alpha}
\|p_{n-1,k,\alpha}^{(-i)}
-q_{k,\alpha}\|_E
\le
z_n,
\qquad
z_n=
L_F\delta
+
2M_FC_\delta e^{-c_\delta n}.
\label{eq:dkw-density}
\end{equation}

Let the evaluation exponent $\gamma=a-1$ range over
$[\gamma_-,\gamma_+]\subset(0,\infty)$ and put
$\beta=\min(1,\gamma_-)$. Since all relevant densities are bounded by
$M_0:=\max_k c_{s_k}$, there is $C<\infty$ such that, uniformly in
$\gamma\in[\gamma_-,\gamma_+]$,
\[
|p(x)^\gamma-q(x)^\gamma|
\le C|p(x)-q(x)|^\beta
\]
and
\[
\left|
\int p^{1+\gamma}\,d\mu-
\int q^{1+\gamma}\,d\mu
\right|
\le C\|p-q\|_1.
\]
Consequently,
\[
|S_{1+\gamma}(p,x)-S_{1+\gamma}(q,x)|
\le
C\{\|p-q\|_\infty^\beta+\|p-q\|_1\}
=:\omega(\|p-q\|_E),
\]
where $\omega(z)\downarrow0$ as $z\downarrow0$. Thus
\begin{equation}
\max_{i,k,u}
|S_a(p_{n-1,k,b}^{(-i)},X_i)
-
S_a(q_{k,b},X_i)|
\le
\omega(z_n)
\label{eq:dkw-score}
\end{equation}
on $\mathcal D_n(t)$. Also,
\[
\max_{k,u}
|
P_nS_a(q_{k,b})
-
P_0S_a(q_{k,b})
|
\le
2M_{\rm eval}t.
\]

Let
\[
\Gamma
=
\inf_{u\in\mathcal R_0}
\left[
U_{k_\star(u)}(u)
-
\max_{\ell\ne k_\star(u)}
U_\ell(u)
\right]
>0.
\]
Choose $\delta$, then $t$, and then $n_0$ such that
\[
2\{\omega(z_n)+2M_{\rm eval}t\}<\Gamma
\]
for every $n\ge n_0$. Then no ranking error occurs on
$\mathcal D_n(t)$. Hence
\[
\Pz\{
\exists u\in\mathcal R_0:
\widehat k_n(u)\ne k_\star(u)
\}
\le
\Pz\{\|F_n-F\|_\infty>t\}
\le
2e^{-2nt^2}
\]
by the Dvoretzky--Kiefer--Wolfowitz inequality with Massart's sharp constant \cite{massart}.
\end{proof}

\section{Verification for location--scale and half-line scale families}
\label{sec:family-verification}

This section verifies the score and prediction-map conditions for
location--scale models with bounded observations and prior support in a
fixed rectangle. It covers the normal, logistic, Student-$t$ with fixed
degrees of freedom, and minimum-Gumbel families. The uniqueness,
curvature, and benchmark conditions are hypotheses on the pair consisting
of the model and $P_0$; sample diagnostics provide evidence for them rather
than a proof. These restrictions are specific to this verification and do
not impose compact parameter spaces on the general results above.
The additional half-line example in Section~\ref{v:sec:halfline} replaces
bounded observations by a moment condition.

\subsection{Location--scale setting}\label{v:sec:setting}

Throughout, the observation space is $\mathbb R$, $\mu$ is Lebesgue
measure, and one model is fixed; its label $k$ is suppressed. The
number of models is finite, so every statement extends to maxima
over $k$.

\begin{enumerate}[label=\textbf{(S\arabic*)},leftmargin=1.4cm]
\item \emph{Bounded observations.} There are
$-\infty<x_-<x_+<\infty$ with $P_0(\X)=1$, $\X=[x_-,x_+]$.
No density of $P_0$ is assumed; $P_0$ may have atoms.

\item \emph{Base density.} The model is
\[
 f_\theta(y)=\frac1\sigma f_0\!\left(\frac{y-\mu}{\sigma}\right),
 \qquad \theta=(\mu,\sigma),
\]
where $f_0$ satisfies:
\begin{enumerate}[label=(F\arabic*)]
\item $f_0:\mathbb R\to(0,\infty)$ is a twice continuously
differentiable probability density with
$M_0:=\sup_tf_0(t)<\infty$. Write $\lz=\log f_0$.
\item With
\[
 \begin{aligned}
 \lambda_0(t)&=1+\lz(t)^2+(1+t^2)\bigl\{\lz'(t)^2+|\lz''(t)|\bigr\},\\
 \bar e_0(r)&=\sup_{|t|\ge r}f_0(t)\lambda_0(t),\quad r\ge0,
 \end{aligned}
\]
we have $\bar e_0(0)<\infty$ and $\int_0^\infty\bar e_0(r)\,dr<\infty$.
\end{enumerate}

\item \emph{Parameter set and prior.}
$\Theta=(\mu_-,\mu_+)\times(\sigma_-,\sigma_+)$ with
$-\infty<\mu_-<\mu_+<\infty$ and $0<\sigma_-<\sigma_+<\infty$;
$\cT=[\mu_-,\mu_+]\times[\sigma_-,\sigma_+]$. The prior $\Pi$ has a
Lebesgue density $\pi$ on $\Theta$ that is continuous, bounded and
strictly positive on $\Theta$.

\item \emph{Indices and score.} $\B=[1,b_+]$ with $b_+<\infty$, and
$\Rcal\subseteq\B^2$ is compact. For $b\in\B$ and $t\in\mathbb R$ put
\[
 \kappa_b(t)=t\int_0^1e^{(b-1)ts}\,ds
 =\begin{cases}\dfrac{e^{(b-1)t}-1}{b-1},&b>1,\\[6pt] t,&b=1,\end{cases}
\]
and use the centered beta score of Section~\ref{sec:setup},
\begin{equation}\label{v:eq:score}
 s_b(\theta,x)=\kappa_b\bigl(\log f_\theta(x)\bigr)
 -\frac1b\left\{\int f_\theta(y)^b\,dy-1\right\}.
\end{equation}
For $b>1$ this is the uncentered score minus the constant
$\{b(b-1)\}^{-1}$; for $b=1$ it is $\log f_\theta(x)$. Posteriors,
score differences and score gradients are unchanged by the centering.
\end{enumerate}

Put $M_b(\theta)=P_0s_b(\theta,\cdot)$ for $(b,\theta)\in\B\times\cT$;
it is finite by Lemma~\ref{v:lem:compact} below. The following are
hypotheses on the pair (model, $P_0$).

\begin{enumerate}[label=\textbf{(H\arabic*)},leftmargin=1.4cm]
\item \emph{Unique interior target on the closed rectangle.} For every
$b\in\B$, the map $\theta\mapsto M_b(\theta)$ has a unique maximizer
$\theta_b^\star$ over $\cT$, and $\theta_b^\star\in\Theta$.
\item \emph{Curvature.} For every $b\in\B$,
$J_b:=-\nabla_\theta^2M_b(\theta_b^\star)$ is positive definite.
\item \emph{Non-degenerate benchmarks.} Conditions
\eqref{v:eq:floorU} and \eqref{v:eq:floorD} of
Remark~\ref{v:rem:notverified} hold.
\end{enumerate}

\paragraph{Constants.}
All of the following are deterministic and depend only on
$(x_\pm,\mu_\pm,\sigma_\pm,b_+,f_0)$:
\[
\begin{gathered}
 \bar m=\max\{|\mu_-|,|\mu_+|\},\qquad
 c_\sigma=\max\{|\log\sigma_-|,|\log\sigma_+|\},\qquad
 \bar z=\frac{\max\{|x_-|,|x_+|\}+\bar m}{\sigma_-},\\
 \ms=\frac{M_0}{\sigma_-},\qquad
 \ms_\star=\max\{1,\ms^{\,b_+-1}\},\qquad
 f_-=\frac1{\sigma_+}\min_{|t|\le\bar z}f_0(t)>0,\\
 \Lambda=\max_{|t|\le\bar z}|\lz(t)|+c_\sigma,\qquad
 \bar\lambda=\max_{|t|\le\bar z}\lambda_0(t),\qquad
 L=\frac{\sqrt{2\bar\lambda}}{\sigma_-},\qquad
 V=\frac{2\bar\lambda}{\sigma_-^2}.
\end{gathered}
\]

\subsection{Preliminary lemmas}

Write $z=(y-\mu)/\sigma$. Direct differentiation of
$\log f_\theta(y)=\lz(z)-\log\sigma$, using
$\partial_\mu z=-1/\sigma$ and $\partial_\sigma z=-z/\sigma$, gives
\begin{equation}\label{v:eq:derivs}
\begin{aligned}
 \partial_\mu\log f_\theta&=-\frac{\lz'(z)}{\sigma},&
 \partial_\sigma\log f_\theta&=-\frac{1+z\lz'(z)}{\sigma},\\
 \partial^2_{\mu\mu}\log f_\theta&=\frac{\lz''(z)}{\sigma^2},&
 \partial^2_{\mu\sigma}\log f_\theta&=\frac{\lz'(z)+z\lz''(z)}{\sigma^2},\qquad
 \partial^2_{\sigma\sigma}\log f_\theta=\frac{1+2z\lz'(z)+z^2\lz''(z)}{\sigma^2}.
\end{aligned}
\end{equation}

\begin{lemma}[Pointwise derivative bounds]\label{v:lem:pointwise}
Under \textup{(F1)}, for all $y\in\mathbb R$ and $\theta\in\cT$,
\[
 f_\theta(y)\le\ms,\qquad
 \norm{\nabla_\theta\log f_\theta(y)}^2\le\frac{2}{\sigma_-^2}\lambda_0(z),\qquad
 \norm{\nabla_\theta^2\log f_\theta(y)}_{\mathrm{op}}\le\frac{2}{\sigma_-^2}\lambda_0(z).
\]
\end{lemma}

\begin{proof}
The first bound is $f_0\le M_0$ and $\sigma\ge\sigma_-$. For the
second, by \eqref{v:eq:derivs} and $(1+a)^2\le2+2a^2$,
\[
 \begin{aligned}
 \sigma^2\norm{\nabla_\theta\log f_\theta}^2
 &=\lz'(z)^2+\{1+z\lz'(z)\}^2\\
 &\le 2+(1+2z^2)\lz'(z)^2\\
 &\le2\{1+(1+z^2)\lz'(z)^2\}\le2\lambda_0(z).
 \end{aligned}
\]
For the third, the operator norm of a symmetric $2\times2$ matrix is
at most the sum of the absolute values of its four entries, so by
\eqref{v:eq:derivs}
\[
 \sigma^2\norm{\nabla^2_\theta\log f_\theta}_{\mathrm{op}}
 \le1+2(1+|z|)|\lz'(z)|+(1+|z|)^2|\lz''(z)|.
\]
Now $2(1+|z|)|\lz'|\le1+(1+|z|)^2\lz'^2$ and $(1+|z|)^2\le2(1+z^2)$,
whence the right-hand side is at most
$2+2(1+z^2)\{\lz'(z)^2+|\lz''(z)|\}\le2\lambda_0(z)$.
\end{proof}

\begin{lemma}[Integrable envelope over the observation space]\label{v:lem:envelope}
Under \textup{(F1)--(F2)} define
\[
 \bar E(y)=\frac1{\sigma_-}\,\bar e_0\!\left(\frac{(|y|-\bar m)_+}{\sigma_+}\right),
 \qquad y\in\mathbb R.
\]
Then $\sup_{\theta\in\cT}f_\theta(y)\lambda_0\bigl((y-\mu)/\sigma\bigr)\le\bar E(y)$ for
every $y$, and
\[
 C_E:=\int_{\mathbb R}\bar E(y)\,dy
 =\frac1{\sigma_-}\left\{2\bar m\,\bar e_0(0)+2\sigma_+\int_0^\infty\bar e_0(r)\,dr\right\}<\infty.
\]
Consequently, for all $y\in\mathbb R$, $\theta\in\cT$, $b\in\B$,
\begin{equation}\label{v:eq:env-uses}
\begin{aligned}
 f_\theta(y)^b\norm{\nabla_\theta\log f_\theta(y)}
 &\le\ms_\star\Bigl(\tfrac12+\tfrac1{\sigma_-^2}\Bigr)\bar E(y),\\
 f_\theta(y)^b\bigl\{\norm{\nabla_\theta\log f_\theta(y)}^2
 +\norm{\nabla^2_\theta\log f_\theta(y)}_{\mathrm{op}}\bigr\}
 &\le\frac{4\ms_\star}{\sigma_-^2}\bar E(y).
\end{aligned}
\end{equation}
\end{lemma}

\begin{proof}
Since $|y-\mu|\ge(|y|-\bar m)_+$ and $\sigma\le\sigma_+$, we have
$|z|\ge(|y|-\bar m)_+/\sigma_+$. The function $\bar e_0$ is
nonincreasing by construction, and
$f_\theta(y)\lambda_0(z)=\sigma^{-1}f_0(z)\lambda_0(z)\le\sigma_-^{-1}\bar e_0(|z|)$.
This gives the pointwise bound. The integral is computed by splitting
at $|y|=\bar m$ and substituting $r=(|y|-\bar m)/\sigma_+$. For
\eqref{v:eq:env-uses}, $f_\theta^b\le\ms_\star f_\theta$ because
$f_\theta\le\ms$ and $b\ge1$; then use Lemma~\ref{v:lem:pointwise},
$\lambda_0\ge1$ and $a\le\frac12(1+a^2)$.
\end{proof}

\begin{lemma}[Normalizer]\label{v:lem:normalizer}
Under \textup{(F1)--(F2)} put $c_b=\int f_0(t)^b\,dt$, $b\in\B$. Then:
\begin{enumerate}[label=(\roman*)]
\item $\int f_\theta(y)^b\,dy=\sigma^{1-b}c_b$ for all $\theta\in\cT$,
and $0<c_b\le\max\{1,M_0^{\,b_+-1}\}$;
\item $b\mapsto c_b$ is continuously differentiable on $\B$, with
$c_b'=\int f_0^b\,\lz\,dt$;
\item for all $(b,\theta)\in\B\times\cT$,
\begin{equation}\label{v:eq:m-explicit}
 m_{b,\theta}:=\int f_\theta(y)^b\,\nabla_\theta\log f_\theta(y)\,dy
 =\Bigl(0,\;-\frac{b-1}{b}\,c_b\,\sigma^{-b}\Bigr)^{\T}.
\end{equation}
\end{enumerate}
In particular $m_{b,\theta}$ and its first partial derivatives in
$(b,\mu,\sigma)$ are continuous on the compact set $\B\times\cT$;
let $C_m<\infty$ bound their norms there.
\end{lemma}

\begin{proof}
(i) Substitute $t=(y-\mu)/\sigma$; the bound uses
$f_0^b\le\max\{1,M_0^{b_+-1}\}f_0$.

(ii) $|\partial_bf_0^b|=f_0^b|\lz|\le\max\{1,M_0^{b_+-1}\}f_0(1+\lz^2)
\le\max\{1,M_0^{b_+-1}\}f_0\lambda_0$, and
$\int f_0\lambda_0\,dt\le2\int_0^\infty\bar e_0(r)\,dr<\infty$.
Dominated convergence gives differentiability and continuity of the
derivative.

(iii) The integrand is integrable by \eqref{v:eq:env-uses}. By
\eqref{v:eq:derivs} and the same substitution,
\[
 \int f_\theta^b\,\partial_\mu\log f_\theta\,dy
 =-\sigma^{-b}\int f_0^b\lz'\,dt
 =-\frac{\sigma^{-b}}{b}\int(f_0^b)'\,dt .
\]
Here $(f_0^b)'=bf_0^b\lz'$ is integrable and so is $f_0^b$; hence
$f_0^b$ has limits at $\pm\infty$, and these are zero. The integral
therefore vanishes. Next,
\[
 \int f_\theta^b\,\partial_\sigma\log f_\theta\,dy
 =-\sigma^{-b}\Bigl\{c_b+\frac1b\int t\,(f_0^b)'(t)\,dt\Bigr\}.
\]
The function $t(f_0^b)'=bf_0^b\,t\lz'$ is integrable, because
$|t\lz'|\le\frac12(1+t^2\lz'^2)\le\lambda_0$. Moreover
$|t|f_0(t)^b\le\max\{1,M_0^{b_+-1}\}|t|\bar e_0(|t|)\to0$ as
$|t|\to\infty$: for a nonincreasing integrable function,
$\tfrac r2\bar e_0(r)\le\int_{r/2}^r\bar e_0\to0$. Integration by
parts on $[-R,R]$ and $R\to\infty$ give
$\int t(f_0^b)'\,dt=-c_b$, which proves \eqref{v:eq:m-explicit}. The
last statement follows from (ii).
\end{proof}

\begin{lemma}[Uniform bounds on the support]\label{v:lem:compact}
Under \textup{(S1)--(S4)}, for all $x\in\X$, $\theta\in\cT$, $b\in\B$:
\begin{enumerate}[label=(\roman*)]
\item $f_-\le f_\theta(x)\le\ms$, $|\log f_\theta(x)|\le\Lambda$,
$\norm{\nabla_\theta\log f_\theta(x)}\le L$, and
$\norm{\nabla_\theta^2\log f_\theta(x)}_{\mathrm{op}}\le V$;
\item $(b,\theta,x)\mapsto s_b(\theta,x)$ is continuous on
$\B\times\cT\times\X$ and $|s_b(\theta,x)|\le\bar S$, where
\[\bar S=\ms_\star\Lambda+\max\{1,\sigma_-^{1-b_+}\}\max\{1,M_0^{b_+-1}\}+1;\]
\item $s_b(\cdot,x)$ is twice continuously differentiable on a
neighbourhood of $\cT$, with
\begin{align}
 \psi_b(\theta,x)&:=\nabla_\theta s_b(\theta,x)=u_{b,\theta}(x)-m_{b,\theta},
 \qquad u_{b,\theta}(x)=f_\theta(x)^{b-1}\nabla_\theta\log f_\theta(x),\label{v:eq:psi}\\
 D_\theta u_{b,\theta}(x)&=f_\theta(x)^{b-1}\bigl\{(b-1)\nabla_\theta\log f_\theta\nabla_\theta\log f_\theta^{\T}
 +\nabla_\theta^2\log f_\theta\bigr\}(x),\notag
\end{align}
and
\[
 \norm{\psi_b(\theta,x)}\le G:=\ms_\star L+C_m,\qquad
 \norm{D_\theta\psi_b(\theta,x)}_{\mathrm{op}}\le C_\psi:=\ms_\star\{(b_+-1)L^2+V\}+C_m;
\]
\item $b\mapsto s_b(\theta,x)$ and $b\mapsto\psi_b(\theta,x)$ are
continuously differentiable on $\B$, with
\[
 |\partial_bs_b(\theta,x)|\le A:=\tfrac12\ms_\star\Lambda^2+C_N,\qquad
 \norm{\partial_b\psi_b(\theta,x)}\le A':=\ms_\star\Lambda L+C_m,
\]
where $C_N<\infty$ bounds $|\partial_b\{b^{-1}(\sigma^{1-b}c_b-1)\}|$
on $\B\times[\sigma_-,\sigma_+]$.
\end{enumerate}
\end{lemma}

\begin{proof}
For $x\in\X$ and $\theta\in\cT$, $|z|\le\bar z$. Continuity and
strict positivity of $f_0$ on $[-\bar z,\bar z]$ give (i), together
with Lemma~\ref{v:lem:pointwise}. For (ii), by
Lemma~\ref{v:lem:normalizer}(i),
\[
 s_b(\theta,x)=\kappa_b\bigl(\lz(z)-\log\sigma\bigr)-\frac{\sigma^{1-b}c_b-1}{b},
\]
and $(b,t)\mapsto\kappa_b(t)$ is jointly continuous with
$|\kappa_b(\log f_\theta)|\le\ms_\star|\log f_\theta|$; since $e^{(b-1)s\log f_\theta}\le\ms_\star$ for $s\in[0,1]$, the same bound in the integral for $\partial_b\kappa_b$ gives $|\partial_b\kappa_b(\log f_\theta)|\le\ms_\star\Lambda^2/2$; $c_b$ is continuous by
Lemma~\ref{v:lem:normalizer}(ii). For (iii), $\kappa_b'(t)=e^{(b-1)t}$,
so $\nabla_\theta\kappa_b(\log f_\theta)=f_\theta^{b-1}\nabla_\theta\log f_\theta$,
and $\nabla_\theta\{b^{-1}(\sigma^{1-b}c_b-1)\}=m_{b,\theta}$ by
\eqref{v:eq:m-explicit}. The bounds follow from (i),
$f_\theta^{b-1}\le\ms_\star$ and the definition of $C_m$. For (iv),
$\partial_b\kappa_b(t)=t^2\int_0^1se^{(b-1)ts}ds$ and
$\partial_bf_\theta^{b-1}=f_\theta^{b-1}\log f_\theta$; the normalizer
term is continuously differentiable in $b$ by
Lemma~\ref{v:lem:normalizer}(ii).
\end{proof}

\begin{lemma}[Target path]\label{v:lem:path}
Under \textup{(S1)--(S4)} and \textup{(H1)}:
\begin{enumerate}[label=(\roman*)]
\item $(b,\theta)\mapsto M_b(\theta)$ is continuous on $\B\times\cT$,
and $b\mapsto\theta_b^\star$ is continuous on $\B$;
\item $\Theta_\star=\{\theta_b^\star:b\in\B\}$ is a compact subset of
$\Theta$ and $\rho_\Theta:=\frac12\dist(\Theta_\star,\mathbb R^2\setminus\Theta)>0$;
\item $d_b(\theta)=M_b(\theta_b^\star)-M_b(\theta)$ is continuous on
$\B\times\cT$, and for every $\delta>0$ for which
$\overline A_\delta=\{(b,\theta)\in\B\times\cT:\norm{\theta-\theta_b^\star}\ge\delta\}$
is nonempty,
$\bar c_\delta:=\min_{\overline A_\delta}d_b(\theta)>0$;
\item $M_b$ is twice continuously differentiable on $\Theta$ with
$\nabla_\theta M_b=P_0\psi_b$ and
$\nabla^2_\theta M_b=P_0D_\theta\psi_b$, both continuous in
$(b,\theta)$.
\end{enumerate}
\end{lemma}

\begin{proof}
(i) Continuity of $M$ is Lemma~\ref{v:lem:compact}(ii) and bounded
convergence. Let $b_n\to b$ and let $\theta'$ be a limit point of
$\theta^\star_{b_n}$ in the compact set $\cT$. Along the subsequence,
$M_b(\theta')=\lim M_{b_n}(\theta^\star_{b_n})\ge\lim M_{b_n}(\theta^\star_b)=M_b(\theta^\star_b)$,
so $\theta'=\theta_b^\star$ by (H1). (ii) is immediate from (i) and
(H1). (iii) $\overline A_\delta$ is closed in $\B\times\cT$ by (i),
hence compact; $d$ is continuous and strictly positive on it by (H1).
(iv) Differentiate under $P_0$ using the constant bounds of
Lemma~\ref{v:lem:compact}(iii) and bounded convergence.
\end{proof}

The bounds are sufficient for asymptotic arguments and are not finite-sample accuracy guarantees. For minimum Gumbel, $-\log f_0(z)$ grows on the order of $e^z$ in its right tail; even on a bounded support the log-score envelope can be extremely large when the scale is small. This is compatible with the tail-driven discrepancies in Section~\ref{n:sec:numerical}.

\subsection{Verification}\label{v:sec:verification}

\begin{proposition}\label{v:prop:verification}
Assume \textup{(S1)--(S4)}, \textup{(H1)} and \textup{(H2)}. Then the
following assumptions hold for the model, with the
deterministic constants shown.
\begin{enumerate}[label=\textup{(\alph*)},leftmargin=1cm]
\item Assumption~\ref{ass:cons-lower-cover} (finite lower cover).
\item Assumption~\ref{ass:cons-prior} (finite fixed-ball prior cover), with envelope
$2\bar S$.
\item Assumption~\ref{ass:primitive-local} (local family regularity), with $\kappa_H=1$ and
constant envelopes.
\item Assumption~\ref{ass:prediction-map} (prediction map), with $E=L^1(\mu)$ and
$\eta(\delta)\le2\sigma_-^{-2}\ms_\star C_E\,\delta$.
\item Assumption~\ref{ass:deletion} (local deletion envelope), with envelope $G$.
\item Assumption~\ref{ass:relative-density} (local log-density derivatives and exterior
ratios), with the constants $L$, $V$ and $\log^+(\ms/f_-)$.
\item Assumption~\ref{ass:relative-evaluation} (Bregman evaluation and weighted prediction),
with $W\equiv\max\{1,(e\ms)^{b_+-1}\}$, $w\equiv\ms_\star$ and
$E=L^1(\mu)$.
\item Assumption~\ref{ass:evaluation-process} (primitive evaluation-process regularity), with
$\beta=\gamma=1$.
\item Assumption~\ref{ass:bootstrap-primitives} (primitive score conditions for multiplier
inference), with $\zeta=1$.
\end{enumerate}
In addition, the generalized posteriors and all deleted posteriors
have finite, strictly positive normalizers; the prior satisfies the
first-moment condition used for the EGAP and the bounded continuous
density condition used for the MGAP.
\end{proposition}

\begin{proof}
\emph{Side conditions.} By Lemma~\ref{v:lem:compact}(ii),
$e^{-n\bar S}\le\exp\{\sum_is_b(\theta,X_i)\}\le e^{n\bar S}$ on the
event $\{X_i\in\X\ \forall i\}$, which has probability one; the same
holds after one deletion. $\Theta$ is bounded, so
$\int\norm\theta\,\Pi(d\theta)<\infty$; $\pi$ is continuous and
bounded by \textup{(S3)}.

\smallskip\noindent\emph{(a).}
$C_{b,\theta}(x)=s_b(\theta_b^\star,x)-s_b(\theta,x)$ is continuous on
the compact set $\B\times\cT\times\X$ by Lemma~\ref{v:lem:compact}(ii)
and Lemma~\ref{v:lem:path}(i), hence uniformly continuous. Fix $\delta$
with $A_\delta\ne\emptyset$ and let $\bar c_\delta$ be as in
Lemma~\ref{v:lem:path}(iii). Choose $\rho>0$ such that
\[
 |C_{b,\theta}(x)-C_{b',\theta'}(x)|\le\bar c_\delta/2
 \quad\text{whenever }|b-b'|+\norm{\theta-\theta'}\le\rho,\ x\in\X.
\]
Cover $\overline A_\delta$ by finitely many $\rho$-balls with centres
$(b_j,\theta_j)\in\overline A_\delta$, $j\le J_\delta$, and put
$\ell_{\delta,j}(x)=C_{b_j,\theta_j}(x)-\bar c_\delta/2$ for
$x\in\X$. Each $\ell_{\delta,j}$ is bounded, and
$P_0\ell_{\delta,j}=d_{b_j}(\theta_j)-\bar c_\delta/2\ge\bar c_\delta/2>0$.
If $(b,\theta)\in\overline A_\delta$ (in particular if
$(b,\theta)\in A_\delta$) lies in the $j$th ball, then $C_{b,\theta}(x)\ge\ell_{\delta,j}(x)$ for every
$x\in\X$, a $P_0$-full set that does not depend on $(b,\theta)$.

\smallskip\noindent\emph{(b).}
Fix $\eta>0$. By uniform continuity of $d$ and $d_b(\theta_b^\star)=0$
there is $r\in(0,2\rho_\Theta]$ such that $d_b(\theta)\le\eta$
whenever $\norm{\theta-\theta_b^\star}\le r$. By uniform continuity
of the path there is $t>0$ with
$\norm{\theta_b^\star-\theta_{b'}^\star}\le r/2$ whenever
$|b-b'|\le t$. Partition $\B$ into finitely many compact intervals
$I_{\eta,j}$ of length at most $t$, fix $b_j\in I_{\eta,j}$, and let
$B_{\eta,j}$ be the open ball of radius $r/2$ about
$\theta_{b_j}^\star$. Then $B_{\eta,j}\subset\Theta$,
$\Pi(B_{\eta,j})>0$ by \textup{(S3)}, and for $b\in I_{\eta,j}$,
$\theta\in B_{\eta,j}$ we have $\norm{\theta-\theta_b^\star}\le r$,
hence $d_b(\theta)\le\eta$. Finally
$h_{\eta,j,b}(x)=\int_{B_{\eta,j}}C_{b,\theta}(x)\,\nu_{\eta,j}(d\theta)$
is defined for every $x\in\X$, is continuous in $b$ by bounded
convergence, and $|h_{\eta,j,b}(x)|\le2\bar S$.

\smallskip\noindent\emph{(c).}
Use $\rho_\Theta$ from Lemma~\ref{v:lem:path}(ii); the tube
$\Theta_\star^{\rho_\Theta}$ is contained in $\Theta\subset\cT$, and
all bounds below hold on the convex set $\cT$.

(i) $f_\theta(x)$ is twice continuously differentiable in $\theta$
for every $x$ by \textup{(F1)}. For the beta generators
$\phi_b''(v)=v^{b-2}$ and $\phi_b'''(v)=(b-2)v^{b-3}$ are jointly
continuous on $\B\times(0,\infty)$, and $f_\theta>0$.

(ii) In the notation of Section~\ref{sec:post}
$u_{b,\theta}=\phi_b''(f_\theta)\dot f_\theta=f_\theta^{b-1}\nabla_\theta\log f_\theta$,
which agrees with \eqref{v:eq:psi}, and
$f_\theta u_{b,\theta}=f_\theta^b\nabla_\theta\log f_\theta$,
$D_\theta(f_\theta u_{b,\theta})=f_\theta^b\{b\nabla_\theta\log f_\theta\nabla_\theta\log f_\theta^{\T}+\nabla_\theta^2\log f_\theta\}$.
All four functions are continuous in $(b,\theta)$ for every $x$. On
$\X$, $\norm{u_{b,\theta}}\le\ms_\star L$ and
$\norm{D_\theta u_{b,\theta}}_{\mathrm{op}}\le\ms_\star\{(b_+-1)L^2+V\}$
by Lemma~\ref{v:lem:compact}; these constants are $L^1(P_0)$ envelopes.
On $\mathbb R$, \eqref{v:eq:env-uses} gives the $L^1(\mu)$ envelopes
$\ms_\star(\frac12+\sigma_-^{-2})\bar E$ and
$4b_+\ms_\star\sigma_-^{-2}\bar E$ for $f_\theta u_{b,\theta}$ and
$D_\theta(f_\theta u_{b,\theta})$. The normalizer
$m_{b,\theta}=\int f_\theta u_{b,\theta}\,d\mu$ is given explicitly by
\eqref{v:eq:m-explicit}. Hence
$\Psi_b(\theta)=P_0u_{b,\theta}-m_{b,\theta}=P_0\psi_b(\theta,\cdot)$ is
continuously differentiable in $\theta$ and
$(b,\theta)\mapsto D_\theta \Psi_b(\theta)$ is continuous
(Lemma~\ref{v:lem:path}(iv)).

(iii) The anchor $u_{b_0,\theta_0}$ is bounded on $\X$. For
$b,c\in\B$ and $x\in\X$, the mean value theorem in $b$ and
$|\log f_\theta(x)|\le\Lambda$ give
\[
 \norm{u_{b,\theta}(x)-u_{c,\theta}(x)}
 \le\ms_\star\Lambda L\,|b-c| ,
\]
so the first display of Assumption~\ref{ass:primitive-local}(iii) holds with $\kappa_H=1$
and $L_b\equiv\ms_\star\Lambda L$. Since $\cT$ is convex and
$\norm{D_\theta u}_{\mathrm{op}}\le\ms_\star\{(b_+-1)L^2+V\}$ on
$\X\times\cT\times\B$, the $\theta$-Lipschitz bound holds with the
constant $L_\theta\equiv\ms_\star\{(b_+-1)L^2+V\}$. The two bounds on
$m_{b,\theta}$ hold with $C_b=C_\theta=C_m$
(Lemma~\ref{v:lem:normalizer}). All bounds hold for every $x\in\X$.

(iv) By Lemma~\ref{v:lem:path}(iv),
$-D_\theta \Psi_b(\theta_b^\star)=-\nabla^2_\theta M_b(\theta_b^\star)=J_b$,
which is symmetric, and positive definite by \textup{(H2)}.

\smallskip\noindent\emph{(d).}
Let $E=L^1(\mu)$ and $F(\theta)=f_\theta$. (i) If
$\theta_n\to\theta$ in $\Theta$ then $f_{\theta_n}\to f_\theta$
pointwise, hence in $L^1(\mu)$ by Scheff\'e's lemma; a continuous map
into a separable Banach space is Bochner measurable. (ii) Put
$\mathsf L_\theta h=h^{\T}\nabla_\theta f_\theta$. For
$\theta\in\Theta_\star$ and $\norm h\le\rho_\Theta$ the segment
$\{\theta+th\}$ lies in $\cT$, and Taylor's formula with integral
remainder gives, for every $y$,
\[
 \bigl|f_{\theta+h}(y)-f_\theta(y)-h^{\T}\nabla_\theta f_\theta(y)\bigr|
 \le\frac{\norm h^2}{2}\sup_{\vartheta\in\cT}\norm{\nabla_\theta^2f_\vartheta(y)}_{\mathrm{op}}
 \le\frac{2\ms_\star}{\sigma_-^2}\,\bar E(y)\,\norm h^2 ,
\]
because
$\nabla^2_\theta f=f\{\nabla_\theta^2\log f+\nabla_\theta\log f\nabla_\theta\log f^{\T}\}$
and \eqref{v:eq:env-uses} with $b=1$. Integrating,
$\eta(\delta)\le2\sigma_-^{-2}\ms_\star C_E\,\delta\to0$; boundedness
of $\mathsf L_\theta$ follows from \eqref{v:eq:env-uses}. (iii) By the
same bound on $\nabla_\theta^2f$,
$\norm{\mathsf L_\theta-\mathsf L_{\theta'}}_{\mathrm{op}}
\le\int\norm{\nabla_\theta f_\theta-\nabla_\theta f_{\theta'}}\,dy
\le4\sigma_-^{-2}\ms_\star C_E\norm{\theta-\theta'}$
for $\theta,\theta'\in\cT$; with Lemma~\ref{v:lem:path}(i) this gives
continuity of $b\mapsto\mathsf L_{\theta_b^\star}$ in operator norm.
(iv) Every density has unit $L^1$ norm.

\smallskip\noindent\emph{(e).}
$\sup_{b\in\B}\norm{\psi_b(\theta,x)}\le G$ on $\X\times\cT$ by
Lemma~\ref{v:lem:compact}(iii).

\smallskip\noindent\emph{(f).}
Take $D=\Theta_\star^{\rho_\Theta}$. The bounds on
$\nabla_\theta\log f_\theta$ and $\nabla_\theta^2\log f_\theta$ are
Lemma~\ref{v:lem:compact}(i), and segments between points of $D$ lie in
$\cT$, where the same bounds hold. Since
$m_\Pi(x)=\int f_\theta(x)\,\Pi(d\theta)\le\ms$ and
$f_z(x)\ge f_-$ for $x\in\X$, $z\in\cT$, the ratio condition holds
with the constant $\log^+(\ms/f_-)$. The fitted densities are
strictly positive everywhere.

\smallskip\noindent\emph{(g).}
For $a\in\B$, $z\in\cT$, $|t|\le1$ and $x\in\mathbb R$,
$f_z(x)e^t\phi_a''(f_z(x)e^t)=\{f_z(x)e^t\}^{a-1}\le\max\{1,(e\ms)^{b_+-1}\}=W$;
the three moment conditions hold because $W$, $L$, $V$ are constants.
Every admissible predictive density $p=\int f_\theta\,Q(d\theta)$,
$Q$ a probability measure on $\Theta$, satisfies $0\le p\le\ms$, so
$0\le q_t\le\ms$ on every segment $q_t=f_z+t(p-f_z)$ and
$q_t\phi_a''(q_t)=q_t^{a-1}\le\ms_\star=w$, with $w\ge1$. Hence
$L^1(w\,d\mu)=L^1(\mu)$, and the embedding constant equals $w$. For $a\in\B$,
$N_a(q_t)=a^{-1}\int q_t^a\,d\mu$ is finite and differentiable in $t$
with derivative $\int q_t^{a-1}(p-f_z)\,d\mu$, by dominated
convergence with dominating function $w|p-f_z|\in L^1(\mu)$. The
prediction-map clause is (d), and the deleted-posterior clause rests
on (a)--(e).

\smallskip\noindent\emph{(h).}
By (c) and Lemma~\ref{lem:target-curvature} with $\kappa_H=1$, there is
$C_\star<\infty$ with
$\norm{\theta_b^\star-\theta_c^\star}\le C_\star|b-c|$. Here
$g_u(x)=s_a(\theta_b^\star,x)$ for $u=(a,b)$. (i) $|g_u|\le\bar S$,
and by Lemma~\ref{v:lem:compact}(iii)--(iv), for $u=(a,b)$, $v=(c,d)$
and $x\in\X$,
\[
 |g_u(x)-g_v(x)|\le A|a-c|+GC_\star|b-d| .
\]
(ii) $\norm{\nabla_\theta s_a(\theta,x)}\le G$. (iii)
$\omega_\delta(x)\le C_\psi\delta$. (iv)
$\norm{\nabla_\theta s_a(\theta_b^\star,x)-\nabla_\theta s_c(\theta_d^\star,x)}
\le A'|a-c|+C_\psi C_\star|b-d|$. All bounds are constants, hence in
$L^2(P_0)$.

\smallskip\noindent\emph{(i).}
(i) is (h)(ii). (ii) holds with $\zeta=1$ and $A_k\equiv A$ by
Lemma~\ref{v:lem:compact}(iv); every score is bounded on $\X$. (iii)
Uniform consistency of the fits is Theorem~\ref{thm:con} under (a);
Assumption~\ref{ass:primitive-local}(ii) is (c); uniform nonsingularity of the curvature is
Lemma~\ref{lem:target-curvature} under (c).
\end{proof}

\begin{lemma}[Exact interior maximizers]\label{v:lem:interior}
Assume \textup{(S1)--(S4)} and \textup{(H1)}. For every $n$ and
$b\in\B$ there is a measurable maximizer $\widehat\theta_{n,b}$ of
$\theta\mapsto P_ns_b(\theta,\cdot)$ over $\cT$. Almost surely, for
all sufficiently large $n$, every such maximizer, and every maximizer
over $\cT$ of a criterion with one observation deleted, lies in
$\Theta$, simultaneously for all $b\in\B$ and all deletions. On that
event it is an exact maximizer over $\Theta$.
\end{lemma}

\begin{proof}
For fixed $b$ the criterion is continuous in $\theta\in\cT$ and
measurable in the observations, so a measurable maximizer exists by
the measurable maximum theorem. Fix $\delta\in(0,2\rho_\Theta)$ and
let $\ell_{\delta,j}$, $j\le J_\delta$, be the cover constructed in
the proof of Proposition~\ref{v:prop:verification}(a); it covers
$\overline A_\delta$, including parameters on the boundary of the
rectangle. By the strong law, almost surely
$\min_jP_n\ell_{\delta,j}\ge\bar c_\delta/4$ for all large $n$. Since
$|\ell_{\delta,j}|\le2\bar S+\bar c_\delta$ on $\X$, the same holds
with $\bar c_\delta/8$ for every average over $n-1$ of the
observations, for all large $n$. On this event the empirical regret
is at least $\bar c_\delta/8>0$ on $\overline A_\delta$ and is zero
at $\theta_b^\star$, for the full and all deleted samples. Hence
every maximizer over $\cT$ satisfies
$\norm{\widehat\theta-\theta_b^\star}<\delta<2\rho_\Theta$, and
therefore lies in $\Theta$ by Lemma~\ref{v:lem:path}(ii).
\end{proof}

\begin{corollary}\label{v:cor:consequences}
Assume \textup{(S1)--(S4)}, \textup{(H1)} and \textup{(H2)} for every
candidate model. Then the primitive assumptions named in the
statements of the following results are those established in
Proposition~\ref{v:prop:verification} and Lemma~\ref{v:lem:interior}:
Theorem~\ref{thm:con} (uniform consistency), Theorem~\ref{thm:posterior-TV} (uniform posterior
Gaussian approximation), Theorem~\ref{thm:fit-process} (empirical-fit process, which
asks for measurable interior exact maximizers), Theorems~\ref{thm:EGAP} and~\ref{thm:MGAP} (EGAP and MGAP), Theorem~\ref{thm:predict} (predictive-density process),
Lemma~\ref{loo:deleted} (deleted fits), Lemma~\ref{lem:joint-empirical} and Corollary~\ref{loo:joint} (joint
fluctuations), Lemma~\ref{lem:bootstrap-primitives} and Theorem~\ref{thm:multiplier} (multiplier validity, for
multipliers with a finite $2+\nu$ moment). Theorem~\ref{loo:theorem} applies by Lemma~\ref{loo:deleted}, which derives the local deleted-posterior bounds from these primitives in $L^1(\mu)$. The
utility-consistency route of Remark~\ref{rem:loo-utility-consistency} applies: the class
$\{s_a(\theta_b^\star,\cdot):(a,b)\in\Rcal\}$ is uniformly bounded
and Lipschitz in $(a,b)$ on $\X$, hence $P_0$-Glivenko--Cantelli.
\end{corollary}

\subsection{The four families}

\begin{proposition}\label{v:prop:families}
Conditions \textup{(F1)--(F2)} hold for the following base densities;
for the Student family the degrees of freedom $\nu>0$ are fixed.
In each case $f_0\lambda_0\le C\,\bar g$ for a finite constant $C$ and
a function $\bar g$ that is even, nonincreasing in $|t|$ and
integrable, so that $\bar e_0\le C\bar g$.
\begin{center}
\begin{tabular}{@{}llll@{}}
\toprule
Family & $\lz'(t)$ & $\lz''(t)$ & $\bar g(t)$\\
\midrule
Normal, $f_0=(2\pi)^{-1/2}e^{-t^2/2}$ & $-t$ & $-1$ & $e^{-t^2/4}$\\[2pt]
Logistic, $f_0=e^{-t}(1+e^{-t})^{-2}$ & $-\tanh(t/2)$ & $-\tfrac12\operatorname{sech}^2(t/2)$ & $e^{-|t|/2}$\\[2pt]
Student, $f_0=c_\nu(1+t^2/\nu)^{-(\nu+1)/2}$ & $-\dfrac{(\nu+1)t}{\nu+t^2}$ & $-\dfrac{(\nu+1)(\nu-t^2)}{(\nu+t^2)^2}$ & $(1+t^2)^{-(\nu+2)/4}$\\[8pt]
Minimum Gumbel, $f_0=\exp(t-e^t)$ & $1-e^t$ & $-e^t$ & $e^{-|t|/2}$\\
\bottomrule
\end{tabular}
\end{center}
\end{proposition}

\begin{proof}
Each $f_0$ is positive, smooth and bounded.

\emph{Normal.} $\lz^2\le C(1+t^4)$ and
$(1+t^2)\{\lz'^2+|\lz''|\}=(1+t^2)^2$, so
$f_0\lambda_0\le C(1+t^4)e^{-t^2/2}\le C'e^{-t^2/4}$.

\emph{Logistic.} $f_0(t)\le e^{-|t|}$, $|\lz(t)|\le|t|+2\log2$,
$|\lz'|\le1$, $|\lz''|\le\frac12$. Hence
$\lambda_0\le C(1+t^2)$ and $f_0\lambda_0\le C'e^{-|t|/2}$.

\emph{Student.} $|\lz(t)|\le C\{1+\log(1+t^2)\}$,
$(1+t^2)\lz'(t)^2\le(\nu+1)^2t^2(1+t^2)/(\nu+t^2)^2\le C$ and
$(1+t^2)|\lz''(t)|\le C$. Hence
$\lambda_0\le C\{1+\log^2(1+t^2)\}\le C'(1+t^2)^{\nu/4}$ and
$f_0\lambda_0\le C''(1+t^2)^{-(\nu+2)/4}$, which is integrable because
$(\nu+2)/2>1$.

\emph{Minimum Gumbel.} $\lz=t-e^t$, so
$\lz^2\le2t^2+2e^{2t}$,
$(1+t^2)\lz'^2\le2(1+t^2)(1+e^{2t})$ and
$(1+t^2)|\lz''|\le(1+t^2)(1+e^{2t})$; thus
$\lambda_0\le5(1+t^2)(1+e^{2t})$. For $t\le0$,
$f_0\lambda_0\le10(1+t^2)e^{t}\le Ce^{-|t|/2}$. For $t\ge0$,
$f_0\lambda_0\le10(1+t^2)e^{3t-e^t}\le Ce^{-t/2}$, because
$\sup_{t\ge0}(1+t^2)e^{7t/2-e^t}<\infty$.
\end{proof}

\subsection{Scale families on the half line under a moment condition}
\label{v:sec:halfline}

This section removes \textup{(S1)} for one-parameter scale families
on $[0,\infty)$. The intended application is $Y=\log(X/x_0)$, where
$X\ge x_0$ is a loss recorded above a threshold $x_0$. The
exponential model for $Y$ is the Pareto model for $X$.

\paragraph{Setting}

The observation space is $[0,\infty)$ and $\mu$ is Lebesgue measure
on it. Fix an exponent $p\ge1$.

\begin{enumerate}[label=\textbf{(T\arabic*)},leftmargin=1.4cm]
\item \emph{Moment condition.} $P_0$ is a probability measure on
$[0,\infty)$ with $P_0Y^{4p}<\infty$. No density is assumed.

\item \emph{Base density.} $f_\sigma(y)=\sigma^{-1}f_0(y/\sigma)$,
$y\ge0$, where $f_0:[0,\infty)\to(0,\infty)$ is a bounded,
twice continuously differentiable probability density (one-sided
derivatives at $0$), $M_0=\sup f_0$, $\lz=\log f_0$, and:
\begin{enumerate}[label=(G\arabic*)]
\item there is $C_0<\infty$ with
$|\lz(t)|+|t\lz'(t)|+t^2|\lz''(t)|\le C_0(1+t)^p$ for all $t\ge0$;
\item with
$\lambda_0(t)=1+\lz(t)^2+t^2\lz'(t)^2+t^2|\lz''(t)|$ and
$\bar e_0(r)=\sup_{t\ge r}f_0(t)\lambda_0(t)$, we have
$\bar e_0(0)<\infty$ and $\int_0^\infty\bar e_0(r)\,dr<\infty$.
\end{enumerate}

\item \emph{Parameter set and prior.} $\Theta=(\sigma_-,\sigma_+)$
with $0<\sigma_-<\sigma_+<\infty$, $\cT=[\sigma_-,\sigma_+]$, and
$\Pi$ has a continuous, bounded, strictly positive Lebesgue density
on $\Theta$.

\item \emph{Indices and score.} As in \textup{(S4)}, with the score
\eqref{v:eq:score}.
\end{enumerate}

Hypotheses \textup{(H1)--(H3)} are as in Section~\ref{v:sec:setting},
with $\cT=[\sigma_-,\sigma_+]$. Keep $\ms=M_0/\sigma_-$,
$\ms_\star=\max\{1,\ms^{b_+-1}\}$ and
$c_\sigma=\max\{|\log\sigma_-|,|\log\sigma_+|\}$, and put
\[
 C_\star=\Bigl(c_\sigma+\frac{1}{\sigma_-}+\frac{1}{\sigma_-^2}
 +3C_0\max\{1,\sigma_-^{-2}\}\Bigr)\max\{1,\sigma_-^{-p}\},
 \qquad e_p(y)=C_\star(1+y)^p .
\]

\paragraph{Formulas and envelopes}

With $z=y/\sigma$ and $\partial_\sigma z=-z/\sigma$,
\begin{equation}\label{v:eq:derivs-half}
 \partial_\sigma\log f_\sigma(y)=-\frac{1+z\lz'(z)}{\sigma},
 \qquad
 \partial^2_{\sigma\sigma}\log f_\sigma(y)
 =\frac{1+2z\lz'(z)+z^2\lz''(z)}{\sigma^2}.
\end{equation}

\begin{lemma}\label{v:lem:half}
Assume \textup{(T2)--(T4)}. For all $y\ge0$, $\sigma\in\cT$, $b\in\B$:
\begin{enumerate}[label=(\roman*)]
\item $f_\sigma(y)\le\ms$, and
$\max\{|\log f_\sigma(y)|,\,|\partial_\sigma\log f_\sigma(y)|,\,
|\partial^2_{\sigma\sigma}\log f_\sigma(y)|\}\le e_p(y)$;
\item $(\partial_\sigma\log f_\sigma)^2\le2\sigma_-^{-2}\lambda_0(z)$,
$|\partial^2_{\sigma\sigma}\log f_\sigma|\le2\sigma_-^{-2}\lambda_0(z)$,
and
$\sup_{\sigma\in\cT}f_\sigma(y)\lambda_0(y/\sigma)\le\bar E(y)
:=\sigma_-^{-1}\bar e_0(y/\sigma_+)$, with
$\int_0^\infty\bar E\,dy=(\sigma_+/\sigma_-)\int_0^\infty\bar e_0<\infty$;
\item $\int_0^\infty f_\sigma^b\,dy=\sigma^{1-b}c_b$ with
$c_b=\int_0^\infty f_0^b\,dt$ continuously differentiable on $\B$,
and
\[
 m_{b,\sigma}:=\int_0^\infty f_\sigma^b\,\partial_\sigma\log f_\sigma\,dy
 =-\frac{b-1}{b}\,c_b\,\sigma^{-b};
\]
\item with $\psi_b=\partial_\sigma s_b
=f_\sigma^{b-1}\partial_\sigma\log f_\sigma-m_{b,\sigma}$, and with
$\bar N$, $C_m$, $C_N$ the constants bounding the normalizer term,
$m_{b,\sigma}$ and their first partial derivatives on $\B\times\cT$,
\begin{align*}
 |s_b(\sigma,y)|&\le\bar S(y):=\ms_\star e_p(y)+\bar N,\\
 |\psi_b(\sigma,y)|&\le G(y):=\ms_\star e_p(y)+C_m,\\
 |\partial_\sigma\psi_b(\sigma,y)|&\le C_\psi(y):=\ms_\star\{(b_+-1)e_p(y)^2+e_p(y)\}+C_m,\\
 |\partial_bs_b(\sigma,y)|&\le A(y):=\tfrac12\ms_\star e_p(y)^2+C_N,\\
 |\partial_b\psi_b(\sigma,y)|&\le A'(y):=\ms_\star e_p(y)^2+C_m .
\end{align*}
\end{enumerate}
In particular $\bar S,G\le C(1+y)^p$ and
$C_\psi,A,A'\le C(1+y)^{2p}$ for a deterministic constant $C$; under
\textup{(T1)} the first two are in $L^4(P_0)$ and the last three in
$L^2(P_0)$.
\end{lemma}

\begin{proof}
(i) Since $z\le y/\sigma_-$, $(1+z)^p\le\max\{1,\sigma_-^{-p}\}(1+y)^p$.
By \textup{(G1)},
$|\log f_\sigma|\le c_\sigma+C_0(1+z)^p$,
$|\partial_\sigma\log f_\sigma|\le\sigma_-^{-1}\{1+C_0(1+z)^p\}$ and
$|\partial^2_{\sigma\sigma}\log f_\sigma|\le\sigma_-^{-2}\{1+2C_0(1+z)^p\}$
by \eqref{v:eq:derivs-half}; each is at most $e_p(y)$.
(ii) $(1+z\lz')^2\le2(1+z^2\lz'^2)\le2\lambda_0$ and
$1+2|z\lz'|+z^2|\lz''|\le2+z^2\lz'^2+z^2|\lz''|\le2\lambda_0$. Since
$z\ge y/\sigma_+$ and $\bar e_0$ is nonincreasing,
$f_\sigma\lambda_0(z)=\sigma^{-1}f_0(z)\lambda_0(z)\le\sigma_-^{-1}\bar e_0(y/\sigma_+)$.
(iii) The substitution $t=y/\sigma$ gives the first identity, and
$c_b$ is continuously differentiable as in
Lemma~\ref{v:lem:normalizer}(ii). By \eqref{v:eq:derivs-half},
\[
 m_{b,\sigma}=-\sigma^{-b}\Bigl\{c_b+\frac1b\int_0^\infty t\,(f_0^b)'(t)\,dt\Bigr\},
\]
where $t(f_0^b)'=bf_0^b\,t\lz'$ is integrable because
$|t\lz'|\le\lambda_0$. The boundary term $tf_0(t)^b$ vanishes at $0$
and, as in Lemma~\ref{v:lem:normalizer}(iii), at infinity, so
$\int_0^\infty t(f_0^b)'\,dt=-c_b$.
(iv) For $t\le0$, $\kappa_b(t)\in[t,0]$; for
$0<t\le\log\ms$, $0<\kappa_b(t)\le te^{(b_+-1)t}\le\ms_\star t$.
Hence $|\kappa_b(\log f_\sigma)|\le\ms_\star|\log f_\sigma|$, which
gives $\bar S$. The same case distinction gives
$|\partial_b\kappa_b(t)|=t^2\int_0^1se^{(b-1)ts}ds\le\frac12\ms_\star t^2$,
whence $A$. The remaining bounds follow from $f_\sigma^{b-1}\le\ms_\star$,
(i), and the formulas of Lemma~\ref{v:lem:compact}(iii)--(iv), which
hold verbatim.
\end{proof}

\paragraph{Verification}

\begin{proposition}\label{v:prop:half}
Assume \textup{(T1)--(T4)}, \textup{(H1)} and \textup{(H2)}. Then
parts \textup{(a)--(i)} of Proposition~\ref{v:prop:verification}, its
side conditions, Lemma~\ref{v:lem:path}, Lemma~\ref{v:lem:interior} and
Corollary~\ref{v:cor:consequences} hold for the model, with $\kappa_H=\beta=\gamma=\zeta=1$,
$E=L^1(\mu)$, constant $W$ and $w$, and the following
envelopes in place of the constants of Section~\ref{v:sec:setting}:
\begin{center}
\begin{tabular}{@{}lll@{}}
\toprule
Assumption & Envelope & Moment of $Y$\\
\midrule
\ref{ass:cons-lower-cover}, \ref{ass:cons-prior} & $2\bar S$ in $L^1(P_0)$ & $p$\\
\ref{ass:primitive-local}(ii) & $G$, $C_\psi$ in $L^1(P_0)$ & $2p$\\
\ref{ass:primitive-local}(iii) & $L_b=\ms_\star e_p^2$, $L_\theta=C_\psi$, in $L^2(P_0)$ & $4p$\\
\ref{ass:deletion} & $G$ in $L^2(P_0)$ & $2p$\\
\ref{ass:relative-density} & $L=V=e_p$, ratio envelope $\log^+\ms+e_p$ & $2p$\\
\ref{ass:relative-evaluation} & $P_0[\{W(L^2+V)\}^{2/3}]<\infty$ & $4p/3$\\
\ref{ass:evaluation-process}, \ref{ass:bootstrap-primitives} & $A_0=\bar S$, $W_k=G$; $A_1,A_2,A_k\le C(1+y)^{2p}$ & $4p$\\
\bottomrule
\end{tabular}
\end{center}
\end{proposition}

\begin{proof}
Only the steps that used \textup{(S1)} change.

\emph{Continuity of the criterion and the path.} For each $y$,
$(b,\sigma)\mapsto s_b(\sigma,y)$ is continuous on $\B\times\cT$ and
dominated by $\bar S\in L^1(P_0)$. Dominated convergence gives
continuity of $M_b(\sigma)$ and of $d_b(\sigma)$; the proofs of
Lemma~\ref{v:lem:path}(i)--(iii) are unchanged. For
Lemma~\ref{v:lem:path}(iv), the first two $\sigma$-derivatives of $s_b$
are dominated by $G$ and $C_\psi$, both in $L^1(P_0)$.

\emph{(a).} Fix $\delta$ with $\overline A_\delta\ne\emptyset$ and
$(b_0,\sigma_0)\in\overline A_\delta$. For $\rho>0$ let
\[
 \ell_\rho(y)=\inf\bigl\{C_{b,\sigma}(y):(b,\sigma)\in\B\times\cT,\
 |b-b_0|+|\sigma-\sigma_0|<\rho\bigr\}.
\]
By continuity in $(b,\sigma)$ the infimum may be taken over a
countable dense set, so $\ell_\rho$ is measurable;
$|\ell_\rho|\le2\bar S$; and $\ell_\rho(y)\uparrow C_{b_0,\sigma_0}(y)$
as $\rho\downarrow0$ for every $y$. By dominated convergence
$P_0\ell_\rho\to d_{b_0}(\sigma_0)\ge\bar c_\delta$, so there is
$\rho(b_0,\sigma_0)>0$ with
$P_0\ell_{\rho(b_0,\sigma_0)}\ge\bar c_\delta/2$. The open balls of
these radii cover the compact set $\overline A_\delta$; a finite
subcover gives the functions $\ell_{\delta,j}$, with
$C_{b,\sigma}(y)\ge\ell_{\delta,j}(y)$ for every $y\ge0$ on the $j$th
ball.

\emph{(b).} Unchanged, except that continuity of $h_{\eta,j,b}(y)$ in
$b$ uses the bound $|C_{b,\sigma}(y)|\le2\bar S(y)$, which is free of
$(b,\sigma)$, and the envelope is $2\bar S$.

\emph{(c).} Parts (i) and (iv) are unchanged. In (ii), the
$L^1(P_0)$ envelopes of $u$ and $D_\theta u$ are $\ms_\star e_p$ and
$\ms_\star\{(b_+-1)e_p^2+e_p\}$; the $L^1(\mu)$ envelopes come from
Lemma~\ref{v:lem:half}(ii) exactly as in \eqref{v:eq:env-uses}. In (iii),
for every $y\ge0$,
\[
 |u_{b,\sigma}(y)-u_{c,\sigma}(y)|\le\ms_\star e_p(y)^2\,|b-c|,
 \qquad
 |u_{b,\sigma}(y)-u_{b,\vartheta}(y)|\le C_\psi(y)\,|\sigma-\vartheta|,
\]
by the mean value theorem in $b$ and in $\sigma$ on the interval
$\cT$; both envelopes are in $L^2(P_0)$ by \textup{(T1)}, and the
anchor $u_{b_0,\theta_0}$ is in $L^2(P_0)$.

\emph{(d), (g).} These do not involve $P_0$ except through the
moments of the constant $W$ and of $L=V=e_p$, which are finite.

\emph{(e), (f).} $G\in L^2(P_0)$. For the ratio condition,
$m_\Pi(y)\le\ms$ and $-\log f_z(y)\le e_p(y)$, so
\[\log^+\sup_z\{m_\Pi(y)/f_z(y)\}\le\log^+\ms+e_p(y)\in L^1(P_0).\]

\emph{(h), (i).} With $C_\star^{\mathrm{path}}$ the Lipschitz
constant of the target path from Lemma~\ref{lem:target-curvature},
\begin{align*}
 |g_u(y)-g_v(y)|&\le A(y)|a-c|+G(y)C_\star^{\mathrm{path}}|b-d|,\\
 |\partial_\sigma s_a(\sigma_b^\star,y)-\partial_\sigma s_c(\sigma_d^\star,y)|
 &\le A'(y)|a-c|+C_\psi(y)C_\star^{\mathrm{path}}|b-d|,
\end{align*}
and $\omega_\delta(y)\le C_\psi(y)\delta$, so
$P_0\omega_\delta\to0$. All envelopes are in $L^2(P_0)$.

\emph{Side conditions and interior maximizers.} For every sample,
\[
 \exp\Bigl\{-\sum_i\bar S(Y_i)\Bigr\}\le\exp\Bigl\{\sum_is_b(\sigma,Y_i)\Bigr\}
 \le\exp\Bigl\{\sum_i\bar S(Y_i)\Bigr\},
\]
so all normalizers are finite and strictly positive. In the proof of Lemma~\ref{v:lem:interior} the
functions $\ell_{\delta,j}$ are now integrable, not bounded; the
strong law still gives $\min_jP_n\ell_{\delta,j}\ge\bar c_\delta/4$
eventually, and $\max_{i\le n}|\ell_{\delta,j}(Y_i)|/n\to0$ almost
surely because $\ell_{\delta,j}\in L^1(P_0)$, which controls every
average with one observation deleted.

\emph{Corollary.} The class
$\{s_a(\sigma_b^\star,\cdot):(a,b)\in\Rcal\}$ is Lipschitz in $(a,b)$
with an integrable Lipschitz envelope and has the integrable envelope
$\bar S$, hence is $P_0$-Glivenko--Cantelli.
\end{proof}

\begin{proposition}\label{v:prop:half-families}
Conditions \textup{(G1)--(G2)} hold for:
\begin{enumerate}[label=(\roman*)]
\item the exponential density $f_0(t)=e^{-t}$, with $p=1$;
\item the half-logistic density $f_0(t)=2e^{-t}(1+e^{-t})^{-2}$, with
$p=1$;
\item the half-normal density $f_0(t)=\sqrt{2/\pi}\,e^{-t^2/2}$, with
$p=2$.
\end{enumerate}
Thus \textup{(T1)} reads $P_0Y^4<\infty$ for (i) and (ii), and
$P_0Y^8<\infty$ for (iii).
\end{proposition}

\begin{proof}
(i) $\lz=-t$, $t\lz'=-t$, $\lz''=0$, so
$|\lz|+|t\lz'|+t^2|\lz''|=2t$ and $f_0\lambda_0=(1+2t^2)e^{-t}\le Ce^{-t/2}$.
(ii) $|\lz(t)|\le t+3\log2$, $\lz'(t)=-\tanh(t/2)$, and
$t^2|\lz''(t)|=\frac12t^2\operatorname{sech}^2(t/2)\le2t^2e^{-t}\le2$;
$f_0\le2e^{-t}$ and $\lambda_0\le C(1+t^2)$, so
$f_0\lambda_0\le Ce^{-t/2}$.
(iii) $|\lz(t)|\le\frac12t^2+1$, $t\lz'=-t^2$, $t^2\lz''=-t^2$, so
\textup{(G1)} holds with $p=2$; $\lambda_0\le C(1+t^4)$ and
$f_0\lambda_0\le Ce^{-t^2/4}$. In each case the majorant is
nonincreasing and integrable on $[0,\infty)$.
\end{proof}

\begin{remark}[The moment condition on the loss scale]
If $Y=\log(X/x_0)$ and $E X^\tau<\infty$ for some $\tau>0$, then
$Ee^{\tau Y}<\infty$ and \textup{(T1)} holds for every $p$. Thus any
loss distribution with a power tail, however heavy, is covered: the
heavy tail of $X$ is an exponential-type tail of $Y$.
\end{remark}

\begin{remark}[No extension of the main results is needed]
\label{v:rem:noextension}
The envelope assumptions in the main asymptotic results do not require bounded observations. Heavy tails
therefore enter only through \textup{(T1)}, and the theorems apply as
stated. What the theory cannot accommodate is an influence function
outside $L^2(P_0)$. That occurs, for example, for a candidate on the
raw loss scale whose log density decreases linearly in $x$ when $X$
has infinite variance: the logarithmic score is then not square
integrable, the Gaussian limit theory does not apply, and such
candidates must be excluded, not accommodated. The finite-sample bounds in Section~\ref{app:finite-selection} require their own envelope or tail assumptions.
\end{remark}

\begin{remark}[Choice of scale]
Let $f_Y$ be a candidate density for $Y$ and
$f_X(x)=f_Y(\log(x/x_0))/x$ the induced density for $X$. Then
$\log f_X(x)=\log f_Y(y)-\log x$, and the second term is the same for
every candidate. At the logarithmic score, comparisons between
candidates are therefore identical on the two scales. For $b>1$ they
are not: the score on the loss scale weights an observation by
$f_X(x)^{b-1}=\{f_Y(y)/x\}^{b-1}$. The scale on which the score is
applied is part of the specification, like the unit of measurement,
and this section fixes the logarithmic scale.
\end{remark}

\begin{remark}[Polynomial envelopes on the whole line]
The same argument, with $e_p$ a polynomial in $|x|$, extends
Section~\ref{v:sec:verification} to unbounded observations for the normal ($p=2$), logistic
and Student families under the corresponding moment conditions. This observation is not used in the bounded-support verification. It does not
extend to the minimum Gumbel family without exponential moments.
\end{remark}

\subsection{Scope and remaining conditions}

\begin{remark}[What is assumed, not verified]\label{v:rem:notverified}
\textup{(H1)} and \textup{(H2)} are properties of $P_0$ and the
model jointly and are not implied by \textup{(S1)--(S4)}: for a
multimodal $P_0$ the maximizer of $M_b$ can fail to be unique or can
change branch as $b$ varies. Uniqueness is required on the
\emph{closed} rectangle, so it depends on the rectangle chosen.
\textup{(H3)} consists of the two benchmark conditions of
Section~\ref{sec:simultaneous},
\begin{align}
 \inf_{a\in\mathcal A}\max_k\sup_{b\in\mathcal B_a}\sigma_k(a,b)&>0,\label{v:eq:floorU}\\
 \inf_{a\in\mathcal A}\max_{k<\ell}\sup_{b\in\mathcal B_a}\sigma_{k\ell}(a,b)&>0,\label{v:eq:floorD}
\end{align}
needed for Theorem~\ref{thm:studentized-bands} and Corollary~\ref{cor:model-confidence}. The transversality and
positive-variance conditions of Proposition~\ref{prop:ranking-switch} at a ranking switch
are likewise properties of $P_0$. The deleted-posterior bounds follow from Lemma~\ref{loo:deleted} under the verified global, local and predictive hypotheses.
\end{remark}

\begin{remark}[Atoms and rounding]
No density of $P_0$ is used above, so rounded observations are
covered. The integral representation of $J_b$ displayed after
Assumption~\ref{ass:primitive-local} presupposes a density $g$; here
$J_b$ is defined by
Assumption~\ref{ass:primitive-local}(iv), that is, as $-\nabla^2_\theta M_b(\theta_b^\star)$.
\end{remark}
\begin{remark}[Open parameter set]
$\Theta$ is open, as Assumption~\ref{ass:primitive-local} requires, and an exact maximizer
of $P_ns_b$ over $\Theta$ need not exist for every sample.
Lemma~\ref{v:lem:interior} shows that maximizers over the closed
rectangle are eventually interior, which is what Theorem~\ref{thm:fit-process} uses.
The MGAP is taken in the coordinates $(\mu,\sigma)$.
\end{remark}

\begin{remark}[Unbounded observations]
\textup{(S1)} is used in Section~\ref{v:sec:verification} to make every $P_0$-envelope a
constant. Section~\ref{v:sec:halfline} shows how it is replaced by a
moment condition when the log-density derivatives grow polynomially.
\end{remark}

\subsection{An alternative influence obtained from the predictive mixture}
\label{v:sec:pp-influence}

The fitted influence of Section~\ref{sec:simultaneous} can also be obtained
by differentiating the full-data posterior predictive utility with
respect to observation weights. We verify the equivalence in the
location--scale setting of Section~\ref{v:sec:setting}, which includes
the four families used in the numerical study.

Suppress $k$, put $z_b=\widehat\theta_{n,b}$, $Q_b=\Pi_{n,b}$ and
$p_b=\int f_\theta\,Q_b(d\theta)$. For the centered beta score define
the linear functional
\[
 {\cal D}_{n,a,p}(v)=P_n\{p^{a-2}v\}-\int p^{a-1}v\,d\mu,
 \qquad a\in\B .
\]
This is the derivative of $p\mapsto P_nS_a^c(p,\cdot)$ in the
direction $v$. Reweighting the observations in the updating
posterior gives the influence, up to an $x$-independent term,
\begin{equation}\label{v:eq:pp-influence}
 h^{P}_{n,u}(x)=S_a^c(p_b,x)+
 n\operatorname{Cov}_{Q_b}
 \{{\cal D}_{n,a,p_b}(f_\theta),\,s_b(\theta,x)\}.
\end{equation}
Indeed, for $P_{n,t}=(1-t)P_n+t\delta_x$, differentiation at $t=0$
of the posterior based on $nP_{n,t}s_b$ gives
$n\operatorname{Cov}_{Q_b}(f_\theta,s_b(\theta,x)-P_ns_b(\theta))$.
Differentiating $P_{n,t}S_a^c(p_{b,t},\cdot)$ and centering as a
function of $x$ gives \eqref{v:eq:pp-influence} centered under $P_n$.
The differentiations are justified by the bounded updating scores,
the lower bound $f_-$ on $\X$, and the normalizer derivative bound
of Proposition~\ref{v:prop:verification}.

\begin{proposition}[Equivalence of the two influence estimates]
\label{v:prop:pp-equivalence}
Under the hypotheses of Proposition~\ref{v:prop:verification}, write
\[
 \widehat h_u(x)=s_a(z_b,x)+
 \widehat r_u^{\mathsf T}\widehat J_b^{-1}\psi_b(z_b,x),
 \qquad \widehat r_u=P_n\psi_a(z_b),
 \quad \widehat J_b=-P_nD_\theta\psi_b(z_b).
\]
For a function $l$, let $l^c=l-P_nl$. Then
\begin{equation}\label{v:eq:pp-uniform}
 \sup_{u\in\Rcal}\sup_{x\in\X}
 \big|(h^P_{n,u})^c(x)-\widehat h_u^c(x)\big|\toP0.
\end{equation}
The conditional multiplier processes constructed using the two
centered influences differ by $o(1)$ in the supremum norm,
in conditional probability in $\Pz$-probability. Their estimated
individual and paired variances agree uniformly to $o_{\Pz}(1)$.
Consequently the simultaneous inference results of
Section~\ref{sec:simultaneous} apply to \eqref{v:eq:pp-influence}
under the same respective variance benchmark conditions.
\end{proposition}

\begin{proof}
Put $T_b=\sqrt n(\theta-z_b)$ and use the density norm
$\|v\|_E=\|v\|_1+\sup_{x\in\X}|v(x)|$ on $L^1(\mu)$ functions with
continuous representatives on $\X$.
By \eqref{v:eq:env-uses} and compactness on $\X$, the first two
parameter derivatives of $F(\theta)=f_\theta$ are uniformly bounded
in this norm on $\cT$. The first two derivatives of $s_b(\theta,x)$
are uniformly bounded on $\B\times\cT\times\X$.
For any fixed $j\le4$, the Gaussian envelope
\eqref{eq:Gaussian-envelope} gives uniform local integrability of
$\|T_b\|^j$ by the argument of Lemma~\ref{lem:local-first-moment}.
On the exterior of a fixed target tube,
\[
 \sup_b\int_{\mathrm{ext}}\|T_b\|^j\,dQ_b
 \le C n^{j/2}e^{-cn}
\]
with probability tending to one, since the prior is supported
on $\cT$. Consequently Theorem~\ref{thm:posterior-TV} yields
\[
 \sup_b\|\operatorname{Cov}_{Q_b}(T_b)-J_b^{-1}\|\toP0,
 \qquad \sup_b Q_b\|T_b\|^4=O_{\Pz}(1).
\]
Here and below we work on the event that the fitted points are interior.
In the norm of $E$ and uniformly in $x\in\X$, respectively,
\begin{align*}
 \sqrt n(F(\theta)-F(z_b))&=DF(z_b)T_b+R_{n,b}(\theta),\\
 \sqrt n(s_b(\theta,x)-s_b(z_b,x))
   &=\psi_b(z_b,x)^{\mathsf T}T_b+r_{n,b}(\theta,x),
\end{align*}
where the squared $Q_b$-norms of both remainders are bounded by
$Cn^{-1}Q_b\|T_b\|^4=o_{\Pz}(1)$ uniformly in their indices.
This also gives $\sup_b\|p_b-f_{z_b}\|_E=O_{\Pz}(n^{-1/2})$.

Since $f_-\le p_b(x),f_{z_b}(x)\le\ms$ on $\X$ and
$p_b(y),f_{z_b}(y)\le\ms$ on $\mathbb R$,
$\|{\cal D}_{n,a,p_b}\|_{E^\ast}\le C$ uniformly.
Write $A_{n,u}={\cal D}_{n,a,p_b}(DF(z_b))$, a row vector.
Cauchy--Schwarz and the preceding expansions give
\begin{align}
 &n\operatorname{Cov}_{Q_b}
 \{{\cal D}_{n,a,p_b}(F(\theta)),s_b(\theta,x)\}\notag\\
 &\qquad=A_{n,u}\operatorname{Cov}_{Q_b}(T_b)
 \psi_b(z_b,x)+o_{\Pz}(1),\label{v:eq:pp-cov}
\end{align}
uniformly in $u,x$.

We next show $\sup_u\|A_{n,u}-\widehat r_u^{\mathsf T}\|\toP0$.
The difference of the observation terms is bounded by
$C\sup_b\|p_b-f_{z_b}\|_{C(\X)}$, using the common lower bound.
For the normalization terms, fix $L<\infty$.
On $[-L,L]$ the family densities have a positive common lower
bound, and posterior concentration and uniform continuity give
$\sup_{b,|y|\le L}|p_b(y)-f_{z_b}(y)|\toP0$.
Thus the integrals of
$(p_b^{a-1}-f_{z_b}^{a-1})DF(z_b)$ on $[-L,L]$ tend to zero uniformly.
On its complement their norms are bounded by
$2\ms_\star\int_{|y|>L}\sup_{\theta\in\cT}\|DF(\theta)(y)\|\,dy$,
which tends to zero by \eqref{v:eq:env-uses}.
This proves the assertion, including at $a=1$, since
$\mathcal D_{n,a,f_{z_b}}(DF(z_b))=\widehat r_u^{\mathsf T}$.
By Lemma~\ref{lem:bootstrap-primitives},
$\sup_b\|\widehat J_b^{-1}-J_b^{-1}\|\toP0$.
Also the observation and normalization derivative bounds imply
\[
 \sup_{u,x\in\X}|S_a^c(p_b,x)-s_a(z_b,x)|
 \le C\sup_b\|p_b-f_{z_b}\|_E\toP0.
\]
Together with \eqref{v:eq:pp-cov} this gives
\eqref{v:eq:pp-uniform}; centering multiplies the uniform error
by at most two.

For the multiplier assertion, we also verify equicontinuity.
The fitted influences and the first term of \eqref{v:eq:pp-influence}
are uniformly bounded and Lipschitz in $x\in\X$ on events of
probability tending to one. The derivative in $x$ of the covariance
term is obtained by replacing $s_b(\theta,x)$ by
$\partial_xs_b(\theta,x)$. This latter function is uniformly
Lipschitz in $\theta$ on $\cT$, since $f_0$ is positive and twice
continuously differentiable on the relevant compact interval.
Cauchy--Schwarz and the bounded $E$-derivative of $F$ give
\[
 \sup_{u,x\in\X}
 n\left|\operatorname{Cov}_{Q_b}
 \{{\cal D}_{n,a,p_b}(F(\theta)),\partial_xs_b(\theta,x)\}\right|
 \le C\sup_b Q_b\|T_b\|^2 .
\]
The right side is bounded by a fixed constant with probability
tending to one, by uniform convergence of the second moments
proved above using the same weighted Gaussian integral.
Thus the centered influences belong, on such events, to one
fixed bounded Lipschitz class on the compact interval $\X$.
A mesh and quantization of function values give
$\log N_{[]}(\epsilon,L^2(P_0))\le C\epsilon^{-1}\log(1/\epsilon)$
for this class, so its bracketing entropy integral is finite.
Conditional multiplier asymptotic equicontinuity for this
$P_0$-Donsker class \cite{vw} and \eqref{v:eq:pp-uniform} establish
the multiplier assertion. Uniform boundedness and
\eqref{v:eq:pp-uniform} give variance equivalence by the
difference-of-squares identity. Finite unions over models and
the studentization argument of Section~\ref{sec:simultaneous}
complete the proof.
\end{proof}

The compact prior and bounded observation assumptions here are
those of the numerical family verification. They are unnecessary
for the general fitted-influence theorem. For unbounded parameter
or observation spaces, the same covariance expansion requires
appropriate weighted posterior moment and evaluation-envelope
control; the proposition makes no such additional claim.

\section{Numerical details and additional simulations}
\label{n:sec:numerical}

This section gives details about the data, computations and numerical checks behind the analysis in Section~\ref{m:sec:natality} and the population targets and protocol for the coverage study in Section~\ref{m:sec:coverage}.

\subsection{Data, search regions and fitted paths}
\label{n:sec:data}

The data are from the 2024 CDC/NCHS Natality Public-Use File \cite{cdc2024}.
Records are restricted to singleton births and we exclude observations with unknown birthweight, gestational age, pre-pregnancy body mass index, or live birth order, and require recorded yes/no responses for smoking, pre-pregnancy and gestational diabetes, and pre-pregnancy and gestational hypertension.
This leaves a population of $3,\!412,\!665$ births.

For Section~\ref{m:sec:natality}, we draw a simple random sample of $n=1500$ from the eligible records.
The birthweight is expressed in kilograms (kg) throughout.
The observed range is $0.550$--$4.970$ kg, the median is $3.290$ kg and the standard deviation is $0.549$ kg.
Weights are recorded in grams, giving $554$ distinct values in the $n=1500$ sample, and $15$ births exceed $4.5$ kg.

The main analysis fits normal, logistic, Student-$t_5$ and minimum-Gumbel location--scale families.
Both score indices $a,b$ use $\mathcal G=\{1,1.01,1.025,1.05,1.075,1.1,1.2,\ldots,2\}$, giving $15$ updating indices and $225$ updating--evaluation pairs.
The three rectangles in Table~\ref{n:tab:rectangles} are specified before conducting the score-path fits.
The prior is uniform on the primary rectangle (see Table~\ref{n:tab:rectangles}), whereas the wider and narrower rectangles are used as alternative prior supports and search regions for a sensitivity analysis.

\begin{table}[htbp]
\centering
\caption{Parameter rectangles in the natality analysis.
The scale is the family's scale parameter, not necessarily its standard deviation.
All entries are in kilograms.}
\label{n:tab:rectangles}
\begin{tabular}{lrr}
\toprule
Rectangle & Location interval & Scale interval\\
\midrule
Primary & $[2,4.5]$ & $[0.15,1.2]$\\
Wider & $[1.5,5]$ & $[0.08,2]$\\
Narrower & $[2.5,4]$ & $[0.2,0.9]$\\
\bottomrule
\end{tabular}
\end{table}

\begin{figure}[htbp]
\centering
\includegraphics[width=\textwidth]{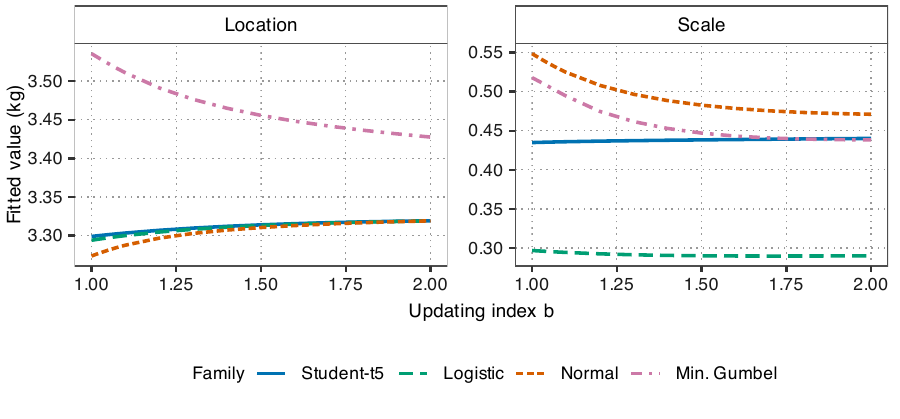}
\caption{Fitted location and scale paths $b\mapsto\widehat\theta_{n,k,b}$ of the four location--scale families for the birthweight data.
The paths are identical on the three rectangles.}
\label{n:fig:paths}
\end{figure}

For each family, updating index and rectangle, the centered empirical score is evaluated on a $121\times121$ parameter grid over the closed rectangle, including its edges and corners.
Grid-local maxima are refined by constrained optimization.
Each of the $180$ searches yields a single refined candidate in the interior and the fitted parameters are identical across the rectangles.
Figure~\ref{n:fig:paths} shows the fitted paths, and Table~\ref{n:tab:fits} gives the fits at the ends of the updating grid.
The location estimates are in $[3.27,3.54]$ and the scale estimates in $[0.29,0.55]$.
The smallest empirical-curvature eigenvalue, in location and scale coordinates, decreases with $b$ for every family.
These are finite-sample diagnostics of the searches and fitted paths and do not prove uniqueness of a population optimum, a uniform population curvature bound, or absence of modes between grid points.

\begin{table}[htbp]
\centering
\caption{Fitted parameters, smallest empirical-curvature eigenvalues and posterior standard deviations at $b=1$ and $b=2$, primary rectangle.
Locations, scales and standard deviations are in kilograms.}
\label{n:tab:fits}
\begin{tabular}{lrrrrrr}
\toprule
& & \multicolumn{2}{c}{Fit} & & \multicolumn{2}{c}{Posterior SD}\\
Family & $b$ & Location & Scale & Eigenvalue & Location & Scale\\
\midrule
Normal         & $1$ & $3.273$ & $0.549$ & $3.32$ & $0.014$ & $0.010$\\
               & $2$ & $3.319$ & $0.471$ & $1.34$ & $0.022$ & $0.019$\\
Logistic       & $1$ & $3.294$ & $0.297$ & $3.81$ & $0.013$ & $0.006$\\
               & $2$ & $3.319$ & $0.290$ & $1.36$ & $0.022$ & $0.012$\\
Student-$t_5$  & $1$ & $3.299$ & $0.435$ & $3.95$ & $0.013$ & $0.010$\\
               & $2$ & $3.319$ & $0.440$ & $1.37$ & $0.022$ & $0.019$\\
Minimum Gumbel & $1$ & $3.536$ & $0.518$ & $3.09$ & $0.014$ & $0.009$\\
               & $2$ & $3.428$ & $0.438$ & $1.35$ & $0.022$ & $0.018$\\
\bottomrule
\end{tabular}
\end{table}

\subsection{Stable scores, posterior quadrature and numerical checks}
\label{n:sec:computation}

For a normalized positive density $p$ and $\epsilon=a-1$, the centered beta score is evaluated using the numerically stable expression
\begin{equation}\label{n:eq:stable-score}
S_a^c(p,y)
 =\frac{\operatorname{expm1}\{\epsilon\log p(y)\}}{\epsilon}
 -\frac1a\int p(z)\,\operatorname{expm1}\{\epsilon\log p(z)\}\,\mathrm{d}z,
 \qquad a>1,
\end{equation}
with $S_1^c(p,y)=\log p(y)$ and $\operatorname{expm1}(x) = \exp(x)-1$.
This avoids cancellation in both $(p(y)^\epsilon-1)/\epsilon$ and $\int p^{1+\epsilon}-1=\int p\,\operatorname{expm1}(\epsilon\log p)$.
The same convention is used for updating and evaluation.
Units and score scaling are held fixed.

The posterior and its deleted versions are computed by quadrature with quadrature nodes $\theta_r$, integration weights $v_r$ and prior density $\pi_k$:
\begin{align}
 w_{r,k,b}^{(-i)}
 &\propto v_r\pi_k(\theta_r)
     \exp\!\left\{\sum_{j=1}^n
          s_{k,b}^c(\theta_r,Y_j)-s_{k,b}^c(\theta_r,Y_i)\right\},
 \qquad \sum_r w_{r,k,b}^{(-i)}=1,
 \label{n:eq:loo-quadrature}\\
 p_{k,b}^{(-i)}(y)&\approx
       \sum_r w_{r,k,b}^{(-i)}f_{k,\theta_r}(y).
 \notag
\end{align}

We use a $61\times61$ grid for the nodes with Simpson weights on a box centered at the posterior mode, with half-widths of eight Laplace standard deviations in each coordinate, intersected with the rectangle.
The box is expanded by half until the log posterior on every box edge inside the rectangle is at least $25$ units below its maximum.
This is necessary for $b\ge1.2$, where the half-width is twelve Laplace standard deviations. Across all families, indices and rectangles, the largest edge value is $25.1$ below the maximum.
Deleting $Y_i$ multiplies the full-data node weights by $\exp\{-s^c_{k,b}(\theta_r,Y_i)\}$, hence we do not need to refit or use importance-sampling correction for the deleted posteriors.
Weights are normalized after subtracting their largest log weight.
The integral in \eqref{n:eq:stable-score} for the predictive mixture is evaluated using Simpson's rule on an equally spaced grid in $y$ that extends $40$ times the largest node scales beyond the range of node locations, with spacing $1/20\text{th}$ of the smallest node scale.

We assess numerical stability for every family and rectangle at $b\in\{1,1.05,1.2,2\}$ using the refinements described next.
While these checks do not guarantee a uniform bound over all $225$ score pairs and all case deletions, they verify the endpoints, the transition region near $b=1$ and the most influential deletions, confirming that quadrature, truncation and reweighting errors are orders of magnitude smaller than the paired standard errors.
Exact deleted-data refits, with a new mode and quadrature box, are computed for $20$ randomly chosen observations and for the three observations with the largest total-variation effect of deletion on the posterior.
The largest difference from the reweighted LOO is $<10^{-9}$.
A $91\times91$ grid on a box of ten Laplace standard deviations changes the LOO utilities by at most $1.1\times10^{-8}$, and a $y$ grid half as fine and half as wide by at most $5.5\times10^{-8}$.
Similarly, the rectangle choice does not affect the results, as the utilities agree across the three rectangles to $10^{-12}$.
The largest total-variation distance between a deleted and the full posterior is $0.29$, for the minimum-Gumbel family at $b=1$.
Posterior standard deviations range over $0.013$--$0.022$ kg for location and $0.006$--$0.019$ kg for scale and increase with $b$ (Table~\ref{n:tab:fits}).

\subsection{Influence functions and multiplier calibration}
\label{n:sec:influence}

The additional bands in this supplement are centered at the actual LOO utilities using the influence of the in-sample posterior predictive utility.
Let $\widehat p_{k,b}=\sum_r w_{r,k,b}f_{k,\theta_r}$ be the full-data posterior predictive density and $\bar U_{k}(a,b)=P_nS^c_a(\widehat p_{k,b},\cdot)$.
Differentiating $\bar U_k(a,b)$ in the observation weights of the generalized posterior gives the influence of observation $i$,
\begin{equation}\label{n:eq:pp-influence}
 \widehat h_{k,i}(a,b)
 =S_a^c(\widehat p_{k,b},Y_i)-\bar U_k(a,b)
 +\sum_r w_{r,k,b}\,\{G_{k,a}(\theta_r)-\bar G_{k,a}\}\,s^c_{k,b}(\theta_r,Y_i),
\end{equation}
where $G_{k,a}(\theta)=\sum_{j=1}^n\widehat p_{k,b}(Y_j)^{a-2}f_{k,\theta}(Y_j)-n\int\widehat p_{k,b}^{\,a-1}f_{k,\theta}$ and $\bar G_{k,a}=\sum_rw_{r,k,b}G_{k,a}(\theta_r)$.
The last term is the posterior covariance between the derivative of the utility and the updating score of $Y_i$.
Proposition~\ref{v:prop:pp-equivalence} establishes uniform equivalence with the fitted influence for these location--scale models under its stated support and population conditions. The finite-sample differences below are nevertheless appreciable.
A central finite-difference check of \eqref{n:eq:pp-influence} agrees to $1.3\times10^{-6}$.
Its correlation with the fitted influence is $\ge0.992$ for every family and index pair, and the ratio of its standard deviation to that of the fitted influence is in $[0.82,1.00]$.
The smallest ratios are for the minimum-Gumbel family at $a=1$ and $b\ge1.8$.

The multiplier calibration uses $R=9999$ Rademacher draws. The floor fraction is fixed throughout the numerical study; we do not examine sensitivity to other values of this fraction. The ratio $\widehat\tau/\widehat\sigma$ diagnoses when the floor matters; the full width also depends on the multiplier critical value.
The variance floor $\varpi\widehat B_\Delta(a)$ uses $\varpi=0.05$, with the benchmark $\widehat B_\Delta(a)$ the largest paired standard deviation over pairs and updating indices at evaluation index $a$.
At $95\%$ the paired critical value is $\widehat d_{0.95}=2.74$, and the individual critical value is $2.49$.
The paired critical value is the same, to two decimals, with fitted influences and with fitted-score centers, and on all three rectangles.
The largest paired standard deviation is $1.44$ at $a=1$ and $0.143$ at $a=2$, so raw band widths are not comparable across evaluation indices.

The following diagnostic concerns only the observed sample and the two matched endpoint pairs; it cannot exclude population variance dominated by rare births.
For every pair of families, the five observations with the largest $|\widehat\Delta_i|$ account for at most $9\%$ of $\sum_i|\widehat\Delta_i|$ at $a=b=1$ and for less than $1\%$ at $a=b=2$.

The gap between LOO and fitted criteria for the minimum-Gumbel family is largest at $(a,b)=(1,2)$, where the LOO, fitted and in-sample posterior predictive log scores are $-0.922$, $-0.950$ and $-0.920$.
The in-sample posterior predictive and LOO utilities are close, and hence the gap is due to replacing the plug-in density by the posterior predictive mixture and not from case deletion.
The $15$ births above $4.5$ kg contribute $0.025$ of the gap of $0.029$.
In the right tail the plug-in minimum-Gumbel density decays doubly exponentially, and averaging over the posterior of the location and scale assigns these observations much more density.

\subsection{Birthweight bands and model confidence sets}
\label{n:sec:data-bands}

As an illustration of the alternative influence, the birthweight figures use the influence of the in-sample posterior predictive utility with respect to the observation weights (Supplementary Section~\ref{n:sec:influence}).
The asymptotic equivalence with the fitted influence is established under the location--scale conditions of Proposition~\ref{v:prop:pp-equivalence}. Their correlations in this sample are at least $0.992$, but their standard deviations differ by up to $18\%$. The reported sample bands and sets are those obtained with the alternative influence; the fitted-influence bands and sets for this sample are not reported.
With $R=9999$ replications of the Rademacher multipliers bootstrap, $\eta=0.05$ and $\varpi=0.05$, the critical value over all model and index pairs is $\widehat d_{0.95}=2.74$.
The utilities and widths at different evaluation indices have different score scales, so the paired standard deviations at $a=1$ are about ten times as large as those at $a=2$.

\begin{figure}[t]
\centering
\includegraphics[width=\textwidth]{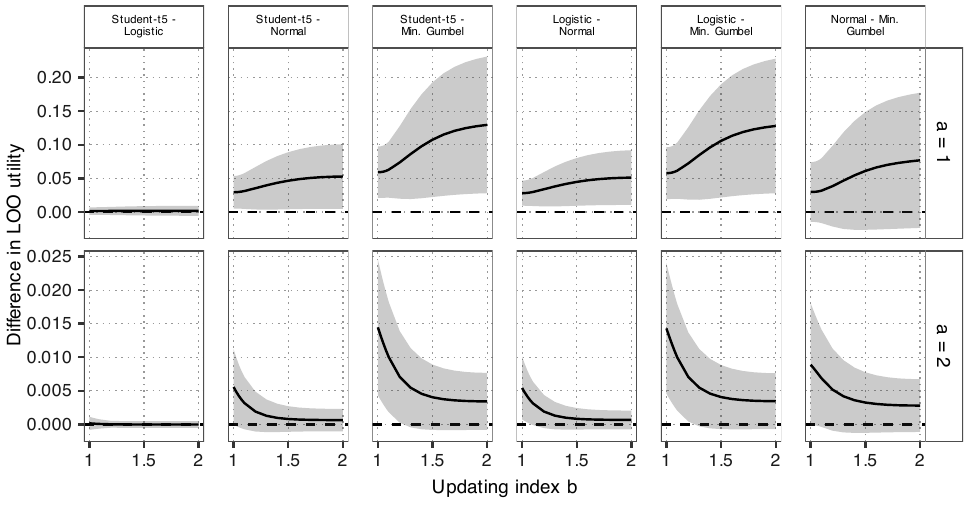}
\caption{Paired differences of actual LOO utilities for the birthweight data at $a=1$ (top) and $a=2$ (bottom).
Shaded regions are $95\%$ simultaneous bands \eqref{m:eq-paired-bands} over all model and index pairs, centered at the LOO differences, with influences of the posterior predictive utility.}
\label{n:fig:loo-bands}
\end{figure}

\begin{figure}[t]
\centering
\includegraphics[width=\textwidth]{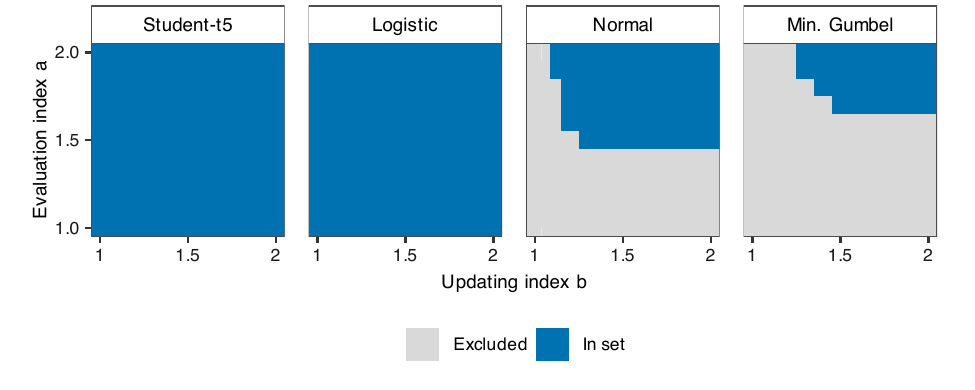}
\caption{Simultaneous $95\%$ model confidence sets based on the posterior predictive influence, $\widehat{\mathcal K}_n(a,b)$ for the birthweight data.
A family is in the set at $(a,b)$ when no other family exceeds it by more than the simultaneous paired margin.}
\label{n:fig:mcs}
\end{figure}

Fig.~\ref{n:fig:loo-bands} shows the bands at the two endpoints, $a=1$ and $a=2$.
The Student-$t_5$ and logistic utilities are almost identical, and the simultaneous $95\%$ confidence band for their difference contains zero everywhere.
Both families exceed the Normal and minimum Gumbel families on more than 135 index pairs, whereas the normal and minimum Gumbel families are never separated.
The resulting model confidence sets \eqref{m:eq-model-set}, shown in Fig.~\ref{n:fig:mcs}, contain Student-$t_5$ and logistic at all indices, the normal family at $55$ index pairs and the minimum Gumbel family at $29$ of these.
The Normal and minimum Gumbel are included only for large evaluation and updating indices, i.e., when poorly fitted observations are downweighted the data does not separate the models.
The sets are constructed with a common critical value over the whole grid. In the untrimmed cohort, the rare births above $6$ kg account for $99.9\%$ of the direct log-score variance for minimum Gumbel at $(a,b)=(1,2)$ (Table~\ref{n:tab:population-tail}); none occurred in the observed sample. Thus the minimum-Gumbel exclusions near logarithmic evaluation are descriptive of the computed bands, not evidence of reliable nominal coverage for the untrimmed population.
For the fitted influence, Corollary~\ref{m:cor-model-set} guarantees asymptotic simultaneous inclusion of the population-best families, also at data-selected indices.
Proposition~\ref{v:prop:pp-equivalence} gives the same asymptotic guarantee for these bands under its stated conditions.

Along the matched path $a=b$, the studentized difference $\sqrt n\widehat\Delta(b,b)/\widehat\tau(b,b)$ between Student-$t_5$ and logistic changes sign between updating indices $b=1.7$ and $b=1.8$, but it stays within $[-0.17,0.72]$ throughout.
The pointwise inversion set \eqref{m:eq-switch-set} uses the unfloored $\widehat\sigma$ instead of $\widehat\tau$.
Here, the floor is active at $6$ of the $15$ indices on this path, but $\sqrt n|\widehat\Delta(b,b)|/\widehat\sigma(b,b)\le0.72$ throughout, so the pointwise set contains all 15 evaluated nodes and the data do not localize a switch.
Proposition~\ref{m:prop-switch} requires a transverse crossing of the population utilities, which these data neither support nor rule out.

\subsection{Population targets}
\label{n:sec:population}

The coverage study in Section~\ref{m:sec:coverage} samples without replacement from a finite population derived from the $3,\!412,\!665$ singleton births of the 2024 file that pass the screening of Section~\ref{n:sec:data}.
These birthweights range over $0.227$--$8.160$ kg, and $139$ ($0.004\%$) exceed $6$ kg.
Under the logarithmic score, the minimum-Gumbel family is dominated by these births.
Retaining them, the minimum-Gumbel influence standard deviation at $a=1$ is up to $26$ times larger than after trimming (Fig.~\ref{m:fig:population-sd} of the main paper), and at $(a,b)=(1,2)$ these births contribute almost all of the variance of the score (Table~\ref{n:tab:population-tail}).
The normal approximation for the minimum-Gumbel utilities near $a=1$ then depends on whether one of those births is drawn, which happens in at most $12\%$ of the samples at the sizes considered and so cannot be assessed.
We therefore trim the population to the $3,\!412,\!526$ births with birthweight $\leq 6\text{ kg}$.
The generating law $P_0$ is the empirical distribution of these births, and all population quantities are computed exactly from the $5,\!152$ distinct birthweights and their frequencies in the trimmed population.

For every family and updating index, $\theta^\star_{k,b}$ is the maximizer of $P_0s_{k,b}(\theta,\cdot)$ computed with grid search and refinement of Section~\ref{n:sec:data}.
All $60$ population maximizers are interior, each search gives a single refined maximum, and the gradient norms at the maximizers are below $2\times10^{-8}$.
The population locations are in $[3.27,3.53]$ and the scales in $[0.29,0.56]$ (Table~\ref{n:tab:population}).
The smallest population-curvature eigenvalue is attained at $b=2$ for every family, with values $1.339$ for the normal, $1.358$ for the logistic, $1.361$ for the Student-$t_5$ and $1.314$ for the minimum-Gumbel family.
The population parameters differ from the sample fits of Table~\ref{n:tab:fits} by at most $0.007$ kg over the whole updating grid.

\begin{table}[htbp]
\centering
\caption{Population parameters $\theta^\star_{k,b}$ and smallest population-curvature eigenvalues at $b=1$ and $b=2$.
Locations and scales are in kilograms.}
\label{n:tab:population}
\begin{tabular}{lrrrr}
\toprule
Family & $b$ & Location & Scale & Eigenvalue\\
\midrule
Normal         & $1$ & $3.273$ & $0.555$ & $3.24$\\
               & $2$ & $3.314$ & $0.472$ & $1.34$\\
Logistic       & $1$ & $3.294$ & $0.297$ & $3.82$\\
               & $2$ & $3.314$ & $0.290$ & $1.36$\\
Student-$t_5$  & $1$ & $3.299$ & $0.433$ & $3.98$\\
               & $2$ & $3.314$ & $0.441$ & $1.36$\\
Minimum Gumbel & $1$ & $3.535$ & $0.523$ & $3.05$\\
               & $2$ & $3.422$ & $0.439$ & $1.31$\\
\bottomrule
\end{tabular}
\end{table}

In the coverage analysis we target $U_k(a,b)=P_0s_{k,a}(\theta^\star_{k,b},\cdot)$ and $\Delta_{kl}=U_k-U_l$, the common limits of the actual LOO, posterior predictive and fitted utilities.
The population standard deviations $\sigma_k(u)$ and $\sigma_{kl}(u)$ of $h_k(u)$ and $h_k(u)-h_l(u)$, with $h_k$ defined in Section~\ref{n:sec:protocol}, are the limits of the band standard deviations.
The score-only and independence variants of ablations (A) and (C) described in Section~\ref{n:sec:protocol} are computed in the same way.
Student-$t_5$ has the largest population utility at $162/225$ index pairs and the logistic family at the other $63$, all with $a\ge1.5$.
The margins are at most $9.7\times10^{-5}$ where the logistic family is best and at most $4.8\times10^{-3}$ where Student-$t_5$ is best.
Along the matched path $a=b$, the Student-$t_5$ minus logistic difference $\Delta_{kl}(b,b)$ changes sign once, at $b^\star=1.494$, located by root finding along the path with both families refitted at each evaluated $b$.

Table~\ref{n:tab:population-separation} compares the population differences with their standard deviations for the sample sizes considered in Section~\ref{n:sec:protocol}.
With the critical value $\widehat d_{0.95}=2.74$ of Section~\ref{n:sec:influence} as a reference, no pair has $\sqrt n|\Delta_{kl}|/\sigma_{kl}>2.74$ at any index pair when $n=500$, and the Student-$t_5$ and logistic families never do.
The other pairs exceed it at $108$--$213$ index pairs when $n=1500$ and at $140$--$225$ when $n=3000$.

\begin{table}[htbp]
\centering
\caption{Population utility differences over the $225$ index pairs, primary rectangle, population trimmed at $6$ kg.
The last three columns count the index pairs with $\sqrt n|\Delta_{kl}|/\sigma_{kl}>2.74$.}
\label{n:tab:population-separation}
\begin{tabular}{lcrrrr}
\toprule
& & & \multicolumn{3}{c}{Index pairs $\sqrt n|\Delta_{kl}|/\sigma_{kl}>2.74$ }\\
Pair & Sign & $\max|\Delta_{kl}|/\sigma_{kl}$ & $n=500$ & $n=1500$ & $n=3000$\\
\midrule
Student-$t_5$ -- logistic         & $\pm$  & $0.042$ & $0$ & $0$   & $0$\\
Student-$t_5$ -- normal           & $+$    & $0.099$ & $0$ & $113$ & $168$\\
Student-$t_5$ -- minimum Gumbel   & $+$    & $0.112$ & $0$ & $213$ & $225$\\
Logistic -- normal                & $+$    & $0.117$ & $0$ & $148$ & $176$\\
Logistic -- minimum Gumbel        & $+$    & $0.115$ & $0$ & $209$ & $225$\\
Normal -- minimum Gumbel          & $+$    & $0.093$ & $0$ & $108$ & $140$\\
\bottomrule
\end{tabular}
\end{table}

Figure~\ref{m:fig:population-sd} of the main paper shows the population influence standard deviations at $a=1$ and $a=2$.
For the normal, logistic and Student-$t_5$ families they are largest at $a=1$, and trimming hardly changes them.
For the minimum-Gumbel family at $a=1$, even the trimmed population influence standard deviations increase with $b$ to about $2.8$ at $b=2$, compared to $1.58$ in the untrimmed sample of Section~\ref{n:sec:data}. Table~\ref{n:tab:population-tail} separately reports the direct score variance, including the untrimmed value.
Even after trimming, the right tail is very influential for this family at $a=1$: the $0.09\%$ of births above $5$ kg account for roughly $66\%$ of the variance of the score term at $(a,b)=(1,2)$, and a sample of size $500$ contains one of them with probability of only about one third (Table~\ref{n:tab:population-tail}).
The normal approximation for the minimum-Gumbel utilities near $a=1$ is therefore expected to be less accurate than for the other families at the smaller sample sizes.

\begin{table}[htbp]
\centering
\small
\setlength{\tabcolsep}{3.5pt}
\caption{Minimum-Gumbel score at $(a,b)=(1,2)$ in the untrimmed population and in the population trimmed at $6$ kg: standard deviation of $s_{k,1}(\theta^\star_{k,2},\cdot)$ with and without the births above the tail threshold, the number of these births and their share of the score variance, and the probability that a sample of size $n$ contains at least one of them.}
\label{n:tab:population-tail}
\begin{tabular}{lrrrrrrrr}
\toprule
& & & \multicolumn{2}{c}{Standard deviation} & & \multicolumn{3}{c}{Probability in sample}\\
Population & Threshold & Births above & All & Without & Var.\ share & $n=500$ & $1500$ & $3000$\\
\midrule
Untrimmed & $6$ kg & $139$     & $74.4$ & $2.78$ & $99.9\%$ & $0.020$ & $0.059$ & $0.115$\\
Trimmed   & $5$ kg & $2,\!999$ & $2.79$ & $1.63$ & $65.8\%$ & $0.356$ & $0.733$ & $0.928$\\
\bottomrule
\end{tabular}
\end{table}

\subsection{Coverage study and ablation protocol}
\label{n:sec:protocol}
For the coverage study we consider sample sizes in $n\in \{500, 1500, 3000\}$.
In each of $1000$ replications, we nest the three sample sizes by choosing the first $n$ observations from $3000$ births drawn without replacement from the population of Section~\ref{n:sec:population}.
Since the sampling fraction is below $0.1\%$, we expect that sampling without replacement is practically indistinguishable from independent sampling from $P_0$.
The population targets, utility differences and ranking switch of Section~\ref{n:sec:population} are computed before, and independently of, the replications.

Empirical fits and full influences are computed on every replication.
For the baseline and fitted-influence procedures, coverage, band widths and model-confidence-set sizes use centers from the LOO posterior prediction, evaluated by the quadrature of Section~\ref{n:sec:computation}.

Let $g_{k,u}=s_{k,a}(\theta_{k,b}^\star,\cdot)$, $r_{k,u}=P_0\nabla_\theta s_{k,a}(\theta_{k,b}^\star,\cdot)$ and
\[
 h_k(u)=g_{k,u}-P_0g_{k,u}
       +r_{k,u}^{\mathsf T}J_{k,b}^{-1}\psi_{k,b}^\star,
 \qquad u=(a,b).
\]
All ablations described below use the same simulated data and tuning grid.
The following comparisons isolate distinct approximation choices.

\paragraph{(A) Paired covariance versus model independence.}
We compare common multipliers across models with separate multiplier sequences for each model, preserving the within-model index dependence.
The paired variance is
\[
 \Var\{h_k(u)-h_l(u)\}
 =\Var h_k(u)+\Var h_l(u)-2\Cov\{h_k(u),h_l(u)\},
\]
whereas the independence calculation uses $\Var h_k(u)+\Var h_l(u)$.
We report coverage, average band width, average confidence-set cardinality and exclusion of inferior models.

\paragraph{(B) Pointwise versus simultaneous calibration.}
We replace the simultaneous multiplier critical value by the pointwise normal quantile, keeping the actual LOO centers and the same full, paired influence estimates and standard errors.
We report average pointwise coverage and the probability that all pairwise grid intervals cover together, with simultaneous family coverage as the primary comparison.

\paragraph{(C) Full influence versus score-only influence.}
We compare $h_k$ with $g_{k,u}-P_0g_{k,u}$ using the same common multipliers.
Writing $v_k=r_{k,u}^{\mathsf T}J_{k,b}^{-1}\psi_{k,b}^\star$, the variance difference is
\[
 \Var(h_k)-\Var(g_{k,u})
       =\Var(v_k)+2\Cov(g_{k,u},v_k).
\]
Dropping estimation effects can therefore either increase or decrease variance under mismatch.
On a regular matched path, $r_{k,(b,b)}=0$ provides a useful first-order check.

\paragraph{(D) Actual LOO versus the fitted criterion.}
For each sample size we report the signed gaps and empirical quantiles of
\begin{equation}\label{n:eq:ablation-d}
 D_n=\sqrt n\max_k\max_{(a,b)\in\mathcal R_{\mathrm{grid}}}
 \left|\widehat U_{n,k}^{\rm LOO}(a,b)
       -P_ns_{k,a}(\widehat\theta_{n,k,b})\right|,
\end{equation}
where $\mathcal R_{\mathrm{grid}}$ is the numerical grid in Section~\ref{m:sec:natality}.
A model-complexity correction of order $d_k/n$ is a useful second-order heuristic in regular fixed-dimensional problems, but the first-order LOO theorem alone does not provide this rate.
Here, deletion and scoring the posterior predictive mixture can contribute different terms and a separate second-order argument would be needed to identify their coefficient.
The natality value $D_n=1.11$ (Section~\ref{n:sec:influence}) shows that the gap can be appreciable at $n=1500$ under mismatch.

For a one-dimensional path $u(t)$, we distinguish the single-crossing inversion set from the simultaneous-band inversion set:
\begin{align}
 \widehat{\mathcal C}_{\rm pw}
 &=\{t:\sqrt n|\widehat\Delta_{kl}\{u(t)\}|
             \le z_{1-\eta/2}\widehat\sigma_{kl}\{u(t)\}\},
 \label{n:eq:switch-sets}\\
 \widehat{\mathcal C}_{\rm sim}
 &=\{t:\sqrt n|\widehat\Delta_{kl}\{u(t)\}|
             \le c^*_{1-\eta}\widehat\tau_{kl}\{u(t)\}\}.
 \notag
\end{align}
Here, $\widehat\sigma$ is the paired standard deviation and $\widehat\tau$ is the scale used for the simultaneous band.
At a single regular crossing with positive variance, the pointwise normal construction has limiting coverage $1-\eta$.
Simultaneous inversion, on the other hand, has coverage at least $1-\eta$ under the corresponding band result.
In the Monte Carlo study, coverage proportions of the switch sets are determined by checking whether they contain the population crossing $t^\star$ itself.
To evaluate this, both families are also fitted at $u(t^\star)$ in every replication.
For the simultaneous set, $\widehat\tau$ at $u(t^\star)$ uses the variance floor at the evaluation index of $u(t^\star)$, whose benchmark is the largest paired standard deviation over all pairs and the $b$ grid.
The check at the additional crossing is an empirical coverage diagnostic; a guarantee for simultaneous inversion there requires calibration over a region including that index. The length of the sets is summarized by the number of retained grid nodes.
Matched-path figures use studentized differences, because raw score magnitudes have different scales across $b$.

\subsection{Monte Carlo results}
\label{n:sec:mc-results}

The results are based on $1000$ replications from the trimmed population of Section~\ref{n:sec:population}, each with nested samples of $n=500$, $1500$ and $3000$.
All fits are interior with positive curvature, and all band variants are computed in every replication.
The bands are reconstructed from the standard deviations and critical values with the floor $\varpi=0.05$ of Section~\ref{n:sec:influence}.
A band covers when it contains the population difference $\Delta_{kl}(u)$ of Section~\ref{n:sec:population}, and simultaneous coverage requires this for all six pairs at all index pairs.
For the three pairs without the minimum-Gumbel family, the whole procedure is applied to only these three families.
The variance floor uses the largest standard deviation over their pairs, and the critical values are calibrated over their pairs with the same multipliers.
Table~\ref{m:tab:mc} of the main paper reports the simultaneous coverage using the fitted influence. The baseline for the additional ablations A--D below is the posterior-predictive influence.
Table~\ref{n:tab:mc-ablations} reports coverage, widths and model confidence sets for both influences and the additional ablations.

\begin{table}[htbp]
\centering
\small
\setlength{\tabcolsep}{4pt}
\caption{Monte Carlo results by band construction and sample size.
Simultaneous coverage is over all six pairs (``All''), over the three pairs excluding minimum Gumbel with the procedure applied to these families alone (``Non-Gum.'').
Monte Carlo standard errors of the coverage proportions are at most $0.016$.
Pointwise coverage is averaged over the three regular pairs and $225$ index pairs.
The width ratio is the median, over replications, pairs and index pairs, of the half-width relative to the posterior-predictive baseline band.
The last three columns concern the model confidence sets: the probability that the set contains the population-best family at every index pair, the average set size, and the average proportion of inferior families excluded.
$1000$ replications.}
\label{n:tab:mc-ablations}
\begin{tabular}{lrrrrrrrr}
\toprule
 & & \multicolumn{2}{c}{Simultaneous} & & & & & \\
 & & \multicolumn{2}{c}{coverage} & Pointwise & Width & Contains & & Excludes \\
Bands & $n$ & All & Non-Gum. & coverage & ratio & best & Size & inferior\\
\midrule
Posterior predictive        & $500$  & $0.610$ & $0.802$ & $0.968$ & $1$     & $0.968$ & $3.58$ & $0.14$\\
                            & $1500$ & $0.774$ & $0.901$ & $0.991$ & $1$     & $0.987$ & $2.45$ & $0.52$\\
                            & $3000$ & $0.821$ & $0.916$ & $0.988$ & $1$     & $0.986$ & $2.14$ & $0.62$\\
A: separate multipliers     & $500$  & $0.972$ & $1.000$ & $1.000$ & $4.73$  & $1.000$ & $4.00$ & $0.00$\\
                            & $1500$ & $0.975$ & $1.000$ & $1.000$ & $4.61$  & $1.000$ & $3.98$ & $0.01$\\
                            & $3000$ & $0.974$ & $1.000$ & $1.000$ & $4.58$  & $1.000$ & $3.84$ & $0.05$\\
B: pointwise quantile       & $500$  & $0.346$ & $0.698$ & $0.912$ & $0.73$  & -- & -- & --\\
                            & $1500$ & $0.477$ & $0.808$ & $0.946$ & $0.71$  & -- & -- & --\\
                            & $3000$ & $0.514$ & $0.811$ & $0.941$ & $0.71$  & -- & -- & --\\
C: score-only influence     & $500$  & $0.504$ & $0.780$ & $0.969$ & $1.02$  & $0.974$ & $3.54$ & $0.15$\\
                            & $1500$ & $0.682$ & $0.892$ & $0.991$ & $1.02$  & $0.995$ & $2.47$ & $0.51$\\
                            & $3000$ & $0.719$ & $0.904$ & $0.989$ & $1.02$  & $0.990$ & $2.17$ & $0.61$\\
D: fitted-criterion centers & $500$  & $0.622$ & $0.837$ & $0.974$ & $1$     & $0.972$ & $3.41$ & $0.19$\\
                            & $1500$ & $0.801$ & $0.919$ & $0.992$ & $1$     & $0.990$ & $2.41$ & $0.53$\\
                            & $3000$ & $0.829$ & $0.926$ & $0.989$ & $1$     & $0.987$ & $2.13$ & $0.62$\\
Fitted influence           & $500$  & $0.747$ & $0.846$ & $0.976$ & $1.02$  & $0.973$ & $3.66$ & $0.11$\\
                            & $1500$ & $0.848$ & $0.916$ & $0.992$ & $1.01$  & $0.987$ & $2.52$ & $0.49$\\
                            & $3000$ & $0.854$ & $0.922$ & $0.989$ & $1.00$  & $0.986$ & $2.16$ & $0.61$\\
\bottomrule
\end{tabular}
\end{table}

\begin{table}[htbp]
\centering
\caption{Posterior-predictive baseline bands for the minimum-Gumbel pairs near $a=1$.
Pointwise coverage is averaged over the minimum-Gumbel pairs and index pairs in the given region; the smallest cell is at $(a,b)=(1,2)$ for every $n$.
The overestimation is the mean error of the minimum-Gumbel utility difference at $a=1$, and the half-width the median over replications.
A tail birth is a birth above $5$ kg, the threshold of Table~\ref{n:tab:population-tail}.
Monte Carlo standard errors are at most $0.016$ for proportions over all $1000$ replications.}
\label{n:tab:mc-gumbel}
\begin{tabular}{lrrr}
\toprule
 & $n=500$ & $1500$ & $3000$\\
\midrule
\multicolumn{4}{l}{\emph{Pointwise coverage}}\\
\quad Minimum Gumbel, $a=1$                         & $0.899$ & $0.939$ & $0.954$\\
\quad Minimum Gumbel, $a=1$, smallest cell          & $0.733$ & $0.855$ & $0.904$\\
\quad Minimum Gumbel, $a>1$                         & $0.980$ & $0.988$ & $0.989$\\
\quad Other pairs                                   & $0.968$ & $0.991$ & $0.988$\\
\multicolumn{4}{l}{\emph{Minimum Gumbel at $a=1$}}\\
\quad Overestimation                                & $0.026$ & $0.014$ & $0.008$\\
\quad Median half-width                             & $0.098$ & $0.077$ & $0.063$\\
\quad Sample contains a tail birth                  & $0.356$ & $0.752$ & $0.942$\\
\multicolumn{4}{l}{\emph{Simultaneous coverage}}\\
\quad Minimum Gumbel, $a=1$                         & $0.702$ & $0.828$ & $0.883$\\
\quad \quad sample without tail birth$^\dagger$     & $0.578$ & $0.577$ & $0.483$\\
\quad \quad sample with tail birth$^\ddagger$       & $0.927$ & $0.911$ & $0.908$\\
\quad All pairs, except minimum Gumbel at $a\le1.1$ & $0.806$ & $0.914$ & $0.910$\\
\bottomrule
\addlinespace[3pt]
\multicolumn{4}{l}{\footnotesize $^\ddagger$ Based on $356$, $752$ and $942$ replications with tail birth.}\\
\multicolumn{4}{l}{\footnotesize $^\dagger$ Based on $644$, $248$ and $58$ replications without a tail birth.}\\
\end{tabular}
\end{table}

\begin{figure}[htbp]
\centering
\includegraphics[width=\textwidth]{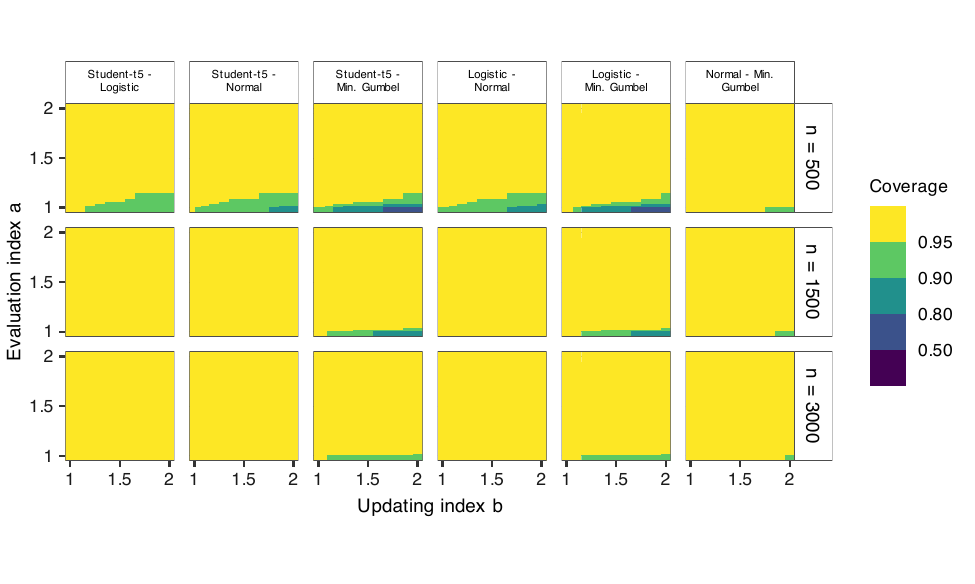}
\caption{Pointwise coverage of the posterior-predictive baseline $95\%$ simultaneous paired bands at each index pair, by pair (columns) and sample size (rows), for the population trimmed at $6$ kg.
Coverage below $90\%$ occurs only for $a\le1.025$.}
\label{n:fig:mc-coverage}
\end{figure}

Figure~\ref{n:fig:mc-coverage} shows that the undercoverage of the posterior-predictive baseline bands is concentrated at the smallest $a$ and the largest $b$, mostly for the minimum-Gumbel pairs, and Table~\ref{n:tab:mc-gumbel} summarizes these pairs.
Their pointwise coverage at $a=1$ approaches the nominal level as $n$ grows, while at $a>1$ it exceeds the nominal level as for the other pairs.
At $a=1$ the minimum-Gumbel utility is overestimated, because the births above $5$ kg that carry most of its influence variance (Table~\ref{n:tab:population-tail}) are often missing from the sample.
The simultaneous coverage of these pairs is above $90\%$ in samples with such a birth, but below $60\%$ in samples without one, so its increase with $n$ comes from the increasing chance of drawing a tail birth.
Excluding only the minimum-Gumbel pairs at $a\le1.1$ brings the simultaneous coverage of the remaining pairs to about $91\%$ for $n\ge1500$.

Ignoring the covariance between models (A) widens the bands by a factor of about $4.6$, so the model confidence sets contain almost all four families.
The pointwise quantile (B) gives bands about $30\%$ narrower, with pointwise coverage approaching the nominal level but substantially lower simultaneous coverage.
The score-only influence (C) and fitted-criterion centers (D) change the widths and the model confidence sets very little.
The fitted influence gives slightly wider bands at $n=500$ and higher simultaneous coverage than the posterior-predictive baseline bands, mostly over all six pairs.
Calibrating over three pairs lowers the median critical value of the posterior-predictive baseline bands by about $12\%$, and the variance floor of the three-pair procedure no longer reflects the large minimum-Gumbel standard deviations at $a\approx1$.

\begin{table}[htbp]
\centering
\caption{Selection, the gap between LOO utility and fitted criterion, and switch sets.
Correct selection is the probability, over replications and index pairs, that the family with the largest LOO utility is the population-best family.
The second row is the probability that it is Student-$t_5$ or logistic, the families that are best somewhere.
$D_n$ is \eqref{n:eq:ablation-d} restricted to one family, and the table shows its median over replications for the minimum Gumbel family and the largest median among the other families.
The switch sets \eqref{n:eq:switch-sets} are for the Student-$t_5$ minus logistic difference along the matched path $a=b$.
``Covers'' is the proportion of replications where the set contains the population crossing $b^\star=1.494$, ``Nodes'' the average number of the $15$ grid nodes in the set, and ``Whole path'' the proportion of replications where it contains all of them.
The probability of containing the grid node $b=1.5$ nearest to $b^\star$ differs from ``Covers'' by at most $0.002$.
``Floor inflation'' is the median over replications of $\widehat\tau/\widehat\sigma$ at $b^\star$, the multiplier on the local standard error before critical-value recalibration ($1$ when the floor is not active).
Monte Carlo standard errors are at most $0.016$.}
\label{n:tab:mc-selection}
\begin{tabular}{lrrr}
\toprule
 & $n=500$ & $1500$ & $3000$\\
\midrule
\multicolumn{4}{l}{\emph{Selection by the largest LOO utility}}\\
\quad Correct                         & $0.606$ & $0.760$ & $0.825$\\
\quad Student-$t_5$ or logistic       & $0.920$ & $0.977$ & $0.992$\\
\multicolumn{4}{l}{\emph{Median of $D_n$}}\\
\quad Largest of the other families   & $0.32$  & $0.22$  & $0.16$\\
\quad Minimum Gumbel                  & $1.32$  & $1.41$  & $1.42$\\
\multicolumn{4}{l}{\emph{Pointwise switch set}}\\
\quad Covers                          & $0.938$ & $0.958$ & $0.943$\\
\quad Nodes (of 15)                   & $13.7$  & $12.2$  & $10.0$\\
\quad Whole path                      & $0.766$ & $0.535$ & $0.238$\\
\multicolumn{4}{l}{\emph{Simultaneous switch set}}\\
\quad Covers                          & $0.994$ & $0.997$ & $0.993$\\
\quad Nodes (of 15)                   & $14.9$  & $14.6$  & $13.5$\\
\quad Whole path                      & $0.980$ & $0.915$ & $0.729$\\
\quad Floor inflation $\widehat\tau/\widehat\sigma$ & $1.12$ & $1.11$ & $1.13$\\
\bottomrule
\end{tabular}
\end{table}

Table~\ref{n:tab:mc-selection} shows that the family with the largest LOO utility is the population-best family increasingly often as $n$ grows, and nearly always one of the two families that are best somewhere.
The table reports $D_n$ on the $\sqrt n$-scaled metric of \eqref{n:eq:ablation-d}.
The minimum-Gumbel median remains around $1.32$--$1.42$ on that scale, while the unscaled discrepancy $D_n/\sqrt n$ decreases with $n$.
The largest median among the other families decreases on the scaled metric as well.
The pointwise switch set contains the population crossing with probability close to the nominal $0.95$ at every $n$, and the simultaneous set, as expected, with probability above $0.99$.
At $b^\star$ the paired standard deviation of Student-$t_5$ and logistic is below $5\%$ of the floor benchmark, which comes from a minimum-Gumbel pair, in most replications, so the median local standard-error multiplier is about $1.12$. This ratio alone does not quantify the change in the inversion set or in its critical value.
Both sets are quite wide, and at $n=3000$ the pointwise set still retains $10$ of the $15$ grid nodes on average and the whole path in about $25\%$ of the replications, so the data localize the change in ranking only weakly.

\subsection{Controlled designs}
\label{n:sec:mc-controlled}

To separate the behavior of the procedures from features of the natality population, we repeat the coverage study with samples drawn i.i.d.\ from two known laws.
We standardize these laws to mean $3.3$ kg and standard deviation $0.55$ kg, matching the natality birthweight population.
The first design uses a normal mixture $0.9\,N(0,1)+0.1\,N(-2,2^2)$, whose long left tail resembles preterm births and under which the Student-$t_5$ and logistic families are again close, with a ranking switch along the matched path at $b^\star=1.641$.
The second design uses density $2\phi(x)\Phi(-4x)$, where $\phi$ and $\Phi$ are the density and CDF of a Standard Normal.
In this design the right tail is much lighter than that of a Gaussian and should favor the minimum-Gumbel family.
In the sense of Table~\ref{n:tab:population-separation}, the minimum Gumbel is separated from every other family at all $225$ index pairs for all $n$ considered.
The population targets are computed as in Section~\ref{n:sec:population}, but on a composite Simpson discretization of the law with step $0.0025$ kg over a range wide enough that the tail contributions to the score moments are negligible.
All $60$ population maximizers are interior with a single maximum in both designs.
Sample sizes, nesting, band constructions and summaries are identical to those of Sections~\ref{n:sec:protocol} and~\ref{n:sec:mc-results}.
We again use $1000$ replications per design, and the tail threshold of Table~\ref{n:tab:mc-gumbel} is replaced by the $0.99967$ quantile of the law.
Table~\ref{n:tab:mc-controlled} summarizes the results.

\begin{table}[htbp]
\centering
\small
\caption{Controlled designs.
The tail threshold is the $0.99967$ quantile of the law.
The tail share is the share of the variance of the minimum-Gumbel score $s_{k,1}(\theta^\star_{k,2},\cdot)$ contributed by the law above it.
Coverage is that of the posterior-predictive baseline bands unless stated otherwise, defined as in Tables~\ref{n:tab:mc-ablations}--\ref{n:tab:mc-selection}.
The switch set is for the Student-$t_5$ minus logistic difference along $a=b$.
Under the skew-normal design no difference changes sign along the matched path.
Monte Carlo standard errors are at most $0.016$ for proportions over all $1000$ replications.}
\label{n:tab:mc-controlled}
\begin{tabularx}{\textwidth}{l *{6}{>{\raggedleft\arraybackslash}X}}
\toprule
 & \multicolumn{3}{c}{Contaminated} & \multicolumn{3}{c}{Skew-normal}\\
 & $n=500$ & $1500$ & $3000$ & $500$ & $1500$ & $3000$\\
\midrule
\multicolumn{7}{l}{\emph{Population}}\\
\quad Skewness, excess kurtosis & \multicolumn{3}{c}{$-1.03$, $3.00$} & \multicolumn{3}{c}{$-0.78$, $0.63$}\\
\quad Best family (index pairs) & \multicolumn{3}{c}{Student-$t_5$ ($190$), logistic ($35$)} & \multicolumn{3}{c}{Minimum Gumbel ($225$)}\\
\quad Min.-Gumbel influence SD at $(1,2)$ & \multicolumn{3}{c}{$2.12$} & \multicolumn{3}{c}{$0.74$}\\
\quad Largest influence SD of other families & \multicolumn{3}{c}{$1.58$} & \multicolumn{3}{c}{$1.01$}\\
\quad Tail threshold, tail share & \multicolumn{3}{c}{$4.95$ kg, $65.9\%$} & \multicolumn{3}{c}{$4.51$ kg, $2.2\%$}\\
\multicolumn{7}{l}{\emph{Simultaneous coverage}}\\
\quad All pairs                     & $0.726$ & $0.834$ & $0.873$ & $0.847$ & $0.904$ & $0.927$\\
\quad Non-Gumbel pairs              & $0.816$ & $0.891$ & $0.935$ & $0.839$ & $0.902$ & $0.920$\\
\quad C: score-only, all pairs      & $0.647$ & $0.766$ & $0.807$ & $0.742$ & $0.815$ & $0.854$\\
\quad C: score-only, non-Gumbel    & $0.796$ & $0.879$ & $0.917$ & $0.743$ & $0.820$ & $0.867$\\
\quad Fitted influence, all pairs  & $0.806$ & $0.862$ & $0.885$ & $0.890$ & $0.921$ & $0.931$\\
\multicolumn{7}{l}{\emph{Minimum-Gumbel pairs at $a=1$}}\\
\quad Pointwise coverage, smallest cell & $0.858$ & $0.922$ & $0.942$ & $0.952$ & $0.975$ & $0.983$\\
\quad Sample contains a tail observation & $0.161$ & $0.405$ & $0.640$ & $0.146$ & $0.394$ & $0.637$\\
\quad Simultaneous coverage, without$^\dagger$     & $0.810$ & $0.854$ & $0.822$ & $0.938$ & $0.954$ & $0.964$\\
\quad Simultaneous coverage, with$^\ddagger$        & $0.950$ & $0.988$ & $0.975$ & $0.945$ & $0.967$ & $0.972$\\
\multicolumn{7}{l}{\emph{Model confidence sets and selection}}\\
\quad Contains best                 & $0.976$ & $0.995$ & $0.993$ & $1.000$ & $1.000$ & $1.000$\\
\quad Size                          & $3.69$  & $2.94$  & $2.30$  & $1.36$  & $1.00$  & $1.00$\\
\quad Correct selection             & $0.634$ & $0.827$ & $0.889$ & $0.999$ & $1.000$ & $1.000$\\
\multicolumn{7}{l}{\emph{Pointwise switch set}}\\
\quad Covers                        & $0.944$ & $0.955$ & $0.947$ & -- & -- & --\\
\quad Nodes (of 15)                 & $12.9$  & $9.3$   & $6.6$   & -- & -- & --\\
\multicolumn{7}{l}{\emph{Simultaneous switch set}}\\
\quad Floor inflation $\widehat\tau/\widehat\sigma$ & $1.32$ & $1.32$ & $1.33$ & -- & -- & --\\
\bottomrule
\addlinespace[3pt]
\multicolumn{7}{l}{\footnotesize $^\dagger$ Based on $839$, $595$ and $360$ (contaminated) and $854$, $606$ and $363$ (skew-normal) replications without tail observations.}\\
\multicolumn{7}{l}{\footnotesize $^\ddagger$ Based on $161$, $405$ and $640$ (contaminated) and $146$, $394$ and $637$ (skew-normal) replications with tail observations.}\\
\end{tabularx}
\end{table}

Under the contaminated design the results are qualitatively those of the main study, with milder undercoverage.
The law has a Gaussian right tail and no extreme observations.
However, the logarithmic score of the minimum-Gumbel family grows exponentially in the right tail, so the $0.03\%$ of the law above the tail threshold again carries two thirds of the minimum-Gumbel score variance at $(a,b)=(1,2)$.
As in Table~\ref{n:tab:mc-gumbel}, the coverage of the minimum-Gumbel pairs at $a=1$ depends on whether the sample contains such an observation.
This indicates that the finite-sample undercoverage is associated with the combination of the minimum-Gumbel score, the right-tail behavior of the generating law, and logarithmic evaluation, rather than arising solely from the finite-population sampling scheme.
The pointwise switch set contains the population crossing with probability close to the nominal $0.95$, and the number of included grid nodes decreases faster with $n$ than in the main study, suggesting that the switch is better localized.
The median local standard-error multiplier at $b^\star$ is about $1.33$, larger than in the main study, because the Student-$t_5$ and logistic families are closer relative to the minimum-Gumbel benchmark.

Under the skew-normal design the right tail is too light for this mechanism, and the minimum-Gumbel pairs have pointwise coverage close to or above the nominal level at every index pair.
Simultaneous coverage over all six pairs increases with $n$ (with fitted-influence coverage $93.1\%$ at $n=3000$), and the undercoverage at $n=500$ comes from the regular pairs near $(a,b)=(1,2)$.
Accordingly, the procedure applied to the three other families alone does not cover more often than the procedure over all six pairs.
With a well-separated best family, the model confidence sets contain it in every replication and reduce to it alone for $n\ge1500$.
Unlike in the main study, dropping the fitting term (C) also lowers the coverage of the regular pairs, even though the score-only bands are about $5\%$ wider in median, so the fitting term matters for how the width is distributed over the index pairs.
In both designs, ablations (A), (B) and (D) and the fitted influence behave as in the main study.

\clearpage
\bibliographystyle{plainnat}
\bibliography{references}
\end{document}